\documentclass{amsart}
\newcommand{\RR}[1]{\textcolor{red}{#1}}
\RequirePackage{ntrees}
\usepackage{amssymb}
\usepackage{amsmath}
\usepackage{amsfonts}
\usepackage{geometry}
\usepackage{bbm}
\usepackage{hyperref}
\usepackage{tikz}
\usepackage{enumitem}
\usepackage{xcolor}
\usepackage{adjustbox}
\usepackage{mathrsfs}
\usepackage{multirow}
\usetikzlibrary{matrix,arrows,decorations.pathmorphing}
\usepackage{verbatim }
\usepackage{mathtools}
\usepackage{mathrsfs}
\usetikzlibrary{arrows.meta, positioning}
\usepackage[author={Sebastian}]{pdfcomment}
\usetikzlibrary{arrows.meta,decorations.markings}
\definecolor{attractorgreen}{HTML}{18826C}
\definecolor{pastblue}{HTML}{2F6EA4}
\definecolor{pastorange}{HTML}{BD702B}
\newcommand{\triplenorm}[1]{\lvert\!\lVert #1 \rVert\!\rvert}

\providecommand{\gIc}{{\gI}_{\mathrm c}}
\providecommand{\gIs}{{\gI}_{\mathrm s}}
\newcounter{cprop}[section]

\newtheorem{theorem}[cprop]{Theorem}

\usepackage{etoolbox}

\makeatletter
\newcommand{\boldsubsubsectionstart}[6]{%
	\@startsection{#1}{#2}{#3}{#4}{#5}{#6\upshape\bfseries}%
}
\patchcmd{\subsubsection}
{\@startsection}{\boldsubsubsectionstart}{}{}

\usepackage{tikz}
\usetikzlibrary{decorations.markings}

\theoremstyle{plain}

\newtheorem{corollary}[cprop]{Corollary}

\newtheorem{lemma}[cprop]{Lemma}
\newtheorem{proposition}[cprop]{Proposition}

\newtheorem{assumption}[cprop]{Assumption}

\numberwithin{equation}{section}
\theoremstyle{definition}
\newtheorem{setting}[cprop]{Setting}

\newtheorem{definition}[cprop]{Definition}

\theoremstyle{definition}
\newtheorem{remark}[cprop]{Remark}

\newcommand{\E}{\mathbb{E}}

\newcommand{\R}{\mathbb{R}}

\newcommand{\Z}{\mathbb{Z}}
\newcommand{\T}{\mathbb{T}}
\renewcommand{\d}{\mathrm{d}}

\newcommand{\vertiii}[1]{{\left\vert\kern-0.25ex\left\vert\kern-0.25ex\left\vert #1 
		\right\vert\kern-0.25ex\right\vert\kern-0.25ex\right\vert}}

\begin{document}
	\title[Random Attractors and Synchronization for Singular SPDEs]
	{Random Attractors and Synchronization for Singular SPDEs}
	\author{A. Blessing Neam\c{t}u}
	\address{Alexandra Blessing Neam\c{t}u\\
		Fachbereich Mathematik und Statistik, Universität Konstanz, Konstanz, Germany}
	\email{alexandra.blessing@uni-konstanz.de}
	
	\author{M. Ghani Varzaneh}
	\address{Mazyar Ghani Varzaneh\\
		Fachbereich Mathematik und Statistik, Universität Konstanz, Konstanz, Germany}
	\email{mazyar.ghani-varzaneh@uni-konstanz.de}

	
	\begin{abstract}
		We study random attractors and synchronization for singular stochastic
		partial differential equations with nonlinear multiplicative noise.
		Our main applications are the generalised parabolic Anderson model
		driven by temporally fractional Gaussian noise and the massive
		dynamical sine--Gordon equation, formulated through its transformed
		remainder. For bounded, sufficiently regular multiplicative
		coefficients, we construct random dynamical systems
		using regularity structures and stationary enhanced models with
		ergodic time-one noise shifts. Pathwise a priori estimates and spatial
		regularisation yield tempered absorbing sets and unique compact
		random pullback attractors whenever the linear drift parameter
		satisfies $\mu<0$. We further derive estimates for the reconstructed
		derivative of the solution map that quantify its dependence on $\mu$
		and control the time-one Lipschitz constants on absorbing sets.
		For sufficiently negative $\mu$, ergodic averaging yields singleton
		random attractors and almost-sure exponential synchronization along
		pullback iterates. In the white-in-time case $H=\frac12$, we identify
		gPAM with its It\^o formulation and establish synchronization
		for every $\mu<0$. 
	\end{abstract}
	\maketitle
	\tableofcontents
	\section*{Introduction}
	\noindent\textbf{Setting.}
	We study random pullback attractors and synchronization for a class of
	singular stochastic partial differential equations (SPDEs) with
	multiplicative noise. Our starting point is the semilinear equation
	\begin{equation}\label{MAIN0}
		\begin{cases}
			(\partial_t-\Delta)u=\mu u+\Sigma(u)\xi,
			& t>0,\\
			u(0,\cdot)=u_0\in C(\mathbb{T}^d).
		\end{cases}
	\end{equation}
	Here $\mu\leq0$ is the linear drift parameter, $\Sigma$ is the
	multiplicative noise coefficient, and $\xi$ is a noise distribution
	singular in both space and time. Our principal applications are the
	generalised parabolic Anderson model (gPAM) with temporally fractional
	noise and the massive dynamical sine--Gordon equation. For sine--Gordon,
	we study the continuous remainder obtained by subtracting the stationary
	Gaussian component. We use regularity structures to interpret the equation and combine
	the resulting pathwise estimates with methods from random dynamical
	systems. We build on the solution theory and differentiability results
	of the companion paper \cite{Gh26}, which studies local dynamics
	near stationary solutions through invariant manifolds and stability
	analysis. To analyse the long-time dynamics, we track the dependence
	on $\mu$ in the pathwise a priori and derivative estimates. These
	estimates yield random pullback attractors for both models for every
	$\mu<0$ and pullback synchronization for sufficiently negative $\mu$.
	
	For gPAM, we assume $\Sigma\in C_b^3(\mathbb R,\mathbb R)$.
	To simplify the exposition and focus on the long-time dynamics, we
	assign parabolic homogeneity $-1-\kappa$, with $0<\kappa<1/3$, to
	the gPAM noise and to the two trigonometric noises in the sine--Gordon
	remainder equation. In this range, the singular products requiring
	renormalization involve at most two noise factors. The pathwise
	arguments developed here can be adapted to the full locally subcritical
	range of noise homogeneities $\alpha>-2$ using the appropriate
	renormalization schemes, provided that $\Sigma$ has sufficiently many
	bounded derivatives and that the corresponding estimates hold for the
	solution and its linearisation.
	
	\noindent\textbf{Literature.}
	The theory of regularity structures \cite{Hai14} provides a pathwise
	solution theory for locally subcritical singular SPDEs. A suitable
	model encodes the driving noise and the singular products needed to
	interpret the equation. For a fixed model, the equation is solved
	as a fixed point problem in a space of modelled distributions.
	The resulting solution map depends continuously on the initial
	condition and the model. This separates the deterministic analysis
	of the equation from the probabilistic construction of the model.
	Constructing the model generally requires renormalisation.
	Suitable counterterms cancel divergences in products involving
	the noise and allow the models to converge. The systematic theory
	developed in \cite{BHZ19,CH16,BCCH21} provides algebraic
	renormalisation maps, establishes convergence of renormalised models,
	and identifies the corresponding renormalised equations.
	The theory of paracontrolled distributions \cite{GIP15} provides
	an alternative approach to the study of singular SPDEs.
	
	These local solution theories must be complemented by a-priori
	estimates to establish global existence and study long-time
	behaviour. For the dynamical $\Phi^4$ models, estimates yielding
	global well-posedness and coming down from infinity were developed
	in \cite{MW17a,MW17b}, with bounds throughout the full subcritical
	regime obtained in \cite{CMW23}. For gPAM, quantitative estimates
	yielding global well-posedness were obtained using regularity
	structures \cite{CFW26} and paracontrolled calculus \cite{SZZ26}.
	The paracontrolled analysis was extended to the whole plane in
	\cite{SZZ26b}. These results cover restricted ranges of noise
	regularities under suitable boundedness and smoothness assumptions
	on the nonlinear coefficient.~A priori bounds throughout the full
	subcritical regime were subsequently established using regularity
	structures in \cite{ES26}, for smooth bounded noise coefficients
	with sufficiently many bounded derivatives.
	
	For the linear parabolic Anderson model driven by fractional
	Gaussian noise, Feynman--Kac representations were established for
	noise derived from a fractional Brownian sheet, under suitable
	conditions on the Hurst parameters \cite{HNS11}. For temporally
	fractional noise with Hurst parameter $H\in(1/4,1/2)$, such
	representations were obtained under suitable regularity assumptions
	on the spatial covariance \cite{HLN12}. Further results include
	precise moment asymptotics and moment Lyapunov exponents for
	Skorohod solutions \cite{Che17}, as well as moment estimates for
	both Skorohod and renormalised Stratonovich solutions in singular
	fractional Gaussian environments \cite{CDOT21}.
	
	The two-dimensional dynamical sine--Gordon equation arises from
	stochastic quantisation of the sine--Gordon Euclidean field theory.
	Local well-posedness for $\beta^2<16\pi/3$ was established using
	regularity structures in \cite{HS16}, and the local theory was
	extended to the full subcritical regime $\beta^2<8\pi$ in
	\cite{CHS18}. After subtracting the Gaussian component, the equation
	takes a gPAM-type form, allowing the estimates of \cite{CFW26} to
	yield global well-posedness slightly beyond the first threshold
	$\beta^2=4\pi$. Global well-posedness for
	$\beta^2<6\pi$ was proved in \cite{BC26}. The associated sine--Gordon
	measures have also been constructed through stochastic quantisation
	in finite and infinite volume for $\beta^2<4\pi$ \cite{GHOZ25},
	and through a forward--backward stochastic differential equation
	approach in infinite volume for $\beta^2<6\pi$ \cite{GM24}.
	\begin{comment}
		Random dynamical systems \cite{Arn98} provide a pathwise framework
		for studying pullback attraction, invariant manifolds, and
		synchronization. A random pullback attractor is an invariant random
		compact set that attracts each bounded deterministic set almost
		surely. Early constructions and the general theory
		appear in \cite{BCF93,CF94,CDF97}, while different notions of
		attraction and minimality are discussed in \cite{Sch02,CS18}.
		Applications include random attractors for reaction--diffusion
		equations on unbounded domains \cite{BLW09}. \textcolor{blue}{why is this relevant? please mention the ref in suggestions referring to attractors for spdes with additive or linear multiplicative noise using flow transformations. For pathwise arguments relying on rough path theory we refer to \cite{BNS25}.} For stochastic
		parabolic equations, pathwise mild solutions were used to construct
		random exponential attractors in \cite{KNS21}. For equations with
		nonlinear multiplicative rough noise, the existence and regularity
		of random pullback attractors were established using rough path
		methods in \cite{BNS25}. 
	\end{comment}
	
	Random dynamical systems~\cite{Arn98} provide a pathwise framework for
	studying pullback attraction, invariant manifolds, and synchronization.
	A global random pullback attractor is a compact invariant random set
	that attracts each bounded deterministic set almost surely in the
	pullback sense. Early constructions and the general theory appear
	in~\cite{BCF93,CF94,CDF97}, while different notions of attraction and
	minimality are discussed in~\cite{Sch02,CS18}. For certain SPDEs with
	additive or scalar linear multiplicative noise, flow transformations
	reduce the SPDE to an evolution equation with random
	coefficients~\cite{DLS03,DLS04}. This approach was used to construct
	random attractors in~\cite[Sections~5 and~6]{CF94}. Subsequent
	applications include locally monotone SPDEs driven by additive
	L\'evy noise~\cite{GLS20} and the two-dimensional stochastic
	Navier--Stokes equations driven by additive or scalar linear
	multiplicative noise~\cite{WKM23}. A pathwise mild formulation has
	also been used to construct nonautonomous random pullback exponential
	attractors for parabolic SPDEs with additive noise and time-dependent
	random operators~\cite{KNS21}. Rough path methods can construct
	solution cocycles directly from enhanced driving signals, independently
	of flow transformations. This approach has yielded random pullback
	attractors for SPDEs with nonlinear multiplicative noise~\cite{BNS25}.
	When the pullback attractor is a singleton, trajectories driven by the
	same realisation of the noise converge almost surely to a common random
	point in the pullback limit. Sufficient conditions for singleton weak
	random attractors were obtained using monotonicity and ergodicity
	in~\cite{CS04}, and further criteria were given in~\cite{FGS17}.
	Order-based coupling yields exponential synchronization in probability
	for a class of stochastic reaction--diffusion equations~\cite{BS20}.
	For systems of stochastic reaction--diffusion equations, estimates
	on the top Lyapunov exponent were used to establish synchronization
	in probability~\cite{GT24}. A weak form of synchronization was also
	established for a class of SDEs driven by additive fractional Brownian
	motion~\cite{BNGH26}.
	
	For the dynamical $\Phi^4_d$ models, $d=2,3$, driven by additive
	space--time white noise, synchronization uniform in the initial
	conditions was proved in~\cite{GT20}, with exponentially decaying
	moment bounds. The proof combines coming-down-from-infinity estimates,
	order preservation, and exponential mixing of the associated Markov
	semigroup. Its white-noise semiflow framework requires independence of
	the forcing on disjoint time intervals. For KPZ-type equations
	with additive forcing, almost-sure exponential synchronization modulo
	spatial constants was established in~\cite{R22}, including an example
	with temporally fractional forcing of Hurst parameter $H>1/2$ and a
	smooth spatial profile. The Cole--Hopf transform reduces the KPZ equation to a linear stochastic heat equation with multiplicative noise. The proof combines contraction of the resulting strictly positive solution operators in Hilbert's projective metric with ergodicity of the noise shift. For the SPDEs with nonlinear multiplicative noise considered here, we obtain contraction directly from pathwise derivative estimates for the solution maps and ergodicity of the noise shift. 
	
	\noindent\textbf{Main ideas and technical challenges.}
	The first challenge is to construct a solution map that depends
	continuously on the initial condition and satisfies the cocycle property
	for all initial conditions and times on a single invariant set of full
	probability. In infinite-dimensional spaces, the standard Kolmogorov
	continuity criterion is not directly applicable
	\cite[Section~9.1.2]{DZ14}. To overcome this difficulty, we use
	the pathwise solution theory based on regularity structures.
	\begin{comment}
		The first challenge is to construct a solution map that depends
		continuously on the initial condition and satisfies the cocycle property
		for all initial conditions and times on a single invariant set of full
		probability. \textcolor{blue}{the issue with the nullsets is well-known by now, i would just say in one sentence that Kolmogorov's criterion breaks down in infinite dim and we use a pathwise approach based on reg structures. The other text is not relevant for the aims of this work } In the classical It\^o framework, the exceptional null set
		may depend on the initial condition. Even in finite dimensions, global
		existence for each fixed initial condition need not yield a global
		continuous stochastic flow on a common set of full probability
		\cite{LS11}. In an infinite-dimensional phase space, the standard
		Kolmogorov continuity theorem does not directly give continuity with
		respect to the initial condition \cite[Section~9.1.2]{DZ14}. For many
		equations with additive or scalar linear multiplicative noise, a suitable
		transformation reduces the equation to a random evolution equation and
		allows one to construct a continuous cocycle \cite{DLS03,DLS04}. For the
		nonlinear multiplicative noise considered here, we use the pathwise
		solution theory provided by regularity structures.
	\end{comment}

	Following \cite{Gh26}, we realise the renormalised model as a random
	element of a Polish space of admissible models. We take this space,
	equipped with the law of the renormalised model, as our noise space.
	The time shifts preserve this law. On a single invariant set of full
	probability, the pathwise solution theory applies simultaneously to all
	initial conditions. For each fixed model, the solution map is
	deterministic and depends continuously on the initial condition.
	Restarting the equation from the state reached at time $s$ with the
	model shifted by $s$ gives, by uniqueness, the continuation of the
	original solution. This gives the cocycle property for all initial
	conditions and times on the same invariant set. For the sine--Gordon
	equation, we apply this construction to the remainder obtained by
	subtracting the stationary Gaussian component.
	
	The next challenge is to derive estimates that retain the damping due
	to the linear drift while controlling the dependence on the enhanced
	noise. Building on \cite{CFW26,ES26}, we obtain a-priori bounds that
	separate the contribution of the initial condition from terms depending
	only on the enhanced model. For $\mu<0$, the contribution of the initial
	condition decays exponentially. Thus, at a fixed observation time, it
	tends to zero as the initial time tends to minus infinity, uniformly
	over each bounded deterministic set of initial conditions. This yields
	a random pullback absorbing ball. The explicit dependence of its radius
	on the model norms allows us to use moment estimates for these norms to
	prove that the radius is tempered. Regularisation at positive times then
	gives bounds in a spatial H\"older space of positive regularity. The
	compact embedding of this space into $C(\mathbb{T}^d)$ provides the
	compactness needed to obtain a random pullback attractor.
	
	%To prove synchronization, we estimate the derivative of the time-one
	%solution map on the absorbing balls. This gives a random Lipschitz bound
	%whose logarithm is integrable and has negative expectation for
	%sufficiently negative $\mu$. Iterating the estimate along the inverse
	%time-one noise shift gives a product of Lipschitz bounds. By Birkhoff's
	%ergodic theorem, this product decays exponentially almost surely in
	%pullback time. By invariance, the diameter of the attractor at the
	%observation time is bounded by this product times the diameter of the
	%absorbing ball at the initial time. Since the absorbing radius is
	%tempered, the latter diameter grows at most subexponentially as the
	%initial time tends to minus infinity. The resulting bound tends to zero,
	%so the random pullback attractor has zero diameter and consists of a
	%single random point. The argument relies on pathwise estimates and the
	%ergodicity of the shifts on the model space, and thus also applies to
	%temporally fractional forcing.
	
	To prove synchronization, we bound the derivative of the time-one
	solution map uniformly on the absorbing ball \(B_\mu(\omega)\).
	The resulting Lipschitz bound \(L_\mu(\omega)\) has an integrable
	logarithm with negative mean for sufficiently negative \(\mu\).
	Since \(A_\mu(\omega)\subseteq B_\mu(\omega)\), invariance gives
	\[
	\operatorname{diam} A_\mu(\omega)
	\le
	2R_\mu(\theta_{-n}\omega)
	\prod_{j=1}^{n}L_\mu(\theta_{-j}\omega),
	\]
	where \(R_\mu\) is the radius of the absorbing ball. By Birkhoff's
	ergodic theorem, the product decays exponentially almost surely.
	Temperedness of \(R_\mu\) makes the right-hand side tend to zero,
	so \(A_\mu(\omega)\) is a singleton. Pullback attraction then gives
	synchronization to the corresponding random equilibrium. The same
	argument applies to temporally fractional forcing through ergodicity
	of the enhanced-noise shift.
	
	\noindent\textbf{Main results.}
	We summarise our main results on the global dynamics of singular
	SPDEs. The precise hypotheses are given in the referenced statements.
	
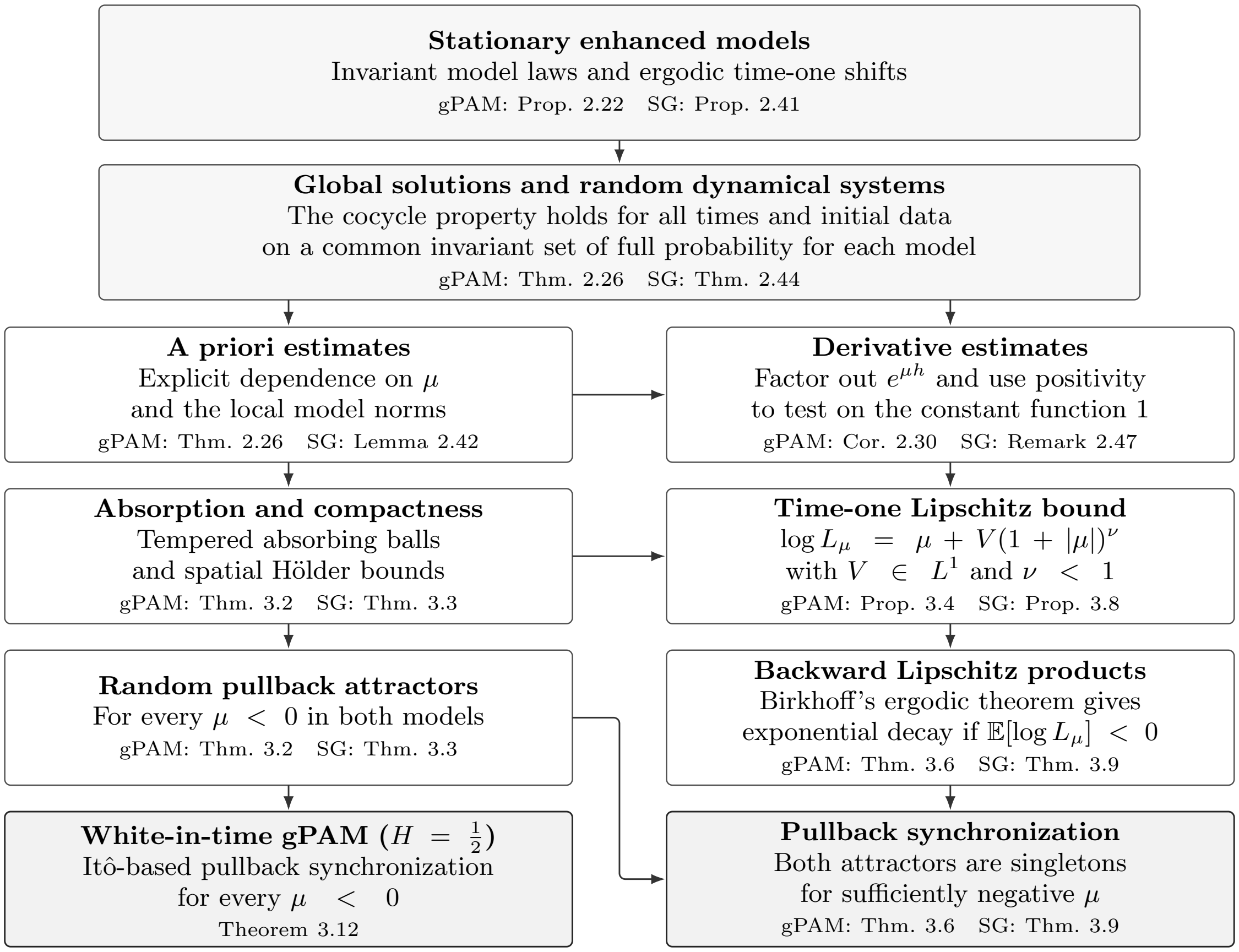
\begin{figure}[htbp]
\centering
\pgfmathsetlengthmacro{\DiagramWidth}{0.985\linewidth}
\pgfmathsetlengthmacro{\DiagramHeight}{0.58\textheight}
\pgfmathsetlengthmacro{\ColumnTextWidth}{0.458*\DiagramWidth-12pt}
\pgfmathsetlengthmacro{\WideTextWidth}{0.84*\DiagramWidth-12pt}
\pgfmathsetlengthmacro{\RowHeight}{0.143*\DiagramHeight}
\newcommand{\diagramref}[2]{\hyperref[#1]{#2~\ref*{#1}}}

\begin{adjustbox}{max totalsize={\linewidth}{0.58\textheight}}
\begin{tikzpicture}[
    x=\DiagramWidth,
    y=\DiagramHeight,
    box/.style={
        draw=black!70,
        line width=0.45pt,
        rounded corners=2pt,
        align=center,
        minimum height=\RowHeight,
        inner xsep=6pt,
        inner ysep=3pt,
        outer sep=0pt,
        font=\fontsize{9}{10.5}\selectfont
    },
    wide/.style={box, fill=black!3, text width=\WideTextWidth},
    branch/.style={box, text width=\ColumnTextWidth},
    result/.style={draw=black!85, fill=black!5, line width=0.55pt},
    arrow/.style={
        -{Latex[length=1.7mm,width=1.25mm]},
        draw=black!80,
        line width=0.55pt,
        shorten >=0.4pt
    }
]

\path (0,0) rectangle (1,-1);
\coordinate (middle) at (0.5,0);

\node[wide] (noise) at (0.5,-0.073) {
    \textbf{Stationary enhanced models}\\
    Invariant model laws and ergodic time-one shifts\\
    {\scriptsize
    \diagramref{YHJs}{gPAM: Prop.}\quad
    \diagramref{prop:SG-mds}{SG: Prop.}}
};

\node[wide] (cocycle) at (0.5,-0.242) {
    \textbf{Global solutions and random dynamical systems}\\
    The cocycle property holds for all times and initial data\\
    on a common invariant set of full probability for each model\\
    {\scriptsize
    \diagramref{YUiasza}{gPAM: Thm.}\quad
    \diagramref{prop:SG-cocycle}{SG: Thm.}}
};

\node[branch] (apriori) at (0.233,-0.414) {
    \textbf{A priori estimates}\\
    Explicit dependence on $\mu$\\
    and the local model norms\\
    {\scriptsize
    \diagramref{YUiasza}{gPAM: Thm.}\quad
    \diagramref{OOLaa}{SG: Lemma}}
};

\node[branch] (derivative) at (0.767,-0.414) {
    \textbf{Derivative estimates}\\
    Factor out $e^{\mu h}$ and use positivity\\
    to test on the constant function $1$\\
    {\scriptsize
    \diagramref{UAIsasa}{gPAM: Cor.}\quad
    \diagramref{UJUJJxs}{SG: Remark}}
};

\node[branch] (absorption) at (0.233,-0.585) {
    \textbf{Absorption and compactness}\\
    Tempered absorbing balls\\
    and spatial H\"older bounds\\
    {\scriptsize
    \diagramref{thm:gPAM-attractor}{gPAM: Thm.}\quad
    \diagramref{thm:SG-attractor}{SG: Thm.}}
};

\node[branch] (lipschitz) at (0.767,-0.585) {
    \textbf{Time-one Lipschitz bound}\\
    $\log L_\mu=\mu+V(1+|\mu|)^\nu$\\
    with $V\in L^1$ and $\nu<1$\\
    {\scriptsize
    \diagramref{prop:gPAM-one-step}{gPAM: Prop.}\quad
    \diagramref{prop:SG-one-step}{SG: Prop.}}
};

\node[branch] (attractor) at (0.233,-0.756) {
    \textbf{Random pullback attractors}\\
    For every $\mu<0$ in both models\\
    {\scriptsize
    \diagramref{thm:gPAM-attractor}{gPAM: Thm.}\quad
    \diagramref{thm:SG-attractor}{SG: Thm.}}
};

\node[branch] (products) at (0.767,-0.756) {
    \textbf{Backward Lipschitz products}\\
    Birkhoff's ergodic theorem gives\\
    exponential decay if $\mathbb E[\log L_\mu]<0$\\
    {\scriptsize
    \diagramref{thm:gPAM-synchronization}{gPAM: Thm.}\quad
    \diagramref{thm:SG-synchronization}{SG: Thm.}}
};

\node[branch,result] (ito) at (0.233,-0.927) {
    \textbf{White-in-time gPAM ($H=\tfrac12$)}\\
    It\^o-based pullback synchronization\\
    for every $\mu<0$\\
    {\scriptsize
    \diagramref{thm:SG-synchronization,ITO}{Theorem}}
};

\node[branch,result] (singleton) at (0.767,-0.927) {
    \textbf{Pullback synchronization}\\
    Both attractors are singletons\\
    for sufficiently negative $\mu$\\
    {\scriptsize
    \diagramref{thm:gPAM-synchronization}{gPAM: Thm.}\quad
    \diagramref{thm:SG-synchronization}{SG: Thm.}}
};

\draw[arrow] (noise.south) -- (cocycle.north);
\draw[arrow] (cocycle.south -| apriori.north) -- (apriori.north);
\draw[arrow] (cocycle.south -| derivative.north) -- (derivative.north);

\draw[arrow] (apriori.east) -- (derivative.west);
\draw[arrow] (apriori.south) -- (absorption.north);
\draw[arrow] (derivative.south) -- (lipschitz.north);
\draw[arrow] (absorption.east) -- (lipschitz.west);

\draw[arrow] (absorption.south) -- (attractor.north);
\draw[arrow] (lipschitz.south) -- (products.north);
\draw[arrow] (attractor.south) -- (ito.north);
\draw[arrow] (products.south) -- (singleton.north);
\draw[arrow,rounded corners=2pt]
    (attractor.east) -- (attractor.east -| middle) |- (singleton.west);

\end{tikzpicture}
\end{adjustbox}

\caption{Random pullback attractors and synchronization
for gPAM and the sine--Gordon remainder.}
\label{fig:proof-strategy}
\end{figure}

	\begin{enumerate}
		\item \textbf{Random dynamical systems for the singular models.}
		For gPAM with temporally fractional noise, Proposition~\ref{IKaszx}
		constructs a renormalised model that is independent of the choice
		of mollifier. For $\mu\le0$, Lemma~\ref{PLP} and
		Theorem~\ref{YUiasza} give a global continuous solution cocycle
		for gPAM on $C(\mathbb T^d)$. Theorem~\ref{prop:SG-cocycle}
		gives the corresponding cocycle for the sine--Gordon remainder
		on $C(\mathbb T^2)$. In each model, the cocycle identity holds
		for all times and all initial conditions on a single invariant
		set of full probability. The time-one shifts of the enhanced
		noises are ergodic by Propositions~\ref{YHJs}
		and~\ref{prop:SG-mds}, respectively.
		
		\item \textbf{Random pullback attractors for negative drift.}
		For every $\mu<0$, Theorems~\ref{thm:gPAM-attractor}
		and~\ref{thm:SG-attractor} establish a unique compact tempered
		random pullback attractor for each model. Each attractor attracts
		every tempered family of initial conditions in the pullback sense.
		For fixed $\mu_0<0$ and all $\mu\le\mu_0$, the absorbing radii are
		$R_{\mu_0}(\omega)$ for gPAM and
		$(1+|\mu|)^{\eta/2}\widehat R_{\mu_0}(\hat\omega)$ for the
		sine--Gordon remainder, with $\eta$ as in
		Theorem~\ref{thm:SG-attractor}. Both random factors are tempered,
		have moments of every finite order, and are independent of $\mu$.
		For each tempered family, the absorption time can also be chosen
		uniformly over $\mu\le\mu_0$.
		
		\item \textbf{A common criterion for singleton attractors.}
		Suppose the time-one noise shift is ergodic and the time-one
		solution map has a Lipschitz bound $L>0$ on a random set
		containing the tempered pullback attractor. If $\log L\in L^1$
		and $\mathbb E[\log L]<0$, then the attractor is almost surely
		a singleton.
		
		Propositions~\ref{prop:gPAM-one-step} and~\ref{prop:SG-one-step}
		bound the derivative of the time-one map uniformly on the
		corresponding convex absorbing ball. In each model, the resulting
		Lipschitz bound has the form
		\[
		L_\mu=\exp\!\left[\mu+(1+|\mu|)^\nu V\right],
		\qquad
		\nu=
		\begin{cases}
			\frac{1+\kappa}{2}, & \text{for gPAM},\\[2pt]
			\frac{1+\kappa}{2}+\eta, & \text{for the sine--Gordon remainder},
		\end{cases}
		\]
		where $V$ is nonnegative, integrable, and independent of
		$\mu\le\mu_0$. Since $\nu<1$ in both cases,
		$\mathbb E[\log L_\mu]<0$ for all sufficiently negative $\mu$.
		Theorems~\ref{thm:gPAM-synchronization}
		and~\ref{thm:SG-synchronization} then give almost sure pullback
		synchronization to a random equilibrium in each model.
		
		\item \textbf{Synchronization in the It\^o case for every negative drift.}
		For gPAM with $H=\frac12$, we identify the renormalised solution
		cocycle with the It\^o solution cocycle. Using this identification,
		Theorem~\ref{thm:SG-synchronization,ITO} establishes almost sure
		pullback synchronization for every $\mu<0$.
	\end{enumerate}
	Figure~\ref{fig:proof-strategy} summarises the common pathwise
	argument and the separate It\^o argument for gPAM.
	% Preamble dependencies
% \usepackage{amsmath,amssymb,adjustbox,tikz}
% \usetikzlibrary{arrows.meta}
% \usepackage{hyperref}

	\noindent\textbf{Organisation of the paper.}
	The paper is organised as follows. The preliminaries introduce the
	notation and recall the tools from regularity structures and random
	dynamical systems used throughout the paper. The section on the
	generalised parabolic Anderson model develops the pathwise solution
	theory, constructs the enhanced models for temporally fractional
	noise, and establishes the associated random dynamical system and
	derivative estimates. It also treats the massive dynamical
	sine--Gordon equation through its transformed remainder. The main
	results section establishes random pullback attractors for negative
	drift and then presents a common pathwise synchronization argument
	for both models. It concludes with the separate It\^o argument for
	gPAM with $H=\frac12$, yielding synchronization for every $\mu<0$.
	The appendices collect several auxiliary lemmas and their proofs,
	together with detailed proofs of the sine--Gordon a priori estimate
	and the time-one derivative and Lipschitz bounds for both models.
	
	\section{Preliminaries}
	\subsection{Notations}
	In this subsection we collect some notations and conventions which will be used
	throughout the manuscript.
	\begin{itemize}
		\item By spatially periodic we mean \(2\pi\mathbb Z^d\)-periodic in the
		spatial variables, equivalently defined on
		\[
		\mathbb T^d=(\mathbb R/2\pi\mathbb Z)^d.
		\]
		
		\item 
		For \(z=(t,x)\) and \(\tilde z=(\tilde t,\tilde x)\) in
		\(\mathbb R\times\mathbb T^d\), we use the same notation \(d\) for the
		corresponding quotient metric,
		\[
		d(z,\tilde z)
		:=
		\max\left\{
		\sqrt{|t-\tilde t|},
		\|x-\tilde x\|_{\mathbb T^d}
		\right\},
		\]
		where
		\[
		\|x-\tilde x\|_{\mathbb T^d}
		:=
		\inf_{k\in\mathbb Z^d}
		\|x-\tilde x+2\pi k\|_{\mathbb R^d}.
		\]
		
		For \(L>0\) and \(z=(t,x)\in\mathbb R\times\mathbb T^d\), set
		\[
		B(z,L)
		:=
		\left\{
		\tilde z=(\tilde t,\tilde x)\in\mathbb R\times\mathbb T^d:
		d(z,\tilde z)<L,\ \tilde t<t
		\right\},
		\]
		and denote its closure by \(\overline{B(z,L)}\).
		
		For \(z=(t,x_1,\ldots,x_d)\in\mathbb R^{d+1}\) and
		\(i=1,\ldots,d\), define
		\[
		X^i(z):=x_i.
		\]
		Finally, if \((Y,d_Y)\) is a metric space, \(B_Y(y,M)\) denotes the open
		ball of radius \(M>0\) centered at \(y\in Y\), and
		\(\overline{B_Y(y,M)}\) its closure.
		\item For a compactly supported function \(f:\mathbb R^{d+1}\to\mathbb R\), we define its spatial periodization by
		\begin{align}\label{PERTAs}
			f^{\mathrm{per}}(t,x)
			:=
			\sum_{k\in\mathbb Z^d}
			f\bigl(t,x+2\pi k\bigr).   
		\end{align}
		\item For $s\in\mathbb R$, set $\mathbf R_s^+(t,x):=\mathbf1_{\{t>s\}}$. Also, for $a,b\in\mathbb{R}$ with $a<b$, we set
		\begin{align*}
			\begin{split}
				&O_b^a:=(a,b]\times\mathbb{R}^d,
				\\
				&\overline{O_b^a}:=[a,b]\times\mathbb{R}^d.
			\end{split}
		\end{align*}
		\item Functions on \(\mathbb R\times\mathbb T^d\) are identified with
		their spatially periodic extensions to \(\mathbb R^{d+1}\) without
		further comment.
		\item Let $z\in\mathbb{R}^{d+1}$, $l>0$, and
		$Q:\mathbb{R}^{d+1}\to\mathbb{R}$. We set
		\begin{align}\label{AAASSsssww}
			\begin{split}
				&Q^{l}_{z}:\mathbb{R}^{d+1}\rightarrow\mathbb{R},
				\\
				&Q^{l}_{z}(\tilde{z})
				:=l^{-2-d}Q\left(
				\frac{\tilde{t}-t}{l^2},
				\frac{\tilde{x}-x}{l}
				\right).
			\end{split}
		\end{align}
		Also, $Q^{l}:=Q^{l}_{0}$.
		\item
		For $r\in\mathbb N$, we set
		\[
		\mathcal B_0^r
		:=
		\left\{
		Q\in C_c^\infty(\mathbb R^{d+1},\mathbb R):
		\|Q\|_{C_b^r}\leq1,\;
		\operatorname{supp}(Q)\subseteq
		B_{\mathbb R^{d+1}}(0,1)
		\right\}.
		\]
		Let $\alpha<0$ and choose $r\in\mathbb N$ such that $r>-\alpha$.
		We denote by $\mathcal C^\alpha_{(2,1)}(\mathbb R^{d+1})$
		the space of $\xi\in\mathcal D'(\mathbb R^{d+1})$ such that,
		for every compact set $\mathcal O\subseteq\mathbb R^{d+1}$,
		\[
		\|\xi\|_{\alpha,\mathcal O}
		:=
		\sup_{\substack{z\in\mathcal O\\0<l\leq1}}
		\sup_{Q\in\mathcal B_0^r}
		l^{-\alpha}
		\left|\langle\xi,Q_z^l\rangle\right|
		<\infty.
		\]
		For $\alpha\in(0,1)$,
		$\mathcal C^\alpha_{(2,1)}(\mathbb R^{d+1})$ denotes the space
		of locally $\alpha$-H\"older functions with respect to the
		metric $d$.
		When the spatial dimension and domain are clear from the
		context, we write simply $\mathcal C^\alpha_{(2,1)}$.
		\item
		For $r\in\mathbb N$, we set
		\[
		\mathcal B_{0,\mathrm{sp}}^r
		:=
		\left\{
		\varphi\in C_c^\infty(\mathbb R^d,\mathbb R):
		\|\varphi\|_{C_b^r}\leq1,\;
		\operatorname{supp}(\varphi)\subseteq
		B_{\mathbb R^d}(0,1)
		\right\}.
		\]
		For $x\in\T^d$ and $0<l\leq1$, we write
		\[
		\varphi_x^{l,\mathrm{sp}}(y)
		:=
		l^{-d}\varphi\bigl((y-x)/l\bigr),
		\]
		where the rescaling is defined in local coordinates around
		$x$ and extended by zero.
		Let $\alpha<0$ and choose $r\in\mathbb N$ such that $r>-\alpha$.
		We denote by $\mathcal C^\alpha(\T^d)$ the space of
		$\xi\in\mathcal D'(\T^d)$ such that
		\[
		\|\xi\|_{\mathcal C^\alpha(\T^d)}
		:=
		\sup_{\substack{x\in\T^d\\0<l\leq1}}
		\sup_{\varphi\in\mathcal B_{0,\mathrm{sp}}^r}
		l^{-\alpha}
		\left|\langle\xi,\varphi_x^{l,\mathrm{sp}}\rangle\right|
		<\infty.
		\]
		For $\alpha\in(0,1)$, $\mathcal C^\alpha(\T^d)$ denotes the
		space of $\alpha$-H\"older functions with respect to the usual
		distance on $\T^d$. When the spatial dimension and domain
		are clear from the context, we write simply $\mathcal C^\alpha$.
	\end{itemize}
	\subsection{Basic tools for regularity structures}
	We briefly recall the main tools from the theory of regularity
	structures used in this manuscript.
	\begin{itemize}
		\item
		Fix $0<\kappa<\frac13$. Let
		$\mathcal T=\bigoplus_{a\in\mathcal A}\mathcal T_a$,
		with $\mathcal T_a:=\mathbb R a$, where
		\[
		\begin{gathered}
			\mathcal A
			=\{\rb,\gIb,\gXXXX\rb,\gY,\gI,\gXXXX:i=1,\ldots,d\},\\
			\begin{aligned}
				|\rb|_h&=-1-\kappa,
				&|\gIb|_h&=-2\kappa,
				&|\gXXXX\rb|_h&=-\kappa,\\
				|\gY|_h&=0,
				&|\gI|_h&=1-\kappa,
				&|\gXXXX|_h&=1.
			\end{aligned}
		\end{gathered}
		\]
		Here $\mathcal A$ indexes the symbols, whose homogeneities determine
		the grading. For $\beta\in\mathbb R$, set
		\[
		\mathcal T_{<\beta}
		:=
		\bigoplus_{\substack{a\in\mathcal A\\|a|_h<\beta}}\mathcal T_a,
		\qquad
		\mathcal T_{\geq\beta}
		:=
		\bigoplus_{\substack{a\in\mathcal A\\|a|_h\geq\beta}}\mathcal T_a.
		\]
		For $\tau\in\mathcal T$, we write $\|\tau\|_a$ for the absolute value
		of the coefficient of $a$ in $\tau$.
		\item
		The structure group $\mathcal G$ of the associated regularity
		structure consists of the linear transformations
		\[
		\begin{aligned}
			g(\rb)&=\rb,
			&g(\gY)&=\gY,\\
			g(\gI)&=\gI-p_1\gY,
			&g(\gIb)&=\gIb-p_2\rb,\\
			g(\gXXXX)&=\gXXXX-q_i\gY,
			&g(\gXXXX\rb)&=\gXXXX\rb-k_i\rb,
		\end{aligned}
		\]
		where $p_1,p_2,q_i,k_i\in\mathbb R$, $i=1,\ldots,d$.
		
		A model $\mathcal Z=(\Pi,\Gamma)$ consists of linear realization maps
		$\Pi_z:\mathcal T\to\mathcal D'(\mathbb R^{d+1})$ and reexpansion maps
		$\Gamma:\mathbb R^{d+1}\times\mathbb R^{d+1}\to\mathcal G$
		satisfying
		\[
		\Gamma_{z,z}=\mathrm{Id},\qquad
		\Gamma_{z,w}\Gamma_{w,v}=\Gamma_{z,v},\qquad
		\Pi_z\Gamma_{z,w}=\Pi_w.
		\]
		We take $\Gamma_{z,w}$ to be the transformation above with
		\begin{align}\label{B1478}
			p_1=p_2&=\Pi_z(\gI)(w),
			&q_i=k_i&=\Pi_z(\gXXXX)(w),\quad i=1,\ldots,d,
		\end{align}
		and realize the polynomial symbols canonically:
		\[
		\Pi_{(t,x)}(\gY)=1,\qquad
		\Pi_{(t,x)}(\gXXXX)(r,y)=y_i-x_i,
		\quad i=1,\ldots,d.
		\]
		The consistency identities imply that
		$\Pi_{(t,x)}(\rb)$ is independent of $(t,x)$.
		Throughout, models are spatially periodic: for
		$m\in\mathbb Z^d$, $z,w\in\mathbb R^{d+1}$, $a\in\mathcal T$,
		and $\phi\in C_c^\infty(\mathbb R^{d+1})$,
		\[
		\begin{aligned}
			\Gamma_{z+2\pi(0,m),\,w+2\pi(0,m)}
			&=\Gamma_{z,w},\\
			\big\langle\Pi_{z+2\pi(0,m)}(a),\phi(\cdot-2\pi(0,m))\big\rangle
			&=\langle\Pi_z(a),\phi\rangle.
		\end{aligned}
		\]
		We require $\|\mathcal Z\|_{\mathcal O}<\infty$ for every compact
		$\mathcal O\subseteq\mathbb R^{d+1}$.
		\item
		For models $\mathcal Z=(\Pi,\Gamma)$,
		$\widetilde{\mathcal Z}=(\widetilde\Pi,\widetilde\Gamma)$,
		a compact set $\mathcal O\subseteq\mathbb R^{d+1}$, and $a\in\mathcal A$,
		define
		\begin{align}
			\|\Pi\|_{a,\mathcal O}
			&:=
			\sup_{\substack{Q\in\mathcal B_0^2,\;0<l\le1\\z\in\mathcal O}}
			l^{-|a|_h}\big|\langle\Pi_z(a),Q_z^l\rangle\big|,
			\notag\\
			\|\Pi;\widetilde\Pi\|_{a,\mathcal O}
			&:=
			\sup_{\substack{Q\in\mathcal B_0^2,\;0<l\le1\\z\in\mathcal O}}
			l^{-|a|_h}
			\big|\langle(\Pi_z-\widetilde\Pi_z)(a),Q_z^l\rangle\big|,
			\label{NBAVsss}\\
			\|\Pi\|_{\mathcal O}
			&:=\max_{a\in\mathcal A}\|\Pi\|_{a,\mathcal O},
			\qquad
			\|\Pi;\widetilde\Pi\|_{\mathcal O}
			:=\max_{a\in\mathcal A}\|\Pi;\widetilde\Pi\|_{a,\mathcal O},
			\notag\\
			\|\Gamma\|_{\mathcal O}
			&:=
			1+
			\max_{\substack{a_1,a_2\in\mathcal A\\|a_1|_h<|a_2|_h}}
			\sup_{\substack{z,w\in\mathcal O\\z\ne w}}
			\frac{\|\Gamma_{z,w}a_2\|_{a_1}}
			{d(z,w)^{|a_2|_h-|a_1|_h}},
			\notag\\
			\|\Gamma;\widetilde\Gamma\|_{\mathcal O}
			&:=
			\max_{\substack{a_1,a_2\in\mathcal A\\|a_1|_h<|a_2|_h}}
			\sup_{\substack{z,w\in\mathcal O\\z\ne w}}
			\frac{\|\Gamma_{z,w}a_2-\widetilde\Gamma_{z,w}a_2\|_{a_1}}
			{d(z,w)^{|a_2|_h-|a_1|_h}},
			\label{NBA1}\\
			\|\mathcal Z\|_{\mathcal O}
			&:=\|\Pi\|_{\mathcal O}+\|\Gamma\|_{\mathcal O},
			\notag\\
			\|\mathcal Z;\widetilde{\mathcal Z}\|_{\mathcal O}
			&:=\|\Pi;\widetilde\Pi\|_{\mathcal O}
			+\|\Gamma;\widetilde\Gamma\|_{\mathcal O}.
			\label{NBA2}
		\end{align}
		We equip the full model space $\mathcal M$
		with the complete metric
		\begin{align}\label{NHMAsi78}
			d_{\mathcal M}(\mathcal Z,\widetilde{\mathcal Z})
			:=
			\sum_{n\ge1}
			\frac{\|\mathcal Z;\widetilde{\mathcal Z}\|_{\mathcal O_n}}
			{2^n\bigl(1+\|\mathcal Z;\widetilde{\mathcal Z}\|_{\mathcal O_n}\bigr)},
		\end{align}
		where $\mathcal O_n:=[-n,n]\times[-\pi,\pi]^d$.
		\item 
		Fix a model $\mathcal Z=(\Pi,\Gamma)$ and $\gamma>0$.
		All functions below are spatially periodic.
		The space $\mathcal D^\gamma$ consists of maps
		$\RR{F}:\mathbb R^{d+1}\to\mathcal T_{<\gamma}$ such that,
		for every compact $\mathcal O\subseteq\mathbb R^{d+1}$,
		\[
		\begin{aligned}
			\triplenorm{\RR{F}}_{\gamma,\mathcal O}
			:={}&
			\sup_{\substack{a\in\mathcal A,\;|a|_h<\gamma\\z\in\mathcal O}}
			\|\RR{F}(z)\|_a+
			\sup_{\substack{a\in\mathcal A,\;|a|_h<\gamma\\
					z,w\in\mathcal O,\;z\ne w}}
			\frac{\|\RR{F}(z)-\Gamma_{z,w}\RR{F}(w)\|_a}
			{d(z,w)^{\gamma-|a|_h}}
			<\infty.
		\end{aligned}
		\]
		For $s\in\mathbb R$, let $P_s:=\{s\}\times\mathbb R^d$ and set
		\[
		\|z\|_{P_s}:=\min\{1,d(z,P_s)\},
		\qquad
		\|z,w\|_{P_s}:=\min\{\|z\|_{P_s},\|w\|_{P_s}\}.
		\]
		For $\eta\in\mathbb R$, the space $\mathcal D^{\gamma,\eta}_{P_s}$
		consists of maps
		$\RR{F}:\mathbb R^{d+1}\setminus P_s\to\mathcal T_{<\gamma}$
		such that, for every compact $\mathcal O\subseteq\mathbb R^{d+1}$,
		\begin{align}\label{Q00}
			\begin{split}
				\triplenorm{\RR{F}}_{\gamma,\eta,\mathcal O}^{(s)}
				:={}&
				\sup_{\substack{a\in\mathcal A,\;|a|_h<\gamma\\
						z\in\mathcal O\setminus P_s}}
				\|z\|_{P_s}^{\max\{0,|a|_h-\eta\}}\|\RR{F}(z)\|_a
				\\
				&+
				\sup_{\substack{a\in\mathcal A,\;|a|_h<\gamma\\
						z,w\in\mathcal O\setminus P_s,\;z\ne w\\
						d(z,w)\le\|z,w\|_{P_s}}}
				\frac{
					\|z,w\|_{P_s}^{\gamma-\eta}
					\|\RR{F}(z)-\Gamma_{z,w}\RR{F}(w)\|_a
				}{
					d(z,w)^{\gamma-|a|_h}
				}
				<\infty.
			\end{split}
		\end{align}
		For any $D\subseteq\mathbb R^{d+1}\setminus P_s$, the same formula
		defines $\triplenorm{\RR{F}}_{\gamma,\eta,D}^{(s)}$.
		For $\alpha<\gamma$, the subspaces
		$\mathcal D^\gamma_\alpha$ and
		$\mathcal D^{\gamma,\eta}_{P_s,\alpha}$
		consist of functions taking values in $\mathcal T_{\geq\alpha}$;
		we call these functions modelled distributions of regularity $\alpha$.
		All these spaces are complete for the topologies generated by their
		local norms. Moreover,
		\[
		\RR{F}|_{\mathbb R^{d+1}\setminus P_s}
		\in\mathcal D^{\gamma,\gamma}_{P_s},
		\qquad \RR{F}\in\mathcal D^\gamma.
		\]
		\item Let $\Sigma\in C^2(\mathbb R,\mathbb R)$,
		$0<\gamma<2(1-\kappa)$, and $0\le\eta\le\gamma$.
		For $\RR{F}\in\mathcal D^{\gamma,\eta}_{P_s,0}$, write $F^a(z)$
		for the coefficient of $a$ in $\RR{F}(z)$ and define
		\begin{align}\label{Hnasssss}
			\Sigma(\RR{F})(z)
			&:=
			\Sigma(F^{\gY}(z))\gY
			+
			\Sigma'(F^{\gY}(z))
			\left[
			F^{\gI}(z)\gI
			+
			\sum_{i=1}^d F^{\gXXXX}(z)\gXXXX
			\right].
		\end{align}
		Then
		\begin{align}\label{Asasqqq}
			\Sigma(\RR{F})\in\mathcal D^{\gamma,\eta}_{P_s}.
		\end{align}
		\item
		Let $\gamma>0$, $\alpha<0$, and choose $r\in\mathbb N$ such that
		$r>\max\{-\alpha,1+\kappa\}$. There exists a unique continuous
		linear reconstruction map
		$\mathcal R:\mathcal D^\gamma_\alpha\to\mathcal C^\alpha_{(2,1)}$
		such that, for $\RR{F}\in\mathcal D^\gamma_\alpha$,
		$Q\in\mathcal B_0^r$, $z\in\mathbb R^{d+1}$, and $0<l\le1$,
		\begin{align}\label{AA}
			\big|\langle\mathcal R\RR{F}-\Pi_z\RR{F}(z),Q_z^l\rangle\big|
			&\lesssim
			l^\gamma\|\Pi\|_{\mathcal O_{z,l}}
			\sup_{\substack{w,\tilde w\in\mathcal O_{z,l},\;w\ne\tilde w\\
					a\in\mathcal A,\;|a|_h<\gamma}}
			\frac{\|\RR{F}(w)-\Gamma_{w,\tilde w}\RR{F}(\tilde w)\|_a}
			{d(w,\tilde w)^{\gamma-|a|_h}},
		\end{align}
		where
		$\mathcal O_{z,l}:=[t-4l^2,t+4l^2]
		\times\overline{B_{\mathbb R^d}(x,2l)}$ for $z=(t,x)$.
		The operator $\mathcal R$ is local and depends on the underlying model.
		With the normalization $\Pi_z(\gY)=1$, it satisfies
		\begin{align}\label{521}
			\mathcal R\RR{F}(z)=F^{\gY}(z),
			\qquad \RR{F}\in\mathcal D^\gamma_0.
		\end{align}
		By locality, every $\RR{F}\in\mathcal D^{\gamma,\eta}_{P_s,\alpha}$
		has a unique reconstruction
		$\overline{\mathcal R}\RR{F}
		\in\bigl(C_c^\infty(\mathbb R^{d+1}\setminus P_s)\bigr)'$
		satisfying, locally uniformly for $z\notin P_s$,
		$Q\in\mathcal B_0^r$, and
		$0<l\le\min\{1,\frac12d(z,P_s)\}$,
		\[
		\big|\langle\overline{\mathcal R}\RR{F}
		-\Pi_z\RR{F}(z),Q_z^l\rangle\big|
		\lesssim l^\gamma\|z\|_{P_s}^{\eta-\gamma}.
		\]
		If $\eta\le\gamma$ and $\min\{\alpha,\eta\}>-2$, then
		\cite[Proposition~6.9]{Hai14} gives a unique extension
		$\mathcal R(\RR{F})\in
		\mathcal C^{\min\{\alpha,\eta\}}_{(2,1)}$, characterized by
		\[
		\langle\mathcal R\RR{F},Q\rangle
		=\langle\overline{\mathcal R}\RR{F},Q\rangle,
		\qquad
		Q\in C_c^\infty(\mathbb R^{d+1}\setminus P_s).
		\]
		\item
		Let $G:(0,\infty)\times\mathbb R^d\to\mathbb R$ be the heat kernel
		of $\partial_t-\Delta$ on $\mathbb R^d$, extended by
		\begin{align}\label{NNAsss}
			G(t,x)=0,\qquad t<0,\quad x\in\mathbb R^d.
		\end{align}
		By \cite[Lemmas~5.5 and~5.24]{Hai14}, we may write
		\begin{align}\label{HEAT}
			G=K+S,
		\end{align}
		where $S\in C^\infty(\mathbb R^{d+1},\mathbb R)$, and both vanish for $t<0$.
		The kernel $K$ is compactly supported in
		$\{(t,x)\in[0,\infty)\times\mathbb R^d:\|x\|^2+t\le1\}$,
		is smooth on $\{(t,x):\|x\|^2+t\ge\frac14\}$, and satisfies
		\[
		K(t,x)=(4\pi t)^{-d/2}
		\exp\!\left(-\frac{\|x\|^2}{4t}\right),
		\qquad t>0,\quad \|x\|^2+t<\frac12.
		\]
		Moreover, $K$ can be chosen to annihilate all polynomials of
		parabolic degree at most $r$, for any fixed integer $r\ge4$,
		and to satisfy Assumptions~5.1 and~5.4 of \cite{Hai14},
		with regularizing order $2$.
		
		\item
		Associated with $K$, define the truncated integration operator
		$\mathcal I:\mathcal T_{<0}\to\mathcal T_{\geq1-\kappa}$
		by linear extension of
		\[
		\mathcal I(a)=
		\begin{cases}
			\gI,&a=\rb,\\
			0,&\text{otherwise},
		\end{cases}
		\qquad a\in\mathcal A,\quad |a|_h<0.
		\]
		We say that $\mathcal Z=(\Pi,\Gamma)$ realizes $K$ for $\mathcal I$
		if, for every $z,w\in\mathbb R^{d+1}$,
		\begin{align}\label{trtetre}
			\Pi_z(\gI)(w)
			&=\gII(w)-\gII(z)
			=\left\langle
			\Pi_z(\rb),K(w-\cdot)-K(z-\cdot)
			\right\rangle.
		\end{align}
		\item Recall that $0<\kappa<1/3$. From now on, choose $\gamma_1$
		and define $\gamma_0$ by
		\[
		1+\kappa<\gamma_1<2-2\kappa,
		\qquad
		\gamma_0:=\gamma_1-1-\kappa.
		\]
		Let $\mathcal Z=(\Pi,\Gamma)$ realize $K$ for $\mathcal I$,
		and let $s\in\mathbb R$ and $\theta\in(0,1-\kappa]$.
		By \cite[Proposition~6.16 and Theorem~7.1]{Hai14} and the continuous
		embedding
		\[
		\mathcal D^{\gamma_0+2,1-\kappa-\theta}_{P_s}
		\hookrightarrow\mathcal D^{\gamma_1,1-\kappa-\theta}_{P_s},
		\]
		there is a continuous linear operator
		\begin{align}\label{ASXZa}
			\mathcal K_{\gamma_0,\theta}^s:
			\mathcal D^{\gamma_0,-1-\kappa}_{P_s}
			\longrightarrow
			\mathcal D^{\gamma_1,1-\kappa-\theta}_{P_s}
		\end{align}
		satisfying, for every
		$\RR{F}\in\mathcal D^{\gamma_0,-1-\kappa}_{P_s}$,
		\begin{align}
			\mathcal R\bigl(\mathcal K_{\gamma_0,\theta}^s(\RR{F})\bigr)
			&=K*\mathcal R(\RR{F}),
			\label{YHNa}\\
			\mathrm{Pr}_{\gI}
			\bigl(\mathcal K_{\gamma_0,\theta}^s(\RR{F})(z)\bigr)
			&=F^{\rb}(z)\gI,\qquad z\notin P_s.
			\label{A1}
		\end{align}
		For $T\in(0,1]$, we have
		\begin{align}\label{A2}
			\begin{split}
				&\triplenorm{
					\mathcal K_{\gamma_0,\theta}^s(\mathbf R_s^+\RR{F})
				}_{\gamma_1,1-\kappa-\theta,O_{T+s}^s}^{(s)}
				\lesssim
				T^{\theta/2}
				\bigl(1+\|\mathcal Z\|_{\overline{O_{s+1}^{s-1}}}^{2}\bigr)
				\triplenorm{\RR{F}}_{\gamma_0,-1-\kappa,O_{T+s}^s}^{(s)}.
			\end{split}
		\end{align}
		\item
		For $s\in\mathbb R$, $\theta\in(0,1-\kappa]$, and a spatially periodic
		$\xi\in\mathcal C^{-1-\kappa}_{(2,1)}$ supported in
		$[s,\infty)\times\mathbb R^d$, define
		$\mathcal S_{\gamma_0,\theta}^s(\xi)
		\in\mathcal D^{\gamma_1,1-\kappa-\theta}_{P_s,0}$ by
		\[
		\mathcal S_{\gamma_0,\theta}^s(\xi)(z)
		=
		\langle\xi,S(z-\cdot)\rangle\gY
		+
		\sum_{i=1}^d
		\langle\xi,\partial_{x_i}S(z-\cdot)\rangle\gXXXX.
		\]
		For $\RR{F}\in\mathcal D^{\gamma_0,-1-\kappa}_{P_s}$,
		the distribution $\mathcal R(\mathbf R_s^+\RR{F})$ is supported
		in $[s,\infty)\times\mathbb R^d$. Since $S$ vanishes for negative times,
		we have
		\[
		\mathcal S_{\gamma_0,\theta}^s
		\bigl(\mathcal R(\mathbf R_s^+\RR{F})\bigr)(t,x)=0,
		\qquad t\le s.
		\]
		Standard smoothing estimates give, for $T\in(0,1]$ and uniformly
		in $s\in\mathbb R$,
		\begin{align}\label{A3}
			\begin{split}
				&\triplenorm{
					\mathcal S_{\gamma_0,\theta}^s
					\bigl(\mathcal R(\mathbf R_s^+\RR{F})\bigr)
				}_{\gamma_1,1-\kappa-\theta,O_{T+s}^s}^{(s)}
				\lesssim
				T\bigl(1+\|\mathcal Z\|_{\overline{O_{s+1}^{s-1}}}^2\bigr)
				\triplenorm{\RR{F}}_{\gamma_0,-1-\kappa,O_{T+s}^s}^{(s)}.
			\end{split}
		\end{align}
		Moreover, reconstruction satisfies
		\begin{align}\label{Z0}
			\mathcal R\Bigl(
			\mathcal S_{\gamma_0,\theta}^s
			\bigl(\mathcal R(\mathbf R_s^+\RR{F})\bigr)
			\Bigr)
			=
			S*\mathcal R(\mathbf R_s^+\RR{F}).
		\end{align}
		
		\item
		For $s\in\mathbb R$, set $G^s(t,x):=G(t-s,x)$ for $t>s$ and
		$G^s(t,x):=0$ for $t<s$.
		Identifying $u\in L^\infty(\mathbb T^d)$ with its periodic extension
		to $\mathbb R^d$, define, for $z=(t,x)\notin P_s$,
		\begin{align}\label{MNAsss}
			G^s(u)(z)
			=
			\langle u,G^s(t,x-\cdot)\rangle
			=
			\langle u,G(t-s,x-\cdot)\rangle.
		\end{align}
		For every $\overline\gamma\in(1,2)$, this admits the enhancement
		$\RR{G^s}(u)\in\mathcal D^{\overline\gamma,0}_{P_s,0}$ given by
		\begin{align}\label{A789}
			\RR{G^s}(u)(z)
			=
			\langle u,G^s(t,x-\cdot)\rangle\gY
			+
			\sum_{i=1}^d
			\langle u,\partial_{x_i}G^s(t,x-\cdot)\rangle\gXXXX.
		\end{align}
		Standard heat-kernel
		estimates yield
		\begin{align}\label{A-11}
			\sup_{s\in\mathbb R}
			\triplenorm{\RR{G^s}(u)}_{\overline\gamma,0,O_{s+1}^s}^{(s)}
			\lesssim
			\|u\|_{L^\infty(\mathbb T^d)}
			=
			\|u\|_{L^\infty(\mathbb R^d)}.
		\end{align}
		Moreover, $\RR{G^s}(u)(t,x)=0$ for $t<s$, and
		\begin{align}\label{IKLa}
			\mathcal R\bigl(\RR{G^s}(u)\bigr)(z)
			=
			G^s(u)(z),
			\qquad z\notin P_s.
		\end{align}
		\item
		We define the convolution map
		\begin{align}\label{Z12}
			\mathcal{G}^{s}_{\gamma_{0},1-\kappa}
			&:=
			\mathcal{K}_{\gamma_0,1-\kappa}^{s}
			\circ\mathbf{R}^+_s
			+
			\mathcal{S}_{\gamma_0,1-\kappa}^{s}
			\circ\mathcal{R}\circ\mathbf{R}^+_s
			\\
			&:
			\mathcal{D}^{\gamma_0,-1-\kappa}_{P_s}
			\longrightarrow
			\mathcal{D}^{\gamma_1,0}_{P_s,0}.
		\end{align}
		Using the continuous embedding
		\[
		\mathcal{D}^{\gamma_0+2,0}_{P_s,0}
		\hookrightarrow
		\mathcal{D}^{\gamma_1,0}_{P_s,0},
		\]
		it follows from \eqref{A2} and \eqref{A3} that for every
		$\RR{F}\in\mathcal{D}^{\gamma_0,-1-\kappa}_{P_s}$
		and $T\in(0,1]$,
		\begin{align}\label{Kias}
			\triplenorm{
				\mathcal{G}^{s}_{\gamma_{0},1-\kappa}
				(\RR{F})
			}_{\gamma_1,0,O_{T+s}^s}^{(s)}
			\lesssim
			T^{\frac{1-\kappa}{2}}
			\big(
			1+\|\mathcal{Z}\|_{\overline{O_{s+1}^{s-1}}}^{2}
			\big)
			\triplenorm{
				\RR{F}
			}_{\gamma_0,-1-\kappa,O_{T+s}^s}^{(s)}.
		\end{align}
		By \eqref{YHNa} and \eqref{Z0}, we have
		\begin{align}\label{YHsssNa}
			\mathcal{R}
			\left(
			\mathcal{G}^{s}_{\gamma_{0},1-\kappa}(\RR{F})
			\right)
			=
			G*
			\mathcal{R}
			\left(
			\mathbf{R}^+_s\RR{F}
			\right).
		\end{align}
		Likewise, let $\widetilde{\theta}\in(0,2]$.
		By \cite[Proposition~6.16 and Theorem~7.1]{Hai14} and the continuous embedding
		\[
		\mathcal{D}^{\gamma_1+2,2-\widetilde{\theta}}_{P_s,0}
		\hookrightarrow
		\mathcal{D}^{\gamma_1,2-\widetilde{\theta}}_{P_s,0},
		\]
		there exists a continuous linear operator
		\[
		\mathcal{K}^{s}_{\gamma_1,\widetilde{\theta}}
		:
		\mathcal{D}^{\gamma_1,0}_{P_s,0}
		\longrightarrow
		\mathcal{D}^{\gamma_1,2-\widetilde{\theta}}_{P_s,0}
		\]
		such that
		\begin{align}
			\mathcal R\bigl(
			\mathcal K^s_{\gamma_1,\widetilde\theta}(\RR{H})
			\bigr)
			&=K*\mathcal R(\RR{H}),
			\label{YHNa100}\\
			\mathrm{Pr}_{\gI}\bigl(
			\mathcal K^s_{\gamma_1,\widetilde\theta}(\RR{H})(z)
			\bigr)
			&=0,\qquad z\notin P_s.
			\label{A1100}
		\end{align}
		Moreover,
		\[
		\triplenorm{
			\mathcal{K}^{s}_{\gamma_1,\widetilde{\theta}}
			\left(
			\mathbf{R}^+_s\RR{H}
			\right)
		}_{\gamma_1,2-\widetilde{\theta},O_{T+s}^s}^{(s)}
		\lesssim
		T^{\frac{\widetilde{\theta}}2}
		\big(
		1+\|\mathcal Z\|_{\overline{O_{s+1}^{s-1}}}^2
		\big)
		\triplenorm{
			\RR{H}
		}_{\gamma_1,0,O_{T+s}^s}^{(s)}.
		\]
		For $s\in\mathbb R$, $\widetilde\theta\in(0,2]$, and
		$v\in L^\infty_{\mathrm{loc}}(\mathbb R\times\mathbb T^d)$
		supported in $[s,\infty)\times\mathbb T^d$, define
		$\mathcal S^s_{\gamma_1,\widetilde\theta}(v)
		\in\mathcal D^{\gamma_1,2-\widetilde\theta}_{P_s,0}$ by
		\[
		\mathcal S^s_{\gamma_1,\widetilde\theta}(v)(z)
		=
		\langle v,S(z-\cdot)\rangle\gY
		+
		\sum_{i=1}^d
		\langle v,\partial_{x_i}S(z-\cdot)\rangle\gXXXX.
		\]
		For every
		$\RR{H}\in\mathcal{D}^{\gamma_1,0}_{P_s,0}$,
		\[
		\triplenorm{
			\mathcal{S}^{s}_{\gamma_1,\widetilde{\theta}}
			\left(
			\mathcal{R}
			\left(
			\mathbf{R}^+_s\RR{H}
			\right)
			\right)
		}_{\gamma_1,2-\widetilde{\theta},O_{T+s}^s}^{(s)}
		\lesssim
		T
		\big(
		1+\|\mathcal Z\|_{\overline{O_{s+1}^{s-1}}}^2
		\big)
		\triplenorm{
			\RR{H}
		}_{\gamma_1,0,O_{T+s}^s}^{(s)}.
		\]
		Moreover,
		\[
		\mathcal{R}
		\left(
		\mathcal{S}^{s}_{\gamma_1,\widetilde{\theta}}
		\left(
		\mathcal{R}
		\left(
		\mathbf{R}^+_s\RR{H}
		\right)
		\right)
		\right)
		=
		S*
		\mathcal{R}
		\left(
		\mathbf{R}^+_s\RR{H}
		\right).
		\]
		Taking $\widetilde{\theta}=2$, we introduce the convolution map
		\begin{align}\label{Z13}
			\mathcal{G}^{s}_{\gamma_{1},2}
			&:=
			\mathcal{K}^{s}_{\gamma_1,2}
			\circ\mathbf{R}^+_s
			+
			\mathcal{S}^{s}_{\gamma_1,2}
			\circ\mathcal{R}\circ\mathbf{R}^+_s
			\\
			&:
			\mathcal{D}^{\gamma_1,0}_{P_s,0}
			\longrightarrow
			\mathcal{D}^{\gamma_1,0}_{P_s,0}.
		\end{align}
		Furthermore, for every
		$\RR{H}\in\mathcal{D}^{\gamma_1,0}_{P_s,0}$,
		\begin{align}\label{YHsssNa11}
			\mathcal{R}
			\left(
			\mathcal{G}^{s}_{\gamma_{1},2}(\RR{H})
			\right)
			=
			G*
			\mathcal{R}
			\left(
			\mathbf{R}^+_s\RR{H}
			\right).
		\end{align}
		Moreover,
		\begin{align}\label{A222233}
			\triplenorm{
				\mathcal{G}^{s}_{\gamma_{1},2}(\RR{H})
			}_{\gamma_1,0,O_{T+s}^s}^{(s)}
			\lesssim
			T
			\big(
			1+\|\mathcal Z\|_{\overline{O_{s+1}^{s-1}}}^2
			\big)
			\triplenorm{
				\RR{H}
			}_{\gamma_1,0,O_{T+s}^s}^{(s)}.   
		\end{align}
		\item
		Let $s<r<t<T$, and let
		$g\in\mathcal D'((s,T)\times\mathbb R^d)$ and
		$f\in\mathcal D'(\mathbb R^d)$ be spatially periodic.
		Assume that the time cutoffs
		$\mathbf R_u^+g:=\mathbf1_{(u,\infty)}(t)g$, $u=s,r$,
		and their heat convolutions are well defined on
		$(-\infty,T)\times\mathbb R^d$, with
		\[
		G*\mathbf R_s^+g
		\in C((s,T);\mathcal D'(\mathbb R^d)).
		\]
		Writing $G^sf$ for the heat evolution of $f$,
		\eqref{NNAsss} and the semigroup property give, in
		$\mathcal D'(\mathbb T^d)$,
		\begin{align}\label{SEMIJ}
			\begin{split}
				&(G*\mathbf R_s^+g)(t,\cdot)+(G^sf)(t,\cdot)
				\\
				&\quad=(G*\mathbf R_r^+g)(t,\cdot)
				+
				G^r\Big(
				(G*\mathbf R_s^+g)(r,\cdot)+(G^sf)(r,\cdot)
				\Big)(t,\cdot).
			\end{split}
		\end{align}
		Here the values at $r$ are the time traces of the corresponding
		continuous distribution-valued representatives.
		\item 
		For $\RR{F},\RR{H}\in\mathcal D^{\gamma_1,0}_{P_s,0}$, define
		\begin{align*}
			(\RR{F}\star\RR{H})(z)
			:={}&
			F^{\gY}(z)H^{\gY}(z)\gY
			+
			\big[
			F^{\gY}(z)H^{\gI}(z)
			+
			H^{\gY}(z)F^{\gI}(z)
			\big]\gI
			\\
			&+
			\sum_{i=1}^d
			\big[
			F^{\gY}(z)H^{\gXXXX}(z)
			+
			H^{\gY}(z)F^{\gXXXX}(z)
			\big]\gXXXX.
		\end{align*}
		Let $\RR{F},\RR{H}\in\mathcal D^{\gamma_1,0}_{P_s,0}$.
		By \cite[Proposition~6.12]{Hai14} and the reexpansion
		bounds on this sector, for every compact
		$\mathcal O\subseteq\mathbb R^{d+1}$,
		\begin{align}
			\RR{F}\star\RR{H}
			&\in\mathcal D^{\gamma_1,0}_{P_s,0},
			\label{Jmas}\\
			\triplenorm{\RR{F}\star\RR{H}}_{\gamma_1,0,\mathcal O}^{(s)}
			&\le
			C_{\mathcal O}\bigl(1+\|\Gamma\|_{\mathcal O}^{2}\bigr)
			\triplenorm{\RR{F}}_{\gamma_1,0,\mathcal O}^{(s)}
			\triplenorm{\RR{H}}_{\gamma_1,0,\mathcal O}^{(s)}.
			\label{multi}
		\end{align}
		Here $C_{\mathcal O}$ depends only on $\mathcal O$, the
		regularity structure, and the fixed exponents. For fixed $s$
		and $T$, when applying \eqref{multi} with reference time $b$,
		we can choose $C_{\mathcal O}$ uniformly over the slabs
		$\mathcal O=\overline{O_{b+h}^b}$ with
		$s\le b<b+h\le s+T$ and $h\le1$.
		Finally, we set
		\[
		(\mathbf R_s^+\gY)(t,x):=\mathbf R_s^+(t,x)\gY,
		\qquad
		\mathbf R_s^+\RR{F}:=
		(\mathbf R_s^+\gY)\star\RR{F},
		\]
		and
		\[
		(\RR{F}\tilde{\star}\rb)(z)
		:=
		{F}^{\gY}(z)\rb
		+
		{F}^{\small{\gI}}(z)\gIb
		+
		\sum_{i=1}^{d}{F}^{\gXXXX}(z)\gXXXX\rb .
		\]
	\end{itemize}
	We conclude this part with several remarks.
	\begin{comment}
		\begin{remark}
			For the convolution operators $\mathcal G^s_{\gamma_0,1-\kappa}$
			and $\mathcal G^s_{\gamma_1,2}$ defined in \eqref{Z12} and
			\eqref{Z13}, respectively, we apply \cite[Theorem~7.1]{Hai14}
			to the singular kernel $K$ in the extended regularity structure
			of \cite[Theorem~5.14]{Hai14} and project the output onto
			homogeneities below $\gamma_1$. The smooth remainder is treated
			as in \cite[Lemma~7.3]{Hai14}.
			Tracking the local model norms in the proof, using
			\cite[Lemmas~5.18 and~6.7 and Proposition~7.2]{Hai14}, gives
			the common model factor in \eqref{A2}, \eqref{Kias}, and
			\eqref{A222233} through the bound
			\[
			(1+\|\Pi\|_{\mathcal O})(1+\|\Gamma\|_{\mathcal O})
			\lesssim 1+\|\mathcal Z\|_{\mathcal O}^2,
			\qquad
			\mathcal O:=\overline{O_{s+1}^{s-1}}.
			\]
			The short-time factors are $T^{(1-\kappa)/2}$ in \eqref{Kias}
			and $T$ in \eqref{A222233}.
		\end{remark}
		\begin{remark}\label{8asa}
			In our setting, one can show that
			\[
			\|\Gamma\|_{\mathcal{O}}
			\lesssim
			1+[ \ \gI\ ]_{\mathcal{O}},
			\]
			where
			\[
			[\ \gI\ ]_{\mathcal{O}}
			:=
			\sup_{\substack{z,w\in\mathcal{O}\\z\neq w}}
			\frac{
				\|\gII(w)-\gII(z)\|
			}{
				d(z,w)^{1-\kappa}
			}.
			\]
		\end{remark}
	\end{comment}
	
	\begin{remark}
		For the convolution operators $\mathcal G^s_{\gamma_0,1-\kappa}$
		and $\mathcal G^s_{\gamma_1,2}$ defined in \eqref{Z12} and
		\eqref{Z13}, respectively, we adjoin the full canonical polynomial
		sector and extend the integration map from $\operatorname{span}\{\rb\}$
		using \cite[Theorem~5.14]{Hai14}. We then apply
		\cite[Theorem~7.1]{Hai14} to the singular kernel $K$ and retain
		only the components of homogeneity below $\gamma_1$. These lie
		in the original structure since the new symbols have homogeneities
		at least $2-2\kappa>\gamma_1$. The smooth remainder is treated
		as in \cite[Lemma~7.3]{Hai14}.
		Tracking the local model norms using
		\cite[Lemmas~5.18 and~6.7 and Proposition~7.2]{Hai14}
		gives the common model factor in \eqref{A2}, \eqref{Kias}, and
		\eqref{A222233} through the bound
		\[
		(1+\|\Pi\|_{\mathcal O})(1+\|\Gamma\|_{\mathcal O})
		\lesssim 1+\|\mathcal Z\|_{\mathcal O}^2,
		\qquad
		\mathcal O:=\overline{O_{s+1}^{s-1}}.
		\]
		The short-time factors are $T^{(1-\kappa)/2}$ in \eqref{Kias}
		and $T$ in \eqref{A222233}.
	\end{remark}
	
	\begin{remark}\label{8asa}
		In our setting,
		\[
		\|\Gamma\|_{\mathcal O}
		\lesssim 1+[ \ \gI \ ]_{\mathcal O},
		\]
		where
		\[
		[ \ \gI \ ]_{\mathcal O}
		:=
		\sup_{\substack{z,w\in\mathcal O\\z\ne w}}
		\frac{\|\gII(w)-\gII(z)\|}
		{d(z,w)^{1-\kappa}}.
		\]
	\end{remark}
	\begin{remark}\label{asdada}
		For the parabolic scaling \(\mathfrak s=(2,1,\ldots,1)\), fix
		\(r\in\mathbb N\). By the wavelet construction in
		\cite[Section~2.2, p.~1016]{HL18}, one can choose a compactly
		supported scaling function \(\zeta\in C^r(\mathbb R^{d+1})\)
		and an associated finite family \(\mathfrak P\) of compactly
		supported \(C^r\) wavelets. For each integer \(n\ge0\), set
		\[
		\Lambda_n=2^{-2n}\mathbb Z\times2^{-n}\mathbb Z^d,
		\]
		and, for \(\varrho\in\{\zeta\}\cup\mathfrak P\) and
		\(z=(t,x)\in\Lambda_n\), define
		\[
		\varrho_{n,z}(s,y)
		=
		2^{\frac{n(d+2)}{2}}
		\varrho\bigl(2^{2n}(s-t),2^n(y-x)\bigr)
		=
		2^{-\frac{n(d+2)}{2}}\varrho_z^{2^{-n}}(s,y).
		\]
		For every integer \(N\ge0\), the collection
		\begin{equation}\label{eq:parabolic-wavelet-basis}
			\bigl\{\zeta_{N,z}:z\in\Lambda_N\bigr\}
			\cup
			\bigl\{\varrho_{n,z}:
			n\ge N,\ z\in\Lambda_n,\ \varrho\in\mathfrak P\bigr\}
		\end{equation}
		is an orthonormal basis of \(L^2(\mathbb R^{d+1})\). Moreover,
		\[
		\int_{\mathbb R^{d+1}}
		z^k\varrho(z)\,\mathrm dz=0,
		\qquad
		\varrho\in\mathfrak P,\quad
		k\in\mathbb N_0^{d+1},\quad
		|k|_{\mathfrak s}:=2k_0+k_1+\cdots+k_d\le r.
		\]
		
		For a compact set \(\mathcal O\subset\mathbb R^{d+1}\), write
		\(d(z,\mathcal O):=\inf_{w\in\mathcal O}d(z,w)\), where \(d\)
		denotes the parabolic metric on \(\mathbb R^{d+1}\). Set
		\[
		\mathcal O^{+1}
		:=
		\left\{
		z\in\mathbb R^{d+1}:d(z,\mathcal O)\le1
		\right\}.
		\]
		By \cite[Proposition~3.32, Eq.~(3.46)]{Hai14}, provided
		\(r>-\min_{a\in\mathcal A}|a|_h\), we have
		\begin{align}\label{sd885}
			\|\Pi\|_{\mathcal O}
			\lesssim
			\bigl(1+\|\Gamma\|_{\mathcal O^{+1}}\bigr)
			\max_{a\in\mathcal A}
			\sup_{n\ge0}
			\sup_{z\in\Lambda_n\cap\mathcal O^{+1}}
			2^{n|a|_h+\frac{n(d+2)}{2}}
			\left|(\Pi_z a)(\zeta_{n,z})\right|.
		\end{align}
		Finally, let \(V_N\) be the closed span of
		\(\{\zeta_{N,z}:z\in\Lambda_N\}\). The bases in
		\eqref{eq:parabolic-wavelet-basis} with starting levels \(N\)
		and \(N+1\) share all wavelets \(\varrho_{n,z}\) with
		\(n\ge N+1\), \(z\in\Lambda_n\), and \(\varrho\in\mathfrak P\).
		Taking the orthogonal complement of their closed span in
		\(L^2(\mathbb R^{d+1})\) gives
		\[
		V_{N+1}
		=
		V_N\oplus
		\overline{\operatorname{span}}
		\bigl\{\varrho_{N,z}:z\in\Lambda_N,\ \varrho\in\mathfrak P\bigr\}.
		\]
		Thus \(V_N\subset V_{N+1}\). Iterating the direct-sum decomposition
		shows that \(V_N\) contains all scaling functions \(\zeta_{0,z}\)
		with \(z\in\Lambda_0\) and all wavelets \(\varrho_{n,z}\) with
		\(0\le n<N\), \(z\in\Lambda_n\), and \(\varrho\in\mathfrak P\).
		By completeness of the basis in \eqref{eq:parabolic-wavelet-basis}
		with starting level \(0\), the orthogonal projections onto \(V_N\)
		satisfy, for every \(f\in L^2(\mathbb R^{d+1})\),
		\begin{equation}\label{eq:parabolic-scaling-projection}
			\sum_{z\in\Lambda_N}
			\langle f,\zeta_{N,z}\rangle\,\zeta_{N,z}
			\longrightarrow f
			\qquad\text{in }L^2(\mathbb R^{d+1})\text{ as }N\to\infty.
		\end{equation}
	\end{remark}
	\subsection{Basic tools for random dynamical systems}
	
	We recall the definitions and tools needed below, with particular
	emphasis on attractors; for more details on this topic, see \cite{Arn98}.
	
	\begin{definition}\label{SAGBAsd}
		Let \((\Omega,\mathcal F)\) be a measurable space and
		\( \mathbb I\in\{\mathbb R,[0,\infty)\}\).
		A family \(\theta=\{\theta_t:\Omega\to\Omega\}_{t\in\mathbb I}\)
		is a \emph{measurable dynamical system} if
		\((t,\omega)\mapsto\theta_t(\omega)\) is
		\((\mathcal B(\mathbb I)\otimes\mathcal F,\mathcal F)\)-measurable and
		\[
		\theta_0=\mathrm{Id},
		\qquad
		\theta_{s+t}=\theta_s\circ\theta_t,
		\quad s,t\in\mathbb I.
		\]
		Given a probability measure \(\mathbf P\) on
		\((\Omega,\mathcal F)\), the quadruple
		\((\Omega,\mathcal F,\mathbf P,\theta)\) is a
		\emph{metric dynamical system} if
		\((\theta_t)_\#\mathbf P=\mathbf P\) for every \(t\in\mathbb I\).
		Here, we use the stronger convention that the system is
		\emph{ergodic} if every nonzero time map is ergodic:
		for every \(t\in\mathbb I\setminus\{0\}\) and \(A\in\mathcal F\),
		\[
		\mathbf P\bigl(A\triangle\theta_t^{-1}(A)\bigr)=0
		\quad\Longrightarrow\quad
		\mathbf P(A)\in\{0,1\}.
		\]
	\end{definition}
	
	Throughout, fix such a system with \(\mathbb I=\mathbb R\), and let
	\((\mathcal X,d_{\mathcal X})\) be a complete separable metric space
	equipped with its Borel \(\sigma\)-algebra.
	
	\begin{definition}\label{Olas5d}
		A jointly measurable map
		\[
		\Phi:[0,\infty)\times\Omega\times\mathcal X\to\mathcal X,
		\qquad
		\Phi^t_\omega(x):=\Phi(t,\omega,x),
		\]
		is a \emph{random dynamical system} (RDS), or \emph{cocycle}, if
		\[
		\Phi^0_\omega=\mathrm{Id}_{\mathcal X},
		\qquad
		\Phi^{t+s}_\omega
		=\Phi^s_{\theta_t\omega}\circ\Phi^t_\omega,
		\quad s,t\ge0,\ \omega\in\Omega.
		\]
		It is \emph{ergodic} if the base system is ergodic, and
		\emph{continuous} if \((t,x)\mapsto\Phi^t_\omega(x)\) is continuous
		for every \(\omega\in\Omega\).
	\end{definition}
	
	\begin{definition}\label{ARTASS}
		A family \(\mathcal E=\{\mathcal E(\omega)\}_{\omega\in\Omega}\)
		of nonempty subsets of \(\mathcal X\) is a \emph{random set} if
		\(\omega\mapsto d_{\mathcal X}(x,\mathcal E(\omega))\)
		is measurable for every \(x\in\mathcal X\).
		It is \emph{closed}, \emph{compact}, or \emph{bounded}
		if its values have the corresponding property almost surely.
		A positive random variable \(Y\) is \emph{tempered} if
		\[
		\limsup_{|t|\to\infty}
		\frac{\log^+Y(\theta_t\omega)}{|t|}=0
		\quad\mathbf P\text{-a.s.},
		\qquad
		\log^+y:=\max\{\log y,0\}.
		\]
		A bounded random set \(\mathcal E\) is \emph{tempered} if
		\[
		1+\sup_{x\in\mathcal E(\omega)}d_{\mathcal X}(x,x_0)
		\]
		is tempered for some fixed \(x_0\in\mathcal X\).
		The collection of tempered random sets is denoted by
		\(\mathcal D(\mathcal X)\).
		For an RDS \(\Phi\), a random set \(\mathcal A\) is
		\emph{invariant} if, for \(\mathbf P\)-almost every \(\omega\),
		\[
		\Phi^t_\omega(\mathcal A(\omega))
		=\mathcal A(\theta_t\omega)
		\qquad\text{for all }t\ge0.
		\]
		A random set \(\mathcal C\) is
		\emph{pullback \(\mathcal D(\mathcal X)\)-absorbing} if,
		for every \(\mathcal E\in\mathcal D(\mathcal X)\),
		there exists a measurable, almost surely finite random time
		\(T_{\mathcal E}\ge0\) such that, almost surely,
		\[
		\Phi^t_{\theta_{-t}\omega}
		\bigl(\mathcal E(\theta_{-t}\omega)\bigr)
		\subseteq\mathcal C(\omega)
		\qquad\text{for all }t\ge T_{\mathcal E}(\omega).
		\]
	\end{definition}
	
	\begin{remark}\label{TEMOER}
		By \cite[Proposition~4.1.3]{Arn98}, \(Y\) is tempered whenever
		\[
		\mathbb E_{\mathbf P}\left[
		\sup_{0\le t\le1}Y(\theta_t\omega)
		\right]<\infty.
		\]
	\end{remark}
	
	\begin{definition}\label{ATTRACTOR}
		An invariant random compact set \(\mathcal A\) is a
		\emph{pullback attractor} if, for every deterministic compact
		set \(K\subseteq\mathcal X\),
		\[
		\lim_{t\to\infty}
		\sup_{x\in K}
		d_{\mathcal{X}}\bigl(\Phi^t_{\theta_{-t}\omega}(x),\mathcal A(\omega)\bigr)
		=0
		\quad\mathbf P\text{-a.s.}
		\]
		Replacing almost sure convergence by convergence in probability
		defines a \emph{weak attractor}.
		An invariant random compact set
		\(\mathcal A\in\mathcal D(\mathcal X)\) is a
		\emph{pullback \(\mathcal D(\mathcal X)\)-attractor} if the
		displayed convergence holds with \(K\) replaced by
		\(\mathcal E(\theta_{-t}\omega)\) for every
		\(\mathcal E\in\mathcal D(\mathcal X)\).
	\end{definition}
	
	\begin{remark}\label{IIKAss}
		Every pullback attractor is a weak attractor for the same
		class of initial sets, but the converse may fail;
		see \cite{Sch02}.
		The definition in \cite[Definition~3.9]{CF94} requires
		attraction of all deterministic bounded sets, which is
		generally stronger than attraction of all deterministic
		compact sets.
		Nevertheless, if a continuous RDS on a Polish space admits
		compact, strictly invariant pullback attractors for both
		classes, then these attractors coincide almost surely;
		see \cite[Corollary~5.8]{C99}.
	\end{remark}
	
	\begin{theorem}
		Let \(\Phi\) be a continuous RDS possessing a compact
		pullback \(\mathcal D(\mathcal X)\)-absorbing set
		\(\mathcal C\in\mathcal D(\mathcal X)\).
		Then \(\Phi\) has a unique pullback
		\(\mathcal D(\mathcal X)\)-attractor \(\mathcal A\), up to
		almost sure equality, given by
		\[
		\mathcal A(\omega)
		=
		\bigcap_{s\ge0}
		\overline{
			\bigcup_{t\ge s}
			\Phi^t_{\theta_{-t}\omega}
			\bigl(\mathcal C(\theta_{-t}\omega)\bigr)
		}
		\quad\mathbf P\text{-a.s.},
		\]
		where the closure is taken in \(\mathcal X\).
	\end{theorem}
	\begin{proof}
		The result follows from \cite[Theorem~3.5]{FS96}.
	\end{proof}
	This leads to the following useful criterion for the existence of random attractors. For completeness, we include a proof.
	\begin{corollary}\label{iaS78S}
		Let \(\Phi\) be a continuous RDS such that
		\(\Phi^t_\omega\) maps bounded sets into relatively compact sets
		for every \(t>0\) and \(\omega\in\Omega\).
		Suppose there exist \(x_0\in\mathcal X\) and a positive tempered
		random variable \(R\) such that, for every
		\(\mathcal E\in\mathcal D(\mathcal X)\),
		\[
		\limsup_{t\to\infty}
		\sup_{x\in\mathcal E(\theta_{-t}\omega)}
		d_{\mathcal{X}}\bigl(\Phi^t_{\theta_{-t}\omega}(x),x_0\bigr)
		\le R(\omega)
		\quad\mathbf P\text{-a.s.}
		\]
		Then \(\Phi\) possesses a compact pullback absorbing set in
		\(\mathcal D(\mathcal X)\), and hence a unique pullback
		\(\mathcal D(\mathcal X)\)-attractor, up to almost sure equality.
	\end{corollary}
	\begin{proof}
		Fix \(\delta>0\). The random ball
		\[
		B(\omega)
		:=
		\{x\in\mathcal X:d_{\mathcal X}(x,x_0)\le R(\omega)+\delta\}
		\]
		is tempered and pullback \(\mathcal D(\mathcal X)\)-absorbing.
		Choose a measurable integer-valued \(N\ge1\) exceeding
		a self-absorption time of \(B\), and define
		\[
		\mathcal C(\omega)
		:=
		\overline{
			\Phi^{N(\omega)}_{\theta_{-N(\omega)}\omega}
			\bigl(B(\theta_{-N(\omega)}\omega)\bigr)
		}
		\subseteq B(\omega)
		\quad\mathbf P\text{-a.s.}
		\]
		On the exceptional measurable null set, redefine
		\(\mathcal C(\omega)=\{x_0\}\).
		Then \(\mathcal C\) is a compact random set contained
		pointwise in \(B\), hence belongs to \(\mathcal D(\mathcal X)\).
		For \(\mathcal E\in\mathcal D(\mathcal X)\), let
		\(T_{\mathcal E}\) be an absorbing time into \(B\).
		The cocycle property and the integer-valuedness of \(N\)
		show that \(\mathcal C\) absorbs \(\mathcal E\) after
		\[
		N(\omega)+T_{\mathcal E}
		\bigl(\theta_{-N(\omega)}\omega\bigr),
		\]
		which is almost surely finite.
		The preceding theorem applies.
	\end{proof}
	\begin{remark}
		The collection \(\mathcal D(\mathcal X)\) of bounded
		tempered random sets is inclusion-closed, with inclusion
		understood pointwise in \(\omega\);
		see \cite[Definition~3.2]{FS96}.
		Under the hypotheses of Corollary~\ref{iaS78S}, the unique
		pullback \(\mathcal D(\mathcal X)\)-attractor \(\mathcal A\)
		attracts every tempered random set and, in particular,
		every deterministic bounded set.
		By Remark~\ref{IIKAss}, \(\mathcal A\) also coincides
		almost surely with any compact, strictly invariant
		pullback attractor attracting all deterministic compact sets.
	\end{remark}
	\section{Generalized parabolic Anderson and sine--Gordon models}
	\subsection{Preliminaries}
	We use the regularity structure for gPAM recalled in the previous section
	to study the formal initial value problem on
	$\mathbb T^d=(\mathbb R/2\pi\mathbb Z)^d$,
	\begin{equation}\label{MAIN1}
		\begin{cases}
			(\partial_t-\Delta)u=\mu u+\Sigma(u)\,\xi,
			& t>s,\\
			u(s,\cdot)=u_0,
			& u_0\in L^\infty(\mathbb T^d).
		\end{cases}
	\end{equation}
	We construct random dynamical systems for gPAM driven by temporally
	fractional noise and for the massive dynamical sine--Gordon equation.
	In both cases, time shifts of the enhanced noise define the driving
	metric dynamical system. For $\mu\le0$, pathwise a priori bounds extend
	the local solutions globally, and continuous dependence and the
	restarting property yield continuous solution cocycles over these
	shifts. The gPAM cocycle acts on $C(\mathbb T^d)$, and the sine--Gordon
	remainder cocycle acts on $C(\mathbb T^2)$. We begin by defining solutions of \eqref{MAIN1}.
	\begin{definition}\label{dfn}
		Assume that $\mu\in\R$, $\Sigma\in C^3(\mathbb R,\mathbb R)$, and
		$\xi\in\mathcal C^{-1-\kappa}_{(2,1)}$ is spatially periodic for some
		$0<\kappa<1/3$. Choose
		\[
		1+\kappa<\gamma_1<2-2\kappa,
		\qquad
		\gamma_0:=\gamma_1-1-\kappa.
		\]
		Let $\mathcal Z=(\Pi,\Gamma)$ be a spatially periodic model that
		realises the kernel $K$ for the abstract integration map $\mathcal I$
		and satisfies $\Pi_z(\rb)=\xi$ for every $z\in\mathbb R^{d+1}$.
		Fix $s\in\mathbb R$, $u_0\in L^\infty(\mathbb T^d)$, and $T>0$.
		A modelled distribution $\RR{\mathcal U}_{s,u_0}
		\in\mathcal D^{\gamma_1,0}_{P_s,0}$ with expansion
		\[
		\RR{\mathcal U}_{s,u_0}(z)
		=
		\mathcal U^{\gY}_{s,u_0}(z)\gY
		+
		\mathcal U^{\gI}_{s,u_0}(z)\gI
		+
		\sum_{i=1}^d
		\mathcal U^{\gXXXX}_{s,u_0}(z)\gXXXX
		\]
		is a solution of \eqref{MAIN1} relative to $\mathcal Z$ if it
		satisfies the fixed point equation
		\begin{align}\label{LOAswe}
			\RR{\mathcal U}_{s,u_0}
			&=
			\mathcal G^s_{\gamma_0,1-\kappa}
			\bigl(
			\Sigma(\RR{\mathcal U}_{s,u_0})\tilde\star\rb
			\bigr)
			+
			\mu\mathcal G^s_{\gamma_1,2}
			\bigl(\RR{\mathcal U}_{s,u_0}\bigr)
			+
			\RR{G^s}(u_0)
		\end{align}
		on $(s,s+T]\times\mathbb T^d$. We write \eqref{LOAswe} formally as
		\begin{equation}\label{MAIN_11}
			\begin{cases}
				(\partial_t-\Delta)\RR{\mathcal U}_{s,u_0}
				=
				\mu\RR{\mathcal U}_{s,u_0}
				+
				\Sigma(\RR{\mathcal U}_{s,u_0})\tilde\star\rb,
				& t\in(s,s+T],\\
				\mathcal R(\RR{\mathcal U}_{s,u_0})(s,\cdot)=u_0,
			\end{cases}
		\end{equation}
		where the initial condition is understood in the sense of distributions.
		The corresponding reconstructed solution of \eqref{MAIN1} is
		\[
		\mathcal R(\RR{\mathcal U}_{s,u_0})(z)
		=
		\mathcal U^{\gY}_{s,u_0}(z).
		\]
	\end{definition}
	\begin{remark}\label{AA78as}
		It follows from \eqref{A1} and \eqref{LOAswe} that, for every
		$z\in(s,T+s]\times\mathbb{T}^d$, the modelled distribution
		$\RR{\mathcal{U}}_{s,u_0}$ admits the representation
		\begin{align}\label{OPASxzaxsa}
			\RR{\mathcal{U}}_{s,u_0}(z)
			&=
			{\mathcal{U}}_{s,u_0}^{\gY}(z)\,\gY
			+
			\Sigma\big({\mathcal{U}}_{s,u_0}^{\gY}(z)\big)\,\gI
			+
			\sum_{i=1}^{d}
			{\mathcal{U}}_{s,u_0}^{\gXXXX}(z)\,\gXXXX .
		\end{align}
		Also, by \eqref{Hnasssss},
		\begin{align*}
			\Sigma(\RR{\mathcal{U}}_{s,u_0})(z)
			&=
			\Sigma\big({\mathcal{U}}_{s,u_0}^{\gY}(z)\big)\gY
			+
			\Sigma^{\prime}\big({\mathcal{U}}_{s,u_0}^{\gY}(z)\big)
			\left[
			\Sigma\big({\mathcal{U}}_{s,u_0}^{\gY}(z)\big)\gI
			+
			\sum_{i=1}^{d}
			{\mathcal{U}}_{s,u_0}^{\gXXXX}(z)\gXXXX
			\right].
		\end{align*}
		In addition,
		local existence and uniqueness follow from
		\cite[Proposition~6.13 and Theorem~7.8]{Hai14}.
	\end{remark}
	\begin{remark}\label{AA78as2}
		For $T\in(0,1]$, define on $O_{T+s}^s$
		\[
		\mathcal Q_T^s(u_0,\RR{\mathcal U})
		:=
		\mathcal G^s_{\gamma_0,1-\kappa}
		\bigl(\Sigma(\RR{\mathcal U})\tilde\star\rb\bigr)
		+
		\mu\mathcal G^s_{\gamma_1,2}(\RR{\mathcal U})
		+
		\RR{G^s}(u_0).
		\]
		By \eqref{A-11}, \eqref{Kias}, and \eqref{A222233}, there exists
		a constant $C\ge1$ such that
		\begin{align}\label{fixed-point}
			\begin{split}
				&\triplenorm{
					\mathcal Q_T^s(u_0,\RR{\mathcal U})
				}_{\gamma_1,0,O_{T+s}^s}^{(s)}
				\\
				&\quad\le
				C\left(1+\|\mathcal Z\|_{\overline{O_{s+1}^{s-1}}}^2\right)
				\Bigg[
				T^{\frac{1-\kappa}{2}}
				\triplenorm{
					\mathbf R_s^+
					\bigl(\Sigma(\RR{\mathcal U})\tilde\star\rb\bigr)
				}_{\gamma_0,-1-\kappa,O_{T+s}^s}^{(s)}
				+
				T|\mu|
				\triplenorm{\RR{\mathcal U}}_{\gamma_1,0,O_{T+s}^s}^{(s)}
				\Bigg]
				+
				C\|u_0\|_{L^\infty(\T^d)},
				\\[0.5em]
				&\triplenorm{
					\mathbf R_s^+\bigl(
					\mathcal Q_T^s(u_0,\RR{\mathcal U_2})
					-
					\mathcal Q_T^s(u_0,\RR{\mathcal U_1})
					\bigr)
				}_{\gamma_1,0,O_{T+s}^s}^{(s)}
				\\
				&\quad\le
				C\left(1+\|\mathcal Z\|_{\overline{O_{s+1}^{s-1}}}^2\right)
				\Bigg[
				T^{\frac{1-\kappa}{2}}
				\triplenorm{
					\mathbf R_s^+\Bigl(
					\bigl(\Sigma(\RR{\mathcal U_2})
					-\Sigma(\RR{\mathcal U_1})\bigr)\tilde\star\rb
					\Bigr)
				}_{\gamma_0,-1-\kappa,O_{T+s}^s}^{(s)}
				+
				T|\mu|
				\triplenorm{
					\RR{\mathcal U_2}-\RR{\mathcal U_1}
				}_{\gamma_1,0,O_{T+s}^s}^{(s)}
				\Bigg].
			\end{split}
		\end{align}
		Together with the local Lipschitz estimates for the composition map,
		these bounds yield local existence and uniqueness by Banach's fixed point theorem.
	\end{remark}
	We now establish the flow property and include its proof for completeness.
	\begin{lemma}\label{A1000}
		Let $T>0$ and $s<s_1<s+T$. Suppose that equation \eqref{MAIN_11}
		admits a solution on the interval $[s,s+T]$. We set
		$u_1\in L^{\infty}(\T^d)$ by
		\begin{align*}
			u_1(x)
			=
			\mathcal{R}\Big(\RR{\mathcal{U}}_{s,u_0}\Big)(s_1,x),
		\end{align*}
		for $x\in\T^d$. Then
		\begin{align}\label{AS8}
			\mathbf{R}^+_{s_1}\RR{\mathcal{U}}_{s,u_0}
			=
			\mathbf{R}^+_{s_1}\RR{\mathcal{U}}_{s_1,u_1}.
		\end{align}
	\end{lemma}
	\begin{proof}
		Define
		\begin{align*}
			\RR{\mathcal W}
			:={}&
			\mathcal G^{s_1}_{\gamma_0,1-\kappa}
			\Bigl(
			\mathbf R_{s_1}^+
			\bigl(
			\Sigma(\RR{\mathcal U}_{s,u_0})\tilde\star\rb
			\bigr)
			\Bigr)+
			\mu\mathcal G^{s_1}_{\gamma_1,2}
			\bigl(\mathbf R_{s_1}^+\RR{\mathcal U}_{s,u_0}\bigr)
			+
			\RR{G^{s_1}}(u_1).
		\end{align*}
		The semigroup identity \eqref{SEMIJ}, applied to the reconstruction
		of \eqref{LOAswe}, gives
		\[
		\mathcal R(\RR{\mathcal W})
		=
		\mathcal R\bigl(
		\mathbf R_{s_1}^+\RR{\mathcal U}_{s,u_0}
		\bigr)
		\qquad\text{on }(s_1,s+T]\times\mathbb T^d.
		\]
		Moreover, Remark~\ref{AA78as}, \eqref{A1}, and \eqref{A1100}
		show that both modelled distributions have $\gI$-coefficient
		$\Sigma(\mathcal U^{\gY}_{s,u_0})$ on this interval.
		Thus, by \eqref{521} and \cite[Proposition~3.29]{Hai14},
		\[
		\RR{\mathcal W}
		=
		\mathbf R_{s_1}^+\RR{\mathcal U}_{s,u_0}.
		\]
		By the definition of $\RR{\mathcal W}$, this means that
		$\mathbf R_{s_1}^+\RR{\mathcal U}_{s,u_0}$
		solves \eqref{LOAswe} with initial time $s_1$ and initial datum $u_1$.
		Uniqueness (see Remark~\ref{AA78as2}) yields \eqref{AS8}
		on $(s_1,s+T]\times\mathbb T^d$.
	\end{proof}
	\subsection{gPAM with Temporally Fractional Noise}
	We consider \eqref{MAIN1} driven by Gaussian noise that is irregular
	in both space and time and has fractional temporal covariance.
	The construction of the renormalized model in Proposition~\ref{IKaszx}
	occupies a substantial part of this subsection. The model gives a
	pathwise interpretation of the singular term $\Sigma(u)\,\xi$.
	We realize the time shifts of the noise on an ergodic metric dynamical
	system. Lifting the shifted noise gives the same model as shifting
	the lift of the original noise. The induced shifts therefore preserve
	the model law and are ergodic. When we restart a solution and reset
	the time origin, we use its current value as initial data and the
	shifted model as the environment. This gives the cocycle identity for
	the global solution map on $C(\mathbb T^d)$ constructed for $\mu\le0$
	in Lemma~\ref{PLP}. Theorem~\ref{YUiasza} gives the resulting random
	dynamical system over the ergodic model shifts.
	Lemma~\ref{lem:linear-positivity} proves that the drift-free linearised
	evolution preserves positivity. Corollary~\ref{UAIsasa} uses positivity
	to obtain the product estimate needed later for synchronization.
	
	We specify the driving noise through an isonormal Gaussian process.
	\begin{definition}\label{isonormal}
		Let \(H\in(1/3,1)\), and let
		\(Q:L^2(\mathbb{T}^d)\to L^2(\mathbb{T}^d)\)
		be a positive self-adjoint operator diagonal in the
		Fourier basis
		\[
		e_k(x)=(2\pi)^{-d/2}e^{ik\cdot x},
		\qquad Qe_k=q_ke_k,
		\qquad k\in\mathbb{Z}^d,
		\]
		with \(q_{-k}=q_k>0\).
		For real test functions on $\mathbb R\times\mathbb T^d$,
		we use the Fourier convention
		\[
		\widehat f(\tau,k)
		:=
		\int_{\mathbb R}\int_{\mathbb T^d}
		e^{-i(\tau t+k\cdot x)}f(t,x)
		\,\mathrm dx\,\mathrm dt.
		\]
		Let $\mathcal W^{H,Q}$ be the real Hilbert space
		obtained by completing
		$C_c^\infty(\mathbb R\times\mathbb T^d;\mathbb R)$
		with respect to the inner product
		\[
		\langle f,g\rangle_{\mathcal W^{H,Q}}
		:=
		c_H\sum_{k\in\mathbb Z^d}q_k
		\int_{\mathbb R}|\tau|^{1-2H}
		\widehat f(\tau,k)\overline{\widehat g(\tau,k)}
		\,\mathrm d\tau,
		\]
		where $c_H>0$ is normalized by
		\[
		(2\pi)^d c_H
		\int_{\mathbb R}|\tau|^{1-2H}
		\left|\int_0^1e^{-i\tau t}\,\mathrm dt\right|^2
		\,\mathrm d\tau=1.
		\]
		In particular, $c_{1/2}=(2\pi)^{-(d+1)}$,
		so for $H=1/2$ and $Q=I$ this reduces
		to the usual space-time $L^2$ inner product.
		An isonormal Gaussian process over
		$\mathcal W^{H,Q}$ is a centered jointly Gaussian family
		\[
		W^{H,Q}
		=
		\{W^{H,Q}(f):f\in\mathcal W^{H,Q}\}
		\]
		with covariance
		\[
		\mathbb E[W^{H,Q}(f)W^{H,Q}(g)]
		=
		\langle f,g\rangle_{\mathcal W^{H,Q}},
		\qquad f,g\in\mathcal W^{H,Q}.
		\]
		Since $\mathcal W^{H,Q}$ is separable,
		such a process exists on a suitable probability
		space $(\Omega,\mathcal F,\mathbb P)$.
	\end{definition}
	
	Throughout this subsection, we impose the following assumptions.
	
	\begin{assumption}
		Let $H$, $Q$, and $(q_k)_{k\in\mathbb Z^d}$
		be as in Definition~\ref{isonormal}.
		Assume that, for some $\beta<d/2$,
		\begin{align}\label{BNASnmss}
			q_k\lesssim (1+|k|^2)^{-\beta},
			\qquad k\in\mathbb{Z}^d,
		\end{align}
		and that
		\[
		\overline{\kappa}:=1-2H+\frac d2-\beta,
		\qquad
		0<\overline{\kappa}<\kappa<\frac13.
		\]
		Furthermore, assume
		\[
		\beta>
		\begin{cases}
			\displaystyle
			\max\left\{\frac14,\frac34-H\right\},
			& d=1,
			\\[2mm]
			\displaystyle
			\frac{d-1}{2},
			& d\ge2.
		\end{cases}
		\]
		We assume that $\Omega$ in Definition~\ref{isonormal}
		is a Polish space, which is possible since
		$\mathcal W^{H,Q}$ is separable.
	\end{assumption}
	We proceed with the following definition.
	\begin{definition}
		We define
		\[
		\mathbf M:
		C(\mathbb R\times\mathbb T^d)\times\mathbb R
		\longrightarrow \mathcal M,
		\qquad
		\mathbf M(f,c)
		:=
		(\Pi^{(f,c)},\Gamma^{(f,c)}),
		\]
		as follows. For \(z\in\mathbb R^{d+1}\),
		\begin{align}\label{Ik78965}
			\begin{split}
				\Pi_z^{(f,c)}(\rb)
				&=f,
				\qquad
				\Pi_z^{(f,c)}(\gXXXX)
				=X^i-X^i(z),
				\\
				\Pi_z^{(f,c)}(\gI)
				&=K*f-(K*f)(z),
				\qquad
				\Pi_z^{(f,c)}(\gIb)
				=
				\bigl(K*f-(K*f)(z)\bigr)f-c,
				\\
				\Pi_z^{(f,c)}(\gY)
				&=1,
				\qquad
				\Pi_z^{(f,c)}(\gXXXX\rb)
				=
				\Pi_z^{(f,c)}(\rb)\Pi_z^{(f,c)}(\gXXXX).
			\end{split}
		\end{align}
		For \(z_1,z_2\in\mathbb R^{d+1}\), the reexpansion map
		\(\Gamma_{z_1,z_2}^{(f,c)}\in\mathcal G\) is given by
		\begin{align}\label{Ik789655}
			\begin{split}
				\Gamma^{(f,c)}_{z_1,z_2}(\rb) &= \rb, \quad
				\Gamma^{(f,c)}_{z_1,z_2}(\gI) = \gI - (\Pi^{(f,c)}_{z_1} \gI)(z_2)\, \gY, \quad
				\Gamma^{(f,c)}_{z_1,z_2}(\gY) = \gY, \\
				\Gamma^{(f,c)}_{z_1,z_2}(\gXXXX) &= \gXXXX - (\Pi^{(f,c)}_{z_1}\gXXXX)(z_2)\, \gY, \quad
				\Gamma^{(f,c)}_{z_1,z_2}(\gIb) = \gIb - (\Pi^{(f,c)}_{z_1} \gI)(z_2)\, \rb, \\
				\Gamma^{(f,c)}_{z_1,z_2}(\gXXXX\rb) &= \gXXXX\rb - (\Pi^{(f,c)}_{z_1} \gXXXX)(z_2)\, \rb.
			\end{split}
		\end{align}
		Finally, we set
		\[
		\mathcal M_0
		:=
		\overline{
			\mathbf M\bigl(
			C(\mathbb R\times\mathbb T^d)\times\mathbb R
			\bigr)
		}^{\,d_{\mathcal M}}.
		\]
	\end{definition}
	Since \(\mathcal{W}^{H,Q}\) is separable, there exists a Polish space $\Omega$ endowed with its Borel $\sigma$-algebra $\mathcal{F}$ and a probability measure $\mathbb{P}$, supporting an isonormal Gaussian
	process \(W^{H,Q}\) as in Definition~\ref{isonormal}. To define the associated noise, we first use a spatial cutoff to obtain
	compactly supported representatives of periodic test functions.
	\begin{definition}\label{CHII}
		Fix \(\chi\in C_c^\infty(\mathbb R^d)\) satisfying
		\[
		\sum_{m\in\mathbb Z^d}\chi(x+2\pi m)=1,
		\qquad x\in\mathbb R^d.
		\]
		For \(f\in C_c^2(\mathbb R\times\mathbb T^d)\), define
		\(f_\chi\in C_c^2(\mathbb R^{d+1})\) by
		\[
		f_\chi(t,x):=\chi(x)f(t,x),
		\]
		In particular, \((f_\chi)^{\mathrm{per}}=f\).
	\end{definition}
	\begin{lemma}\label{ASasaxas}
		Let \(\zeta\) and \(\mathfrak P\) be as in
		Remark~\ref{asdada}, with \(r=2\).
		Almost surely, the series
		\begin{align}\label{BASzasa}
			\begin{split}
				\langle\xi^{H,Q},f\rangle
				&:=
				\sum_{z\in\Lambda_0}
				\langle f_\chi,\zeta_{0,z}\rangle
				W^{H,Q}\bigl((\zeta_{0,z})^{\mathrm{per}}\bigr)
				\\
				&\quad+
				\sum_{n\ge0}\sum_{\varrho\in\mathfrak P}
				\sum_{z\in\Lambda_n}
				\langle f_\chi,\varrho_{n,z}\rangle
				W^{H,Q}\bigl((\varrho_{n,z})^{\mathrm{per}}\bigr)
			\end{split}
		\end{align}
		converges absolutely for every
		\(f\in C_c^2(\mathbb R\times\mathbb T^d)\)
		and defines a continuous linear functional
		\[
		\xi^{H,Q}\in
		\bigl(C_c^2(\mathbb R\times\mathbb T^d)\bigr)^*.
		\]
		Moreover, almost surely, for every
		\(\delta\in(0,1-\overline{\kappa})\),
		\[
		\xi^{H,Q}
		\in\mathcal C^{-1-\overline{\kappa}-\delta}_{(2,1)}.
		\]
	\end{lemma}
	\begin{proof}
		For \(\varrho\in\{\zeta\}\cup\mathfrak P\), \(z=(t,x)\), and \(n\geq0\), recall that
		\[
		\varrho_{n,z}(s,y)
		=
		2^{\frac{n(d+2)}{2}}
		\varrho\bigl(2^{2n}(s-t),2^n(y-x)\bigr)=2^{\frac{-n(d+2)}{2}}\varrho_z^{2^{-n}}(s,y).
		\]
		Note that
		\begin{align*}
			&\widehat{(\varrho_{n,z})^{\mathrm{per}}}(\tau,k)
			=
			\int_{\mathbb R} e^{-is\tau}
			\left(
			\int_{\mathbb T^d}
			e^{-ik\cdot y}
			(\varrho_{n,z})^{\mathrm{per}}(s,y)\,\d y
			\right)\d s
			\\
			&=
			\int_{\mathbb R} e^{-is\tau}
			\left(
			\int_{\mathbb T^d}
			e^{-ik\cdot y}
			\sum_{m\in\mathbb Z^d}
			\varrho_{n,z}(s,y+2\pi m)\,\d y
			\right)\d s
			\\
			&=
			\int_{\mathbb R} e^{-is\tau}
			\int_{\mathbb R^d}
			e^{-ik\cdot y}
			\varrho_{n,z}(s,y)\,\d y\,\d s
			=
			\mathscr F(\varrho_{n,z})(\tau,k),
		\end{align*}
		where \(\mathscr F\) denotes the space-time Fourier transform on
		\(\mathbb R\times\mathbb R^d\). Moreover,
		\begin{align*}
			\left|\mathscr F(\varrho_{n,z})(\tau,k)\right|^2
			=
			2^{-n(2+d)}
			\left|
			\mathscr F(\varrho)
			\left(2^{-2n}\tau,2^{-n}k\right)
			\right|^2.
		\end{align*}
		Therefore,
		\begin{align*}
			\int_{\R}
			\left|\mathscr F(\varrho_{n,z})(\tau,k)\right|^2
			|\tau|^{1-2H}\,\d\tau
			=
			2^{-nd+2n(1-2H)}
			\int_{\R}
			\left|\mathscr F(\varrho)(\tau,2^{-n}k)\right|^2
			|\tau|^{1-2H}\,\d\tau.
		\end{align*}
		Thus,
		\begin{align*}
			\mathbb{E}\left[
			\left|
			W^{H,Q}\bigl((\varrho_{n,z})^{\mathrm{per}}\bigr)
			\right|^2
			\right]
			=
			c_H2^{-n(d+2)+2n(2-2H)}
			\sum_{k\in\mathbb{Z}^d}q_k
			\int_{\R}
			\left|\mathscr F(\varrho)(\tau,2^{-n}k)\right|^2
			|\tau|^{1-2H}\,\d\tau.
		\end{align*}
		Since \(\varrho\) is compactly supported and has bounded derivatives up to
		order \(2\),
		\begin{align*}
			\left|\mathscr F(\varrho)(\tau,2^{-n}k)\right|^2
			\lesssim
			\frac{1}
			{(1+|\tau|^2)(1+2^{-2n}|k|^2)}.
		\end{align*}
		Thanks to \eqref{BNASnmss}
		\begin{align*}
			&\sum_{k\in\mathbb{Z}^d}q_k
			\int_{\R}
			\left|\mathscr F(\varrho)(\tau,2^{-n}k)\right|^2
			|\tau|^{1-2H}\,\d\tau
			\lesssim
			\sum_{k\in \Z^d}
			\frac{(1+|k|^2)^{-\beta}}
			{1+2^{-2n}|k|^2}
			\\
			&=
			\sum_{|k|\leq 2^{n}}
			\frac{(1+|k|^2)^{-\beta}}
			{1+2^{-2n}|k|^2}
			+
			\sum_{|k|> 2^{n}}
			\frac{(1+|k|^2)^{-\beta}}
			{1+2^{-2n}|k|^2}
			\\
			&\lesssim
			2^{n(d-2\beta)}
			+
			\sum_{|k|>2^n}
			2^{2n}|k|^{-2\beta-2}
			\lesssim
			2^{n(d-2\beta)}.
		\end{align*}
		Consequently,
		\begin{align*}
			\mathbb{E}\left[
			\left|
			W^{H,Q}\bigl((\varrho_{n,z})^{\mathrm{per}}\bigr)
			\right|^2
			\right]
			\lesssim
			2^{-n(d+2)+2n\left(1+\overline{\kappa}\right)}.
		\end{align*}
		Since
		\[
		W^{H,Q}\bigl((\varrho_{n,z})^{\mathrm{per}}\bigr)
		\]
		is a centered Gaussian random variable, equivalence of Gaussian moments
		yields, for every \(p\ge2\),
		\[
		\left\|
		W^{H,Q}\bigl((\varrho_{n,z})^{\mathrm{per}}\bigr)
		\right\|_{L^p(\Omega)}
		\lesssim_p
		2^{\frac{-n(d+2)}{2}+n(1+\overline{\kappa})}.
		\]
		Now let \(\mathcal O\subset\mathbb R^{d+1}\) be compact. Since
		\[
		\#(\Lambda_n\cap\mathcal O^{+1})
		\lesssim_{\mathcal O}2^{n(d+2)},
		\]
		for \(\delta>0\), choosing \(p\ge2\) such that \(p\delta>d+2\)
		and summing the \(p\)-th moments over \(n\ge0\) and
		\(z\in\Lambda_n\cap\mathcal O^{+1}\) yields
		\begin{align}\label{BASzasa4}
			\left\|
			\sup_{n\ge0}
			\sup_{z\in\Lambda_n\cap\mathcal O^{+1}}
			2^{-n(1+\overline{\kappa}+\delta)+\frac{n(d+2)}{2}}
			\left|
			W^{H,Q}\bigl((\varrho_{n,z})^{\mathrm{per}}\bigr)
			\right|
			\right\|_{L^p(\Omega)}
			\lesssim_{p,\delta,\varrho,\mathcal O}1.
		\end{align}
		By Remark~\ref{asdada},
		\[
		f_{\chi}
		=
		\sum_{z\in\Lambda_0}
		\langle  f_{\chi},\zeta_{0,z}\rangle\zeta_{0,z}
		+
		\sum_{n\ge0}\sum_{\varrho\in\mathfrak P}
		\sum_{z\in\Lambda_n}
		\langle  f_{\chi},\varrho_{n,z}\rangle\varrho_{n,z}.
		\]
		After periodisation,
		\[
		f
		=
		\sum_{z\in\Lambda_0}
		\langle  f_{\chi},\zeta_{0,z}\rangle
		(\zeta_{0,z})^{\mathrm{per}}
		+
		\sum_{n\ge0}\sum_{\varrho\in\mathfrak P}
		\sum_{z\in\Lambda_n}
		\langle  f_{\chi},\varrho_{n,z}\rangle
		(\varrho_{n,z})^{\mathrm{per}}.
		\]
		For \(z=(t,x)\), set
		\[
		P_z(s,y)
		:=
		f_{\chi}(t,x)
		+
		\nabla_x f_\chi(t,x)\cdot(y-x).
		\]
		For \(\varrho\in\mathfrak P\), the vanishing moments and
		Taylor's theorem yield
		\[
		\left|\langle f_\chi,\varrho_{n,z}\rangle\right|
		=
		\left|\langle f_\chi-P_z,\varrho_{n,z}\rangle\right|
		\lesssim
		\|f_\chi\|_{C_c^2(\R\times\R^d)}
		2^{-n\left(\frac{d+2}{2}+2\right)}
		\lesssim_\chi
		\|f\|_{C_c^2(\R\times\T^d)}
		2^{-n\left(\frac{d+2}{2}+2\right)}.
		\]
		Fix \(0<\delta<1-\overline{\kappa}\).
		Together with \eqref{BASzasa4}, and using that only
		\(O(2^{n(d+2)})\) wavelets at scale \(n\) intersect
		\(\operatorname{supp}f_\chi\), we obtain, almost surely,
		\begin{align*}
			\sum_{z\in\Lambda_0}
			\left|
			\langle f_\chi,\zeta_{0,z}\rangle
			W^{H,Q}\bigl((\zeta_{0,z})^{\mathrm{per}}\bigr)
			\right|&+
			\sum_{n\ge0}\sum_{\varrho\in\mathfrak P}
			\sum_{z\in\Lambda_n}
			\left|
			\langle f_\chi,\varrho_{n,z}\rangle
			W^{H,Q}\bigl((\varrho_{n,z})^{\mathrm{per}}\bigr)
			\right|
			\\
			&\lesssim_{\omega,\chi,\delta,\operatorname{supp}f}
			\|f\|_{C_c^2(\R\times\T^d)}
			\big(
			1+\sum_{n\ge0}2^{-n(1-\overline{\kappa}-\delta)}
			\big)
			<\infty.
		\end{align*}
		Thus \(\xi^{H,Q}\in(C_c^2)^*\) almost surely. The wavelet series in \eqref{BASzasa}, with \(f_\chi\) replaced by
		an arbitrary \(g\in C_c^2(\mathbb R^{d+1})\), defines a distribution
		\(\widetilde\xi^{H,Q}\) whose wavelet coefficients satisfy
		\eqref{BASzasa4} by orthonormality.
		By \cite[Proposition~3.20]{Hai14}, the claimed regularity holds for
		\(\widetilde\xi^{H,Q}\) and hence for
		\(\xi^{H,Q}=(\chi\widetilde\xi^{H,Q})^{\mathrm{per}}\)
		on a set of full measure.
	\end{proof}
	We now mollify the noise constructed in Lemma~\ref{ASasaxas} in time
	and space and define the convolution of the mollified noise with \(K\).
	\begin{definition}\label{Ikaasa}
		Let \(\rho:\mathbb{R}\times\mathbb{R}^d\to[0,\infty)\) be a smooth,
		compactly supported mollifier satisfying
		\[
		\int_{\mathbb{R}\times\mathbb{R}^d}\rho(z)\,dz=1,
		\]
		Also, $\rho$ is even separately in the temporal and spatial variables, i.e.,
		\[
		\rho(t,x)=\rho(-t,x)=\rho(t,-x),
		\qquad (t,x)\in\mathbb{R}\times\mathbb{R}^d.
		\]
		For each \(\epsilon>0\) and \(z=(t,x)\in\mathbb{R}\times\mathbb{T}^d\), define
		\[
		\xi^{H,Q,\epsilon}(z)
		:=
		W^{H,Q}\!\left((\rho_z^\epsilon)^{\mathrm{per}}\right),
		\]
		where \(\rho_z^\epsilon\) is given by \eqref{AAASSsssww}, and
		\((\rho_z^\epsilon)^{\mathrm{per}}\) denotes the spatial periodization defined as in \eqref{PERTAs}. We write
		$\mathcal P^\epsilon(\omega):=\xi^{H,Q,\epsilon}(\omega,\cdot)$
		for the mollified noise at $\omega$.
		We define the regularized stochastic convolution
		\[
		\mathcal{I}\bigl[\xi^{H,Q,\epsilon}\bigr](z)
		:=
		(K*\xi^{H,Q,\epsilon})(z).
		\]
		We also set
		\[
		K^\epsilon:=(K*\rho^\epsilon)^{\mathrm{per}},
		\qquad
		\overline K_z^\epsilon(w):=K^\epsilon(z-w).
		\]
	\end{definition}
	\begin{remark}\label{Zia4}
		By a standard calculation, one can see that
		\begin{align}\label{AISmfdsd}
			\begin{split}
				&\mathbb{E}\big[\xi^{H,Q,\epsilon}(z)\,\mathcal{I}[\xi^{H,Q,\epsilon}](z)\big] = \mathbb{E}\left[ \int_{\mathbb{R}\times\mathbb{R}^d} K(z-z_1)\, \xi^{H,Q,\epsilon}(z_1)\xi^{H,Q,\epsilon}(z) \mathrm{d}z_1 \right] \\ &= \int_{\mathbb{R}\times\mathbb{R}^d} K(z-z_1)\, \mathbb{E}\big[\xi^{H,Q,\epsilon}(z_1)\xi^{H,Q,\epsilon}(z) \big]\ \mathrm{d}z_1 = \int_{\mathbb{R}\times\mathbb{R}^d} K(z-z_1)\, \langle (\rho^{\epsilon}_{z})^{\mathrm{per}},(\rho^{\epsilon}_{z_1})^{\mathrm{per}}\rangle_{\mathcal{W}^{H,Q}}\, \mathrm{d}z_1 \\ &= \int_{\mathbb{R}\times\mathbb{R}^d} K(z-z_1)\, \langle (\rho^{\epsilon}_{z-z_1})^{\mathrm{per}},(\rho^{\epsilon})^{\mathrm{per}}\rangle_{\mathcal{W}^{H,Q}}\,\mathrm{d}z_1 =:C_\epsilon .
			\end{split}
		\end{align}
		The constant $C_\epsilon$ is independent of $z$. 
	\end{remark}
	Using the Wick product, we decompose the product of the recentered
	stochastic convolution and the mollified noise into a term in the
	second Wiener chaos and a deterministic covariance term.
	\begin{definition}
		For \(z,z_1\in\mathbb R^{d+1}\), define
		\begin{align}
			\begin{split}
				\hat{\mathcal Y}^{\epsilon;2}(z_1,z)
				&:=
				\int_{\mathbb R^{d+1}}
				\bigl(
				K(z-z_2)-K(z_1-z_2)
				\bigr)
				\xi^{H,Q,\epsilon}(\omega,z_2)
				\diamond
				\xi^{H,Q,\epsilon}(\omega,z)
				\,\mathrm dz_2,
				\\
				\hat{\mathcal Y}^{\epsilon;0}(z_1,z)
				&:=
				\int_{\mathbb R^{d+1}}
				K(z_1-z_2)
				\left\langle
				(\rho^\epsilon_{z-z_2})^{\mathrm{per}},
				(\rho^\epsilon)^{\mathrm{per}}
				\right\rangle_{\mathcal W^{H,Q}}
				\,\mathrm dz_2.
			\end{split}
		\end{align}
		Here \(\diamond\) denotes the Wick product. See
		\cite[Proposition~1.1.3]{Nua06} for the Wiener--It\^o product formula.
	\end{definition}
	\begin{remark}
		By Remark~\ref{Zia4}, for \(z,z_1\in\mathbb{R}^{d+1}\),
		\begin{align*}
			&\left(
			\mathcal{I}[\xi^{H,Q,\epsilon}(\omega)](z)
			-
			\mathcal{I}[\xi^{H,Q,\epsilon}(\omega)](z_1)
			\right)
			\xi^{H,Q,\epsilon}(\omega,z)
			\\
			&=
			\int_{\R\times\R^d}
			\bigl(
			K(z-z_2)-K(z_1-z_2)
			\bigr)
			\xi^{H,Q,\epsilon}(\omega,z_2)
			\diamond
			\xi^{H,Q,\epsilon}(\omega,z)\,\mathrm{d}z_2
			\\
			&\quad+
			\int_{\R\times\R^d}
			\bigl(
			K(z-z_2)-K(z_1-z_2)
			\bigr)
			\E\left[
			\xi^{H,Q,\epsilon}(\omega,z_2)
			\xi^{H,Q,\epsilon}(\omega,z)
			\right]
			\,\mathrm{d}z_2
			\\
			&=
			\hat{\mathcal{Y}}^{\epsilon;2}(z_1,z)
			-
			\hat{\mathcal{Y}}^{\epsilon;0}(z_1,z)
			+
			C_{\epsilon}= \Pi^{(\mathcal P^{\epsilon}(\omega),C_{\epsilon})}_{z_1}(\gIb) (z) + C_{\epsilon}.
		\end{align*}
	\end{remark}
	We will use the Wick product to construct the renormalized model.
	The following lemma provides the estimates needed to pass to the
	limit as \(\epsilon\to0\).
	\begin{lemma}\label{Kiasasasasa}
		Let \(\psi\in C_c^1(\mathbb R\times\mathbb R^d)\), and let
		\(\mathcal O\subset\mathbb R^{d+1}\) be compact.
		There exists \(\alpha_0>0\), depending on \(H,\beta,d\), such
		that the following holds.
		\begin{enumerate}
			\item
			For every \(\delta>0\) and every \(1\le p<\infty\),
			\[
			\left\|
			\sup_{n\ge0}
			\sup_{z_1\in\Lambda_n\cap\mathcal O^{+1}}
			2^{-2n(\overline{\kappa}+\delta)}
			\left|
			\left(
			\Pi^{(\mathcal P^\epsilon(\omega),C_\epsilon)}_{z_1}(\gIb)
			\right)
			\bigl(\psi_{z_1}^{2^{-n}}\bigr)
			\right|
			\right\|_{L^p(\Omega)}
			\lesssim_{p,\delta,\psi,\mathcal O}1,
			\]
			uniformly in \(\epsilon\in(0,1]\).
			
			\item
			For every \(\delta>0\), every
			\[
			0<\alpha<\min\{\alpha_0,2\delta\},
			\]
			and every \(1\le p<\infty\),
			\[
			\left\|
			\sup_{n\ge0}
			\sup_{z_1\in\Lambda_n\cap\mathcal O^{+1}}
			2^{-2n(\overline{\kappa}+\delta)}
			\left|
			\left(
			\Pi^{(\mathcal P^{\epsilon_2}(\omega),C_{\epsilon_2})}_{z_1}(\gIb)
			-
			\Pi^{(\mathcal P^{\epsilon_1}(\omega),C_{\epsilon_1})}_{z_1}(\gIb)
			\right)
			\bigl(\psi_{z_1}^{2^{-n}}\bigr)
			\right|
			\right\|_{L^p(\Omega)}
			\lesssim_{p,\delta,\alpha,\psi,\mathcal O}
			|\epsilon_2-\epsilon_1|^\alpha,
			\]
			uniformly in \(\epsilon_1,\epsilon_2\in(0,1]\).
		\end{enumerate}
	\end{lemma}
	\begin{proof}
		See Appendix~\ref{AlexB}.
	\end{proof}
	\begin{remark}
		For our purposes, it would suffice to assume
		\(\psi\in C_c^2(\mathbb R\times\mathbb R^d)\)
		in Lemma~\ref{Kiasasasasa}.
		We have proved the result under the weaker assumption
		\(\psi\in C_c^1(\mathbb R\times\mathbb R^d)\).
	\end{remark}
	We can now also prove the following.
	\begin{lemma}\label{Kiasasasasa58}
		Let \(\mathcal O\subset\mathbb R^{d+1}\) be compact. Then there exists
		\(\alpha_0>0\), depending on \(H,\beta,d\), such that the following holds.
		\begin{enumerate}
			\item Let \(\psi\in C_c^2(\mathbb R\times\mathbb R^d)\). For every
			\(\delta>0\) and every \(1\le p<\infty\)
			\begin{align*}
				&\left\|
				\sup_{n\ge0}
				\sup_{z_1\in\Lambda_n\cap\mathcal O^{+1}}
				2^{-n(1+\overline{\kappa}+\delta)}
				\left|
				\left(\Pi^{(\mathcal P^{\epsilon}(\omega),C_{\epsilon})}_{z_1}(\rb)\right)
				\bigl(\psi_{z_1}^{2^{-n}}\bigr)
				\right|
				\right\|_{L^p(\Omega)}
				\lesssim_{p,\delta,\psi,\mathcal O}1,
				\\
				&\left\|
				\sup_{n\ge0}
				\sup_{z_1\in\Lambda_n\cap\mathcal O^{+1}}
				2^{n(1-\overline{\kappa}-\delta)}
				\left|
				\left(\Pi^{(\mathcal P^{\epsilon}(\omega),C_{\epsilon})}_{z_1}(\gI)\right)
				\bigl(\psi_{z_1}^{2^{-n}}\bigr)
				\right|
				\right\|_{L^p(\Omega)}
				\lesssim_{p,\delta,\psi,\mathcal O}1,
			\end{align*}
			uniformly in \(\epsilon\in(0,1]\).
			
			\item Let \(\psi\in C_c^2(\mathbb R\times\mathbb R^d)\). For every \(\delta>0\), every \(0<\alpha<\min\{\alpha_0,\delta\}\), and every \(1\le p<\infty\)
			\begin{align*}
				&\left\|
				\sup_{n\ge0}
				\sup_{z_1\in\Lambda_n\cap\mathcal O^{+1}}
				2^{-n(1+\overline{\kappa}+\delta)}
				\left|
				\left(
				\Pi^{(\mathcal P^{\epsilon_2}(\omega),C_{\epsilon_2})}_{z_1}(\rb)
				-
				\Pi^{(\mathcal P^{\epsilon_1}(\omega),C_{\epsilon_1})}_{z_1}(\rb)
				\right)
				\bigl(\psi_{z_1}^{2^{-n}}\bigr)
				\right|
				\right\|_{L^p(\Omega)}
				\lesssim_{p,\delta,\alpha,\psi,\mathcal O}
				|\epsilon_2-\epsilon_1|^\alpha,
				\\
				&\left\|
				\sup_{n\ge0}
				\sup_{z_1\in\Lambda_n\cap\mathcal O^{+1}}
				2^{n(1-\overline{\kappa}-\delta)}
				\left|
				\left(
				\Pi^{(\mathcal P^{\epsilon_2}(\omega),C_{\epsilon_2})}_{z_1}(\gI)
				-
				\Pi^{(\mathcal P^{\epsilon_1}(\omega),C_{\epsilon_1})}_{z_1}(\gI)
				\right)
				\bigl(\psi_{z_1}^{2^{-n}}\bigr)
				\right|
				\right\|_{L^p(\Omega)}
				\lesssim_{p,\delta,\alpha,\psi,\mathcal O}
				|\epsilon_2-\epsilon_1|^\alpha,
			\end{align*}
			uniformly in \(\epsilon_1,\epsilon_2\in(0,1]\).
		\end{enumerate}
	\end{lemma}
	\begin{proof}
		The proof follows the same idea as that of Lemma~\ref{Kiasasasasa} and is in fact simpler. We only outline the main steps. For
		\(\psi\in C_c^2(\R\times\R^d)\),
		\begin{align}
			\begin{split}
				&\E\left[
				\left(
				\int_{\R^{d+1}}
				W^{H,Q}\big(
				(\rho_z^{\epsilon})^{\mathrm{per}}
				\big)
				\psi^{l}_{z_1}(z)\,\mathrm{d}z
				\right)^2
				\right]
				\\
				&=
				\int_{\R^{d+1}}\int_{\R^{d+1}}
				\psi^{l}_{z_1}(z)\psi^{l}_{z_1}(\bar z)
				\left\langle
				(\rho^{\epsilon}_{z})^{\mathrm{per}},
				(\rho^{\epsilon}_{\bar z})^{\mathrm{per}}
				\right\rangle_{\mathcal W^{H,Q}}
				\,\mathrm{d}z\,\mathrm{d}\bar z
				\lesssim_{\psi}
				l^{-2(1+\overline{\kappa})}.
			\end{split}
		\end{align}
		Also, for \(\psi\in C_c^1(\R\times\R^d)\),
		\begin{align*}
			\begin{split}
				&\E\left[
				\left(
				\int_{\R^{d+1}}
				W^{H,Q}\Big(
				\overline K^\epsilon_z-\overline K^\epsilon_{z_1}
				\Big)
				\psi^l_{z_1}(z)\,\mathrm{d}z
				\right)^2
				\right]
				\\
				&=
				\int_{\R^{d+1}}\int_{\R^{d+1}}
				\psi^l_{z_1}(z)\psi^l_{z_1}(\bar z)
				\left\langle
				\overline K^\epsilon_z-\overline K^\epsilon_{z_1},
				\overline K^\epsilon_{\bar z}-\overline K^\epsilon_{z_1}
				\right\rangle_{\mathcal W^{H,Q}}
				\,\mathrm{d}z\,\mathrm{d}\bar z
				\lesssim_{\psi}
				l^{2(1-\overline{\kappa})}.
			\end{split}
		\end{align*}
		For the differences, the same argument gives the corresponding
		\(L^2(\Omega)\)-norm bounds with an additional factor
		\[
		|\epsilon_2-\epsilon_1|^\alpha l^{-\alpha}.
		\]
		Gaussian hypercontractivity and the estimate
		\[
		\#(\Lambda_n\cap\mathcal O^{+1})\lesssim_{\mathcal{O}} 2^{n(d+2)}
		\]
		then yield the stated bounds, exactly as in the proof of Lemma~\ref{Kiasasasasa}.
	\end{proof}
	\begin{remark}\label{9qasxa}
		By Kolmogorov's continuity criterion and Gaussian
		hypercontractivity, for every compact
		\(\mathcal O\subset\mathbb R^{d+1}\) and every \(1\le p<\infty\),
		\[
		\left(
		\E\left[
		\left\|K*\xi^{H,Q,\epsilon_2}-K*\xi^{H,Q,\epsilon_1}
		\right\|_{{\mathcal C}^{1-\kappa}_{(2,1)}(\mathcal O)}^p
		\right]
		\right)^{1/p}
		\lesssim_{p,\alpha,\kappa,\mathcal O}
		|\epsilon_2-\epsilon_1|^\alpha,
		\]
		uniformly in \(\epsilon_1,\epsilon_2\in(0,1]\), whenever
		\(\overline{\kappa}<\kappa<1/3\) and
		\(0<\alpha<\min\{\alpha_0,\kappa-\overline{\kappa}\}\).
	\end{remark}
	The following lemma allows us to pass from wavelet estimates on the
	countable dyadic grids \(\Lambda_n\) to bounds on model differences.
	\begin{lemma}\label{UAsasas}
		Let \(\mathcal Z=(\Pi,\Gamma)\) and
		\(\widetilde{\mathcal Z}=(\widetilde\Pi,\widetilde\Gamma)\)
		be two models. Fix the compactly supported scaling function
		\(\zeta\) from Remark~\ref{asdada}, with regularity at least \(C^2\).
		Then, for every compact set
		\(\mathcal O\subset\mathbb R^{d+1}\), we have
		\begin{align}\label{sd886}
			\begin{split}
				\|\Pi;\widetilde{\Pi}\|_{\mathcal O}
				&\lesssim
				\bigl(1+\|\widetilde{\Gamma}\|_{\mathcal O^{+1}}\bigr)
				\max_{a\in\mathcal A}
				\sup_{n\ge0}
				\sup_{z\in\Lambda_n\cap\mathcal O^{+1}}
				2^{n|a|_h+\frac{n(d+2)}2}
				\left|
				\bigl((\Pi_z-\widetilde{\Pi}_z)a\bigr)(\zeta_{n,z})
				\right|
				\\
				&\quad+
				\|\Gamma;\widetilde{\Gamma}\|_{\mathcal O^{+1}}
				\|{\Pi}\|_{\mathcal O^{+1}}.
			\end{split}
		\end{align}
	\end{lemma}
	\begin{proof}
		Let \(w\in\mathcal O\) and \(z\in\Lambda_n\). For every
		\(a\in\mathcal A\), the model identities yield
		\[
		(\Pi_w-\widetilde\Pi_w)a
		=
		(\Pi_z-\widetilde\Pi_z)\widetilde\Gamma_{z,w}a
		+
		\Pi_z(\Gamma_{z,w}-\widetilde\Gamma_{z,w})a.
		\]
		Using this identity, the result follows by the same argument as in
		\cite[Proposition~3.32]{Hai14}, based on the wavelet decomposition.
	\end{proof}
	To interpret \eqref{MAIN1} with the fractional noise \(\xi^{H,Q}\),
	we need a model that gives meaning to the singular products in the
	equation. The following proposition constructs this model as the
	limit of the renormalized approximations and shows that the limit
	is independent of the choice of mollifier.
	\begin{proposition}\label{IKaszx}
		Consider the setting of Lemma~\ref{Kiasasasasa}. For \(\epsilon>0\), let
		\[
		\mathcal Z^\epsilon(\omega)
		:=
		\mathbf M\bigl(
		\mathcal P^\epsilon(\omega),C_\epsilon
		\bigr),
		\]
		where \(C_\epsilon\) is defined in \eqref{AISmfdsd}. Then there exists a
		random model
		\[
		\mathcal Z=(\Pi,\Gamma)\in\mathcal M_0,
		\]
		independent of the choice of mollifier \(\rho\), such that, for every
		compact set \(\mathcal O\subset\mathbb R^{d+1}\),
		\begin{align}\label{Oaslnr}
			\lim_{\epsilon\to0}
			\E\left[
			\|\mathcal Z^\epsilon;\mathcal Z\|_{\mathcal O}
			\right]
			=0.
		\end{align}
		Moreover, for \(z\in\mathbb R^{d+1}\),
		\begin{align}\label{Ik7896508}
			\begin{split}
				\Pi_z(\rb)
				&=\xi^{H,Q},
				\qquad
				\Pi_z(\gXXXX)
				=X^i-X^i(z),
				\qquad
				\Pi_z(\gY)=1,
				\\
				\Pi_z(\gI)
				&=
				K*\xi^{H,Q}
				-
				(K*\xi^{H,Q})(z), \qquad
				\Pi_z(\gXXXX\rb)=
				\Pi_z(\rb)\Pi_z(\gXXXX).
			\end{split}
		\end{align}
		For \(z_1,z_2\in\mathbb R^{d+1}\), the reexpansion map
		\(\Gamma_{z_1,z_2}\in\mathcal G\) is given by the same formulas as in
		\eqref{Ik789655}.
	\end{proposition}
	\begin{proof}
		First note that from \cite[Lemma 3.16]{Gh26} \((\mathcal M_0,d_{\mathcal M})\) is Polish.
		Let \(\zeta\) be the compactly supported scaling function from
		Remark~\ref{asdada}, with regularity at least \(C^2\).
		By Lemma~\ref{UAsasas}, we have
		\begin{align}\label{ZZZczx}
			\begin{split}
				&\|\Pi^{(\mathcal P^{\epsilon_2}(\omega),C_{\epsilon_2})};
				\Pi^{(\mathcal P^{\epsilon_1}(\omega),C_{\epsilon_1})}\|_{\mathcal O}
				\\
				&\lesssim
				\bigl(
				1+
				\|\Gamma^{(\mathcal P^{\epsilon_1}(\omega),C_{\epsilon_1})}\|_{\mathcal O^{+1}}
				\bigr)
				\\
				&\qquad\times
				\max_{a\in\mathcal A}
				\sup_{n\ge0}
				\sup_{z\in\Lambda_n\cap\mathcal O^{+1}}
				2^{n|a|_h+\frac{n(d+2)}2}
				\left|
				\left(
				\Pi^{(\mathcal P^{\epsilon_2}(\omega),C_{\epsilon_2})}_z a
				-
				\Pi^{(\mathcal P^{\epsilon_1}(\omega),C_{\epsilon_1})}_z a
				\right)(\zeta_{n,z})
				\right|
				\\
				&\quad+
				\|\Gamma^{(\mathcal P^{\epsilon_2}(\omega),C_{\epsilon_2})};
				\Gamma^{(\mathcal P^{\epsilon_1}(\omega),C_{\epsilon_1})}\|_{\mathcal O^{+1}} \|\Pi^{(\mathcal P^{\epsilon_2}(\omega),C_{\epsilon_2})}\|_{\mathcal O^{+1}}.
			\end{split}
		\end{align}
		Recall that
		\[
		\zeta_{n,z}
		=
		2^{-\frac{n(d+2)}{2}}\zeta_z^{2^{-n}}
		\]
		and that \(\overline{\kappa}<\kappa<\frac{1}{3}\).
		By Remarks~\ref{8asa} and~\ref{9qasxa}, we obtain
		\[
		\E\left[\left(
		\left\|
		\Gamma^{(\mathcal P^{\epsilon_2}(\omega),C_{\epsilon_2})};
		\Gamma^{(\mathcal P^{\epsilon_1}(\omega),C_{\epsilon_1})}
		\right\|_{\mathcal O^{+1}}\right)^2
		\right]
		\longrightarrow0
		\qquad
		\text{as }\epsilon_1,\epsilon_2\to0.
		\]
		Therefore, by Lemmas~\ref{Kiasasasasa} and~\ref{Kiasasasasa58} and
		\eqref{ZZZczx}, we conclude that
		\begin{align}\label{UAJSxasa}
			\E\left[
			\|\mathcal Z^{\epsilon_2};
			\mathcal Z^{\epsilon_1}\|_{\mathcal O}
			\right]
			\longrightarrow0
			\qquad
			\text{as }\epsilon_1,\epsilon_2\to0.  
		\end{align}
		The identities in \eqref{Ik7896508} and the corresponding formulas for
		\(\Gamma\) follow by passing to the limit in the formulas for the
		approximating models. Finally, for any two admissible mollifiers \(\rho,\widetilde\rho\)
		and every \(0<\alpha<1\), we have
		\[
		\left|
		\mathscr F(\rho)(\epsilon^2\tau,\epsilon k)
		-
		\mathscr F(\widetilde\rho)(\epsilon^2\tau,\epsilon k)
		\right|
		\lesssim
		\epsilon^\alpha (|\tau|+|k|^2)^{\alpha/2}.
		\]
		Then, using this bound, we can argue as in
		\hyperref[Step2]{\textbf{Step 2}} of the proof of
		Lemma~\ref{Kiasasasasa} to prove that the limiting model
		is independent of the choice of mollifier.
	\end{proof}
	We now have all the ingredients needed to introduce our random
	dynamical systems setting. We begin with the following definition.
	\begin{definition}\label{asasasdfc}
		For \(t\in\mathbb R\), define
		\[
		\langle U_t\Upsilon,\varphi\rangle
		:=
		\langle\Upsilon,\varphi(\cdot-(t,0))\rangle,
		\qquad
		\Upsilon\in\mathcal D'(\mathbb R^{d+1}),\quad
		\varphi\in C_c^\infty(\mathbb R^{d+1}).
		\]
		Define \(\Theta_t:\mathcal M_0\to\mathcal M_0\) by
		\[
		\Theta_t\widetilde{\mathcal Z}
		:=
		\bigl(\mathcal U_t^{(1)}\widetilde\Pi,
		\mathcal U_t^{(2)}\widetilde\Gamma\bigr),
		\qquad
		\widetilde{\mathcal Z}
		=(\widetilde\Pi,\widetilde\Gamma)\in\mathcal M_0,
		\]
		where
		\[
		\bigl(\mathcal U_t^{(1)}\widetilde\Pi\bigr)_z\tau
		:=
		U_t\bigl(\widetilde\Pi_{z+(t,0)}\tau\bigr),
		\qquad
		\tau\in\{\rb,\gIb,\gXXXX\rb,\gY,\gI,\gXXXX\}.
		\]
		The map \(\mathcal U_t^{(2)}\widetilde\Gamma\) is defined by
		\eqref{Ik789655}, replacing \(\Pi^{(f,c)}\) by
		\(\mathcal U_t^{(1)}\widetilde\Pi\).
	\end{definition}
	Let us now continue with the following lemma.
	\begin{lemma}\label{B12}
		Let $\mathcal{Z}^\epsilon(\omega)
		=
		\mathbf M\bigl(
		\mathcal P^\epsilon(\omega),C_\epsilon
		\bigr)$  be the smooth model from  Proposition~\ref{IKaszx} and denote its law on $\mathcal{M}_0$ by $\mathbb{P}_\epsilon:=(\mathcal {Z}^\epsilon)_\#\mathbb P$,  where \((\mathcal Z^\epsilon)_\#\mathbb P\) denotes the pushforward of
		\(\mathbb P\) under \(\mathcal Z^\epsilon\). Further, let $\Theta$ be the time shift from Definition \ref{asasasdfc}. Then: % the probability space
		%\[
		%\left(
		%\mathcal M_0,\mathcal B(\mathcal M_0),
		%(\mathcal Z^\epsilon)_\#\mathbb P
		%\right),
		%\]
		%where \((\mathcal Z^\epsilon)_\#\mathbb P\) denotes the pushforward of
		%\(\mathbb P\) under \(\mathcal Z^\epsilon\). Then:
		\begin{enumerate}
			\item
			The map
			\[
			\mathbb R\times\mathcal M_0\longrightarrow\mathcal M_0,
			\qquad
			(t,\mathcal Z)\longmapsto\Theta_t\mathcal Z,
			\]
			is jointly continuous. Moreover, $\Theta_0=\mathrm{Id}$ and,
			for every $t,s\in\mathbb R$,
			\begin{align}\label{UAJsss}
				\Theta_{t+s}=\Theta_t\circ\Theta_s.
			\end{align}
			
			\item For every $\epsilon>0$, the law of $\mathcal{Z}^\epsilon(\omega)$ is invariant under $\Theta$, i.e.
			\begin{align}\label{UAJsss1}
				(\Theta_t)_\#(\mathcal Z^\epsilon)_\#\mathbb P
				=
				(\mathcal Z^\epsilon)_\#\mathbb P,\quad t\in \R.
			\end{align}
			% so that \(\Theta_t\) is measure-preserving.
		\end{enumerate}
	\end{lemma}
	\begin{proof}
		For the first statement, note that
		\[
		\Theta_t\mathbf M(f,c)=\mathbf M(U_tf,c)
		\]
		for every smooth model.
		The extension to $\mathcal M_0$, including joint continuity
		in $(t,\mathcal Z)$, follows as in the proof of
		\cite[Lemma~3.21]{Gh26}. To prove the invariance, we have by the stationarity of the noise for every \(f,g\in\mathcal W^{H,Q}\) and $t\in\R$ that
		\[
		\mathbb E\left[
		W^{H,Q}(U_tf)W^{H,Q}(U_tg)
		\right]
		=
		\mathbb E\left[
		W^{H,Q}(f)W^{H,Q}(g)
		\right].
		\]
		Since $W^{H,Q}$ is centered Gaussian, this implies that for $t\in\R$
		\[  U_t\mathcal{P}^\epsilon(\omega)\stackrel{\text{law}}= \mathcal{P}^\epsilon(\omega). \]
		Since the renormalization constant $C_\epsilon$ is independent of time we get for $t\in\R$
		\[ \Theta_t \mathcal{Z}^\epsilon(\omega)= \mathbf{M}(U_t \mathcal{P}^\epsilon(\omega), C_\epsilon) \stackrel{\text{law}}=\mathbf{M}(\mathcal{P}^\epsilon(\omega),C_\epsilon) =\mathcal{Z}^\epsilon(\omega), \] which proves the statement. 
		%The first item follows from \cite[Lemma~3.21]{Gh26}. For the second item,
		%it is enough to show that, for every bounded measurable function
		%\(\overline F:\mathcal M_0\to\mathbb R\),
		%\begin{align*}
		%\int_{\Omega}
		%\overline F\left(
		%\mathbf M\bigl(
		%\mathcal P^\epsilon(\omega),C_\epsilon
		%\bigr)
		%\right)
		%\,\mathbb P(\mathrm d\omega)
		%=
		%\int_{\Omega}
		%\overline F\left(
		%\Theta_t
		%\mathbf M\bigl(
		%\mathcal P^\epsilon(\omega),C_\epsilon
		%\bigr)
		%\right)
		%\,\mathbb P(\mathrm d\omega).
		%\end{align*}

		%With this observation, the result follows by a minor adaptation of
		%\cite[Lemmas~3.15 and~3.18 and Remark~3.19]{Gh26}.
	\end{proof}
	We can now finally prove the following result, which associates a metric dynamical system with the Borel space
	\((\mathcal M_0,\mathcal B(\mathcal M_0))\).
	\begin{proposition}\label{YHJs}
		Consider the setting of Lemma~\ref{B12}. Then
		\[
		\bigl(
		\mathcal M_0,\mathcal B(\mathcal M_0),
		\mathcal Z_\#\mathbb P,
		\{\Theta_t\}_{t\in\mathbb R}
		\bigr)
		\]
		is an ergodic, invertible, measurable metric dynamical system.
	\end{proposition}
	\begin{proof}
		First note that, as a direct consequence of \eqref{Oaslnr} and
		Lemma~\ref{B12}, for every \(t\in\mathbb R\),
		\[
		(\Theta_t)_\#\mathcal Z_\#\mathbb P
		=
		\mathcal Z_\#\mathbb P.
		\]
		The ergodicity follows from an adaptation of \cite[Proposition~3.26 and Theorem~3.28]{Gh26}.
	\end{proof}
	\begin{remark}\label{REFRass}
		For $\epsilon>0$, set
		$\xi^\epsilon(\omega,z):=\mathcal P^\epsilon(\omega,z)$, and let
		$u_\epsilon$ solve
		\begin{align}\label{NKMAs78as}
			\begin{cases}
				(\partial_t-\Delta)u_\epsilon
				=
				\mu u_\epsilon+\Sigma(u_\epsilon)\xi^\epsilon
				-C_\epsilon\Sigma'(u_\epsilon)\Sigma(u_\epsilon),
				& t>0,\\
				u_\epsilon(0,\cdot)=u_0\in L^\infty(\mathbb T^d).
			\end{cases}
		\end{align}
		Let $\RR{\mathcal U}_{0,u_0}^{\epsilon}$ denote the local solution
		of \eqref{MAIN_11} with model $\mathcal Z^\epsilon$,
		initial time $0$, and initial datum $u_0$,
		as in Definition~\ref{dfn}. Since
		\[
		\begin{aligned}
			\Pi_z^{(\mathcal P^\epsilon(\omega),C_\epsilon)}(\rb)
			&=\mathcal P^\epsilon(\omega,\cdot)
			=\xi^\epsilon(\omega,\cdot),\\
			\Pi_z^{(\mathcal P^\epsilon(\omega),C_\epsilon)}(\gIb)
			&=
			\bigl(K*\mathcal P^\epsilon-(K*\mathcal P^\epsilon)(z)\bigr)
			\mathcal P^\epsilon-C_\epsilon,
		\end{aligned}
		\]
		and the model realizations are smooth, reconstruction evaluates
		each local realization at its base point. Thus,
		\eqref{Hnasssss} and Remark~\ref{AA78as} give
		\[
		\mathcal R\bigl(
		\Sigma(\RR{\mathcal U}_{0,u_0}^\epsilon)\tilde\star\rb
		\bigr)
		=
		\Sigma(\mathcal U^{\epsilon,\gY}_{0,u_0})\xi^\epsilon
		-
		C_\epsilon\Sigma'(\mathcal U^{\epsilon,\gY}_{0,u_0})
		\Sigma(\mathcal U^{\epsilon,\gY}_{0,u_0}).
		\]
		Consequently, $\mathcal R(\RR{\mathcal U}_{0,u_0}^\epsilon)$
		satisfies the displayed classical PDE, and uniqueness yields
		\[
		\mathcal R(\RR{\mathcal U}_{0,u_0}^\epsilon)=u_\epsilon
		\]
		on their common interval of existence.
		Classical parabolic regularity and local continuation then extend
		the modelled solution throughout the interval of existence of
		$u_\epsilon$. In particular, existence of $u_\epsilon$ on $[0,T]$
		implies existence of $\RR{\mathcal U}_{0,u_0}^\epsilon$ on $(0,T]$.
	\end{remark}
	We have constructed the random model
	\(\mathcal Z:\Omega_0\to\mathcal M_0\), where
	\(\Omega_0\in\mathcal B(\Omega)\) has full measure.
	We use this model to solve \eqref{MAIN1} in the sense of
	Definition~\ref{dfn} and establish the cocycle property of the
	solution map over the metric dynamical system of
	Proposition~\ref{YHJs}.
	
	\begin{lemma}\label{PLP}
		Consider the setting of Proposition~\ref{YHJs}. Let
		\(\Sigma\in C^3(\mathbb R,\mathbb R)\) and \(\mu\leq0\).
		Assume that, for every \(\mathcal Z\in\mathcal M_0\),
		\(s\in\mathbb R\), and \(u_0\in C(\mathbb T^d)\), the problem
		\begin{align}\label{MAIN_1}
			\begin{cases}
				(\partial_t-\Delta)\RR{\mathcal U}
				=
				\mu\RR{\mathcal U}
				+
				\Sigma(\RR{\mathcal U})\tilde{\star}\rb,
				& t>s,\\
				\mathcal R(\RR{\mathcal U})(s,\cdot)=u_0,
				& t=s,
			\end{cases}
		\end{align}
		admits a global solution
		\(\RR{\mathcal U}(s,u_0,\mathcal Z)\) with respect to the model
		\(\mathcal Z\), in the sense of Definition~\ref{dfn}.
		For \(t>s\), set
		\[
		\phi(s,t,\mathcal Z,u_0)
		:=
		\mathcal R\Bigl(
		\mathbf R_s^+\RR{\mathcal U}(s,u_0,\mathcal Z)
		\Bigr)(t,\cdot)
		\in C(\mathbb T^d),
		\]
		and set \(\phi(s,s,\mathcal Z,u_0)=u_0\).
		Then, for every \(s_1<s_2<s_3\),
		\(\mathcal Z\in\mathcal M_0\), and
		\(u_0\in C(\mathbb T^d)\), the flow property holds:
		\[
		\phi(s_1,s_3,\mathcal Z,u_0)
		=
		\phi\bigl(
		s_2,s_3,\mathcal Z,\phi(s_1,s_2,\mathcal Z,u_0)
		\bigr).
		\]
		Moreover, the map
		\[
		\varphi:[0,\infty)\times\mathcal M_0\times C(\mathbb T^d)
		\longrightarrow C(\mathbb T^d),
		\]
		defined by
		\[
		\varphi(t,\mathcal Z,u_0)
		=
		\varphi^t_{\mathcal Z}(u_0)
		:=
		\phi(0,t,\mathcal Z,u_0),
		\]
		is a cocycle over the metric dynamical system
		\[
		\bigl(
		\mathcal M_0,\mathcal B(\mathcal M_0),
		\mathcal Z_\#\mathbb P,\{\Theta_t\}_{t\in\mathbb R}
		\bigr).
		\]
		In particular, for every \(s,t\ge0\),
		\(\mathcal Z\in\mathcal M_0\), and
		\(u_0\in C(\mathbb T^d)\),
		\[
		\varphi^{s+t}_{\mathcal Z}(u_0)
		=
		\varphi^t_{\Theta_s\mathcal Z}
		\bigl(\varphi^s_{\mathcal Z}(u_0)\bigr).
		\]
	\end{lemma}
	\begin{proof}
		Local well-posedness and stability, together with global
		existence, imply that
		$(t,\mathcal Z,u_0)\mapsto\varphi^t_{\mathcal Z}(u_0)$
		is jointly continuous, and hence measurable.
		The flow property follows from Lemma~\ref{A1000} and uniqueness.
		Compatibility of the equation with time shifts gives
		\[
		\phi(s,s+t,\mathcal Z,u_0)
		=
		\phi(0,t,\Theta_s\mathcal Z,u_0)
		=
		\varphi^t_{\Theta_s\mathcal Z}(u_0),
		\qquad s\in\mathbb R,\quad t\ge0.
		\]
		Combining this identity with the flow property yields
		the cocycle property.
	\end{proof}
	\begin{remark}\label{rem:invariant-model-space}
		Let
		\[
		\nu:=\mathcal Z_\#\mathbb P,
		\qquad
		\mathcal M_0^*:=\operatorname{supp}\nu.
		\]
		The convergence in Proposition~\ref{IKaszx} implies that
		$\nu$ is supported on the closure of the smooth renormalized
		models realizing $K$. Consequently, every
		$\mathcal Z\in\mathcal M_0^*$ admits an approximation by such
		models.
		Moreover, $\mathcal M_0^*$ is closed and
		$\nu(\mathcal M_0^*)=1$. Since $\nu$ is invariant under
		$\Theta_t$ and each $\Theta_t$ is a homeomorphism,
		\[
		\Theta_t\mathcal M_0^*=\mathcal M_0^*,
		\qquad t\in\mathbb R.
		\]
		Thus the metric dynamical system of
		Proposition~\ref{YHJs} restricts to $\mathcal M_0^*$.
		In the sequel, we work on this restricted space and,
		with a slight abuse of notation, continue to denote it
		by $\mathcal M_0$.
	\end{remark}
	
	\begin{theorem}\label{YUiasza}
		Consider the setting of Proposition~\ref{YHJs}, with
		$\mathcal M_0$ understood as in
		Remark~\ref{rem:invariant-model-space}.
		Assume that $\Sigma\in C_b^3(\mathbb R,\mathbb R)$ and
		$\mu\le0$. Then:
		\begin{enumerate}
			\item
			For every $\mathcal Z\in\mathcal M_0$, $s\in\mathbb R$,
			and $u_0\in C(\mathbb T^d)$, problem \eqref{MAIN_1}
			admits a global solution in the sense of Definition~\ref{dfn}.
			Consequently, all conclusions of Lemma~\ref{PLP} hold.
			In particular, the map
			\[
			\varphi:[0,\infty)\times\mathcal M_0\times C(\mathbb T^d)
			\longrightarrow C(\mathbb T^d),
			\qquad
			\varphi^t_{\mathcal Z}(u_0):=\phi(0,t,\mathcal Z,u_0),
			\]
			is a cocycle over the metric dynamical system specified there.
			
			\item
			For every $\delta\in(0,1)$, there exists $c\in(0,1]$,
			depending only on $\delta$, $\Sigma$, $\gamma_1$, $\kappa$,
			and the fixed spatial domain, such that, defining
			\[
			q:=\frac{2}{1-\kappa}
			\left(2+\frac{\gamma_1}{1-\kappa}\right),
			\qquad
			\mathscr P_\delta(x)
			:=
			\delta\left\lceil c^{-1}(1\vee x)^q\right\rceil,
			\quad x\ge0,
			\]
			we have
			\begin{align}\label{GPAM:global-apriori}
				\begin{split}
					\|\varphi^t_{\Theta_s\mathcal Z}(u_0)\|_{C(\mathbb T^d)}
					\le{}&
					e^{\frac{\mu t}{1+\delta}}
					\|u_0\|_{C(\mathbb T^d)}
					\\
					&+
					\mathscr P_\delta\left(
					\|\mathcal Z\|_{\overline{O_{s+2}^{s-1}}}
					\right),
					\qquad 0\le t\le1,
				\end{split}
			\end{align}
			for every $\mathcal Z\in\mathcal M_0$, $s\in\mathbb R$,
			and $u_0\in C(\mathbb T^d)$.
			The function $\mathscr P_\delta$ is independent of $\mu$,
			$s$, and $u_0$.
		\end{enumerate}
	\end{theorem}
	\begin{proof}
		Global existence and the a priori bound
		\eqref{GPAM:global-apriori} follow by adapting the arguments
		of \cite{ES26}. We briefly summarize the main steps.
		Fix $\delta,\mu,\mathcal Z,s,u_0$ as in the statement. Choose smooth
		renormalized models converging to $\mathcal Z$ as in
		Remark~\ref{rem:invariant-model-space}, and index them by
		$\epsilon_n\downarrow0$ as $\mathcal Z^{\epsilon_n}$.
		Let $\xi^{\epsilon_n}$ and $C_{\epsilon_n}$ denote the smooth
		driving function and renormalisation constant defining
		$\mathcal Z^{\epsilon_n}$. Set
		\[
		M:=1\vee\|\mathcal Z\|_{\overline{O_{s+2}^{s-1}}}.
		\]
		By model convergence,
		$1\vee\|\mathcal Z^{\epsilon_n}\|_{\overline{O_{s+2}^{s-1}}}\le 2M$
		for all sufficiently large $n$.
		Let $u_n$ solve \eqref{NKMAs78as} with $\epsilon=\epsilon_n$ and
		initial datum $u_0$ at time $s$. For each fixed $n$, $u_n$ is global
		since the reaction term is globally Lipschitz in the state on every
		bounded time interval. By Remark~\ref{REFRass}, $u_n$ is the
		reconstruction of the corresponding modelled solution.
		For $b\in[s,s+1)$ and $\ell\in\mathbb R$, let $v_{n,b}^\ell$ solve
		the same equation with $\mu=0$ and constant initial datum $\ell$ at
		time $b$. Then $w_{n,b}^\ell:=v_{n,b}^\ell-\ell$ solves
		\[
		\begin{cases}
			(\partial_t-\Delta)w_{n,b}^\ell
			=
			\Sigma(\ell+w_{n,b}^\ell)\xi^{\epsilon_n}
			-C_{\epsilon_n}\Sigma'(\ell+w_{n,b}^\ell)
			\Sigma(\ell+w_{n,b}^\ell),
			& t>b,\\
			w_{n,b}^\ell(b,\cdot)=0.
		\end{cases}
		\]
		The translated coefficient $\Sigma(\ell+\cdot)$ has
		$C_b^3$-norm $\|\Sigma\|_{C_b^3}$ for every $\ell$.
		At each restart time $b\in[s,s+1)$, we apply the zero-drift
		fixed-point argument of \cite[Lemma~2.1, Eqs.~(9)--(11)]{ES26}
		to $w_{n,b}^\ell$. For every $b\in[s,s+1)$, we have
		$\overline{O_{b+1}^{b-1}}\subseteq\overline{O_{s+2}^{s-1}}$.
		Hence, for all sufficiently large $n$, the model norm in
		\eqref{Kias} satisfies
		\[
		\sup_{b\in[s,s+1)}
		\|\mathcal Z^{\epsilon_n}\|_{\overline{O_{b+1}^{b-1}}}
		\le
		\|\mathcal Z^{\epsilon_n}\|_{\overline{O_{s+2}^{s-1}}}
		\le 2M.
		\]
		We choose the time step as in \cite[Eq.~(11)]{ES26}. Since the
		model norms are bounded by $2M$ and
		$\|\Sigma(\ell+\cdot)\|_{C_b^3}=\|\Sigma\|_{C_b^3}$ for every
		$\ell\in\mathbb R$, we may take
		\begin{equation}\label{eq:gPAM-time-step}
			h:=cM^{-q}\in(0,1]
		\end{equation}
		for every restart time $b\in[s,s+1)$, every initial level $\ell$,
		and all sufficiently large $n$. Here $q$ and $c$
		are as in the statement, and $h$ is independent of $\mu$ and $u_0$.
		Set $I_b=[b,\min\{b+h,s+1\}]$. Applying
		\cite[Lemma~2.1, Eqs.~(9)--(10)]{ES26} with initial time $b$
		and $\delta/2$ in place of $\delta$, we obtain for all
		$\ell,\ell'\in\mathbb R$
		\begin{align}
			\sup_{t\in I_b}
			\|w_{n,b}^\ell(t,\cdot)\|_{C(\mathbb T^d)}
			&\le \frac{\delta}{2}, \label{eq:gPAM-w-bound}\\
			\sup_{t\in I_b}
			\|w_{n,b}^\ell(t,\cdot)-w_{n,b}^{\ell'}(t,\cdot)\|_{C(\mathbb T^d)}
			&\le \frac{\delta}{2}|\ell-\ell'|.
			\label{eq:gPAM-w-lipschitz}
		\end{align}
		Since $v_{n,b}^\ell=\ell+w_{n,b}^\ell$
		is differentiable in $\ell$, \eqref{eq:gPAM-w-lipschitz} gives
		\[
		\partial_\ell v_{n,b}^\ell(t,x)
		\le 1+\frac{\delta}{2}\le 1+\delta,
		\qquad (t,x)\in I_b\times\mathbb T^d.
		\]
		Set
		\[
		A(t):=e^{\mu(t-b)/(1+\delta)}\|u_n(b)\|_\infty,
		\qquad
		B_\pm(t,x):=v_{n,b}^{\pm(A(t)+\delta/2)}(t,x).
		\]
		By \eqref{eq:gPAM-w-bound}, we have
		\begin{align}\label{eq:gPAM-barrier-bounds}
			\begin{split}
				A(t) &\le B_+(t,x) \le A(t)+\delta,\\
				-A(t)-\delta &\le B_-(t,x) \le -A(t),
				\qquad (t,x)\in I_b\times\mathbb T^d.
			\end{split}
		\end{align}
		Using
		$\mu\le0$ and $\partial_\ell v_{n,b}^\ell\le1+\delta$, the
		barrier argument of \cite[Proposition~1.4]{ES26} shows that
		$B_+$ is a supersolution and $B_-$ is a subsolution of the
		equation for $u_n$. 
		At time $b$, the choice of initial levels gives $B_-(b,\cdot)\le u_n(b,\cdot)\le B_+(b,\cdot)$.
		The comparison principle yields
		\[
		B_-\le u_n\le B_+
		\qquad\text{on } I_b\times\mathbb T^d.
		\]
		Combining this comparison with \eqref{eq:gPAM-barrier-bounds} gives
		\[
		\|u_n(t)\|_\infty
		\le A(t)+\delta
		= e^{\mu(t-b)/(1+\delta)}\|u_n(b)\|_\infty+\delta,
		\qquad t\in I_b.
		\]
		Iterating the one-step estimate on subintervals of length at most
		$h$ and using $\mu\le0$, we obtain
		\[
		\|u_n(s+t)\|_\infty
		\le e^{\mu t/(1+\delta)}\|u_0\|_\infty
		+\delta\left\lceil t/h\right\rceil,
		\qquad 0\le t\le1.
		\]
		Let $u$ be the reconstructed solution for $\mathcal Z$ on its maximal
		existence interval $[s,s+\tau_{\max})$. For $0\le t\le1$, we have
		\[
		\delta\left\lceil t/h\right\rceil
		\le \delta\left\lceil c^{-1}M^q\right\rceil
		=
		\mathscr P_\delta\left(
		\|\mathcal Z\|_{\overline{O_{s+2}^{s-1}}}
		\right).
		\]
		Stability of the solution map with respect to the model therefore
		yields the bound in \eqref{GPAM:global-apriori} for $u(s+t)$ at
		these times whenever $t<\tau_{\max}$.
		Applying the estimate on successive unit intervals gives
		\[
		\sup_{0\le t<T\wedge\tau_{\max}}
		\|u(s+t)\|_{C(\mathbb T^d)}<\infty
		\qquad\text{for every finite }T>0.
		\]
		The local continuation criterion therefore gives
		$\tau_{\max}=\infty$. The flow and cocycle properties follow from
		Lemma~\ref{PLP}, which identifies
		$u(s+t)=\varphi^t_{\Theta_s\mathcal Z}(u_0)$.
	\end{proof}
	\begin{remark}
		The flow and cocycle identities in Lemma~\ref{PLP} also hold
		for initial data $u_0\in L^\infty(\mathbb T^d)$.
		Likewise, the estimate \eqref{GPAM:global-apriori} remains valid
		with the $C(\mathbb T^d)$-norms replaced by
		$L^\infty(\mathbb T^d)$-norms.
		We take $C(\mathbb T^d)$ as the phase space because it is
		a separable Banach space and hence Polish.
	\end{remark}
	\begin{remark}\label{rem:local-model-moments}
		For every $a<b$ and $p\in[1,\infty)$, the gPAM model satisfies
		\[
		\mathbb E\left[
		\|\mathcal Z\|_{\overline{O_b^a}}^p
		\right]<\infty.
		\]
		The model components belong to the sum of the Wiener chaoses
		of orders zero, one, and two.
		The bound follows by applying Gaussian hypercontractivity
		and the wavelet characterization of model norms in the
		construction of $\mathcal Z$, following the argument in
		the proof of \cite[Proposition~3.23]{Gh26} for the Gaussian
		noise considered here.
	\end{remark}
	By \cite[Lemma~2.10 and Proposition~2.11]{Gh26}, the solution map
	associated with \eqref{MAIN1} is Fr\'echet differentiable with
	respect to the initial condition. Corollary~2.15 of \cite{Gh26}
	bounds the derivative in the full weighted modelled-distribution
	norm used in the invariant-manifold analysis.
	For our purposes, it suffices to control the operator norm of the
	reconstructed derivative on $L^\infty(\mathbb T^d)$. Working in
	this norm allows us to capture more precisely the damping due to
	$\mu$ in the derivative estimate. This damping is crucial for
	proving synchronization. We first establish an auxiliary lemma.
	\begin{lemma}\label{lem:linear-positivity}
		Fix \(b<c\). Let \(\mathcal Z\in\mathcal M_0\) and let
		\((\mathcal Z^\epsilon)_{\epsilon\in(0,1]}\) be a family of smooth
		renormalised models of the form
		\[
		\mathcal Z^\epsilon=\mathbf M(g^\epsilon,C_\epsilon),
		\qquad \epsilon\in(0,1].
		\]
		Let \(\RR{\mathcal U}\) and \(\RR{\mathcal U}^\epsilon\) belong to
		\(\mathcal D_{P_b,0}^{\gamma_1,0}\) with respect to the models
		\(\mathcal Z\) and \(\mathcal Z^\epsilon\), respectively, and suppose that
		\[
		(\mathcal Z^\epsilon,\RR{\mathcal U}^\epsilon)
		\longrightarrow
		(\mathcal Z,\RR{\mathcal U})
		\qquad\text{as }\epsilon\to0
		\]
		in the model and weighted modelled-distribution topologies.
		For \(f\in L^\infty(\mathbb T^d)\), let \(\RR{\mathcal P}_b[f]\) solve
		\[
		\begin{cases}
			(\partial_t-\Delta)\RR{\mathcal P}_b[f]
			=
			\bigl(\RR{\mathcal U}\star\RR{\mathcal P}_b[f]\bigr)
			\tilde\star\rb,
			& b<t\le c,\\
			\mathcal R(\RR{\mathcal P}_b[f])(b,\cdot)=f.
		\end{cases}
		\]
		Write \(p_b[f]:=\mathcal R(\RR{\mathcal P}_b[f])\).
		
		\begin{enumerate}
			\item[(i)] \textbf{Positivity and comparison.}
			If \(f\ge0\), then \(p_b[f]\ge0\). Moreover, for every
			\(f\in L^\infty(\mathbb T^d)\), \(b<t\le c\), and \(x\in\mathbb T^d\),
			\begin{align}\label{NJKJ}
				|p_b[f](t,x)|
				\le
				\|f\|_{L^\infty(\mathbb T^d)}\,p_b[1](t,x).
			\end{align}
			
			\item[(ii)] \textbf{Flow property and iteration.}
			For \(b\le r<c\), let \(p_r[f]\) denote the reconstructed solution
			started from \(f\) at time \(r\), with the coefficient
			\(\RR{\mathcal U}\) restricted to \(O_c^r\). Set
			\[
			T^{r,t}f:=p_r[f](t,\cdot)
			\quad\text{for } b\le r<t\le c,
			\qquad
			T^{r,r}:=\mathrm{Id}
			\quad\text{for } b\le r\le c.
			\]
			Then
			\[
			T^{r,t}=T^{v,t}\circ T^{r,v},
			\qquad b\le r\le v\le t\le c.
			\]
			Consequently, for every partition \(b=t_0<t_1<\cdots<t_N=c\),
			\[
			\|T^{b,c}\|_{\mathcal{L}(L^\infty(\T^d),L^\infty(\T^d))}
			\le
			\prod_{j=0}^{N-1}
			\|p_{t_j}[1](t_{j+1},\cdot)\|_{L^\infty(\mathbb T^d)}.
			\]
		\end{enumerate}
	\end{lemma}
	\begin{proof}
		For the regularised equation, set
		\[
		b_\epsilon:=\mathcal U^{\epsilon,\gY},
		\qquad
		d_\epsilon:=\mathcal U^{\epsilon,\gI},
		\qquad
		p_b^\epsilon[f]
		:=\mathcal R(\RR{\mathcal P}_b^\epsilon[f]).
		\]
		The integrated-noise coefficient of
		$\RR{\mathcal P}_b^\epsilon[f]$ is
		$b_\epsilon p_b^\epsilon[f]$.
		Hence the coefficient of $\gIb$ in the noise product is
		$(d_\epsilon+b_\epsilon^2)p_b^\epsilon[f]$.
		As in Remark~\ref{REFRass}, reconstruction therefore gives
		\[
		\begin{cases}
			(\partial_t-\Delta)p_b^\epsilon[f]
			=V_\epsilon p_b^\epsilon[f],\\
			p_b^\epsilon[f](b,\cdot)=f,
		\end{cases}
		\qquad
		V_\epsilon
		:=b_\epsilon g^\epsilon
		-C_\epsilon(d_\epsilon+b_\epsilon^2).
		\]
		The weighted bounds imply that $b_\epsilon$ is bounded and
		\[
		\|d_\epsilon(t,\cdot)\|_{L^\infty(\T^d)}
		\lesssim (t-b)^{-\frac{1-\kappa}{2}}.
		\]
		Thus $V_\epsilon\in L^1([b,c];L^\infty(\T^d))$ for each
		fixed $\epsilon$. For $f\ge0$, the parabolic comparison principle yields
		\[
		p_b^\epsilon[f](t,x)\ge0.
		\]
		Stability of the linear fixed-point problem gives
		$p_b^\epsilon[f]\to p_b[f]$ locally uniformly on
		$(b,c]\times\mathbb T^d$, so $p_b[f]\ge0$.
		Finally, linearity and
		$$-\|f\|_{L^\infty(\mathbb T^d)}\,1\le f\le\|f\|_{L^\infty(\mathbb T^d)}\,1 ,$$
		yield \eqref{NJKJ}.
		The flow property follows from the semigroup property
		of the heat kernel and uniqueness for the restarted
		linear equation. Positivity and linearity give
		\[
		\|T^{r,t}\|_{\mathcal{L}(L^\infty(\T^d),L^\infty(\T^d))}
		=
		\|T^{r,t}1\|_{L^\infty(\mathbb T^d)}.
		\]
		The product estimate therefore follows by composing
		the evolution operators along the partition.
	\end{proof}
	The following corollary of Lemma~\ref{lem:linear-positivity} makes
	the damping factor \(e^\mu\) explicit in the bound for the linear
	evolution. We will use this bound in the next section to prove
	synchronization.
	\begin{corollary}\label{UAIsasa}
		Consider the setting of Lemma~\ref{lem:linear-positivity} with
		\(b=s\), \(c=s+1\), and fixed coefficient \(\RR{\mathcal U}\).
		For \(\tilde u\in L^\infty(\mathbb T^d)\), let
		\(\RR{\mathcal V}[\tilde u]\) solve
		\begin{align}\label{MAIN3}
			\begin{cases}
				(\partial_t-\Delta)\RR{\mathcal V}[\tilde u]
				=
				\mu\RR{\mathcal V}[\tilde u]
				+
				\bigl(\RR{\mathcal U}\star\RR{\mathcal V}[\tilde u]\bigr)
				\tilde\star\rb,
				& s<t\le s+1,\\
				\mathcal R(\RR{\mathcal V}[\tilde u])(s,\cdot)=\tilde u.
			\end{cases}
		\end{align}
		Then, for \(s<t\le s+1\),
		\[
		\mathcal R(\RR{\mathcal V}[\tilde u])(t,\cdot)
		=
		e^{\mu(t-s)}T^{s,t}\tilde u
		=
		e^{\mu(t-s)}p_s[\tilde u](t,\cdot).
		\]
		Consequently, for every partition \(s=t_0<t_1<\cdots<t_N=s+1\),
		\[
		\|\mathcal R(\RR{\mathcal V}[\tilde u])(s+1,\cdot)\|_{L^\infty(\mathbb T^d)}
		\le
		e^\mu\|\tilde u\|_{L^\infty(\mathbb T^d)}
		\prod_{j=0}^{N-1}
		\|p_{t_j}[1](t_{j+1},\cdot)\|_{L^\infty(\mathbb T^d)}.
		\]
	\end{corollary}
	
	\begin{proof}
		Multiplication by \(e^{-\mu(t-s)}\) transforms \eqref{MAIN3} into
		the equation of Lemma~\ref{lem:linear-positivity} with initial
		datum \(\tilde u\). Uniqueness gives the identity, and the product
		estimate follows from part~\textup{(ii)} of that lemma.
	\end{proof}
	\begin{remark}
		In the application to synchronization, we take
		\(\RR{\mathcal U}=\Sigma'(\RR{\mathcal U}_{s,u_0})\), where
		\(\RR{\mathcal U}_{s,u_0}\) is the modelled solution of \eqref{MAIN1}
		started from \(u_0\) at time \(s\).
	\end{remark}
	\subsection{Sine--Gordon Model}
	The massive dynamical sine--Gordon equation on $\T^2$ can also
	be treated within the gPAM framework. Subtracting a fixed stochastic
	convolution yields an equation with two driving noises and an
	additional forcing term. We begin by specifying the regularity
	structure associated with this formulation.
	\begin{definition}
		We use the two-noise extension of our truncated gPAM
		regularity structure, with noise symbols
		$\rb_{\mathrm c}$ and $\rb_{\mathrm s}$, and write
		\[
		\mathcal I(\rb_{\mathrm c})=\gIc,
		\qquad
		\mathcal I(\rb_{\mathrm s})=\gIs.
		\]
		For $\mathfrak a,\mathfrak b\in\{\mathrm c,\mathrm s\}$, the upper and lower
		nodes of $\gIbij$ are labelled by $\mathfrak a$ and $\mathfrak b$, respectively.
		The homogeneities are
		\[
		\begin{array}{c|cccccc}
			\tau
			&\rb_{\mathfrak a}
			&\gIbij
			&\gXXXXXX\rb_{\mathfrak a}
			&\gY
			&\gIc,\ \gIs
			&\gXXXXXX
			\\ \hline
			|\tau|_h
			&-1-\kappa
			&-2\kappa
			&-\kappa
			&0
			&1-\kappa
			&1
		\end{array}
		\]
		for $\mathfrak a,\mathfrak b\in\{\mathrm c,\mathrm s\}$ and $k\in\{1,2\}$.
		We require the model $\mathcal Z=(\Pi,\Gamma)$ to realise
		$K$ for $\mathcal I$, and so
		\begin{align}\label{trtetrea}
			\Pi_z\bigl(\mathcal I(\rb_{\mathfrak a})\bigr)(w)
			=
			\bigl(K*\Pi_z(\rb_{\mathfrak a})\bigr)(w)
			-
			\bigl(K*\Pi_z(\rb_{\mathfrak a})\bigr)(z),
			\qquad \mathfrak a\in\{\mathrm c,\mathrm s\}.
		\end{align}
		The remaining model and reexpansion rules are obtained
		from \eqref{Ik78965} and \eqref{Ik789655} by retaining
		the noise labels. In particular,
		\[
		\Gamma_{z_1,z_2}(\gIbij)
		=
		\gIbij
		-
		\bigl(\Pi_{z_1}\mathcal I(\rb_{\mathfrak a})\bigr)(z_2)\,\rb_{\mathfrak b}.
		\]
		The spaces of modelled distributions and their weighted
		norms are defined analogously to the one-noise case.
	\end{definition}
	Before proceeding, we introduce the setting and state our assumptions.
	\begin{setting}
		We collect the assumptions, notation, and model construction
		used for the sine--Gordon equation.
		\begin{enumerate}
			\item
			We consider the sine--Gordon equation with initial data in
			the random affine space $P(0,\cdot)+C(\T^2)$:
			\begin{align}\label{MAIN00}
				\begin{cases}
					(\partial_t-\Delta)\Phi_\mu
					=
					\mu\Phi_\mu+\sin(\beta\Phi_\mu)+\sqrt{2}\xi,
					& t>0,\\
					\Phi_\mu(0,\cdot)=\Phi_0:=P(0,\cdot)+u_0,
					& u_0\in C(\T^2),
				\end{cases}
			\end{align}
			understood in the renormalised sense of \cite{HS16}.
			Here $\xi=\xi^{\frac12,I}$ denotes space--time white noise
			on $\mathbb R\times\T^2$, and $P=\sqrt2\,K*\xi$ is the
			stochastic convolution specified below.
			
			\item
			We assume that $\mu\le0$ and $\beta^2\in(0,\frac{16\pi}{3})$,
			and fix $\kappa\in(0,1/3)$ such that
			\[
			\frac{\beta^2}{4\pi}<1+\kappa.
			\]
			We then choose $\gamma_1$ and define $\gamma_0$ by
			\begin{align}\label{SG:regularity-exponents}
				1+\kappa<\gamma_1<2-2\kappa,
				\qquad
				\gamma_0:=\gamma_1-1-\kappa.
			\end{align}
			\item
			Let $(\Omega,\mathcal F,\mathbb P)$ be a probability space
			with $\Omega$ Polish and $\mathcal F=\mathcal B(\Omega)$,
			supporting the isonormal Gaussian process
			$W=W^{\frac12,I}$ from Definition~\ref{isonormal}
			and its associated space--time white noise $\xi$.
			Let $\rho:\mathbb R\times\mathbb R^2\to[0,\infty)$
			be a mollifier satisfying Definition~\ref{Ikaasa} with $d=2$.
			For $\epsilon>0$ and $z\in\mathbb R\times\T^2$, set
			\[
			\xi^\epsilon(z)
			:=
			W\left((\rho_z^\epsilon)^{\mathrm{per}}\right).
			\]
			
			\item
			Throughout, we write
			\[
			\mathcal I[\xi]:=K*\xi,
			\qquad
			\mathcal I[\xi^\epsilon]:=K*\xi^\epsilon,
			\]
			and set
			\[
			P:=\sqrt{2}\,\mathcal I[\xi],
			\qquad
			P^\epsilon:=\sqrt{2}\,\mathcal I[\xi^\epsilon].
			\]
			In particular,
			\[
			P^\epsilon(z)
			=\sqrt2\int K(z-z_1)\,
			W\bigl((\rho_{z_1}^\epsilon)^{\mathrm{per}}\bigr)\,\mathrm dz_1
			=W(h_z^\epsilon),
			\qquad
			h_z^\epsilon
			:=\sqrt2\int K(z-z_1)
			(\rho_{z_1}^\epsilon)^{\mathrm{per}}\,\mathrm dz_1.
			\]
			
			\item
			Almost surely, for every $\eta>0$, the Gaussian fields satisfy
			\[
			\xi\in\mathcal C_{(2,1)}^{-2-\eta},
			\qquad
			P\in\mathcal C_{(2,1)}^{-\eta}
			\cap C\bigl(\mathbb R;\mathcal C^{-\eta}(\T^2)\bigr).
			\]
			Moreover, their regularisations converge in probability in
			the corresponding topologies. 
			Since $G=K+S$ by \eqref{HEAT} and
			$(\partial_t-\Delta)G=\delta_0$, we have
			\[
			(\partial_t-\Delta)S=\delta_0-(\partial_t-\Delta)K.
			\]
			By the choice of $K$, this kernel is smooth and compactly
			supported. Thus, with
			\[
			\mathfrak R^\epsilon
			:=
			\sqrt{2}\,\xi^\epsilon-(\partial_t-\Delta)P^\epsilon
			=
			\sqrt{2}\,\bigl((\partial_t-\Delta)S\bigr)*\xi^\epsilon,
			\]
			we have
			\[
			\mathfrak R^\epsilon
			\longrightarrow
			\mathfrak R:=\sqrt{2}\,\bigl((\partial_t-\Delta)S\bigr)*\xi
			\]
			in probability in
			$C^\infty_{\mathrm{loc}}(\mathbb R\times\T^2)$.
			\item
			For $\epsilon>0$, define
			\[
			a_\epsilon
			:=
			\exp\!\left(
			\frac{\beta^2}{2}\,
			\mathbb E\bigl[(P^\epsilon(0))^2\bigr]
			\right),
			\]
			and set
			\[
			\xi_{\mathrm c}^\epsilon
			:=a_\epsilon\cos(\beta P^\epsilon),
			\qquad
			\xi_{\mathrm s}^\epsilon
			:=a_\epsilon\sin(\beta P^\epsilon).
			\]
			We write
			$\psi^\epsilon:=\xi_{\mathrm c}^\epsilon
			+i\xi_{\mathrm s}^\epsilon$.
			Taking real and imaginary parts in
			\cite[Theorem~2.1 and Eq.~(3.1)]{HS16} gives
			\[
			\xi_{\mathfrak a}^\epsilon\longrightarrow\xi_{\mathfrak a}
			\quad\text{in probability in }\mathcal C_{(2,1)}^{-1-\kappa},
			\qquad \mathfrak a\in\{\mathrm c,\mathrm s\}.
			\]
			The Schauder estimate for $K$ then gives
			\[
			Y_{\mathfrak a}^\epsilon:=K*\xi_{\mathfrak a}^\epsilon
			\longrightarrow Y_{\mathfrak a}:=K*\xi_{\mathfrak a}
			\quad\text{in probability in }\mathcal C_{(2,1)}^{1-\kappa}.
			\]
			
			\item
			Following \cite[Eq.~(2.4) and Remark~4.2]{HS16}, set
			\[
			\widehat C_\epsilon
			:=
			\frac12\int_{\mathbb R\times\T^2}
			K(w)\,\mathbb E\!\left[
			\psi^\epsilon(0)\overline{\psi^\epsilon(w)}
			\right]\,\mathrm dw.
			\]
			The corresponding smooth model
			$\mathcal Z^\epsilon=(\Pi^\epsilon,\Gamma^\epsilon)$
			has first-order realizations
			$\Pi_z^\epsilon\rb_{\mathfrak a}
			=\xi_{\mathfrak a}^\epsilon$
			and second-order realizations
			\[
			\bigl(\Pi_z^\epsilon\gIbij\bigr)(\bar z)
			=
			\bigl(
			Y_{\mathfrak a}^\epsilon(\bar z)
			-
			Y_{\mathfrak a}^\epsilon(z)
			\bigr)
			\xi_{\mathfrak b}^\epsilon(\bar z)
			-
			\widehat C_\epsilon\delta_{\mathfrak a,\mathfrak b},
			\qquad
			\mathfrak a,\mathfrak b\in\{\mathrm c,\mathrm s\}.
			\]
			The remaining model and reexpansion rules are as above.
			
			\item
			For $\beta^2<4\pi$, choose $\beta^2/(4\pi)<\alpha<1$.
			By \cite[Theorem~2.1]{HS16} and the Schauder estimate for $K$,
			$\xi_{\mathfrak b}^\epsilon$ and $Y_{\mathfrak a}^\epsilon$
			converge in $\mathcal C_{(2,1)}^{-\alpha}$ and
			$\mathcal C_{(2,1)}^{2-\alpha}$, respectively.
			The H\"older product estimate for the recentered products
			gives convergence in the model seminorm of homogeneity
			$-2\kappa$.
			The constants $\widehat C_\epsilon$ converge by dominated
			convergence, using \cite[Eq.~(3.7)]{HS16}.
			For $4\pi\le\beta^2<16\pi/3$,
			$\widehat C_\epsilon\to+\infty$,
			and the renormalized second-order realizations converge by
			\cite[Theorem~2.8 and Remarks~2.3 and~4.2]{HS16}
			after doubling the time variable in their formulation.
			In both cases, $\mathcal Z^\epsilon\to\mathcal Z$ in probability
			in the local model topology. The reexpansion maps converge
			by convergence of the increments of $Y_{\mathfrak a}^\epsilon$
			and the fixed polynomial reexpansion rules.
			
			\item
			For the same $u_0\in C(\T^2)$ as in \eqref{MAIN00}, set
			\[
			\Phi_0^\epsilon:=P^\epsilon(0,\cdot)+u_0.
			\]
			The regularised form of \eqref{MAIN00} is
			\begin{align}\label{SG:regularised}
				\begin{cases}
					(\partial_t-\Delta)\Phi_\mu^\epsilon
					=
					\mu\Phi_\mu^\epsilon
					+a_\epsilon\sin(\beta\Phi_\mu^\epsilon)
					+\sqrt{2}\,\xi^\epsilon,
					& t>0,\\
					\Phi_\mu^\epsilon(0,\cdot)=\Phi_0^\epsilon.
				\end{cases}
			\end{align}
			Define the regularised and limiting remainders by
			\[
			u_\mu^\epsilon:=\Phi_\mu^\epsilon-P^\epsilon,
			\qquad
			u_\mu:=\Phi_\mu-P.
			\]
			The regularised remainder satisfies
			\begin{align}\label{SG:remainder}
				\begin{split}
					(\partial_t-\Delta)u_\mu^\epsilon
					={}&
					\mu u_\mu^\epsilon
					+\sin(\beta u_\mu^\epsilon)\xi_{\mathrm c}^\epsilon
					+\cos(\beta u_\mu^\epsilon)\xi_{\mathrm s}^\epsilon
					\\
					&+\mathfrak R^\epsilon+\mu P^\epsilon.  
				\end{split}
			\end{align}
			The two diagonal counterterms cancel, since
			\[
			\Sigma_{\mathrm c}'\Sigma_{\mathrm c}
			+\Sigma_{\mathrm s}'\Sigma_{\mathrm s}=0,
			\qquad
			\Sigma_{\mathrm c}(v)=\sin(\beta v),
			\quad
			\Sigma_{\mathrm s}(v)=\cos(\beta v).
			\]
			The initial remainders therefore satisfy
			\[
			u_\mu^\epsilon(0,\cdot)
			=
			u_\mu(0,\cdot)
			=
			u_0\in C(\T^2).
			\]
			The solution concept for the remainder equation is given
			in Definition~\ref{UIUIUIU} below.
		\end{enumerate}
	\end{setting}
	\begin{remark}
		In \cite{HS16}, the equation is normalised with
		$\frac12\Delta$ and additive noise $\xi$.
		Here we use $\Delta$ and additive noise $\sqrt2\,\xi$.
	\end{remark}
	\begin{remark}\label{rem:SG-affine-setting}
		We choose the initial field in the random affine space
		$P(0,\cdot)+C(\T^2)$. The initial remainder is then
		continuous, allowing us to use $C(\T^2)$ as the fixed
		phase space for the remainder cocycle and to apply the
		a priori estimates below from the initial time.
		The full field at time $t$ belongs to
		$P(t,\cdot)+C(\T^2)$. Any attractor or synchronization
		conclusions established in a subsequent analysis of the
		remainder can then be transferred to the full field on
		these affine fibres, equipped with the $C(\T^2)$-norm
		of differences.
		
		For $0<\beta^2<4\pi$, Hairer and Shen explain that
		first-order convergence and the local PDE theory suffice
		when ``the initial data $u^{(0)}$ is equal to $\Phi(0)$
		plus a continuous function''; see the paragraph following
		Remark~2.2 in \cite{HS16}. Their Gaussian stochastic
		convolution $\Phi$ corresponds to our $P$.
		
		The local theory admits initial remainders of negative
		H\"older regularity; see
		\cite[Theorem~2.5 and Remark~2.6]{HS16}.
		Global well-posedness for rough initial fields is established
		in \cite[Theorem~1.1 and Remark~1.2]{BC26}.
		Our a priori estimates below are stated for continuous
		initial remainders. To use them for rough initial remainders,
		one would first need to control the $C(\T^2)$-norm of the
		remainder at a positive restarting time.
		To keep the paper concise, we retain the affine formulation
		and do not develop this extension here.
	\end{remark}
	The remainder equation involves the forcing $\mathfrak R+\mu P$ in
	addition to the two-noise model. We therefore introduce
	a joint state space that records the model together with
	$P$ and $\mathfrak R$, defined as the closure of the corresponding
	smooth lifts.
	\begin{definition}
		Fix $\eta\in(0, 2-\gamma_1)$.
		For smooth spatially periodic functions $f_{\mathrm c},f_{\mathrm s}$
		and $c\in\mathbb R$, let
		$\mathbf M_2(f_{\mathrm c},f_{\mathrm s},c)$ be defined
		analogously to \eqref{Ik78965} and \eqref{Ik789655}, retaining
		the noise labels in the model and reexpansion rules.
		The symbol $\rb_{\mathfrak a}$ is realised by
		$f_{\mathfrak a}$, and the counterterm for $\gIbij$ is
		$c\delta_{\mathfrak a,\mathfrak b}$,
		for $\mathfrak a,\mathfrak b\in\{\mathrm c,\mathrm s\}$.
		For $f\in C^\infty(\mathbb R\times\T^2)$, set
		\[
		P_f:=\sqrt2\,K*f,
		\qquad
		{\mathfrak R}_f:=\sqrt2\,f-(\partial_t-\Delta)P_f.
		\]
		For $a>0$ and $c\in\mathbb R$, define
		\[
		\widehat{\mathbf M}(f,a,c)
		:=
		\Bigl(
		\mathbf M_2\bigl(
		a\cos(\beta P_f),a\sin(\beta P_f),c
		\bigr),
		P_f,{\mathfrak R}_f
		\Bigr).
		\]
		Analogously to the definition of $\mathcal M_0$, we set
		\[
		\widehat{\mathcal M}_0
		:=
		\overline{
			\widehat{\mathbf M}\bigl(
			C^\infty(\mathbb R\times\T^2)
			\times(0,\infty)\times\mathbb R
			\bigr)
		}^{\,d_{\widehat{\mathcal M}}},
		\]
		where $d_{\widehat{\mathcal M}}$ is the local product metric
		associated with the model topology,
		$\mathcal C_{(2,1)}^{-\eta}
		\cap C(\mathbb R;\mathcal C^{-\eta}(\T^2))$
		for the $P$ component, and
		$C^\infty_{\mathrm{loc}}(\mathbb R\times\T^2)$
		for the $\mathfrak R$ component.
	\end{definition}
	\begin{remark}\label{rem:SG-enhancement}
		We write
		\[
		\mathcal Z^\epsilon
		:=
		\mathbf M_2\bigl(
		\xi_{\mathrm c}^\epsilon,
		\xi_{\mathrm s}^\epsilon,
		\widehat C_\epsilon
		\bigr)
		\]
		for the regularised two-noise model, and set
		\[
		{\mathbf{Z}}^\epsilon
		:=
		\widehat{\mathbf M}(\xi^\epsilon,a_\epsilon,\widehat C_\epsilon)
		=
		(\mathcal Z^\epsilon,P^\epsilon,\mathfrak R^\epsilon).
		\]
		The space $(\widehat{\mathcal M}_0,d_{\widehat{\mathcal M}})$
		is Polish since it is closed in the complete local product space,
		and separability follows from continuity of
		$\widehat{\mathbf M}$ on its separable parameter space.
		For further details, we refer to the analogous construction
		in \cite[Lemma~3.16]{Gh26}.
		By the preceding convergence results,
		\[
		{\mathbf{Z}}^\epsilon
		\longrightarrow
		{\mathbf{Z}}:=(\mathcal Z,P,\mathfrak R)
		\quad\text{in probability in }\widehat{\mathcal M}_0,
		\]
		where $\mathcal Z=(\Pi,\Gamma)$ is the limiting two-noise model.
		The limit $\mathbf{Z}$ can be chosen as a
		$\mathcal B(\widehat{\mathcal M}_0)$-measurable random variable
		depending only on the underlying space--time white noise.
		For details of the analogous measurability argument,
		we refer to \cite[Section~3]{Gh26}.
	\end{remark}
	We continue with the following lemma.
	\begin{lemma}\label{Force}
		Let $1<\gamma_1<2$, $0<\eta<2-\gamma_1$, and let
		\[
		Q\in\mathcal C^{-\eta}_{(2,1)}(\mathbb R\times\T^2),
		\qquad
		f\in C^\infty(\mathbb R\times\T^2).
		\]
		Fix $s\in\mathbb R$, $T>0$, and $\mu\le0$. Define
		\[
		H_\mu^s[Q,f]
		:=
		G*\mathbf R_s^+(f+\mu Q)
		\qquad\text{on }O_{s+T}^s,
		\]
		where $G$ is the heat kernel and the convolution is understood
		distributionally. Its polynomial lift is given by
		\[
		\RR{\mathcal H}_\mu^s[Q,f](t,x)
		:=
		H_\mu^s[Q,f](t,x)\gY
		+
		\sum_{k=1}^2
		\partial_{x_k}H_\mu^s[Q,f](t,x)\,\gXXXXXX.
		\]
		Then, for every $0<h\le\min\{1,T\}$,
		\begin{align}\label{SG:forcing-lift-bound}
			\begin{split}
				&\triplenorm{
					\mathbf R_s^+\RR{\mathcal H}_\mu^s[Q,f]
				}_{\gamma_1,0,O_{s+h}^s}^{(s)}
				\\
				&\quad\le
				C_{\mathrm H}\Biggl[
				|\mu|h^{1-\frac{\eta}{2}}
				\|Q\|_{-\eta,\overline{O_{s+T}^{s}}}
				+
				h\|f\|_{L^\infty([s,s+T]\times\T^2)}
				\Biggr].
			\end{split}
		\end{align}
		The constant $C_{\mathrm H}$ depends only on $\gamma_1$,
		$\eta$, and the fixed spatial domain.
	\end{lemma}
	\begin{proof}
		Parabolic Schauder estimates give, for $s<t\le s+h$,
		\begin{align}\label{BNM12}
			\begin{split}
				\|\nabla^kH_\mu^s(t,\cdot)\|_{L^\infty(\T^2)}
				&\lesssim
				|\mu|(t-s)^{1-\frac{\eta+k}{2}}
				\|Q\|_{-\eta,\overline{O_{s+T}^{s}}}
				\\
				&\quad+
				(t-s)^{1-\frac{k}{2}}
				\|f\|_{L^\infty([s,s+T]\times\T^2)},
				\qquad k=0,1.
			\end{split}
		\end{align}
		For $z=(t,x)$ and $w=(v,y)$ in $O_{s+h}^s$, set
		\[
		\rho:=\sqrt{(t-s)\wedge(v-s)}.
		\]
		If $0<d(z,w)\le\rho$, then
		$t-s,v-s\in[\rho^2,2\rho^2]$. Parabolic rescaling,
		the distributional Schauder estimates in
		\cite[Sections~5 and~7.1]{Hai14}, and spatial Taylor
		expansion yield the following bounds; see also
		\cite[Chapter~8]{Krylov96} for the classical theory. %\textcolor{blue}{i don't think we need to cite Krylov for this, there are only estimates for heat equations}\textcolor{red}{It would be better to cite this book, since these ideas were originally introduced there, and even Weber refers to it in his papers.}
		\begin{align}\label{BNM123}
			\begin{split}
				&|H_\mu^s(t,x)-H_\mu^s(v,y)
				-\nabla H_\mu^s(v,y)\cdot(x-y)|
				\\
				&\quad\lesssim
				d(z,w)^{\gamma_1}
				\Biggl[
				|\mu|\rho^{2-\gamma_1-\eta}
				\|Q\|_{-\eta,\overline{O_{s+T}^{s}}}
				+
				\rho^{2-\gamma_1}
				\|f\|_{L^\infty([s,s+T]\times\T^2)}
				\Biggr],
				\\[0.5em]
				&|\nabla H_\mu^s(t,x)-\nabla H_\mu^s(v,y)|
				\\
				&\quad\lesssim
				d(z,w)^{\gamma_1-1}
				\Biggl[
				|\mu|\rho^{2-\gamma_1-\eta}
				\|Q\|_{-\eta,\overline{O_{s+T}^{s}}}
				+
				\rho^{2-\gamma_1}
				\|f\|_{L^\infty([s,s+T]\times\T^2)}
				\Biggr].
			\end{split}
		\end{align}
		The claim follows from \eqref{BNM12} and \eqref{BNM123},
		together with the definition of
		$\triplenorm{
			\mathbf R_s^+\RR{\mathcal H}_\mu^s
		}_{\gamma_1,0,O_{s+h}^s}^{(s)}$.
	\end{proof}
	With these preliminary results in place, we define the solution
	concept following \cite{Hai14}.
	\begin{definition}\label{UIUIUIU}
		Fix $s\in\mathbb R$ and $T>0$. Let $\gamma_0$ and $\gamma_1$
		be as in \eqref{SG:regularity-exponents}.
		Let $\mathcal Z=(\Pi,\Gamma)$ be an admissible model for
		the two-noise regularity structure defined above.
		Fix $0<\eta<2-\gamma_1$ and let
		\[
		Q\in\mathcal C_{(2,1)}^{-\eta}(\mathbb R\times\T^2),
		\qquad
		f\in C^\infty(\mathbb R\times\T^2).
		\]
		For $\mu\le0$, let
		\[
		H_\mu^s[Q,f]
		:=
		G*\mathbf R_s^+(f+\mu Q)
		\qquad\text{on }O_{s+T}^s,
		\]
		and denote its polynomial lift from Lemma~\ref{Force} by
		$\RR{\mathcal H}_\mu^s[Q,f]$.
		For $u_0\in L^\infty(\T^2)$, we call
		$\RR{\mathcal U}_{u_0}\in
		\mathcal D_{P_s,0}^{\gamma_1,0}(O_{s+T}^s)$
		a solution for the data $(\mathcal Z,Q,f)$ if
		\begin{align}\label{SG:fixed-point}
			\begin{split}
				\mathbf R_s^+\RR{\mathcal U}_{u_0}
				={}&
				\mathcal G^s_{\gamma_0,1-\kappa}
				\Bigl(
				\bigl(\mathbf R_s^+\sin(\beta\RR{\mathcal U}_{u_0})\bigr)
				\tilde\star\rb_{\mathrm c}
				+
				\bigl(\mathbf R_s^+\cos(\beta\RR{\mathcal U}_{u_0})\bigr)
				\tilde\star\rb_{\mathrm s}
				\Bigr)
				\\
				&+
				\mu\mathcal G^s_{\gamma_1,2}
				\bigl(\mathbf R_s^+\RR{\mathcal U}_{u_0}\bigr)
				+
				\mathbf R_s^+\RR{\mathcal H}_\mu^s[Q,f]
				+
				\RR{G^s}(u_0)
			\end{split}
		\end{align}
		on $O_{s+T}^s$.
	\end{definition}
	We now fix notation for solutions of the regularised and
	limiting remainder equations.
	
	\begin{definition}
		In the setting of Definition~\ref{UIUIUIU}, we denote by
		$\RR{\mathcal U}_{u_0}^\epsilon$ and
		$\RR{\mathcal U}_{u_0}$ the solutions of
		\eqref{SG:fixed-point} with data
		$(\mathcal Z^\epsilon,P^\epsilon,{\mathfrak R}^\epsilon)$ and
		$(\mathcal Z,P,\mathfrak R)$, respectively.
		The corresponding forcing lifts are
		$\RR{\mathcal H}_\mu^s[P^\epsilon,{\mathfrak R}^\epsilon]$ and
		$\RR{\mathcal H}_\mu^s[P,\mathfrak R]$, respectively.
	\end{definition}
	We now construct the metric dynamical system associated with
	the joint environment $(\mathcal Z,P,\mathfrak R)$. The construction
	follows the same arguments as in the preceding subsection.
	We collect the corresponding properties in the following
	proposition.
	\begin{proposition}\label{prop:SG-mds}
		Consider the setting of Remark~\ref{rem:SG-enhancement}.
		We use the time shift $U_t$ from Definition~\ref{asasasdfc}
		with $d=2$. Let $\Theta_t^{\mathrm{SG}}$ denote the model
		shift defined analogously there for the two-noise structure,
		retaining the noise labels in the model and reexpansion rules.
		For $t\in\mathbb R$ and
		$(\mathcal Z, P,\mathfrak R)\in\widehat{\mathcal M}_0$, define
		\[
		\widehat\Theta_t(\mathcal Z,P,\mathfrak R)
		:=
		\bigl(
		\Theta_t^{\mathrm{SG}}\mathcal Z,
		U_tP,U_t \mathfrak R
		\bigr).
		\]
		Then:
		\begin{enumerate}
			\item
			The shifts form a jointly continuous group on
			$\widehat{\mathcal M}_0$, with
			\[
			\widehat\Theta_0=\mathrm{Id},
			\qquad
			\widehat\Theta_{t+s}
			=
			\widehat\Theta_t\circ\widehat\Theta_s,
			\qquad s,t\in\mathbb R.
			\]
			
			\item
			The measures
			$(\mathbf{Z}^\epsilon)_\#\mathbb P$, $\epsilon>0$,
			and $\mathbf{Z}_\#\mathbb P$ are invariant under
			$\widehat\Theta_t$ for every $t\in\mathbb R$.
			
			\item
			The system
			\[
			\bigl(
			\widehat{\mathcal M}_0,
			\mathcal B(\widehat{\mathcal M}_0),
			\mathbf{Z}_\#\mathbb P,
			\{\widehat\Theta_t\}_{t\in\mathbb R}
			\bigr)
			\]
			is an ergodic, invertible, measurable metric dynamical system.
		\end{enumerate}
	\end{proposition}
	\begin{proof}
		The first statement follows as in \cite[Lemma~3.21]{Gh26},
		using the density of smooth lifts and
		\[
		\widehat\Theta_t\widehat{\mathbf M}(f,a,c)
		=
		\widehat{\mathbf M}(U_tf,a,c).
		\]
		For the second statement, it suffices to show that, for every
		bounded measurable function
		$\overline F:\widehat{\mathcal M}_0\to\mathbb R$,
		\begin{align*}
			&\int_\Omega
			\overline F\left(
			\widehat{\mathbf M}
			(\xi^\epsilon(\omega),a_\epsilon,\widehat C_\epsilon)
			\right)\,\mathbb P(\mathrm d\omega)=
			\int_\Omega
			\overline F\left(
			\widehat\Theta_t\widehat{\mathbf M}
			(\xi^\epsilon(\omega),a_\epsilon,\widehat C_\epsilon)
			\right)\,\mathbb P(\mathrm d\omega).
		\end{align*}
		The key observation is that, for every
		$f,g\in\mathcal W^{\frac12,I}$ and $t\in\mathbb R$,
		\[
		\mathbb E[W(U_tf)W(U_tg)]
		=
		\mathbb E[W(f)W(g)].
		\]
		With this observation, the identity follows as in the proof
		of Lemma~\ref{B12}.
		Invariance of the limiting law follows by continuity of
		$\widehat\Theta_t$ and passage to the limit.
		Finally, ergodicity follows as in \cite[Section~3]{Gh26}.
	\end{proof}
	The following lemma provides the dissipative a priori
	bound needed for the synchronization argument in the next
	section. Its proof adapts the approach of \cite{ES26}
	to track the dependence on $\mu$.
	In that work, the enhanced noise model itself depends
	on $\mu$, so a direct application of their results
	does not yield the estimate required here.
	\begin{lemma}\label{OOLaa}
		Consider the setting of Definition~\ref{UIUIUIU}, and fix
		$s\in\mathbb R$, $T\in(0,1]$, and
		\[
		0<\eta<
		\min\left\{
		\frac{1-\kappa}{2},\,2-\gamma_1
		\right\}.
		\]
		Let
		\[
		\mathbf{Z}^\epsilon
		=
		(\mathcal Z^\epsilon,P^\epsilon,{\mathfrak R}^\epsilon)
		=
		\widehat{\mathbf M}(\xi^\epsilon,a_\epsilon,\widehat C_\epsilon)
		\]
		be the regularised data from Remark~\ref{rem:SG-enhancement},
		which are independent of $\mu$.
		For $\mu\le0$, $u_0\in L^\infty(\T^2)$, and
		$\epsilon\in(0,1]$, let $\RR{\mathcal U}_{u_0}^\epsilon$
		solve \eqref{SG:fixed-point} with these data and initial
		datum $u_0$ at time $s$. Denote its reconstruction by
		\[
		u_\mu^\epsilon
		:=
		\mathcal R(\RR{\mathcal U}_{u_0}^\epsilon).
		\]
		Then, there exists a polynomial
		$\mathscr P_{\eta,T}:[0,\infty)^3\to[0,\infty)$
		with nonnegative coefficients, depending only on
		$\beta$, $\kappa$, $\gamma_1$, $\eta$, $T$, and the fixed
		spatial domain, such that, setting
		\[
		D_{\eta,T}(\mathcal Z^\epsilon,P^\epsilon,{\mathfrak R}^\epsilon)
		:=
		\mathscr P_{\eta,T}\left(
		\|\mathcal Z^\epsilon\|_{\overline{O_{s+1+T}^{s-1}}},
		\|P^\epsilon\|_{-\eta,\overline{O_{s+T}^{s}}},
		\|{\mathfrak R}^\epsilon\|_{L^\infty([s,s+T]\times\T^2)}
		\right),
		\]
		we have
		\begin{align}\label{SG:regularised-apriori}
			\begin{split}
				\|u_\mu^\epsilon(t,\cdot)\|_{L^\infty(\T^2)}
				\le{}&
				e^{\frac{\mu}{2}(t-s)}
				\|u_0\|_{L^\infty(\T^2)}
				\\
				&+
				(1+|\mu|)^{\frac{\eta}{2}}
				D_{\eta,T}(\mathcal Z^\epsilon,P^\epsilon,{\mathfrak R}^\epsilon),
				\qquad s\le t\le s+T.
			\end{split}
		\end{align}
		An explicit choice of $D_{\eta,T}$ is given in
		\eqref{SG:D-polynomial}.
		In particular,
		\[
		\sup_{s<t\le s+T}
		\|u_\mu^\epsilon(t,\cdot)\|_{L^\infty(\T^2)}
		\le
		\|u_0\|_{L^\infty(\T^2)}
		+
		(1+|\mu|)^{\frac{\eta}{2}}
		D_{\eta,T}(\mathcal Z^\epsilon,P^\epsilon,{\mathfrak R}^\epsilon).
		\]
		The polynomial $\mathscr P_{\eta,T}$ is independent of
		$\mu$, $\epsilon$, $s$, and $u_0$.
		Consequently, the estimates are uniform in $\epsilon$
		whenever the three model and data norms appearing above
		are uniformly bounded.
	\end{lemma}
	\begin{proof}
		See Appendix~\ref{Alexi}.
	\end{proof}
	\begin{remark}
		An explicit choice of $D_{\eta,T}$ is given by \eqref{SG:D-polynomial1} and
		\eqref{SG:D-polynomial}.
	\end{remark}
	The preceding a priori bound yields a global solution cocycle
	for the remainder equation.
	\begin{theorem}\label{prop:SG-cocycle}
		Consider the setting of Lemma~\ref{OOLaa}, and fix $\mu\le0$.
		For every
		$\mathbf{Z}=(\mathcal Z,P,\mathfrak R)\in\widehat{\mathcal M}_0$
		and $u_0\in C(\T^2)$, equation \eqref{SG:fixed-point},
		with data $(\mathcal Z,P,\mathfrak R)$ and initial time $0$,
		admits a unique global solution $\RR{\mathcal U}_{u_0}$.
		Define
		\[
		\widehat{\varphi}(t,\mathbf{Z},u_0)=\widehat{\varphi}^t_{\mathbf{Z}}(u_0)
		:=
		\begin{cases}
			\mathcal R(\RR{\mathcal U}_{u_0})(t,\cdot), & t>0,\\
			u_0, & t=0.
		\end{cases}
		\]
		Then
		\[
		\widehat{\varphi}:[0,\infty)\times\widehat{\mathcal M}_0
		\times C(\T^2)\longrightarrow C(\T^2)
		\]
		is continuous and is a cocycle over the metric dynamical
		system of Proposition~\ref{prop:SG-mds}. In particular,
		\[
		\widehat{\varphi}^{s+t}_{\mathbf{Z}}(u_0)
		=
		\widehat{\varphi}^t_{\widehat\Theta_s\mathbf{Z}}
		\bigl(\widehat{\varphi}^s_{\mathbf{Z}}(u_0)\bigr),
		\qquad s,t\ge0.
		\]
	\end{theorem}
	\begin{proof}
		The proof of Lemma~\ref{OOLaa} applies to all smooth lifts
		$\widehat{\mathbf M}(f,a,c)$.
		The a priori bound, together with local stability and
		continuation, allows passage to the limit and yields
		global solutions on $\widehat{\mathcal M}_0$.
		The remaining assertions follow as in Lemma~\ref{PLP},
		using local continuity of the solution map, uniqueness,
		and the flow property, together with the joint time shifts.
	\end{proof}
	\begin{remark}\label{rem:SG-affine-cocycle}
		In the affine setting of Remark~\ref{rem:SG-affine-setting},
		the original sine--Gordon equation evolves between random
		affine spaces. For $\mathbf{Z}=(\mathcal Z,P,\mathfrak R)$, set 
		\[
		\mathcal X_{\mathbf{Z}}
		:=
		P(0,\cdot)+C(\T^2),
		\]
		equipped with the metric
		\[
		d_{\mathbf{Z}}(\Phi_1,\Phi_2)
		:=
		\|\Phi_1-\Phi_2\|_{C(\T^2)},
		\qquad
		\Phi_1,\Phi_2\in\mathcal X_{\mathbf{Z}}.
		\]
		Fix $\mu\le0$. Adding back $P$ gives the solution map
		for the original equation \eqref{MAIN00}:
		\[
		\Phi_{\mathbf{Z}}^t(\Phi_0)
		:=
		P(t,\cdot)
		+
		\widehat{\varphi}_{\mathbf{Z}}^t
		\bigl(\Phi_0-P(0,\cdot)\bigr),
		\qquad
		\Phi_0\in\mathcal X_{\mathbf{Z}}.
		\]
		Since $(U_tP)(0,\cdot)=P(t,\cdot)$, this map acts between
		the fibres
		\[
		\Phi_{\mathbf{Z}}^t:
		\mathcal X_{\mathbf{Z}}
		\longrightarrow
		\mathcal X_{\widehat\Theta_t\mathbf{Z}}
		=
		P(t,\cdot)+C(\T^2).
		\]
		The remainder cocycle identity yields
		\[
		\Phi_{\mathbf{Z}}^{s+t}
		=
		\Phi_{\widehat\Theta_s\mathbf{Z}}^{t}
		\circ
		\Phi_{\mathbf{Z}}^{s},
		\qquad s,t\ge0,
		\]
		and $\Phi_{\mathbf{Z}}^{0}
		=\mathrm{Id}_{\mathcal X_{\mathbf{Z}}}$.
		Thus the original field defines a cocycle on random
		affine fibres. Subtracting $P(0,\cdot)$ identifies each
		fibre isometrically with $C(\T^2)$ and recovers the
		remainder cocycle.
		One could instead construct a cocycle on a fixed phase
		space of negative H\"older regularity, such as
		\[
		E_\delta
		:=
		\overline{C^\infty(\T^2)}^{\,\mathcal C^{-\delta}(\T^2)},
		\]
		for a suitable $\delta>0$.
		This would require extending the pathwise solution map
		to rough initial remainders. To keep the presentation
		concise, we do not develop this extension here.
	\end{remark}
	The linear comparison argument used for gPAM also applies
	to the sine--Gordon remainder. We record the corresponding
	linearised equation and product bound.
	\begin{remark}\label{rem:SG-model-moments}
		The analogue of Remark~\ref{rem:local-model-moments}
		for the sine--Gordon environment is
		\[
		\mathbb E\left[
		\|\mathcal Z\|_{\overline{O_b^a}}^p
		+
		\|P\|_{-\eta,\overline{O_b^a}}^p
		+
		\|\mathfrak R\|_{L^\infty([a,b]\times\T^2)}^p
		\right]<\infty,
		\]
		for every $a<b$, $p\in[1,\infty)$, and $\eta>0$.
		Here the trigonometric noises have infinitely many
		Wiener-chaos components, so the finite-chaos argument
		of Remark~\ref{rem:local-model-moments} does not apply.
		
		The first-order moment estimates follow from
		\cite[Theorem~3.2]{HS16}.
		For $\beta^2<4\pi$, choose
		$\beta^2/(4\pi)<\alpha<1$.
		These estimates and the Schauder estimate give moments
		of every order for $\xi_{\mathfrak a}$ in
		$\mathcal C_{(2,1)}^{-\alpha}$ and for
		$Y_{\mathfrak a}=K*\xi_{\mathfrak a}$ in
		$\mathcal C_{(2,1)}^{2-\alpha}$.
		Since $2-2\alpha>0$, the H\"older product estimate
		controls the recentered products
		$(Y_{\mathfrak a}-Y_{\mathfrak a}(z))\xi_{\mathfrak b}$;
		the limiting counterterm is finite in this range.
		For $4\pi\le\beta^2<16\pi/3$, the renormalized second-order
		moment estimates follow from
		\cite[Theorem~4.3 and Remark~4.2]{HS16}.
		Schauder estimates also control the increments defining
		$\Gamma$.
		The strict inequality $\beta^2/(4\pi)<1+\kappa$
		allows the wavelet argument in \cite[Remark~2.4]{HS16}
		to yield the stated moment bound for the local model norm.
		Finally, the bounds for the Gaussian components $P$ and $\mathfrak R$
		follow from Fernique's theorem.
	\end{remark}
	\begin{remark}\label{UJUJJxs}
		In the setting of Theorem~\ref{prop:SG-cocycle}, fix
		$s\in\mathbb R$ and a solution $\RR{\mathcal U}$ of
		\eqref{SG:fixed-point} on $O_{s+1}^s$.
		For $\tilde u\in L^\infty(\mathbb T^2)$, consider the
		linearised remainder equation
		\begin{align}\label{SG:linearised-remainder}
			\begin{split}
				(\partial_t-\Delta)\RR{\mathcal V}[\tilde u]
				={}&
				\mu\RR{\mathcal V}[\tilde u]
				+
				\beta\bigl(
				\cos(\beta\RR{\mathcal U})
				\star\RR{\mathcal V}[\tilde u]
				\bigr)\tilde\star\rb_{\mathrm c}
				\\
				&-
				\beta\bigl(
				\sin(\beta\RR{\mathcal U})
				\star\RR{\mathcal V}[\tilde u]
				\bigr)\tilde\star\rb_{\mathrm s},
				\qquad s<t\le s+1,
				\\
				\mathcal R(\RR{\mathcal V}[\tilde u])(s,\cdot)
				={}&\tilde u.
			\end{split}
		\end{align}
		Let $\widehat p_b[v]$ denote the reconstructed linear
		evolution with initial datum $v$ at time $b$, with
		$\RR{\mathcal U}$ held fixed and the scalar term
		$\mu\RR{\mathcal V}$ omitted.
		As in Lemma~\ref{lem:linear-positivity} and
		Corollary~\ref{UAIsasa}, smooth approximation and stability
		of the linear solution map yield a positivity-preserving
		evolution. Moreover,
		\[
		\mathcal R(\RR{\mathcal V}[\tilde u])(t,\cdot)
		=
		e^{\mu(t-s)}\widehat p_s[\tilde u](t,\cdot),
		\qquad s<t\le s+1.
		\]
		Consequently, for every partition
		$s=t_0<t_1<\cdots<t_N=s+1$,
		\begin{align}\label{SG:linear-product-bound}
			\begin{split}
				&\|\mathcal R(\RR{\mathcal V}[\tilde u])
				(s+1,\cdot)\|_{L^\infty(\mathbb T^2)}
				\\
				&\qquad\le
				e^\mu\|\tilde u\|_{L^\infty(\mathbb T^2)}
				\prod_{j=0}^{N-1}
				\|\widehat p_{t_j}[1](t_{j+1},\cdot)\|_{L^\infty(\mathbb T^2)}.
			\end{split}
		\end{align}
	\end{remark}
	\section{Main Results}
	\subsection{Setting and notation}
	In this section, we use the framework developed above
	to study the long-time dynamics of the models considered
	in this paper, focusing on random attractors and
	synchronization.
	
	We begin by fixing notation for the underlying metric
	dynamical systems and solution cocycles.
	\begin{assumption}\label{AHASasa}
		Throughout this section, we use, with a slight abuse of
		notation, the following notation for the metric dynamical
		systems and solution cocycles constructed above.
		\begin{enumerate}
			\item
			In the gPAM setting of Lemma~\ref{PLP} and
			Theorem~\ref{YUiasza}, we write
			\[
			(\Omega,\mathcal F,\mathbb P,\{\theta_t\}_{t\in\mathbb R})
			\]
			for the corresponding metric dynamical system, with
			$\Omega=\mathcal M_0$ and $\theta_t=\Theta_t$.
			For $\mu\le0$, $\omega\in\Omega$, $t\ge0$, and
			$u\in C(\mathbb T^d)$, we denote the solution cocycle by
			\[
			\varphi_{\mu,\omega}^{t}(u)
			:=
			\varphi_\mu(t,\omega,u).
			\]
			
			\item
			For the sine--Gordon remainder, we write
			\[
			(\widehat\Omega,\widehat{\mathcal F},
			\widehat{\mathbb P},
			\{\widehat\theta_t\}_{t\in\mathbb R})
			\]
			for the metric dynamical system of
			Proposition~\ref{prop:SG-mds}, with
			$\widehat\Omega=\widehat{\mathcal M}_0$ and
			$\widehat\theta_t=\widehat\Theta_t$.
			For $\mu\le0$, $\hat{\omega}\in\widehat\Omega$, $t\ge0$, and
			$u\in C(\mathbb T^2)$, we denote the solution cocycle of
			Theorem~\ref{prop:SG-cocycle} by
			\[
			\widehat\varphi_{\mu,\hat{\omega}}^{t}(u)
			:=
			\widehat\varphi_\mu(t,\hat{\omega},u).
			\]
		\end{enumerate}
		In both cases, $\mu$ denotes the drift parameter and
		the underlying metric dynamical systems are independent
		of $\mu$.
	\end{assumption}
	\subsection{Random attractors}
	
	For $\mu<0$, the pathwise a priori bounds for gPAM and the
	sine--Gordon remainder yield pullback estimates in which the
	contribution from the initial data decays exponentially.
	Tempered bounds on the remaining terms give pullback absorption.
	Together with compactness of the solution maps at positive times,
	this yields random pullback attractors by Corollary~\ref{iaS78S}.
	
	\subsubsection{Random attractors for gPAM}
	We first treat gPAM. Iterating
	\eqref{GPAM:global-apriori} gives a pullback estimate that is
	uniform over $\mu\le\mu_0$ for each fixed $\mu_0<0$. The resulting
	tempered absorbing ball is common to these cocycles and contains
	the pullback attractor for each such $\mu$.
	
	\begin{theorem}\label{thm:gPAM-attractor}
		Consider the setting of Theorem~\ref{YUiasza} and use
		the notation introduced in the preliminaries.
		Fix $\delta\in(0,1)$ and $\mu_0<0$. Define
		\[
		a_0:=e^{\frac{\mu_0}{1+\delta}},
		\qquad
		F_\delta(\omega)
		:=
		\mathscr P_\delta\left(
		\|\omega\|_{\overline{O_3^{-1}}}
		\right),
		\]
		and
		\[
		R_{\mu_0}(\omega)
		:=
		1+\sum_{j=1}^{\infty}
		a_0^{j-1}F_\delta(\theta_{-j}\omega).
		\]
		Then:
		\begin{enumerate}
			\item
			The random variable $R_{\mu_0}$ is almost surely finite
			and tempered. On a $\theta$-invariant set of full probability,
			the estimate
			\begin{align}\label{gPAM:pullback-estimate}
				\|\varphi_{\mu,\theta_{-t}\omega}^{t}(u)\|_{C(\T^d)}
				\le
				e^{\frac{\mu_0t}{1+\delta}}
				\|u\|_{C(\T^d)}
				+
				R_{\mu_0}(\omega)-1
			\end{align}
			holds simultaneously for every $\mu\le\mu_0$, $t\ge0$,
			and $u\in C(\T^d)$.
			Moreover, for every $p\in[1,\infty)$,
			\begin{align}\label{TTEEMM}
				\|R_{\mu_0}\|_{L^p(\Omega)}
				\le
				1+\frac{\|F_\delta\|_{L^p(\Omega)}}{1-a_0}
				<\infty.
			\end{align}
			\item
			The random closed ball
			\[
			B_{\mu_0}(\omega)
			:=
			\left\{
			u\in C(\T^d):
			\|u\|_{L^\infty(\T^d)}
			\le R_{\mu_0}(\omega)
			\right\}
			\]
			belongs to $\mathcal D(C(\T^d))$ and is a common pullback
			$\mathcal D(C(\T^d))$-absorbing set for all $\mu\le\mu_0$.
			More precisely, for every $D\in\mathcal D(C(\T^d))$, there
			exists a measurable, almost surely finite random time
			$T_D\ge0$, independent of $\mu\le\mu_0$, such that,
			$\mathbb P$-almost surely,
			\[
			\varphi_{\mu,\theta_{-t}\omega}^{t}
			\bigl(D(\theta_{-t}\omega)\bigr)
			\subseteq B_{\mu_0}(\omega),
			\qquad
			t\ge T_D(\omega),\quad \mu\le\mu_0.
			\]
			For every $\mu\le\mu_0$, the cocycle $\varphi_\mu$
			admits a unique pullback
			$\mathcal D(C(\T^d))$-attractor $\mathcal A_\mu$,
			up to almost sure equality.
			In particular, $\mathcal A_\mu$ is compact, invariant,
			and tempered, and attracts every set in
			$\mathcal D(C(\T^d))$.
			Furthermore, for every $\mu\le\mu_0$,
			\[
			\mathcal A_\mu(\omega)\subseteq B_{\mu_0}(\omega)
			\quad\mathbb P\text{-a.s.}
			\]
			Thus the bounding random radius $R_{\mu_0}$ is independent
			of $\mu\le\mu_0$.
		\end{enumerate}
	\end{theorem}
	\begin{proof}
		By Remark~\ref{rem:local-model-moments} and the definition
		of $\mathscr P_\delta$, we have
		$F_\delta\in L^p(\Omega)$ for every $p\in[1,\infty)$.
		Minkowski's inequality for the partial sums, followed by
		monotone convergence and invariance of $\mathbb P$, gives
		\[
		\|R_{\mu_0}\|_{L^p(\Omega)}
		\le
		1+\sum_{j=1}^{\infty}
		a_0^{j-1}\|F_\delta\|_{L^p(\Omega)}
		=
		1+\frac{\|F_\delta\|_{L^p(\Omega)}}{1-a_0}
		<\infty.
		\]
		This proves \eqref{TTEEMM} and shows that $R_{\mu_0}$
		is almost surely finite.
		Moreover,
		\[
		\sup_{0\le q\le1}F_\delta(\theta_q\omega)
		\le
		\mathscr P_\delta\left(
		\|\omega\|_{\overline{O_4^{-1}}}
		\right),
		\]
		so stationarity and the same moment bounds yield
		\[
		\mathbb E\left[
		\sup_{0\le q\le1}R_{\mu_0}(\theta_q\omega)
		\right]
		\le
		1+
		\frac{
			\mathbb E\left[
			\mathscr P_\delta\left(
			\|\omega\|_{\overline{O_4^{-1}}}
			\right)
			\right]
		}{1-a_0}
		<\infty.
		\]
		Thus $R_{\mu_0}$ is tempered by Remark~\ref{TEMOER}.
		The local supremum bound also ensures finiteness along
		all shifts on a set of full probability.
		We henceforth work on the $\theta$-invariant full-measure
		set where these properties hold.
		Fix $\omega$ in this set, $\mu\le\mu_0$,
		$u\in C(\T^d)$, and $t\ge0$. Write
		\[
		t=n+r,
		\qquad n:=\lfloor t\rfloor,
		\qquad r\in[0,1),
		\]
		and set
		\[
		v_k
		:=
		\|\varphi_{\mu,\theta_{-t}\omega}^{r+k}(u)\|_{C(\T^d)},
		\qquad k=0,\ldots,n.
		\]
		We first estimate the initial interval of length $r$.
		By \eqref{GPAM:global-apriori}, the inclusion
		\[
		\overline{O_{2-t}^{-1-t}}
		\subseteq
		\overline{O_{2-n}^{-n-2}},
		\]
		and the definition of $F_\delta$, we obtain
		\begin{align*}
			v_0
			&\le
			a_0^r\|u\|_{C(\T^d)}
			+
			\mathscr P_\delta\left(
			\|\omega\|_{\overline{O_{2-t}^{-1-t}}}
			\right)
			\\
			&\le
			a_0^r\|u\|_{C(\T^d)}
			+
			F_\delta(\theta_{-(n+1)}\omega).
		\end{align*}
		For each $k=0,\ldots,n-1$, we have $-t+r+k=-n+k$.
		Thus, the cocycle property and
		\eqref{GPAM:global-apriori} give
		\begin{align*}
			v_{k+1}
			&=
			\left\|
			\varphi_{\mu,\theta_{-n+k}\omega}^{1}
			\left(
			\varphi_{\mu,\theta_{-t}\omega}^{r+k}(u)
			\right)
			\right\|_{C(\T^d)}
			\\
			&\le
			a_0v_k+F_\delta(\theta_{-n+k}\omega).
		\end{align*}
		Set $w_k:=a_0^{-k}v_k$. For $k=0,\ldots,n-1$, we have
		\[
		w_{k+1}\le w_k+a_0^{-(k+1)}F_\delta(\theta_{-n+k}\omega).
		\]
		Iterating this inequality and using $w_0=v_0$ and
		$v_n=a_0^n w_n$, we obtain
		\begin{align*}
			v_n
			&\le a_0^n v_0
			+\sum_{k=0}^{n-1}a_0^{n-1-k}F_\delta(\theta_{-n+k}\omega)\\
			&= a_0^n v_0
			+\sum_{j=1}^{n}a_0^{j-1}F_\delta(\theta_{-j}\omega),
		\end{align*}
		Substituting the bound for $v_0$ and using $t=n+r$, we obtain
		\begin{align*}
			\|\varphi_{\mu,\theta_{-t}\omega}^{t}(u)\|_{C(\T^d)}
			&\le
			a_0^t\|u\|_{C(\T^d)}
			+
			\sum_{j=1}^{n+1}
			a_0^{j-1}F_\delta(\theta_{-j}\omega)
			\\
			&\le
			e^{\frac{\mu_0t}{1+\delta}}\|u\|_{C(\T^d)}
			+
			R_{\mu_0}(\omega)-1,
		\end{align*}
		which proves \eqref{gPAM:pullback-estimate}.
		For $n=0$, the same argument applies with empty sums
		understood to equal zero.
		Since $R_{\mu_0}$ is tempered, the random closed ball
		$B_{\mu_0}$ belongs to $\mathcal D(C(\T^d))$.
		For every $D\in\mathcal D(C(\T^d))$, temperedness gives
		\[
		\lim_{t\to\infty}
		a_0^t
		\sup_{u\in D(\theta_{-t}\omega)}
		\|u\|_{C(\T^d)}
		=0
		\quad\mathbb P\text{-a.s.}
		\]
		We can therefore choose a measurable, almost surely finite
		time $T_D$, independent of $\mu\le\mu_0$, such that
		\[
		a_0^t
		\sup_{u\in D(\theta_{-t}\omega)}
		\|u\|_{C(\T^d)}
		\le1,
		\qquad t\ge T_D(\omega).
		\]
		Together with \eqref{gPAM:pullback-estimate}, this proves
		the common pullback absorption into $B_{\mu_0}$.
		The same estimate also yields
		\[
		\limsup_{t\to\infty}
		\sup_{u\in D(\theta_{-t}\omega)}
		\|\varphi_{\mu,\theta_{-t}\omega}^{t}(u)\|_{C(\T^d)}
		\le
		R_{\mu_0}(\omega)-1
		\quad\mathbb P\text{-a.s.}
		\]
		Fix $\mu\le\mu_0$, $\tau>0$, and $M>0$.
		The a priori estimate bounds
		$\varphi_{\mu,\omega}^{s}(u)$ in $C(\T^d)$ uniformly
		for $s\in[0,\tau]$ and $\|u\|_{C(\T^d)}\le M$.
		Applying the local regularity estimates on
		$[\tau/2,\tau]$ then gives, for every
		$\alpha\in(0,1-\kappa)$,
		\[
		\sup_{\|u\|_{C(\T^d)}\le M}
		\|\varphi_{\mu,\omega}^{\tau}(u)\|_{\mathcal C^\alpha(\T^d)}
		<\infty.
		\]
		The compact embedding of $\mathcal C^\alpha(\T^d)$ into
		$C(\T^d)$ therefore shows that
		$\varphi_{\mu,\omega}^{\tau}$ maps bounded sets into
		relatively compact sets.
		Corollary~\ref{iaS78S} now yields a unique pullback
		$\mathcal D(C(\T^d))$-attractor $\mathcal A_\mu$,
		up to almost sure equality.
		Apply the absorbing property to $D=\mathcal A_\mu$.
		By invariance, almost surely,
		\[
		\mathcal A_\mu(\omega)
		=
		\varphi_{\mu,\theta_{-t}\omega}^{t}
		\bigl(\mathcal A_\mu(\theta_{-t}\omega)\bigr)
		\subseteq B_{\mu_0}(\omega),
		\qquad
		t\ge T_{\mathcal A_\mu}(\omega).
		\]
	\end{proof}
	\begin{figure}[htbp]
		\centering
		\begingroup

\definecolor{attractorgreen}{HTML}{0B7561}
\definecolor{pastblue}{HTML}{284FAE}
\definecolor{pastorange}{HTML}{B94E16}
\definecolor{attractorfill}{HTML}{C8EBE1}
\definecolor{pastbluefill}{HTML}{E0EAFB}
\definecolor{pastorangefill}{HTML}{FBE5D5}
\definecolor{pullbackink}{HTML}{223343}
\definecolor{pullbackaxis}{HTML}{566979}
\definecolor{pullbackpaper}{HTML}{F7F9FB}
\definecolor{pullbackrule}{HTML}{D9E2E9}

\def\OlderStart{0}
\def\RecentStart{4.1}
\def\ObserveTime{9.1}
\def\SliceCenter{11.88}
\def\SliceScale{1.86}

\noindent\resizebox{\linewidth}{!}{%
\begin{tikzpicture}[
  x=1cm, y=1cm,
  >={Stealth[length=2.1mm,width=1.5mm]},
  font=\small, text=pullbackink, line cap=round, line join=round,
  declare function={
    ctr(\x)=4.12+0.25*sin(67*\x+11)
                +0.145*sin(137*\x-52)
                +0.078*sin(258*\x+33)
                +0.037*sin(451*\x-6)
                +0.016*sin(728*\x+37);
    wid(\x)=0.31+0.048*sin(58*\x-28)+0.029*sin(166*\x+32);
    edge(\x,\a,\sgn)=ctr(\x)+\sgn*wid(\x)
      +(4.12-ctr(\a)+\sgn*(1.42+0.077*sin(95*\a+18)-wid(\a)))
      *exp(-0.192*(\x-\a))
      *(1+0.07*sin(55*(\x-\a))+0.036*sin(174*(\x-\a)));
  },
  axis/.style={->,draw=pullbackaxis!75,line width=0.56pt},
  past guide/.style={densely dashed,line width=0.56pt,draw opacity=0.50},
  present guide/.style={
    densely dashed,draw=pullbackaxis,line width=0.72pt,draw opacity=0.74
  },
  flow/.style={
    line width=0.93pt,
    postaction={decorate},
    decoration={
      markings,
      mark=at position #1 with {\arrow{Stealth[length=2.2mm,width=1.55mm]}}
    }
  },
  slice/.style={line width=1.25pt}
]

% Shaded schematic images, with the older-start image over the newer one.
\foreach \a/\fillcol in {\RecentStart/pastorangefill,\OlderStart/pastbluefill} {
  \fill[\fillcol]
    plot[domain=\a:\ObserveTime,samples=170] (\x,{edge(\x,\a,1)})
    -- plot[domain=\ObserveTime:\a,samples=170] (\x,{edge(\x,\a,-1)})
    -- cycle;
}

% The invariant family \mathcal A_\mu(\theta_r\omega).
\fill[attractorfill]
  plot[domain=\OlderStart:\ObserveTime,samples=170] (\x,{ctr(\x)+wid(\x)})
  -- plot[domain=\ObserveTime:\OlderStart,samples=170] (\x,{ctr(\x)-wid(\x)})
  -- cycle;
\foreach \sgn in {-1,1} {
  \draw[attractorgreen,line width=0.9pt]
    plot[domain=\OlderStart:\ObserveTime,samples=170]
      (\x,{ctr(\x)+\sgn*wid(\x)});
}
\draw[flow=0.62,attractorgreen,line width=0.63pt,draw opacity=0.65]
  plot[domain=\OlderStart:\ObserveTime,samples=170] (\x,{ctr(\x)});

% Axes and guides for the starting and observation times.
\draw[axis] (-0.66,2.42) -- (-0.66,5.83);
\node[rotate=90,text=pullbackaxis] at (-0.94,4.12)
  {State space $\mathcal X$};
\draw[axis] (-0.10,2.13) -- (9.46,2.13);
\node[anchor=west,text=pullbackaxis] at (9.57,2.03) {Time $r$};

\draw[past guide,pastblue] (\OlderStart,2.13) -- (\OlderStart,5.95);
\draw[past guide,pastorange] (\RecentStart,2.13) -- (\RecentStart,5.95);
\draw[present guide] (\ObserveTime,2.13) -- (\ObserveTime,5.95);

\node[below=2pt,pastblue] at (\OlderStart,2.13) {$-T$};
\node[below=2pt,pastorange] at (\RecentStart,2.13) {$-s$};
\node[below=2pt] at (\ObserveTime,2.13) {$0$};
\node[above,pastblue] at (\OlderStart,5.98) {$B(\theta_{-T}\omega)$};
\node[above,pastorange] at (\RecentStart,5.98) {$B(\theta_{-s}\omega)$};

% Evolving boundaries and their initial slices.
\foreach \a/\col/\arrowpos in {
  \RecentStart/pastorange/0.55,
  \OlderStart/pastblue/0.37%
} {
  \foreach \sgn in {-1,1} {
    \draw[flow=\arrowpos,\col]
      plot[domain=\a:\ObserveTime,samples=170] (\x,{edge(\x,\a,\sgn)});
    \draw[\col,line width=0.9pt]
      ([xshift=-2pt]\a,{edge(\a,\a,\sgn)})
      -- ([xshift=2pt]\a,{edge(\a,\a,\sgn)});
    \filldraw[fill=white,draw=\col,line width=0.78pt]
      (\ObserveTime,{edge(\ObserveTime,\a,\sgn)}) circle[radius=1.1pt];
  }
  \draw[\col,line width=1.45pt]
    (\a,{edge(\a,\a,-1)}) -- (\a,{edge(\a,\a,1)});
}

% Label the green ribbon and emphasise its time-zero section.
\draw[attractorgreen,line width=0.55pt,draw opacity=0.76]
  (2.61,{ctr(2.61)-wid(2.61)}) -- (2.61,3.58);
\node[below=1pt,text=attractorgreen,font=\footnotesize] at (2.61,3.58)
  {$\mathcal A_\mu(\theta_r\omega)$};

\draw[attractorgreen,line width=1.8pt]
  (\ObserveTime,{ctr(\ObserveTime)-wid(\ObserveTime)})
  -- (\ObserveTime,{ctr(\ObserveTime)+wid(\ObserveTime)});
\foreach \sgn in {-1,1} {
  \fill[attractorgreen]
    (\ObserveTime,{ctr(\ObserveTime)+\sgn*wid(\ObserveTime)})
    circle[radius=1.3pt];
}

% At r=0, show the three slices on the same rescaled state coordinate.
\draw[pullbackrule,line width=0.6pt]
  (\ObserveTime,{ctr(\ObserveTime)}) -- (9.67,{ctr(\ObserveTime)});
\draw[fill=pullbackpaper,draw=pullbackrule,line width=0.6pt,rounded corners=5pt]
  (9.67,2.30) rectangle (14.22,6.12);
\node[anchor=west,font=\small\bfseries] at (9.99,5.83) {Slices at $r=0$};
\draw[pullbackrule,line width=0.5pt] (9.99,5.59) -- (13.90,5.59);

\pgfmathsetmacro{\RecentLower}{edge(\ObserveTime,\RecentStart,-1)}
\pgfmathsetmacro{\RecentUpper}{edge(\ObserveTime,\RecentStart,1)}
\pgfmathsetmacro{\OlderLower}{edge(\ObserveTime,\OlderStart,-1)}
\pgfmathsetmacro{\OlderUpper}{edge(\ObserveTime,\OlderStart,1)}
\pgfmathsetmacro{\AttractorLower}{ctr(\ObserveTime)-wid(\ObserveTime)}
\pgfmathsetmacro{\AttractorUpper}{ctr(\ObserveTime)+wid(\ObserveTime)}
\foreach \y/\lo/\hi/\col/\fillcol/\labeltext in {
  4.93/\RecentLower/\RecentUpper/pastorange/pastorangefill/%
    {$\varphi_{\mu,\theta_{-s}\omega}^{s}\bigl(B(\theta_{-s}\omega)\bigr)$},
  3.91/\OlderLower/\OlderUpper/pastblue/pastbluefill/%
    {$\varphi_{\mu,\theta_{-T}\omega}^{T}\bigl(B(\theta_{-T}\omega)\bigr)$},
  2.89/\AttractorLower/\AttractorUpper/attractorgreen/attractorfill/%
    {$\mathcal A_\mu(\omega)$}%
} {
  \pgfmathsetmacro{\SliceLeft}{\SliceCenter+\SliceScale*(\lo-ctr(\ObserveTime))}
  \pgfmathsetmacro{\SliceRight}{\SliceCenter+\SliceScale*(\hi-ctr(\ObserveTime))}
  \draw[pullbackrule,line width=0.55pt] (10.14,\y) -- (13.67,\y);
  \fill[\fillcol,rounded corners=1pt]
    (\SliceLeft,{\y-0.105}) rectangle (\SliceRight,{\y+0.105});
  \draw[slice,\col] (\SliceLeft,\y) -- (\SliceRight,\y);
  \foreach \SliceEnd in {\SliceLeft,\SliceRight} {
    \draw[\col,line width=0.86pt]
      (\SliceEnd,{\y-0.105}) -- (\SliceEnd,{\y+0.105});
  }
  \node[text=\col] at (\SliceCenter,{\y+0.35}) {\labeltext};
}

% Noise shifts along the time axis.
\node[anchor=east,text=pullbackaxis] at (-0.27,1.31) {Noise};
\draw[axis,shorten <=3pt,shorten >=3pt]
  (\OlderStart,1.31)
  -- node[above=2pt,text=pullbackaxis] {$\theta_{T-s}$} (\RecentStart,1.31);
\draw[axis,shorten <=3pt,shorten >=3pt]
  (\RecentStart,1.31)
  -- node[above=2pt,text=pullbackaxis] {$\theta_s$} (\ObserveTime,1.31);
\foreach \a/\noiselabel/\col in {
  \OlderStart/{\theta_{-T}\omega}/pastblue,
  \RecentStart/{\theta_{-s}\omega}/pastorange,
  \ObserveTime/{\omega}/pullbackink%
} {
  \fill[\col] (\a,1.31) circle[radius=1.45pt];
  \node[below=3pt,text=\col] at (\a,1.31) {$\noiselabel$};
}

\end{tikzpicture}%
}\par
\endgroup
		\caption{Pullback attraction along a fixed noise orbit.}
		\label{fig:pullback-attractor}
	\end{figure}
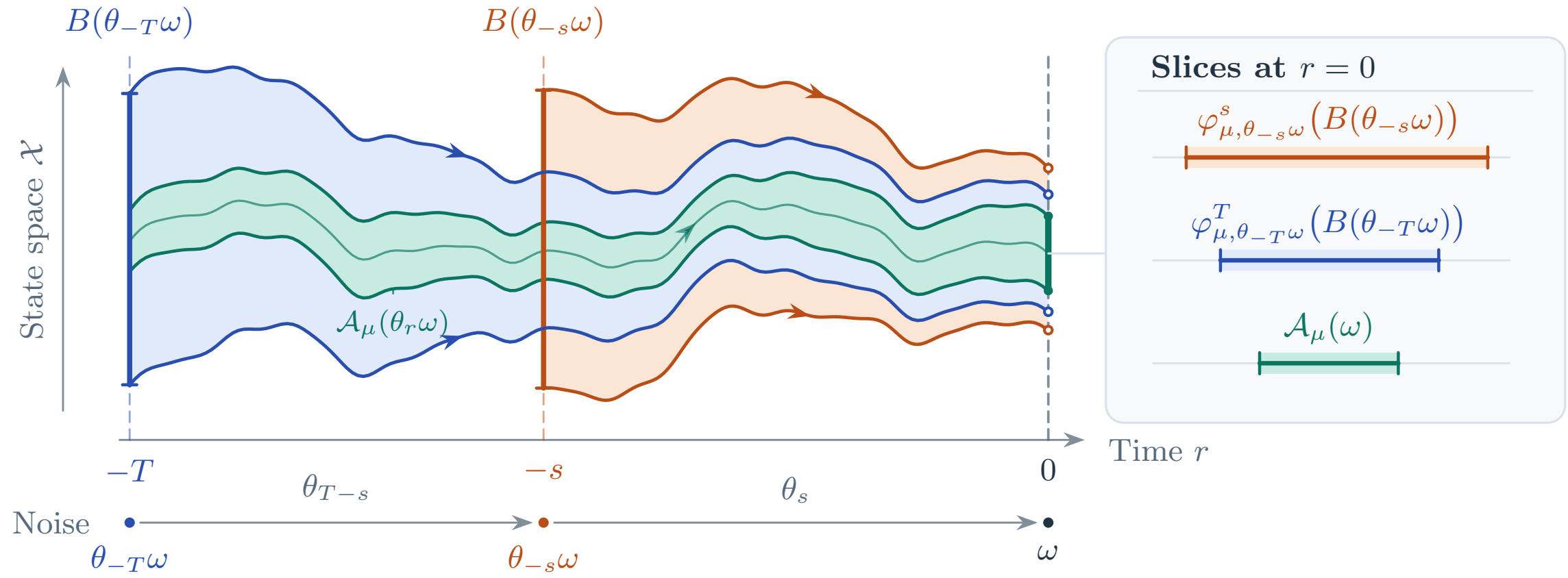
	\subsubsection{Random attractors for the sine--Gordon model}
	We now establish the corresponding random pullback attractor
	result for the sine--Gordon remainder cocycle on $C(\T^2)$.
	We also give a pullback bound that makes the dependence
	of the absorbing radius on the drift parameter $\mu$ explicit.
	\begin{theorem}\label{thm:SG-attractor}
		Consider the setting of Lemma~\ref{OOLaa} and use
		the notation introduced in the preliminaries.
		Fix $\mu_0<0$ and
		\[
		0<\eta<
		\min\left\{
		\frac{1-\kappa}{2},\,2-\gamma_1
		\right\}.
		\]
		Set $\widehat a_0:=e^{\mu_0/2}$.
		For $\hat\omega=(\mathcal Z,P,\mathfrak R)\in\widehat\Omega$, define
		\[
		\widehat F_\eta(\hat\omega)
		:=
		\mathscr P_{\eta,1}\left(
		\|\mathcal Z\|_{\overline{O_3^{-1}}},
		\|P\|_{-\eta,\overline{O_3^{-1}}},
		\|\mathfrak R\|_{L^\infty([-1,3]\times\T^2)}
		\right),
		\]
		where $\mathscr P_{\eta,1}$ is the polynomial from
		Lemma~\ref{OOLaa}, and set
		\[
		\widehat R_{\mu_0}(\hat\omega)
		:=
		1+\sum_{j=1}^{\infty}
		\widehat a_0^{j-1}
		\widehat F_\eta(\widehat\theta_{-j}\hat\omega).
		\]
		Then:
		\begin{enumerate}
			\item
			The random variable $\widehat R_{\mu_0}$ is almost surely
			finite and tempered.
			On a $\widehat\theta$-invariant set of full probability,
			\begin{align}\label{SG:pullback-estimate}
				\begin{split}
					\|\widehat\varphi_{\mu,\widehat\theta_{-t}\hat\omega}^{t}(u)
					\|_{C(\T^2)}
					\le{}&
					e^{\frac{\mu_0t}{2}}\|u\|_{C(\T^2)}+
					(1+|\mu|)^{\frac{\eta}{2}}
					\bigl(\widehat R_{\mu_0}(\hat\omega)-1\bigr)
				\end{split}
			\end{align}
			holds simultaneously for every $\mu\le\mu_0$, $t\ge0$,
			and $u\in C(\T^2)$.
			Moreover, for every $p\in[1,\infty)$,
			\begin{align}\label{MOMIOMa}
				\|\widehat R_{\mu_0}\|_{L^p(\widehat\Omega)}
				\le
				1+
				\frac{\|\widehat F_\eta\|_{L^p(\widehat\Omega)}}
				{1-\widehat a_0}
				<\infty.
			\end{align}
			
			\item
			For every $\mu\le\mu_0$, the random closed ball
			\[
			\widehat B_{\mu_0,\mu}(\hat\omega)
			:=
			\left\{
			u\in C(\T^2):
			\|u\|_{C(\T^2)}
			\le
			(1+|\mu|)^{\frac{\eta}{2}}
			\widehat R_{\mu_0}(\hat\omega)
			\right\}
			\]
			belongs to $\mathcal D(C(\T^2))$ and is pullback
			$\mathcal D(C(\T^2))$-absorbing.
			More precisely, for every $D\in\mathcal D(C(\T^2))$,
			there exists a measurable, almost surely finite time
			$T_D\ge0$, independent of $\mu\le\mu_0$, such that,
			$\widehat{\mathbb P}$-almost surely,
			\[
			\widehat\varphi_{\mu,\widehat\theta_{-t}\hat\omega}^{t}
			\bigl(D(\widehat\theta_{-t}\hat\omega)\bigr)
			\subseteq
			\widehat B_{\mu_0,\mu}(\hat\omega),
			\qquad
			t\ge T_D(\hat\omega),\quad \mu\le\mu_0.
			\]
			
			For every $\mu\le\mu_0$, the cocycle $\widehat\varphi_\mu$
			admits a unique pullback
			$\mathcal D(C(\T^2))$-attractor
			$\widehat{\mathcal A}_\mu$, up to almost sure equality.
			It attracts every set in $\mathcal D(C(\T^2))$ and satisfies
			\[
			\widehat{\mathcal A}_\mu(\hat\omega)
			\subseteq
			\widehat B_{\mu_0,\mu}(\hat\omega)
			\quad\widehat{\mathbb P}\text{-a.s.}
			\]
			The random factor $\widehat R_{\mu_0}$ is independent
			of $\mu\le\mu_0$.
		\end{enumerate}
	\end{theorem}
	\begin{proof}
		The estimate of Lemma~\ref{OOLaa} passes to the limiting
		cocycle by stability.
		Repeating the proof of Theorem~\ref{thm:gPAM-attractor}
		with $\widehat a_0$, $\widehat F_\eta$, and
		$\widehat\theta$, and using
		Remark~\ref{rem:SG-model-moments}, gives the moment,
		temperedness, and pullback bounds, with the additional
		factor $(1+|\mu|)^{\eta/2}$ in the remainder.
		Since this factor is at least one, the absorbing time
		can be chosen independently of $\mu\le \mu_0$.
		The same positive-time compactness argument and
		Corollary~\ref{iaS78S} give the attractor and its inclusion
		in $\widehat B_{\mu_0,\mu}$.
	\end{proof}
	\subsection{Synchronization}
	We now study synchronization for the gPAM and sine--Gordon
	remainder cocycles. Our aim is to identify conditions on
	$\mu$ under which solutions driven by the same noise
	approach one another in the pullback sense and the
	random pullback attractors constructed above reduce
	to single random points.
	In a separate argument for gPAM with $H=\frac12$, we use the identification
	of the renormalised solution with the It\^o solution
	to establish synchronization for every $\mu<0$.
	\begin{figure}[htbp]
		\centering
		\input{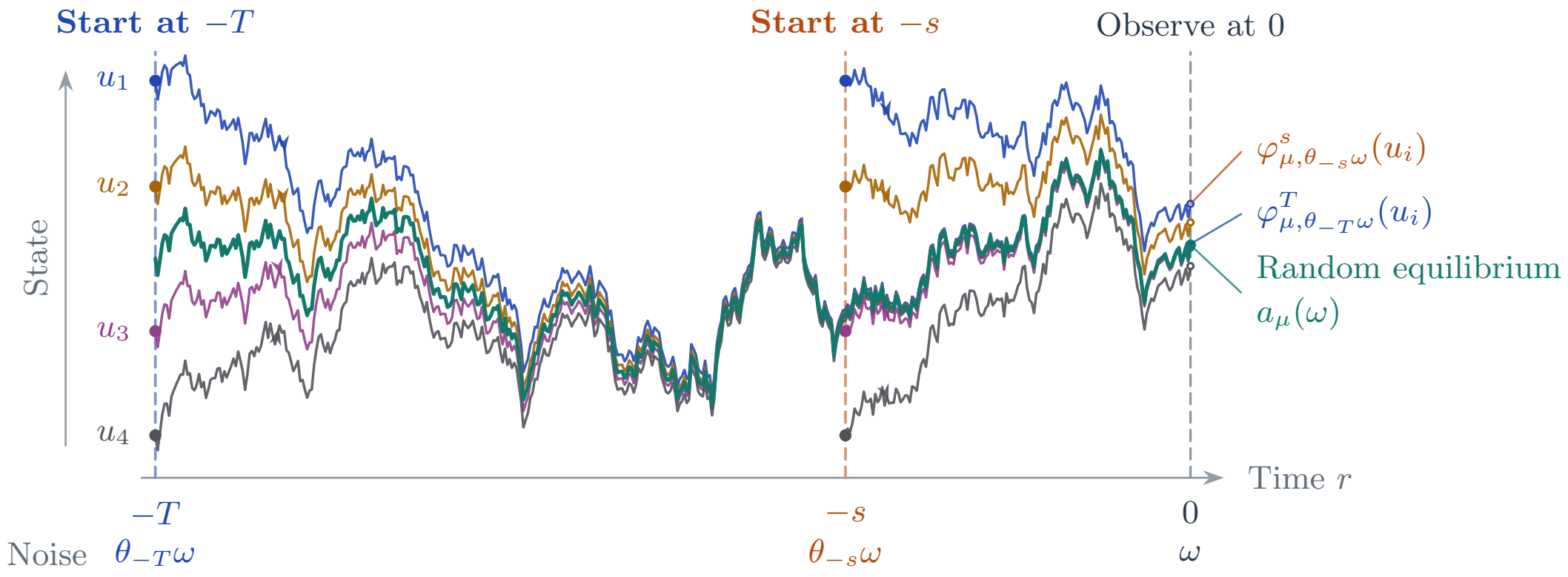}
		\caption{Synchronization under a common noise realization.}
		\label{fig:pathwise-synchronization}
	\end{figure}
	
	\subsubsection{A common pathwise argument}\label{subsubsec:common-pathwise-argument} 
	Fix $\mu_0<0$ and consider $\mu\le\mu_0$.
	We use the gPAM notation below. For the sine--Gordon
	remainder, the corresponding objects carry hats and $d=2$.
	
	\begin{itemize}
		\item \textbf{Time-one derivative and Lipschitz bounds.}
		Theorems~\ref{thm:gPAM-attractor} and~\ref{thm:SG-attractor}
		place each attractor in a convex absorbing ball.
		Propositions~\ref{prop:gPAM-one-step} and~\ref{prop:SG-one-step}
		give, for every $u_0,f,g$ in the corresponding ball,
		\begin{align*}
			\|D_{u_0}\varphi_{\mu,\omega}^{1}\|_{\mathcal L(C(\T^d))}
			&\le L_\mu(\omega),\\
			\|\varphi_{\mu,\omega}^{1}(f)-\varphi_{\mu,\omega}^{1}(g)\|_{C(\T^d)}
			&\le L_\mu(\omega)\|f-g\|_{C(\T^d)},
		\end{align*}
		where
		\[
		L_\mu(\omega)
		:=\exp\!\left[\mu+V(\omega)(1+|\mu|)^\nu\right],
		\qquad
		\nu=
		\begin{cases}
			\frac{1+\kappa}{2}, & \text{for gPAM},\\[2pt]
			\frac{1+\kappa}{2}+\eta, & \text{for the sine--Gordon remainder}.
		\end{cases}
		\]
		In each model, $V$ is nonnegative, integrable, and independent of $\mu$.
		\item \textbf{Singleton attractors and pullback synchronization.}
		The exponent satisfies $\nu<1$ in both models, using
		$\eta<(1-\kappa)/2$ for the sine--Gordon remainder. Thus
		\[
		\mathbb E[\log L_\mu]
		=
		\mu+(1+|\mu|)^\nu\mathbb E[V]<0
		\]
		for all sufficiently negative $\mu$. Theorems~\ref{thm:gPAM-synchronization}
		and~\ref{thm:SG-synchronization} show that, in this regime,
		$\mathcal A_\mu(\omega)=\{a_\mu(\omega)\}$ almost surely and
		the cocycle synchronizes in the pullback sense to the random
		equilibrium $a_\mu$.
	\end{itemize}
	\subsubsection{Application to gPAM}
	We apply the preceding synchronization strategy to gPAM and
	the sine--Gordon remainder. The following proposition
	establishes the \emph{time-one derivative and Lipschitz bounds}
	on the gPAM absorbing ball.
	\begin{proposition}\label{prop:gPAM-one-step}
		Consider the setting of Theorem~\ref{YUiasza} and use 
		the notation introduced in the preliminaries.
		Fix $\delta\in(0,1)$ and $\mu_0<0$, and let
		$B_{\mu_0}$ be the common absorbing ball from
		Theorem~\ref{thm:gPAM-attractor}.
		There exists a nonnegative random variable
		$K_{\mu_0}\in L^1(\Omega)$, independent of
		$\mu\le\mu_0$, such that the following holds on a
		$\theta$-invariant set of full probability.
		For every $\mu\le\mu_0$, the map
		\[
		u_0\longmapsto\varphi_{\mu,\omega}^{1}(u_0)
		\]
		is Fr\'echet differentiable on $C(\T^d)$ and satisfies
		\begin{align}\label{gPAM:one-step-derivative}
			\sup_{u_0\in B_{\mu_0}(\omega)}
			\left\|
			D_{u_0}\varphi_{\mu,\omega}^{1}
			\right\|_{\mathcal L(C(\T^d))}
			\le
			L_\mu(\omega),
		\end{align}
		where
		\[
		L_\mu(\omega)
		:=
		\exp\left[
		\mu+
		K_{\mu_0}(\omega)
		(1+|\mu|)^{\frac{1+\kappa}{2}}
		\right].
		\]
		Consequently, for every $u_1, u_2\in B_{\mu_0}(\omega)$,
		\begin{align}\label{gPAM:one-step-Lipschitz}
			\|\varphi_{\mu,\omega}^{1}(u_2)
			-\varphi_{\mu,\omega}^{1}(u_1)\|_{C(\T^d)}
			\le
			L_\mu(\omega)\|u_2-u_1\|_{C(\T^d)}.
		\end{align}
	\end{proposition}
	\begin{proof}
		See Appendix~\ref{Alexiiii}.
	\end{proof}
	\begin{remark}
		For an explicit choice of $K_{\mu_0}$ in
		Proposition~\ref{prop:gPAM-one-step}, take $s=0$ and $T=1$.
		Set $S_*(\omega):=R_{\mu_0}(\omega)+F_\delta(\omega)$.
		The definition of $A_1$ and \eqref{ASSferg} give the bounds
		\begin{align*}
			\overline A_1(\omega)
			&:=\widetilde M_2(\omega,0,1)
			+\widetilde M_3(\omega,0,1)S_*(\omega)^{\gamma_1-1},\\
			\overline\Lambda(\omega)
			&:=\left(2C+\frac12\right)S_*(\omega)
			+2C R_{\mu_0}(\omega)+2\widetilde M_1(\omega,0,1).
		\end{align*}
		At $s=0$ and $T=1$, substituting
		$\Lambda(u_0,\omega)\le\overline\Lambda(\omega)$ into the
		definition of $\mathfrak M$ following \eqref{Plinearbound} gives
		\[
		\mathfrak M(u_0,\omega)
		\le
		C_1
		\left[1+\|\omega\|_{\overline{O_2^{-1}}}^{2}\right]^2
		\left[
		1+\left([\ \gI\ ]_{\overline{O_1^0}}\right)^2
		+\overline\Lambda(\omega)^2
		\right]
		=:\overline{\mathfrak M}(\omega).
		\]
		Since $1+|\mu|\ge1$, \eqref{delta1-explicit} bounds
		$\delta_1^{-1}/(1+|\mu|)$ by the maximum below.
		Together with \eqref{DerivativeDelta}, this allows the choice
		\[
		K_{\mu_0}(\omega)
		=
		4C_2\overline{\mathfrak M}(\omega)
		\left[
		\max\left\{
		1,\,
		(4\overline A_1(\omega))^{\frac{2}{1-\kappa}},\,
		4\widetilde M_3(\omega,0,1),\,
		(4\overline{\mathfrak M}(\omega))^{\frac{2}{1-\kappa}}
		\right\}
		\right]^{\frac{1+\kappa}{2}}.
		\]
		This expression is bounded by a polynomial in
		$R_{\mu_0}(\omega)$ and $\|\omega\|_{\overline{O_3^{-1}}}$.
		As noted in the proof, any such polynomial is integrable by
		Remark~\ref{rem:local-model-moments} and \eqref{TTEEMM}.
	\end{remark}
	We apply the common pathwise argument (see
	\ref{subsubsec:common-pathwise-argument}) to gPAM, using the
	pullback attractor from Theorem~\ref{thm:gPAM-attractor} and the
	time-one Lipschitz bound from Proposition~\ref{prop:gPAM-one-step}.
	\begin{theorem}\label{thm:gPAM-synchronization}
		Let $K_{\mu_0}$ be as in Proposition~\ref{prop:gPAM-one-step} and set
		\[
		\mu_\ast
		:=
		\sup\left\{
		\mu\le\mu_0:
		\mu+(1+|\mu|)^{(1+\kappa)/2}\mathbb E[K_{\mu_0}]<0
		\right\}.
		\]
		For each $\mu<\mu_\ast$, the pullback attractor $\mathcal A_\mu$
		from Theorem~\ref{thm:gPAM-attractor} is almost surely a singleton
		$\{a_\mu(\omega)\}$, where $a_\mu$ is a random equilibrium of
		$\varphi_\mu$. In particular, for every $D\in\mathcal D(C(\T^d))$,
		\[
		\lim_{t\to\infty}
		\sup_{u\in D(\theta_{-t}\omega)}
		\bigl\|\varphi_{\mu,\theta_{-t}\omega}^{t}(u)-a_\mu(\omega)
		\bigr\|_{C(\T^d)}
		=0
		\quad\mathbb P\text{-a.s.}
		\]
	\end{theorem}
	\begin{proof}
		Fix $\mu<\mu_\ast$. By Proposition~\ref{prop:gPAM-one-step},
		$\log L_\mu\in L^1(\Omega)$. Since
		$x\mapsto x/(1+x)^{(1+\kappa)/2}$ is strictly increasing on
		$[0,\infty)$, the definition of $\mu_\ast$ gives
		\[
		\mathbb E[\log L_\mu]
		=
		\mu+(1+|\mu|)^{(1+\kappa)/2}\mathbb E[K_{\mu_0}]
		<0.
		\]
		By Theorem~\ref{thm:gPAM-attractor}, almost surely for every $j\ge1$,
		the attractor $\mathcal A_\mu(\theta_{-j}\omega)$ lies in
		$B_{\mu_0}(\theta_{-j}\omega)$, and invariance gives
		\[
		\mathcal A_\mu(\theta_{-(j-1)}\omega)
		=
		\varphi_{\mu,\theta_{-j}\omega}^{1}
		\bigl(\mathcal A_\mu(\theta_{-j}\omega)\bigr).
		\]
		Applying \eqref{gPAM:one-step-Lipschitz} at each step gives, for $n\ge1$,
		\begin{align*}
			\operatorname{diam}_{C(\T^d)}\mathcal A_\mu(\omega)
			&\le
			\left(\prod_{j=1}^{n}L_\mu(\theta_{-j}\omega)\right)
			\operatorname{diam}_{C(\T^d)}\mathcal A_\mu(\theta_{-n}\omega)\\
			&\le
			2R_{\mu_0}(\theta_{-n}\omega)
			\prod_{j=1}^{n}L_\mu(\theta_{-j}\omega).
		\end{align*}
		Since $\theta_{-1}$ is ergodic by Proposition~\ref{YHJs},
		Birkhoff's ergodic theorem gives
		\[
		\frac1n\sum_{j=1}^{n}\log L_\mu(\theta_{-j}\omega)
		\longrightarrow \mathbb E[\log L_\mu]<0
		\qquad \mathbb P\text{-a.s.}
		\]
		The product therefore decays exponentially. By Theorem~\ref{thm:gPAM-attractor}, the radius $R_{\mu_0}$ is tempered.
		Hence the right-hand side of the diameter bound tends to zero
		almost surely.
		The unique point $a_\mu(\omega)$ of the random compact attractor
		defines a random equilibrium by invariance. Pullback attraction of each $D\in\mathcal D(C(\T^d))$ gives
		the stated convergence.
	\end{proof}
	\begin{remark}\label{UAJSuxas}
		In the setting of Theorem~\ref{thm:gPAM-synchronization}, fix
		$\mu<\mu_\ast$ and $D\in\mathcal D(C(\T^d))$. With
		$a_0=e^{\mu_0/(1+\delta)}\in(0,1)$ as in
		Theorem~\ref{thm:gPAM-attractor}, set for $t>0$
		\[
		d_t:=1\vee\sup_{u\in D(\theta_{-t}\omega)}\|u\|_{C(\T^d)},
		\qquad
		k_t:=\left\lfloor t-\frac{\log d_t}{|\log a_0|}\right\rfloor.
		\]
		Temperedness gives $k_t/t\to1$. For large $t$ and every integer
		$0\le j\le k_t$, we have $a_0^{t-j}d_t\le1$. Thus
		\eqref{gPAM:pullback-estimate} at $\theta_{-j}\omega$ places the
		trajectories from $D(\theta_{-t}\omega)$ in
		$B_{\mu_0}(\theta_{-j}\omega)$ at time $-j$. The equilibrium lies
		in the same balls, so iterating \eqref{gPAM:one-step-Lipschitz} gives
		\[
		\sup_{u\in D(\theta_{-t}\omega)}
		\bigl\|\varphi_{\mu,\theta_{-t}\omega}^{t}(u)-a_\mu(\omega)\bigr\|_{C(\T^d)}
		\le 2R_{\mu_0}(\theta_{-k_t}\omega)
		\prod_{j=1}^{k_t}L_\mu(\theta_{-j}\omega).
		\]
		By Birkhoff's theorem, temperedness of $R_{\mu_0}$, and $k_t/t\to1$,
		\[
		\limsup_{t\to\infty}\frac1t\log
		\left(
		\sup_{u\in D(\theta_{-t}\omega)}
		\bigl\|\varphi_{\mu,\theta_{-t}\omega}^{t}(u)-a_\mu(\omega)\bigr\|_{C(\T^d)}
		\right)
		\le \mathbb E[\log L_\mu]<0
		\qquad \mathbb P\text{-a.s.}
		\]
	\end{remark}
	\subsubsection{Application to the sine--Gordon model}
	For the sine--Gordon remainder cocycle on $C(\T^2)$, we use the
	same pathwise argument as for gPAM. We first establish the analogue
	of Proposition~\ref{prop:gPAM-one-step}, which bounds the derivative
	and Lipschitz constant of the time-one map on the absorbing ball.
	The short-time estimates account for the additive forcing $\mu P+\mathfrak R$
	and the factor $(1+|\mu|)^{\eta/2}$ in the absorbing radius. The
	synchronization theorem uses these bounds to show that the pullback
	attractor consists of a single random equilibrium for sufficiently
	negative $\mu$.
	\begin{proposition}\label{prop:SG-one-step}
		Consider the sine--Gordon remainder cocycle in the setting of
		Theorem~\ref{thm:SG-attractor}. Fix $\mu_0<0$ and
		\[
		0<\eta<\min\left\{\frac{1-\kappa}{2},\,2-\gamma_1\right\}.
		\]
		For each $\mu\le\mu_0$, let $\widehat B_{\mu_0,\mu}(\hat\omega)$
		denote the absorbing ball in $C(\T^2)$ of radius
		$(1+|\mu|)^{\eta/2}\widehat R_{\mu_0}(\hat\omega)$.
		There exists a nonnegative random variable
		$\widehat K_{\mu_0}\in L^1(\widehat\Omega)$ such that, on a
		$\widehat\theta$-invariant set of full probability, the following
		holds for every $\mu\le\mu_0$. The map
		\[
		u_0\longmapsto\widehat\varphi_{\mu,\hat\omega}^{1}(u_0)
		\]
		is Fr\'echet differentiable on $C(\T^2)$ and satisfies
		\begin{align}\label{SG:one-step-derivative}
			\sup_{u_0\in\widehat B_{\mu_0,\mu}(\hat\omega)}
			\left\|
			D_{u_0}\widehat\varphi_{\mu,\hat\omega}^{1}
			\right\|_{\mathcal L(C(\T^2))}
			\le \widehat L_\mu(\hat\omega),
		\end{align}
		where
		\[
		\widehat L_\mu(\hat\omega)
		:=
		\exp\left[
		\mu+
		\widehat K_{\mu_0}(\hat\omega)
		(1+|\mu|)^{\frac{1+\kappa}{2}+\eta}
		\right].
		\]
		Consequently, for every $u_1,u_2\in\widehat B_{\mu_0,\mu}(\hat\omega)$,
		\begin{align}\label{SG:one-step-Lipschitz}
			\|\widehat\varphi_{\mu,\hat\omega}^{1}(u_2)
			-\widehat\varphi_{\mu,\hat\omega}^{1}(u_1)\|_{C(\T^2)}
			\le \widehat L_\mu(\hat\omega)\|u_2-u_1\|_{C(\T^2)}.
		\end{align}
	\end{proposition}
	\begin{proof}
		See Appendix~\ref{Alexiii}.
	\end{proof}
	We prove pullback synchronization for the sine--Gordon remainder
	by an argument analogous to the one used for
	Theorem~\ref{thm:gPAM-synchronization}. The time-one Lipschitz bound
	in Proposition~\ref{prop:SG-one-step}, applied on the absorbing ball,
	yields a singleton pullback attractor for sufficiently negative $\mu$.
	\begin{theorem}\label{thm:SG-synchronization}
		Let $\widehat K_{\mu_0}$ be as in
		Proposition~\ref{prop:SG-one-step} and set
		\[
		\widehat\mu_\ast
		:=
		\sup\left\{
		\mu\le\mu_0:
		\mu+(1+|\mu|)^{(1+\kappa)/2+\eta}
		\mathbb E_{\widehat{\mathbb P}}[\widehat K_{\mu_0}]<0
		\right\}.
		\]
		For each $\mu<\widehat\mu_\ast$, the pullback attractor
		$\widehat{\mathcal A}_\mu$ from Theorem~\ref{thm:SG-attractor}
		is almost surely a singleton $\{\widehat a_\mu(\hat\omega)\}$,
		where $\widehat a_\mu$ is a random equilibrium of
		$\widehat\varphi_\mu$. In particular, for every
		$D\in\mathcal D(C(\T^2))$,
		\[
		\lim_{t\to\infty}
		\sup_{u\in D(\widehat\theta_{-t}\hat\omega)}
		\bigl\|
		\widehat\varphi_{\mu,\widehat\theta_{-t}\hat\omega}^{t}(u)
		-\widehat a_\mu(\hat\omega)
		\bigr\|_{C(\T^2)}
		=0
		\qquad \widehat{\mathbb P}\text{-a.s.}
		\]
	\end{theorem}
	
	\begin{proof}
		By Proposition~\ref{prop:SG-one-step},
		$\log\widehat L_\mu\in L^1(\widehat\Omega)$ for
		$\mu\le\mu_0$. Since $(1+\kappa)/2+\eta<1$,
		the ratio $|\mu|/(1+|\mu|)^{(1+\kappa)/2+\eta}$
		increases strictly to infinity as $\mu$ decreases to $-\infty$.
		The set defining $\widehat\mu_\ast$ is therefore nonempty, and
		for every $\mu<\widehat\mu_\ast$ we have
		\[
		\mathbb E_{\widehat{\mathbb P}}[\log\widehat L_\mu]
		=
		\mu+(1+|\mu|)^{(1+\kappa)/2+\eta}
		\mathbb E_{\widehat{\mathbb P}}[\widehat K_{\mu_0}]
		<0.
		\]
		Fix such a $\mu$. By Theorem~\ref{thm:SG-attractor}, the
		attractor lies in $\widehat B_{\mu_0,\mu}$, whose
		radius $(1+|\mu|)^{\eta/2}\widehat R_{\mu_0}$ is
		tempered. The proof of Theorem~\ref{thm:gPAM-synchronization}
		applies using \eqref{SG:one-step-Lipschitz} and the ergodic shift
		$\widehat\theta_{-1}$ from Proposition~\ref{prop:SG-mds}.
	\end{proof}
	\begin{remark}
		In the setting of Theorem~\ref{thm:SG-synchronization}, fix
		$\mu<\widehat\mu_\ast$ and $D\in\mathcal D(C(\T^2))$.
		The argument of Remark~\ref{UAJSuxas}, using
		\eqref{SG:pullback-estimate} and \eqref{SG:one-step-Lipschitz}, gives
		\begin{align*}
			&\limsup_{t\to\infty}\frac1t\log\left(
			\sup_{u\in D(\widehat\theta_{-t}\hat\omega)}
			\bigl\|
			\widehat\varphi_{\mu,\widehat\theta_{-t}\hat\omega}^{t}(u)
			-\widehat a_\mu(\hat\omega)
			\bigr\|_{C(\T^2)}
			\right)\\
			&\qquad\le
			\mathbb E_{\widehat{\mathbb P}}[\log\widehat L_\mu]<0
			\qquad \widehat{\mathbb P}\text{-a.s.}
		\end{align*}
	\end{remark}
	
	\subsubsection{gPAM with $H=\frac12$}
	The pathwise argument in Theorem~\ref{thm:gPAM-synchronization}
	establishes pullback synchronization for sufficiently negative $\mu$.
	When $H=\frac12$, we use the It\^o formulation to establish
	synchronization for every $\mu<0$. We first identify the
	renormalized gPAM solution with the mild It\^o solution.
	\begin{lemma}\label{lem:gPAM-Ito}
		Suppose that $H=\frac12$ and $\Sigma\in C_b^3(\mathbb R,\mathbb R)$.
		On the probability space carrying the isonormal Gaussian process
		$W^{1/2,Q}$, let $W^Q$ be the associated two-sided cylindrical
		Wiener process with spatial covariance $Q$, and let $\mathcal Z$
		be the random model constructed from this noise in
		Proposition~\ref{IKaszx}.
		Fix $s\in\mathbb R$, $\mu\le0$, and $u_0\in C(\mathbb T^d)$.
		Then the reconstructed process
		\[
		u(t):=\varphi_{\mu,\theta_s\mathcal Z}^{\,t-s}(u_0),
		\qquad t\ge s,
		\]
		coincides with the unique $L^2(\mathbb T^d)$-valued mild
		It\^o solution of
		\[
		\mathrm du(t)
		=\bigl(\Delta u(t)+\mu u(t)\bigr)\,\mathrm dt
		+\Sigma(u(t))\,\mathrm dW_t^Q,
		\qquad u(s)=u_0,
		\]
		for all $t\ge s$ on a single event of full probability
		that may depend on $s,\mu,u_0$.
	\end{lemma}
	\begin{proof}
		See Appendix~\ref{Alexiii5}.
	\end{proof}
	We now use the It\^o identification in
	Lemma~\ref{lem:gPAM-Ito} to establish synchronization for
	every negative drift in the white-in-time case.
	
	\begin{theorem}\label{thm:SG-synchronization,ITO}
		Consider the setting of Theorem~\ref{YUiasza} and suppose
		that $H=\frac12$. 
		For each $\mu<0$, the random pullback attractor
		$\mathcal A_\mu$ from Theorem~\ref{thm:gPAM-attractor}
		is almost surely a singleton
		\[
		\mathcal A_\mu(\omega)=\{a_\mu(\omega)\},
		\]
		where $a_\mu$ is a tempered random equilibrium of
		$\varphi_\mu$.
		In particular, for every
		$D\in\mathcal D(C(\mathbb T^d))$,
		\[
		\lim_{t\to\infty}
		\sup_{u_0\in D(\theta_{-t}\omega)}
		\left\|
		\varphi_{\mu,\theta_{-t}\omega}^{t}(u_0)
		-a_\mu(\omega)
		\right\|_{C(\mathbb T^d)}
		=0
		\qquad \mathbb P\text{-a.s.}
		\]
	\end{theorem}
	\begin{proof}
		Fix $\mu<0$, and let $\mathcal A_\mu$ be the attractor from
		Theorem~\ref{thm:gPAM-attractor}.
		
		\noindent\textbf{Step 1. Comparison and It\^o identification.}\label{SS1}
		For $\epsilon>0$, consider the smooth renormalized equation
		\[
		\begin{cases}
			(\partial_t-\Delta)u_\epsilon
			=\mu u_\epsilon
			+\Sigma(u_\epsilon)\xi^{1/2,Q,\epsilon}
			-C_\epsilon\Sigma'(u_\epsilon)\Sigma(u_\epsilon),\\
			u_\epsilon(0,\cdot)=u_0.
		\end{cases}
		\]
		The comparison principle holds for this equation.
		By Proposition~\ref{IKaszx}, we can choose a subsequence
		of the smooth models converging almost surely on every
		compact set. Stability of the pathwise solution map then
		preserves comparison for each limiting model. Thus, on
		this common event of full probability, independently of
		the initial condition,
		\[
		\varphi_{\mu,\omega}^{t}(-R)
		\le \varphi_{\mu,\omega}^{t}(u_0)
		\le \varphi_{\mu,\omega}^{t}(R)
		\]
		for every $t\ge0$, $R\in\mathbb N$, and
		$\|u_0\|_{C(\mathbb T^d)}\le R$. 
		Set
		\[
		u_R^\pm(t,\omega):=\varphi_{\mu,\omega}^{t}(\pm R).
		\]
		Apply Lemma~\ref{lem:gPAM-Ito} with $s=0$ to the countably
		many deterministic initial conditions $\pm R$.
		Intersecting their full-probability events identifies all
		these processes with the corresponding mild It\^o solutions,
		simultaneously for every $R\in\mathbb N$ and $t\ge0$.
		
		\noindent\textbf{Step 2. Decay of the expected gap.}\label{SS2}
		Define
		\[
		G_R(t,\omega):=
		\int_{\mathbb T^d}
		\bigl[u_R^+(t,\omega,x)-u_R^-(t,\omega,x)\bigr]\,\mathrm dx
		\ge0.
		\]
		Applying \eqref{eq:gPAM-weak-Ito} to $u_R^\pm$ with
		$\eta=\mathbf1$, subtracting the two identities, and using
		the integrating factor $e^{-\mu t}$ gives
		\begin{align}\label{THAsca}
			\begin{split}
				G_R(t)
				&=2R|\mathbb T^d|e^{\mu t}\\
				&\quad+
				W^{1/2,Q}\!\left(
				\mathbf1_{(0,t]}(r)e^{\mu(t-r)}
				\bigl[\Sigma(u_R^+(r))-\Sigma(u_R^-(r))\bigr]
				\right).
			\end{split}
		\end{align}
		Since $Q$ and $\Sigma$ are bounded, the scalar It\^o
		integral is square integrable and has zero expectation.
		Taking expectations in \eqref{THAsca} therefore gives
		\[
		\mathbb E G_R(t)=2R|\mathbb T^d|e^{\mu t}.
		\]
		
		\noindent\textbf{Step 3. Collapse of the attractor.}\label{SS3} Define the measurable random variables
		\[
		K_\mu(\omega):=
		\sup_{u,v\in\mathcal A_\mu(\omega)}
		\|u-v\|_{L^1(\mathbb T^d)},
		\qquad
		\rho_\mu(\omega):=
		\sup_{u\in\mathcal A_\mu(\omega)}
		\|u\|_{C(\mathbb T^d)}.
		\]
		Compactness gives $\rho_\mu<\infty$ almost surely.
		Work on a common event of full probability where the
		comparison property from \hyperref[SS1]{Step~1} and strict invariance
		of $\mathcal A_\mu$ hold.
		On $\{\rho_\mu\le R\}$, every element of
		$\mathcal A_\mu(\omega)$ lies between $-R$ and $R$.
		By strict invariance, every
		$v\in\mathcal A_\mu(\theta_n\omega)$ can be written as
		$v=\varphi_{\mu,\omega}^{n}(u)$ for some
		$u\in\mathcal A_\mu(\omega)$.
		On $\{\rho_\mu\le R\}$, this initial condition satisfies
		$-R\le u\le R$. Comparison from \hyperref[SS1]{Step~1}
		therefore gives
		\[
		u_R^-(n,\omega)
		\le v=\varphi_{\mu,\omega}^{n}(u)
		\le u_R^+(n,\omega)
		\]
		pointwise on $\mathbb T^d$.
		Hence
		\[
		K_\mu(\theta_n\omega)\le G_R(n,\omega)
		\quad\text{on }\{\rho_\mu\le R\},
		\qquad n,R\in\mathbb N.
		\]
		Since $\theta_n$ preserves $\mathbb P$, \hyperref[SS2]{Step~2}  gives
		\[
		\begin{aligned}
			\mathbb E[K_\mu\wedge1]
			&=\mathbb E[(K_\mu\circ\theta_n)\wedge1]\\
			&\le \mathbb P(\rho_\mu>R)+\mathbb E G_R(n)\\
			&=\mathbb P(\rho_\mu>R)
			+2R|\mathbb T^d|e^{\mu n}.
		\end{aligned}
		\]
		First let $n\to\infty$, and then let $R\to\infty$ through
		the integers. We obtain $\mathbb E[K_\mu\wedge1]=0$,
		hence $K_\mu=0$ almost surely.
		Since the attractor is nonempty and its elements are continuous,
		it follows that
		\[
		\mathcal A_\mu(\omega)=\{a_\mu(\omega)\}
		\qquad\mathbb P\text{-a.s.}
		\]
		for a measurable random point $a_\mu$.
		Strict invariance gives the random-equilibrium property.
		Temperedness and the claimed pullback convergence in
		$C(\mathbb T^d)$ follow from
		Theorem~\ref{thm:gPAM-attractor}.
	\end{proof}
	\appendix
	\section{Auxiliary Lemmas}
	In this part, we state several technical lemmas that are used in the main text.
	\begin{lemma}\label{Ikaszxeasaa}
		Let \(H\in(\frac{1}{3},1)\) and let
		\(\psi\in C_c^1(\mathbb R\times\mathbb R^d)\).
		Then, for \(p,q\in\mathbb R^d\) with \(q\neq0\),
		\begin{align}
			\begin{split}
				&\int_{\mathbb R^2}
				|\sigma|^{1-2H}|\tau|^{1-2H}
				\left|
				\mathscr F(\psi)(\sigma,p+q)
				-\mathscr F(\psi)(\sigma,p)
				\right|^2
				\frac{1}{\tau^2+|q|^4} \,\mathrm{d}\tau\,\mathrm{d}\sigma 
				\\
				&\qquad\lesssim
				\begin{cases}
					\displaystyle
					\int_{0}^{1}\frac{|q|^{2-4H}}{(1+|p+\theta q|^2)^{\frac{1+2H}{2}}}\mathrm{d}\theta,
					& H\in (\frac{1}{3},\frac{1}{2}),
					\\[3mm]
					\displaystyle
					\int_{0}^{1}\frac{|q|^{2-4H}}{(1+|p+\theta q|^2)}\mathrm{d}\theta,
					&H\in [\frac{1}{2},1)
				\end{cases}
			\end{split}
		\end{align}
		where the implicit constant depends only on \(H\), \(d\),
		\(\|\psi\|_{C^1}\), and a fixed compact set containing
		\(\operatorname{supp}\psi\), and is independent of \(p\) and \(q\).
	\end{lemma}
	
	\begin{proof}
		Since the spatial increment is independent of \(\tau\), we first write
		
		\begin{align}\label{YUI0}
			\begin{split}
				&\int_{\mathbb R^2}
				|\sigma|^{1-2H}|\tau|^{1-2H}
				\left|
				\mathscr F(\psi)(\sigma,p+q)
				-\mathscr F(\psi)(\sigma,p)
				\right|^2
				\frac{1}{\tau^2+|q|^4} \,\mathrm{d}\tau\,\mathrm{d}\sigma 
				\\
				&\quad=
				\left(
				\int_{\mathbb R}
				\frac{|\tau|^{1-2H}}{\tau^2+|q|^4}\,\mathrm{d}\tau
				\right)
				\left(
				\int_{\mathbb R}
				|\sigma|^{1-2H}
				\left|
				\mathscr F(\psi)(\sigma,p+q)
				-\mathscr F(\psi)(\sigma,p)
				\right|^2\mathrm{d}\sigma
				\right).
			\end{split}
		\end{align}
		By the change of variables \(\tau=|q|^2r\),
		
		$$
		\int_{\mathbb R}
		\frac{|\tau|^{1-2H}}{\tau^2+|q|^4}\,\mathrm{d}\tau
		=
		C_H|q|^{-4H}.
		$$
		By the fundamental theorem of calculus,
		$$
		\mathscr F(\psi)(\sigma,p+q)
		-\mathscr F(\psi)(\sigma,p)
		=
		\int_0^1
		q\cdot\nabla_\xi\mathscr F(\psi)
		(\sigma,p+\theta q)\,\mathrm{d}\theta.
		$$
		Therefore,
		\begin{align}\label{YU11}
			\begin{split}
				&\int_{\mathbb R}
				|\sigma|^{1-2H}
				\left|
				\mathscr F(\psi)(\sigma,p+q)
				-\mathscr F(\psi)(\sigma,p)
				\right|^2\mathrm{d}\sigma
				\\
				&\qquad\lesssim
				|q|^2
				\int_0^1
				\int_{\mathbb R}
				|\sigma|^{1-2H}
				\left|
				\nabla_\xi\mathscr F(\psi)
				(\sigma,p+\theta q)
				\right|^2
				\mathrm{d}\sigma\,\mathrm{d}\theta.
			\end{split}
		\end{align}
		Since \(\psi\in C_c^1\), by Plancherel's theorem,  and interpolation, for $H\in\left(\frac13,\frac12\right)$,
		\begin{align}\label{YUI}
			\begin{split}
				&\int_{\mathbb R}
				|\sigma|^{1-2H}
				\left|
				\nabla_\xi\mathscr F(\psi)
				(\sigma,p+\theta q)
				\right|^2
				\mathrm{d}\sigma
				\\&
				\leq
				\left(
				\int_{\mathbb R}\left|
				\nabla_\xi\mathscr F(\psi)
				(\sigma,p+\theta q)
				\right|^2\,\mathrm d\sigma
				\right)^{\frac{1}{2}+H}
				\left(
				\int_{\mathbb R}|\sigma|^2\left|
				\nabla_\xi\mathscr F(\psi)
				(\sigma,p+\theta q)
				\right|^2\,\mathrm d\sigma
				\right)^{\frac{1}{2}-H}\\& \lesssim
				\frac{1}{(1+|p+\theta q|^2)^{\frac{1+2H}{2}}}.
			\end{split}
		\end{align}
		On the other hand, for $H\in\left[\frac12,1\right)$, 
		\begin{align}\label{YUI2}
			\begin{split}
				&  \int_{\mathbb R}
				|\sigma|^{1-2H}
				\left|
				\nabla_\xi \mathscr F(\psi)(\sigma,p+\theta q)
				\right|^2
				\,\mathrm d\sigma\\&=\int_{|\sigma|<1}
				|\sigma|^{1-2H}
				\left|
				\nabla_\xi \mathscr F(\psi)(\sigma,p+\theta q)
				\right|^2
				\,\mathrm d\sigma+\int_{|\sigma|\geq 1}
				|\sigma|^{1-2H}
				\left|
				\nabla_\xi \mathscr F(\psi)(\sigma,p+\theta q)
				\right|^2
				\,\mathrm d\sigma
				\lesssim
				\frac{1}{1+|p+\theta q|^2}.
			\end{split}
		\end{align}
		The claim now follows from \eqref{YUI0}--\eqref{YUI2}.
	\end{proof}
	\begin{lemma}\label{lem:Ij-estimate}
		Let \(H\in(\frac13,1)\) and
		\(\psi\in C_c^1(\mathbb R\times\mathbb R^d)\). Write \(\mathscr F_x\) and \(\mathscr F_t\) for the partial
		Fourier transforms in space and time, respectively.
		For \(q\in\mathbb R^d\), define
		\[
		h_q(t):=\mathscr F_x(\psi)(t,q),
		\]
		and
		\[
		I_q(H)
		:=
		\int_{\mathbb R}\int_{\mathbb R}
		|\sigma|^{1-2H}|\tau|^{-1-2H}
		\left|
		\mathscr F(\psi)(\tau+\sigma,q)
		-\mathscr F(\psi)(\sigma,q)
		\right|^2
		\,\mathrm d\tau\,\mathrm d\sigma.
		\]
		Then
		\[
		I_q(H)
		\lesssim
		\begin{cases}
			\displaystyle
			\|h_q\|_{L^2(\mathbb R)}^2
			+
			\|h_q\|_{L^2(\mathbb R)}^{1+2H}
			\|h_q'\|_{L^2(\mathbb R)}^{1-2H},
			& H\in\left(\frac13,\frac12\right),
			\\[3mm]
			\displaystyle
			\|h_q\|_{L^2(\mathbb R)}^2,
			& H\in\left[\frac12,1\right).
		\end{cases}
		\]
		The implicit constant depends only on \(H\) and on a choice of
		\(T>0\) such that \(\psi(t,\cdot)=0\) for \(|t|>T\), and is
		independent of \(q\).
	\end{lemma}
	\begin{proof}
		We only sketch the argument.
		For fixed $\tau$, write
		\[
		g_{\tau,q}(\sigma)
		:=
		\mathscr F(\psi)(\sigma+\tau,q)-\mathscr F(\psi)(\sigma,q).
		\]
		If $H\in\left(\frac13,\frac12\right)$, then $1-2H\in(0,1)$, and interpolation yields
		\[
		\int_{\mathbb R}
		|\sigma|^{1-2H}|g_{\tau,q}(\sigma)|^2\,\mathrm d\sigma
		\lesssim
		\|g_{\tau,q}\|_{L^2(\R)}^{1+2H}
		\|\sigma g_{\tau,q}\|_{L^2(\R)}^{1-2H}.
		\]
		By definition,
		\[
		g_{\tau,q}(\sigma)
		=
		\mathscr F_t\big((e^{-i\tau t}-1)h_q\big)(\sigma),
		\]
		and therefore by Plancherel
		\[
		\|g_{\tau,q}\|_{L^2(\R)}
		\lesssim
		\min\{1,|\tau|\}\|h_q\|_{L^2(\R)},
		\]
		whereas
		\[
		\|\sigma g_{\tau,q}\|_{L^2(\R)}
		\lesssim
		|\tau|\|h_q\|_{L^2(\R)}
		+
		\min\{1,|\tau|\}\|h_q'\|_{L^2(\R)}.
		\]
		Splitting the $\tau$-integration into $|\tau|\leq 1$ and $|\tau|>1$ then gives
		\[
		I_q(H)
		\lesssim
		\|h_q\|_{L^2(\R)}^2
		+
		\|h_q\|_{L^2(\R)}^{1+2H}
		\|h_q'\|_{L^2(\R)}^{1-2H}.
		\]
		If \(H\in[\frac12,1)\), the weight \(|\sigma|^{1-2H}\)
		is locally integrable and bounded by \(1\) for \(|\sigma|\geq1\).
		Using the compact time support of \(h_q\) and Bernstein’s inequality, we obtain
		\[
		I_q(H)\lesssim \|h_q\|_{L^2(\mathbb R)}^2.
		\]
		This proves the claim.
	\end{proof}
	\begin{corollary}\label{cor:Ij-decay}
		Under the setting of Lemma~\ref{lem:Ij-estimate}, we have
		\[
		I_q(H)
		\lesssim
		\begin{cases}
			(1+|q|)^{-(1+2H)},
			& H\in(\frac13,\frac12),
			\\[2mm]
			(1+|q|)^{-2},
			& H\in[\frac12,1).
		\end{cases}
		\]
		The implicit constant depends only on \(H\), \(d\),
		\(\|\psi\|_{C^1}\), and a fixed compact set containing
		\(\operatorname{supp}\psi\), and is independent of \(q\).
	\end{corollary}
	
	\begin{proof}
		Since \(\psi\in C_c^1(\mathbb R\times\mathbb R^d)\),
		integration by parts in the spatial variable gives
		\[
		\|h_q\|_{L^2(\mathbb R)}\lesssim (1+|q|)^{-1},
		\]
		while
		\[
		\|h_q'\|_{L^2(\mathbb R)}\lesssim 1.
		\]
		The assertion therefore follows directly from
		Lemma~\ref{lem:Ij-estimate}.
	\end{proof}
	\begin{lemma}\label{TEasH}
		Let \(H\in(1/3,1)\), set \(a=\min\{1+2H,2\}\), and assume
		\[
		\frac{d-a}{2}<\beta<\frac d2,
		\qquad
		\overline{\kappa}=1-2H+\frac d2-\beta\in(0,1/3).
		\]
		Suppose that, uniformly in \(j\in\mathbb Z^d\), \(0\le q_j\lesssim (1+|j|^2)^{-\beta}\).
		Then, uniformly in \(l\in(0,1]\),
		\[
		l^{2(4H-2)}
		\sum_{j\in\mathbb Z^d}\frac{q_j}{(1+l|j|)^a}
		\lesssim
		l^{-4\overline{\kappa}+d-2\beta}\leq l^{-4\overline{\kappa}}.
		\]
	\end{lemma}
	
	\begin{proof}
		Put \(N=l^{-1}\) and \(\alpha=d-2\beta\in(0,a)\).
		Splitting the sum at \(|j|=N\), elementary lattice estimates give
		\[
		\begin{aligned}
			\sum_j\frac{q_j}{(1+|j|/N)^a}
			&\lesssim
			\sum_{|j|\le N} (1+|j|^2)^{-\beta}
			+N^a\sum_{|j|>N}|j|^{-2\beta-a}\\
			&\lesssim N^\alpha,
		\end{aligned}
		\]
		where the tail converges because \(2\beta+a>d\).
		Multiplying by \(l^{2(4H-2)}\) yields
		\[
		l^{2(4H-2)}N^\alpha
		=l^{-4\overline{\kappa}+d-2\beta}.
		\]
	\end{proof}
	\begin{lemma}\label{TEH}
		Let \(H\in(1/3,1)\) and suppose that, uniformly in \(j\in\mathbb Z^d\), \(0\le q_j\lesssim (1+|j|^2)^{-\beta}\), where
		\[
		\beta<\frac d2,
		\qquad
		\overline{\kappa}=1-2H+\frac d2-\beta\in(0,1/3).
		\]
		Suppose additionally that
		\[
		\beta>
		\begin{cases}
			\max\left\{\frac14,\frac34-H\right\},& d=1,\\[2mm]
			\frac{d-1}{2},& d\ge2.
		\end{cases}
		\]
		Set \(a=\min\{1+2H,2\}\). Then, uniformly in \(l\in(0,1]\),
		\begin{align}\label{Z111}
			\begin{split}
				&l^{2(4H-2)}
				\sum_{j,k\in\mathbb Z^d}
				\frac{q_jq_k}{(1+l|j+k|)^a}\\
				&\quad+
				l^{4H-2}
				\sum_{\substack{j,k\in\mathbb Z^d\\ k\ne0}}
				q_jq_k|k|^{2-4H}
				\int_0^1
				(1+|l(j+\theta k)|^2)^{-a/2}\,\mathrm d\theta
				\lesssim l^{-4\overline{\kappa}}. 
			\end{split}
		\end{align}
	\end{lemma}
	\begin{proof}
		Put \(N=l^{-1}\), \(\alpha=d-2\beta\), \(\eta=4H-2\),
		\(b=2\beta=d-\alpha\), and \(w_j=(1+|j|^2)^{-\beta}\).
		The assumptions imply
		\[
		0<\alpha<d/2,\qquad 2\alpha<a,\qquad
		a-\alpha>1\ \text{if }d\ge2,\qquad
		0<\alpha-\eta<\delta,
		\quad
		\delta=
		\begin{cases}
			1-\alpha,&d=1,\\
			1,&d\ge2.
		\end{cases}
		\]
		It is straightforward to see that
		\[
		\sum_{j\in\mathbb Z^d} w_j w_{n-j}
		\lesssim (1+|n|^2)^{\frac d2-2\beta},
		\]
		and so, splitting the sum at radius \(N\) and using \(0<2\alpha<a\),
		\begin{align}\label{xx1}
			\begin{split}
				l^{2(4H-2)}
				\sum_{j,k\in\mathbb Z^d}
				\frac{q_jq_k}{(1+l|j+k|)^a}
				&\lesssim
				l^{2\eta}\sum_{n\in\mathbb Z^d}
				\frac{(1+|n|^2)^{\frac d2-2\beta}}{(1+|n|/N)^a}\\
				&\lesssim l^{2\eta}N^{2\alpha}
				=l^{2\eta-2\alpha}
				=l^{-4\overline{\kappa}}.
			\end{split}
		\end{align}
		We now estimate the second term,
		\begin{align}
			\begin{split}
				&l^{4H-2}
				\sum_{\substack{j,k\in\mathbb Z^d\\ k\ne0}}
				q_jq_k|k|^{2-4H}
				\int_0^1
				(1+|l(j+\theta k)|^2)^{-a/2}\,\mathrm d\theta\\&=l^{\eta}\sum_{\substack{k\in\mathbb Z^d\\ k\ne0}}q_k |k|^{-\eta}\sum_{j \in \mathbb Z^d}q_j\int_0^1
				(1+|l(j+\theta k)|^2)^{-a/2}\,\mathrm d\theta.    
			\end{split}
		\end{align}
		For \(d=1\), set \(r=1-\alpha\); for \(d\ge2\), fix
		\(r\in(1,a-\alpha)\). Comparison with an integral and a
		decomposition near \(0\), near \(-u/N\), and away from both
		give, uniformly in \(u\in\mathbb R^d\) and \(N\ge1\),
		\[
		\begin{aligned}
			&\sum_{j\in\mathbb Z^d}w_j
			\left(1+\left|\frac{j+u}{N}\right|^2\right)^{-a/2}
			\lesssim   \int_{\mathbb R^d}
			|y|^{-b}
			\left(1+\left|\frac{y+u}{N}\right|^2\right)^{-a/2}\,\mathrm dy\\ & =
			N^\alpha\int_{\mathbb R^d}
			|x|^{-b}
			\left(1+\left|x+\frac{u}{N}\right|^2\right)^{-a/2}\,\mathrm dx\lesssim
			N^\alpha
			\left(1+\frac{|u|^2}{N^2}\right)^{-r/2}.
		\end{aligned}
		\]
		Integrating this estimate with \(u=\theta k\) over
		\(\theta\in[0,1]\), we obtain
		\[
		\begin{aligned}
			&\sum_{j \in \mathbb Z^d}q_j\int_0^1
			(1+|l(j+\theta k)|^2)^{-a/2}\,\mathrm d\theta\lesssim\sum_{j\in\mathbb Z^d}w_j
			\int_0^1
			\left(1+\left|\frac{j+\theta k}{N}\right|^2\right)^{-a/2}
			\,\mathrm d\theta\\
			&\qquad\lesssim
			N^\alpha\int_0^1
			\left(1+\frac{\theta^2|k|^2}{N^2}\right)^{-r/2}
			\,\mathrm d\theta
			\lesssim
			N^\alpha\left(1+\frac{|k|}{N}\right)^{-\delta}.
		\end{aligned}
		\]
		Consequently,
		\begin{align}\label{Uioas}
			\begin{split}
				&l^\eta
				\sum_{\substack{j,k\in\mathbb Z^d\\ k\ne0}}
				q_jq_k|k|^{-\eta}
				\int_0^1
				(1+|l(j+\theta k)|^2)^{-a/2}\,\mathrm d\theta\\
				&\lesssim l^\eta N^\alpha
				\sum_{\substack{k\in\mathbb Z^d\\ k\ne0}}
				w_k|k|^{-\eta}
				\left(1+\frac{|k|}{N}\right)^{-\delta}.
			\end{split}
		\end{align}
		By splitting the sum on the right-hand side of \eqref{Uioas}
		at radius \(N\), we obtain
		\[
		\begin{aligned}
			\sum_{k\ne0}w_k|k|^{-\eta}
			\left(1+\frac{|k|}{N}\right)^{-\delta}
			&\lesssim
			\sum_{0<|k|\le N}|k|^{-b-\eta}
			+N^\delta\sum_{|k|>N}|k|^{-b-\eta-\delta}\\
			&\lesssim N^{d-b-\eta},
		\end{aligned}
		\]
		where we used \(0<d-b-\eta<\delta\).
		Substituting into \eqref{Uioas} gives the desired bound, since
		\[
		l^\eta N^\alpha N^{d-b-\eta}
		=l^{-4\overline{\kappa}}.
		\]
		This completes the proof.
	\end{proof}
	\section{Proof of Lemma \ref{Kiasasasasa}}
	\begin{proof}\label{AlexB}
		For clarity, we divide the proof into several steps.
		
		\textbf{Step 1.}\label{Step1}
		We aim to prove that, for \(z_1=(t_1,x_1)\in\Lambda_n\), the following
		estimates hold uniformly in \(\epsilon,l\in(0,1]\):
		\begin{align}\label{Kn745as}
			\begin{split}
				\E\left[\left|
				\int_{\R^{d+1}}
				\hat{\mathcal{Y}}^{\epsilon;0}(z_1,z)
				\psi^l_{z_1}(z)\,\mathrm{d}z
				\right|^2\right]
				&\lesssim_{\psi}
				l^{-4\overline{\kappa}},
				\\
				\E\left[
				\left|
				\int_{\R^{d+1}}
				\hat{\mathcal{Y}}^{\epsilon;2}(z_1,z)
				\psi^l_{z_1}(z)\,\mathrm{d}z
				\right|^2
				\right]
				&\lesssim_{\psi}
				l^{-4\overline{\kappa}}.
			\end{split}
		\end{align}
		We prove the estimate for \(\hat{\mathcal{Y}}^{\epsilon;2}\), which is the more technical case.
		By definition and using the fact that $\rho(z)=\rho(-z)$, we obtain
		\begin{align*}
			\int_{\R\times \R^d}\left(K(z-z_2)-K(z_1-z_2)\right)\xi^{H,Q,\epsilon}(\omega,z_2)\mathrm{d}z_2= W^{H,Q}\Big(\overline{K}^{\epsilon}_{z}-\overline{K}^{\epsilon}_{z_1}\Big)
		\end{align*}
		Then
		\begin{align*}
			&\E\left[
			\left(
			\int_{\R^{d+1}}
			\hat{\mathcal{Y}}^{\epsilon;2}(z_1,z)
			\psi^{l}_{z_1}(z)\,\mathrm{d}z
			\right)^2
			\right]=
			\E\left[
			\left(
			\int_{\R^{d+1}}
			W^{H,Q}\Big(
			\overline{K}^{\epsilon}_{z}
			-
			\overline{K}^{\epsilon}_{z_1}
			\Big)
			\diamond
			W^{H,Q}\big(
			(\rho_z^{\epsilon})^{\mathrm{per}}
			\big)
			\psi^{l}_{z_1}(z)\,\mathrm{d}z
			\right)^2
			\right]
			\\
			&=
			\int_{\R^{d+1}}\int_{\R^{d+1}}
			\psi^{l}_{z_1}(z)\psi^{l}_{z_1}(\bar z)
			\\
			&\qquad\times
			\E\Bigg[
			\Big(
			W^{H,Q}\big(
			\overline K^\epsilon_z-\overline K^\epsilon_{z_1}
			\big)
			\diamond
			W^{H,Q}\big(
			(\rho^\epsilon_z)^{\mathrm{per}}
			\big)
			\Big)
			\Big(
			W^{H,Q}\big(
			\overline K^\epsilon_{\bar z}-\overline K^\epsilon_{z_1}
			\big)
			\diamond
			W^{H,Q}\big(
			(\rho^\epsilon_{\bar z})^{\mathrm{per}}
			\big)
			\Big)
			\Bigg]
			\,\mathrm dz\,\mathrm d\bar z\\&\lesssim \int_{\R^{d+1}}\int_{\R^{d+1}}\psi^{l}_{z_1}(z)\psi^{l}_{z_1}(\bar{z}) \left\langle \overline{K}^{\epsilon}_{z}-\overline{K}^{\epsilon}_{z_1},\overline{K}^{\epsilon}_{\bar{z}}-\overline{K}^{\epsilon}_{z_1}\right\rangle_{\mathcal{W}^{H,Q}}\left\langle (\rho^{\epsilon}_{z})^{\mathrm{per}},(\rho^{\epsilon}_{\bar{z}})^{\mathrm{per}}\right\rangle_{\mathcal{W}^{H,Q}}\mathrm{d}z \ \mathrm{d}\bar{z},
		\end{align*}
		where the last inequality follows from the second Wiener-chaos isometry and the contractivity of symmetrisation.
		By translation invariance, it is enough to consider \(z_1=0\). Then, since $\rho$ is even by definition, for $z=(t,x)$,
		\begin{align}\label{OLoasa}
			\widehat{\overline{K}^{\epsilon}_{z}}(\tau,k)=e^{-i(\tau t+k\cdot x)}\widehat{{K}^{\epsilon}}(-\tau,-k)=e^{-i(\tau t+k\cdot x)} \widehat{K^{\mathrm{per}}}(-\tau,-k)\mathscr F(\rho)(\epsilon^2\tau,\epsilon k),
		\end{align}
		Therefore, for $\bar z=(\bar t,\bar x)$,
		\begin{align}\label{Nas778qew}
			\begin{split}
				&\left\langle \overline{K}^{\epsilon}_z-\overline{K}_0^\epsilon,
				\overline{K}_{\bar z}^\epsilon-\overline{K}_0^\epsilon\right\rangle_{\mathcal W^{H,Q}}
				\\=&
				c_H\int_{\mathbb R}\sum_{k\in\mathbb Z^d}
				|\tau|^{1-2H}q_k
				\left|\widehat{K^{\mathrm{per}}}(-\tau,-k)\right|^2
				\left|\mathscr F(\rho)(\epsilon^2\tau,\epsilon k)\right|^2
				\left(e^{-i(\tau t+k\cdot x)}-1\right)
				\left(e^{i(\tau \bar t+k\cdot \bar x)}-1\right)
				\,\mathrm{d}\tau .
			\end{split}
		\end{align}
		Analogously,
		\begin{align*}
			\left\langle
			(\rho_z^\epsilon)^{\mathrm{per}},
			(\rho_{\bar z}^\epsilon)^{\mathrm{per}}
			\right\rangle_{\mathcal W^{H,Q}}
			=
			c_H
			\int_{\mathbb R}
			\sum_{j\in\mathbb Z^d}
			|\sigma|^{1-2H}q_j
			\left|\mathscr F(\rho)(\epsilon^2\sigma,\epsilon j)\right|^2
			e^{-i(\sigma(t-\bar t)+j\cdot(x-\bar x))}
			\,\mathrm{d}\sigma.
		\end{align*}
		Now, for every fixed \(\epsilon>0\), by the rapid decay of
		\(\mathscr F(\rho)\), we can apply Fubini's theorem to obtain
		\begin{align}\label{YHnasw}
			\begin{split}
				&\int_{\R^{d+1}}\int_{\R^{d+1}}
				\psi^{l}_{0}(z)\psi^{l}_{0}(\bar z)
				\left\langle
				\overline{K}^{\epsilon}_{z}-\overline{K}^{\epsilon}_{0},
				\overline{K}^{\epsilon}_{\bar z}-\overline{K}^{\epsilon}_{0}
				\right\rangle_{\mathcal{W}^{H,Q}}
				\left\langle
				(\rho^{\epsilon}_{z})^{\mathrm{per}},
				(\rho^{\epsilon}_{\bar z})^{\mathrm{per}}
				\right\rangle_{\mathcal{W}^{H,Q}}
				\,\mathrm dz\,\mathrm d\bar z
				\\
				&=
				(c_H)^2
				\sum_{j,k\in\mathbb Z^d}
				q_jq_k
				\int_{\R}\int_{\R}
				|\sigma|^{1-2H}|\tau|^{1-2H}
				\left|\mathscr F(\rho)(\epsilon^2\tau,\epsilon k)\right|^2
				\left|\mathscr F(\rho)(\epsilon^2\sigma,\epsilon j)\right|^2
				\left|\widehat{K^{\mathrm{per}}}(-\tau,-k)\right|^2
				\\
				&\times
				\underbrace{
					\int_{\R^{d+1}}\int_{\R^{d+1}}
					\psi^{l}_{0}(z)\psi^{l}_{0}(\bar z)
					\left(e^{-i(\tau t+k\cdot x)}-1\right)
					\left(e^{i(\tau\bar t+k\cdot\bar x)}-1\right)
					e^{-i(\sigma(t-\bar t)+j\cdot(x-\bar x))}
					\,\mathrm dz\,\mathrm d\bar z
				}_{=
					\left|
					\mathscr F(\psi^{l}_{0})(\tau+\sigma,k+j)
					-
					\mathscr F(\psi^{l}_{0})(\sigma,j)
					\right|^2}
				\,\mathrm d\tau\,\mathrm d\sigma .
			\end{split}
		\end{align}
		Clearly, we have
		\begin{align}
			\left|
			\mathscr F(\psi^{l}_{0})(\tau+\sigma,k+j)
			-
			\mathscr F(\psi^{l}_{0})(\sigma,j)
			\right|^2
			=
			\left|
			\mathscr F(\psi)(l^2(\tau+\sigma),l(k+j))
			-
			\mathscr F(\psi)(l^2\sigma,lj)
			\right|^2.
		\end{align}
		Moreover,
		\begin{align}\label{Ik7sas}
			\begin{split}
				&\int_{\R^{d+1}}\int_{\R^{d+1}}\psi^{l}_{0}(z)\psi^{l}_{0}(\bar{z}) \left\langle \overline{K}^{\epsilon}_{z}-\overline{K}^{\epsilon}_{0},\overline{K}^{\epsilon}_{\bar{z}}-\overline{K}^{\epsilon}_{0}\right\rangle_{\mathcal{W}^{H,Q}}\left\langle (\rho^{\epsilon}_{z})^{\mathrm{per}},(\rho^{\epsilon}_{\bar{z}})^{\mathrm{per}}\right\rangle_{\mathcal{W}^{H,Q}}\mathrm{d}z \ \mathrm{d}\bar{z}\\&=(c_H)^2 \sum_{j,k\in\mathbb Z^d}q_{j}q_{k}\int_{\R}\int_{\R}|\sigma|^{1-2H}|\tau|^{1-2H}\left|\mathscr F(\rho)(\epsilon^2\tau,\epsilon k)\right|^2\left|\mathscr F(\rho)(\epsilon^2\sigma,\epsilon j)\right|^2 \\&\quad\times \left|\mathscr F(\psi)\big(l^2(\tau+\sigma),l(k+j)\big)-\mathscr F(\psi)(l^2\sigma,lj)\right|^2 \left|\widehat{K^{\mathrm{per}}}(-\tau,-k)\right|^2 \mathrm{d}\tau \ \mathrm{d}\sigma.
			\end{split}
		\end{align}
		Recall from \eqref{HEAT} that the periodic heat kernel
		$G^{\mathrm{per}}$ can be decomposed as
		\begin{align*}
			G^{\mathrm{per}}
			=
			K^{\mathrm{per}}
			+
			S^{\mathrm{per}},
		\end{align*}
		where $S^{\mathrm{per}}$ is smooth.  We aim to prove that
		\begin{align}\label{Ko78asx}
			\begin{split}  
				&\sum_{j,k\in\mathbb Z^d}q_{j}q_{k}\int_{\R}\int_{\R}|\sigma|^{1-2H}|\tau|^{1-2H} \left|\mathscr F(\psi)\big(l^2(\tau+\sigma),l(k+j)\big)-\mathscr F(\psi)(l^2\sigma,lj)\right|^2 \left|\widehat{G^{\mathrm{per}}}(-\tau,-k)\right|^2 \mathrm{d}\tau \ \mathrm{d}\sigma\\&\qquad \lesssim_{\psi} l^{-4\overline{\kappa}}.
			\end{split}
		\end{align} 
		In fact, this yields the desired estimate for
		$\hat{\mathcal Y}^{\epsilon;2}$ in \eqref{Kn745as}.
		The apparent singularity at the zero spatial mode
		$k=0$ is harmless, since the difference of Fourier
		transforms vanishes to first order in $\tau$,
		leaving the locally integrable weight
		$|\tau|^{1-2H}$ for $H<1$.
		The contribution of the smooth remainder
		$S^{\mathrm{per}}$, which coincides with the heat
		kernel outside a bounded set, can be estimated
		similarly; see Remark~\ref{rem:smooth-remainder}
		for details. Note that
		$$
		\left|\widehat{G^{\mathrm{per}}}(\tau,k)\right|^2
		=
		\left|\widehat{G^{\mathrm{per}}}(-\tau,k)\right|^2
		=
		\left|\widehat{G^{\mathrm{per}}}(\tau,-k)\right|^2
		=
		\frac{1}{\tau^2+|k|^4},
		\qquad (\tau,k)\ne(0,0),
		$$
		and
		\begin{align}\label{Ko78as58x}
			\begin{split}  
				&\sum_{j,k\in\mathbb Z^d}q_{j}q_{k}\int_{\R}\int_{\R}|\sigma|^{1-2H}|\tau|^{1-2H} \left|\mathscr F(\psi)\big(l^2(\tau+\sigma),l(k+j)\big)-\mathscr F(\psi)(l^2\sigma,lj)\right|^2 \frac{1}{\tau^2+|k|^4
				}\mathrm{d}\tau \ \mathrm{d}\sigma\\&\qquad =l^{2(4H-2)}\sum_{j,k\in\mathbb Z^d}q_{j}q_{k}\int_{\R}\int_{\R}|\sigma|^{1-2H}|\tau|^{1-2H} \left|\mathscr F(\psi)\big(\tau+\sigma,l(k+j)\big)-\mathscr F(\psi)(\sigma,lj)\right|^2 \frac{1}{\tau^2+l^4|k|^4
				}\mathrm{d}\tau \ \mathrm{d}\sigma.
			\end{split}
		\end{align}
		We then have
		\begin{align}\label{Olaaa}
			\begin{split}
				&\int_{\R^2}
				|\sigma|^{1-2H}|\tau|^{1-2H}
				\left|
				\mathscr F(\psi)\bigl(\tau+\sigma,l(k+j)\bigr)
				-\mathscr F(\psi)(\sigma,lj)
				\right|^2
				\frac{1}{\tau^2+l^4|k|^4} \mathrm{d}\tau \ \mathrm{d}\sigma\\&\lesssim  \int_{\R^2}
				|\sigma|^{1-2H}|\tau|^{1-2H}
				\left|
				\mathscr F(\psi)\bigl(\tau+\sigma,l(k+j)\bigr)
				-\mathscr F(\psi)(\sigma,l(k+j))
				\right|^2
				\frac{1}{\tau^2+l^4|k|^4} \mathrm{d}\tau \ \mathrm{d}\sigma\\& +\quad \int_{\R^2}
				|\sigma|^{1-2H}|\tau|^{1-2H}
				\left|
				\mathscr F(\psi)(\sigma,l(k+j))
				-\mathscr F(\psi)(\sigma,lj)
				\right|^2
				\frac{1}{\tau^2+l^4|k|^4} \mathrm{d}\tau \ \mathrm{d}\sigma
			\end{split}
		\end{align}
		By Corollary~\ref{cor:Ij-decay},
		\begin{align}\label{Ko78as58x1}
			\begin{split}
				&\sum_{\substack{j\in\mathbb Z^d}} q_j q_0 \int_{\R}\int_{\R}|\sigma|^{1-2H}|\tau|^{-1-2H} \left|\mathscr F(\psi)\big(l^2(\tau+\sigma),lj\big)-\mathscr F(\psi)(l^2\sigma,lj)\right|^2 \mathrm{d}\tau \ \mathrm{d}\sigma\\&\lesssim \begin{cases}\displaystyle  \sum_{\substack{j\in\mathbb Z^d}} \frac{l^{2(4H-2)}q_j}{(1+|lj|)^{1+2H}}, & H\in\left(\frac13,\frac12\right), \\[2mm]\displaystyle  \sum_{\substack{j\in\mathbb Z^d}} \frac{l^{2(4H-2)} q_j}{(1+|lj|)^{2}}, & H\in\left[\frac12,1\right). 
				\end{cases}
			\end{split}
		\end{align}
		Thus, by \eqref{Ko78as58x1} and Lemma~\ref{TEasH},
		\begin{align}\label{Bgas}
			\sum_{j\in\mathbb Z^d} q_j q_0
			\int_{\R}\int_{\R}
			|\sigma|^{1-2H}|\tau|^{-1-2H}
			\left|
			\mathscr F(\psi)\big(l^2(\tau+\sigma),lj\big)
			-
			\mathscr F(\psi)(l^2\sigma,lj)
			\right|^2
			\mathrm{d}\tau\,\mathrm{d}\sigma
			\lesssim_{\psi}
			l^{-4\overline{\kappa}}.
		\end{align}
		Also, by \eqref{Olaaa}, Lemma~\ref{Ikaszxeasaa}, and Corollary~\ref{cor:Ij-decay},
		\begin{align}\label{As7as}
			\begin{split}
				&\sum_{\substack{j,k\in\mathbb Z^d\\ k\neq 0}} q_j q_k \int_{\mathbb R}\int_{\mathbb R} |\sigma|^{1-2H}|\tau|^{1-2H} \left| \mathscr F(\psi)\bigl(l^2(\tau+\sigma),l(k+j)\bigr) -\mathscr F(\psi)\bigl(l^2\sigma,lj\bigr) \right|^2 \frac{1}{\tau^2+|k|^4} \,\mathrm d\tau\,\mathrm d\sigma \\ &\lesssim_{\psi} 
				\begin{cases} \displaystyle \sum_{j,k\in\mathbb Z^d} \frac{l^{2(4H-2)}q_jq_k} {(1+|l(k+j)|)^{1+2H}} \\[1mm] \displaystyle\qquad +\sum_{\substack{j,k\in\mathbb Z^d\\ k\neq0}} l^{4H-2}q_jq_k|k|^{2-4H} \int_0^1 \frac{\mathrm d\theta} {(1+|lj+\theta lk|^2)^{\frac{1+2H}{2}}}, & H\in\left(\frac13,\frac12\right), \\[5mm] \displaystyle \sum_{j,k\in\mathbb Z^d} \frac{l^{2(4H-2)}q_jq_k} {(1+|l(k+j)|)^2} \\[1mm] \displaystyle\qquad +\sum_{\substack{j,k\in\mathbb Z^d\\ k\neq0}} l^{4H-2}q_jq_k|k|^{2-4H} \int_0^1 \frac{\mathrm d\theta} {1+|lj+\theta lk|^2}, & H\in\left[\frac12,1\right).
				\end{cases}
			\end{split}
		\end{align}
		Thus, from  \eqref{As7as} and Lemma \ref{TEH}
		\begin{align}\label{Bgasa}
			\begin{split}
				& \sum_{\substack{j,k\in\mathbb Z^d\\ k\neq 0}} q_j q_k \int_{\mathbb R}\int_{\mathbb R} |\sigma|^{1-2H}|\tau|^{1-2H} \left| \mathscr F(\psi)\bigl(l^2(\tau+\sigma),l(k+j)\bigr) -\mathscr F(\psi)\bigl(l^2\sigma,lj\bigr) \right|^2 \frac{1}{\tau^2+|k|^4} \,\mathrm d\tau\,\mathrm d\sigma\\& \lesssim  l^{4\left(2H-1+\beta-\frac d2\right)}=l^{-4\overline{\kappa}}.
			\end{split}
		\end{align}
		Combining \eqref{Bgas} and \eqref{Bgasa}, we conclude that, uniformly in
		\(\epsilon,l\in(0,1]\),
		\begin{align}\label{Kn745asasas}
			\E\left[
			\left|
			\int_{\R^{d+1}}
			\hat{\mathcal{Y}}^{\epsilon;2}(z_1,z)
			\psi^l_{z_1}(z)\,\mathrm{d}z
			\right|^2
			\right]
			\lesssim_{\psi}
			l^{-4\overline{\kappa}}.
		\end{align}
		By an analogous, and simpler, argument,
		\[
		\E\left[
		\left|
		\int_{\R^{d+1}}
		\hat{\mathcal{Y}}^{\epsilon;0}(z_1,z)
		\psi^l_{z_1}(z)\,\mathrm{d}z
		\right|^2
		\right]
		\lesssim_{\psi}
		l^{-4\overline{\kappa}}.
		\]
		
		\textbf{Step 2.}\label{Step2}
		For \(\epsilon_1,\epsilon_2\in(0,1]\), set
		\[
		\overline K_z^{\epsilon_1,\epsilon_2}
		:=
		\overline K_z^{\epsilon_2}
		-
		\overline K_z^{\epsilon_1}.
		\]
		Then
		\begin{align}\label{Hy1}
			\begin{split}
				&\E\left[\left(\int_{\R^{d+1}}\big(\hat{\mathcal{Y}}^{\epsilon_2;2}-\hat{\mathcal{Y}}^{\epsilon_1;2}\big)(0,z)\psi^{l}_{0}(z)\mathrm{d}z\right)^2\right]\\&\lesssim \E\left[\left(  \int_{\R^{d+1}} W^{H,Q}\Big(\overline{K}^{\epsilon_1,\epsilon_2}_{z}-\overline{K}^{\epsilon_1,\epsilon_2}_{0}\Big)\diamond W^{H,Q}\big(\bigl(\rho_z^{\epsilon_2}\bigr)^{\mathrm{per}}\big)\psi^{l}_{0}(z)\mathrm{d}z\right)^2\right]\\&+\E\left[  \left(\int_{\R^{d+1}} W^{H,Q}\Big(\overline{K}^{\epsilon_1}_{z}-\overline{K}^{\epsilon_1}_{0}\Big)\diamond W^{H,Q}\big(\bigl(\rho_z^{\epsilon_2}-\rho_z^{\epsilon_1}\bigr)^{\mathrm{per}}\big)\psi^{l}_{0}(z)\mathrm{d}z\right)^2\right]\\&\lesssim \int_{\R^{d+1}}\int_{\R^{d+1}}\psi^{l}_{0}(z)\psi^{l}_{0}(\bar{z})  \left\langle \overline{K}^{\epsilon_1,\epsilon_2}_{z}-\overline{K}^{\epsilon_1,\epsilon_2}_{0},\overline{K}^{\epsilon_1,\epsilon_2}_{\bar{z}}-\overline{K}^{\epsilon_1,\epsilon_2}_{0}\right\rangle_{\mathcal{W}^{H,Q}}\left\langle (\rho^{\epsilon_2}_{z})^{\mathrm{per}},(\rho^{\epsilon_2}_{\bar{z}})^{\mathrm{per}}\right\rangle_{\mathcal{W}^{H,Q}}\mathrm{d}z \ \mathrm{d}\bar{z}\\
				&+\int_{\R^{d+1}}\int_{\R^{d+1}}\psi^{l}_{0}(z)\psi^{l}_{0}(\bar{z}) \left\langle \overline{K}^{\epsilon_1}_{z}-\overline{K}^{\epsilon_1}_{0},\overline{K}^{\epsilon_1}_{\bar{z}}-\overline{K}^{\epsilon_1}_{0}\right\rangle_{\mathcal{W}^{H,Q}}\left\langle (\rho^{\epsilon_2}_{z}-\rho^{\epsilon_1}_{z})^{\mathrm{per}},(\rho^{\epsilon_2}_{\bar{z}}-\rho^{\epsilon_1}_{\bar{z}})^{\mathrm{per}}\right\rangle_{\mathcal{W}^{H,Q}}\mathrm{d}z \ \mathrm{d}\bar{z}.
			\end{split}
		\end{align}
		Recall that $\rho$ is smooth and has compact support. Thus
		\begin{align*}
			\vert\frac{\mathrm{d \mathscr F(\rho)(\epsilon^2\tau,\epsilon k)}}{\mathrm{d}\epsilon}\vert &=\big\vert 2\epsilon \tau\partial_1\mathscr F(\rho)(\epsilon^2\tau,\epsilon k)+k\cdot\nabla_2\mathscr F(\rho)(\epsilon^2\tau,\epsilon k)\big\vert\lesssim |\tau|^{\frac{1}{2}}+|k|,\\
			& \sup_{\substack{\tau\in\mathbb R,\\ x\in\mathbb R^d}}\vert \mathscr F(\rho)(\tau, x)\vert\lesssim 1 .
		\end{align*}
		Thus, by a simple interpolation, we have the following bound for every \(\alpha\in(0,1)\):
		\begin{align}\label{ASujdcvs}
			\begin{split}
				&\left[\mathscr F(\rho)\right]_{\epsilon_1,\epsilon_2}(\tau, k):=\mathscr F(\rho)(\epsilon_2^2\tau,\epsilon_2 k)-\mathscr F(\rho)(\epsilon_1^2\tau,\epsilon_1 k),
				\\&    \left|\left[\mathscr F(\rho)\right]_{\epsilon_1,\epsilon_2}(\tau, k)\right|
				\lesssim_{\alpha}
				|\epsilon_2-\epsilon_1|^{\alpha}
				\left(|k|^2+|\tau|\right)^{\frac{\alpha}{2}}.
			\end{split}
		\end{align}
		Thanks to \eqref{OLoasa} and \eqref{Nas778qew}, arguing analogously to \eqref{Ik7sas}, we obtain
		\begin{align}
			\begin{split}
				&\int_{\R^{d+1}}\int_{\R^{d+1}}\psi^{l}_{0}(z)\psi^{l}_{0}(\bar{z})  \left\langle \overline{K}^{\epsilon_1,\epsilon_2}_{z}-\overline{K}^{\epsilon_1,\epsilon_2}_{0},\overline{K}^{\epsilon_1,\epsilon_2}_{\bar{z}}-\overline{K}^{\epsilon_1,\epsilon_2}_{0}\right\rangle_{\mathcal{W}^{H,Q}}\left\langle (\rho^{\epsilon_2}_{z})^{\mathrm{per}},(\rho^{\epsilon_2}_{\bar{z}})^{\mathrm{per}}\right\rangle_{\mathcal{W}^{H,Q}}\mathrm{d}z \ \mathrm{d}\bar{z}\\&=(c_H)^2 \sum_{j,k\in\mathbb Z^d}q_{j}q_{k}\int_{\R}\int_{\R}|\sigma|^{1-2H}|\tau|^{1-2H}\left|\left[\mathscr F(\rho)\right]_{\epsilon_1,\epsilon_2}(\tau, k)\right|^2 \left| \mathscr F(\rho)(\epsilon_2^2\sigma,\epsilon_2 j)\right|^2 \\&\quad\times \left|\mathscr F(\psi)\big(l^2(\tau+\sigma),l(k+j)\big)-\mathscr F(\psi)(l^2\sigma,lj)\right|^2 \left|\widehat{K^{\mathrm{per}}}(-\tau,-k)\right|^2 \mathrm{d}\tau \ \mathrm{d}\sigma,
			\end{split}
		\end{align}
		and
		\begin{align}\label{IAS7qw}
			\begin{split}
				&\int_{\R^{d+1}}\int_{\R^{d+1}}\psi^{l}_{0}(z)\psi^{l}_{0}(\bar{z}) \left\langle \overline{K}^{\epsilon_1}_{z}-\overline{K}^{\epsilon_1}_{0},\overline{K}^{\epsilon_1}_{\bar{z}}-\overline{K}^{\epsilon_1}_{0}\right\rangle_{\mathcal{W}^{H,Q}}\left\langle (\rho^{\epsilon_2}_{z}-\rho^{\epsilon_1}_{z})^{\mathrm{per}},(\rho^{\epsilon_2}_{\bar{z}}-\rho^{\epsilon_1}_{\bar{z}})^{\mathrm{per}}\right\rangle_{\mathcal{W}^{H,Q}}\mathrm{d}z \ \mathrm{d}\bar{z}\\& =(c_H)^2 \sum_{j,k\in\mathbb Z^d}q_{j}q_{k}\int_{\R}\int_{\R}|\sigma|^{1-2H}|\tau|^{1-2H}\left| \mathscr F(\rho)(\epsilon_1^2\tau,\epsilon_1 k)\right|^2  \left|\left[\mathscr F(\rho)\right]_{\epsilon_1,\epsilon_2}(\sigma, j)\right|^2 \\&\quad\times \left|\mathscr F(\psi)\big(l^2(\tau+\sigma),l(k+j)\big)-\mathscr F(\psi)(l^2\sigma,lj)\right|^2 \left|\widehat{K^{\mathrm{per}}}(-\tau,-k)\right|^2 \mathrm{d}\tau \ \mathrm{d}\sigma .
			\end{split}
		\end{align}
		Choose \(\alpha_0\in(0,\min\{1,1-2\overline{\kappa}\})\) sufficiently small, depending only on \(H,\beta,d\), and let
		\[
		0<\alpha<\alpha_0.
		\]
		Then, repeating the estimates of \hyperref[Step1]{\textbf{Step 1}} with slightly perturbed exponents, we deduce from \eqref{Hy1}--\eqref{IAS7qw} that
		\[
		\E\left[
		\left|
		\int_{\R^{d+1}}
		\big(
		\hat{\mathcal Y}^{\epsilon_2;2}
		-
		\hat{\mathcal Y}^{\epsilon_1;2}
		\big)(0,z)
		\psi_0^l(z)\,\mathrm dz
		\right|^2
		\right]
		\lesssim_{\alpha,\psi}
		|\epsilon_2-\epsilon_1|^{2\alpha}
		l^{-4\overline{\kappa}-2\alpha},
		\]
		uniformly in \(\epsilon_1,\epsilon_2,l\in(0,1]\).
		A simpler argument yields the analogous estimate for the
		zeroth-chaos term.
		
		\textbf{Step 3.} 
		We can now finalize the proof. Let \(\alpha_0>0\) be sufficiently small that the estimates
		of \hyperref[Step2]{\textbf{Step 2}} hold for every \(0<\alpha<\alpha_0\). By
		\hyperref[Step1]{\textbf{Step 1}} and
		\hyperref[Step2]{\textbf{Step 2}}, for every
		\(z_1\in\Lambda_n\), \(l\in(0,1]\), and \(1\le p<\infty\),
		the equivalence of moments on a finite sum of Wiener chaoses yields,
		uniformly in \(\epsilon,\epsilon_1,\epsilon_2\in(0,1]\),
		\begin{align*}
			&\left\|
			\int_{\R^{d+1}}
			\Pi^{(\mathcal P^{\epsilon}(\omega),C_{\epsilon})}_{z_1}
			\big(\gIb\big)(z)
			\psi^l_{z_1}(z)\,\mathrm{d}z
			\right\|_{L^p(\Omega)}
			\lesssim_{p,\psi}
			l^{-2\overline{\kappa}},
			\\
			&\left\|
			\int_{\R^{d+1}}
			\left(
			\Pi^{(\mathcal P^{\epsilon_2}(\omega),C_{\epsilon_2})}_{z_1}
			\big(\gIb\big)(z)
			-
			\Pi^{(\mathcal P^{\epsilon_1}(\omega),C_{\epsilon_1})}_{z_1}
			\big(\gIb\big)(z)
			\right)
			\psi^l_{z_1}(z)\,\mathrm{d}z
			\right\|_{L^p(\Omega)}
			\lesssim_{p,\alpha,\psi}
			|\epsilon_2-\epsilon_1|^\alpha
			l^{-2\overline{\kappa}-\alpha},
		\end{align*}
		for every \(0<\alpha<\alpha_0\). Since
		\[
		\#\bigl(\Lambda_n\cap\mathcal O^{+1}\bigr)
		\lesssim_{\mathcal{O}} 2^{n(d+2)},
		\]
		for every \(\delta>0\), choosing \(p\) such that
		\[
		2p\delta>d+2,
		\]
		we obtain
		\begin{align}
			\begin{split}
				&\left\|
				\sup_{n\ge0}
				\sup_{z_1\in\Lambda_n\cap\mathcal O^{+1}}
				2^{-n(2\overline{\kappa}+2\delta)}
				\left|
				\left(\Pi^{(\mathcal P^{\epsilon}(\omega),C_{\epsilon})}_{z_1}(\gIb)\right)
				\bigl(\psi_{z_1}^{2^{-n}}\bigr)
				\right|
				\right\|_{L^p(\Omega)}
				\\
				&\leq
				\left(\sum_{n\geq 0}\sum_{z_1\in\Lambda_n\cap\mathcal O^{+1}}
				2^{-np(2\overline{\kappa}+2\delta)}
				\E\left[\left|
				\left(\Pi^{(\mathcal P^{\epsilon}(\omega),C_{\epsilon})}_{z_1}(\gIb)\right)
				\bigl(\psi_{z_1}^{2^{-n}}\bigr)
				\right|^p\right]\right)^{\frac{1}{p}}
				\lesssim_{p,\delta,\psi,\mathcal O}
				\left(\sum_{n\geq 0}
				2^{-n(2p\delta-d-2)}
				\right)^{\frac{1}{p}} 
				<\infty.
			\end{split}
		\end{align}
		Moreover, for every \(0<\alpha<\min\{\alpha_0,2\delta\}\), choosing \(p\) such that
		\[
		p(2\delta-\alpha)>d+2,
		\]
		we have
		\[
		\left\|
		\sup_{n\ge0}
		\sup_{z_1\in\Lambda_n\cap\mathcal O^{+1}}
		2^{-n(2\overline{\kappa}+2\delta)}
		\left|
		\left(
		\Pi^{(\mathcal P^{\epsilon_2}(\omega),C_{\epsilon_2})}_{z_1}(\gIb)
		-
		\Pi^{(\mathcal P^{\epsilon_1}(\omega),C_{\epsilon_1})}_{z_1}(\gIb)
		\right)
		\bigl(\psi_{z_1}^{2^{-n}}\bigr)
		\right|
		\right\|_{L^p(\Omega)}
		\lesssim_{p,\delta,\alpha,\psi,\mathcal O}
		|\epsilon_2-\epsilon_1|^\alpha.
		\]
		The estimates for the remaining values of \(p\) follow by monotonicity of the \(L^p\)-norms.
	\end{proof}
	\begin{remark}\label{rem:smooth-remainder}
		Set \(R:=(\partial_t-\Delta)S\). By \eqref{HEAT},
		\[
		R=\delta_0-(\partial_t-\Delta)K.
		\]
		The smoothness of \(S\) and the compact support of \(K\) imply
		that \(R\) is smooth and compactly supported. Its spatial
		periodisation satisfies
		\[
		R^{\mathrm{per}}=(\partial_t-\Delta)S^{\mathrm{per}},
		\]
		and \(\widehat{R^{\mathrm{per}}}\) decays rapidly. Hence, for
		every \(N>0\),
		\[
		\left|\widehat{S^{\mathrm{per}}}(\tau,k)\right|^2
		=
		\frac{\left|\widehat{R^{\mathrm{per}}}(\tau,k)\right|^2}
		{\tau^2+|k|^4}
		\lesssim_N
		\frac{(1+|\tau|+|k|^2)^{-N}}{\tau^2+|k|^4},
		\qquad (\tau,k)\neq(0,0).
		\]
		Thus, the contribution of \(S^{\mathrm{per}}\) is controlled by
		the same Fourier integral as in \eqref{Ko78as58x}, and the
		preceding estimates apply.
	\end{remark}
	\section{Proof of Lemma \ref{OOLaa}}
	\begin{proof}\label{Alexi}
		We divide the proof into several steps.
		
		\textbf{Step 1.}\label{Step11111}
		Fix $\epsilon \in (0,1]$ and $s\le b<b+h\le s+T$. Write
		\[
		F^\epsilon(t,x,v)
		:=
		\sin(\beta v)\xi_{\mathrm c}^\epsilon(t,x)
		+
		\cos(\beta v)\xi_{\mathrm s}^\epsilon(t,x).
		\]
		Since the diagonal counterterms cancel, the reconstruction
		$u_\mu^\epsilon$ satisfies
		\[
		\begin{cases}
			(\partial_t-\Delta)u_\mu^\epsilon
			=
			\mu u_\mu^\epsilon
			+
			F^\epsilon(t,x,u_\mu^\epsilon)
			+
			\mathfrak{R}^{\epsilon}+\mu P^\epsilon,
			& s<t\le s+T,\\
			u_\mu^\epsilon(s,\cdot)=u_0.
		\end{cases}
		\]
		For each constant $\ell\in\mathbb R$, let
		$\Psi_{\mu,b}^\epsilon(\,\cdot\,;\ell)$ denote the unique
		classical solution of
		\begin{align}\label{SG:auxiliary-barrier}
			\begin{cases}
				(\partial_t-\Delta)\Psi_{\mu,b}^\epsilon
				=
				\mu\bigl(\Psi_{\mu,b}^\epsilon-\ell\bigr)
				+
				F^\epsilon(t,x,\Psi_{\mu,b}^\epsilon)
				+
				\mathfrak{R}^{\epsilon}+\mu P^\epsilon,
				& b<t\le b+h,\\
				\Psi_{\mu,b}^\epsilon(b,\cdot;\ell)=\ell.
			\end{cases}
		\end{align}
		Set
		\[
		M_b^\epsilon
		:=
		\|u_\mu^\epsilon(b,\cdot)\|_{L^\infty(\T^2)},
		\qquad
		\ell_\pm^\epsilon(t)
		:=
		\pm M_b^\epsilon e^{\frac{\mu}{2}(t-b)},
		\qquad b\le t\le b+h,
		\]
		and define
		\[
		B_\pm^\epsilon(t,x)
		:=
		\Psi_{\mu,b}^\epsilon(t,x;\ell_\pm^\epsilon(t)).
		\]
		By the chain rule and \eqref{SG:auxiliary-barrier},
		\begin{align}\label{SG:barrier-residual}
			\begin{split}
				&(\partial_t-\Delta)B_\pm^\epsilon
				-\mu B_\pm^\epsilon
				-F^\epsilon(t,x,B_\pm^\epsilon)
				-\mathfrak{R}^{\epsilon}-\mu P^\epsilon
				\\
				&\qquad=
				-\mu\ell_\pm^\epsilon(t)
				\left[
				1-\frac12
				\partial_\ell\Psi_{\mu,b}^\epsilon
				(t,x;\ell_\pm^\epsilon(t))
				\right].
			\end{split}
		\end{align}
		Consequently, whenever
		\begin{align}\label{YUIa}
			\partial_\ell\Psi_{\mu,b}^\epsilon(t,x;\ell)\le2,
			\qquad
			(t,x,\ell)\in[b,b+h]\times\T^2\times\mathbb R,
		\end{align}
		\eqref{SG:barrier-residual} shows that $B_+^\epsilon$
		is a supersolution and $B_-^\epsilon$ is a subsolution,
		since $\mu\le0$ and
		$\ell_-^\epsilon(t)\le0\le\ell_+^\epsilon(t)$.
		Moreover, at the initial time,
		\[
		B_-^\epsilon(b,\cdot)
		=-M_b^\epsilon
		\le u_\mu^\epsilon(b,\cdot)
		\le M_b^\epsilon
		=B_+^\epsilon(b,\cdot),
		\]
		where the inequalities are understood almost everywhere
		on $\T^2$.
		The comparison principle therefore yields
		\[
		B_-^\epsilon(t,x)
		\le u_\mu^\epsilon(t,x)
		\le B_+^\epsilon(t,x),
		\qquad
		b<t\le b+h,\quad x\in\T^2.
		\]
		
		\textbf{Step 2.}\label{Step2222222}
		For $\epsilon\in(0,1]$, we work with the regularised
		two-noise model $\mathcal Z^\epsilon$ from
		Remark~\ref{rem:SG-enhancement}.
		Fix $s\le b<b+h\le s+T$ with $h\le1$.
		For $\ell\in\mathbb R$, define
		\[
		\Sigma_{\mathrm c,\ell}(v):=\sin(\beta(\ell+v)),
		\qquad
		\Sigma_{\mathrm s,\ell}(v):=\cos(\beta(\ell+v)),
		\]
		and
		\[
		\mathcal N_{\ell,b}^\epsilon(\RR{\mathcal W})
		:=
		\mathcal G^b_{\gamma_0,1-\kappa}
		\left(
		\sum_{\mathfrak a\in\{\mathrm c,\mathrm s\}}
		\bigl(
		\mathbf R_b^+
		\Sigma_{\mathfrak a,\ell}(\RR{\mathcal W})
		\bigr)\tilde\star\rb_{\mathfrak a}
		\right).
		\]
		Suppose that
		\[
		\triplenorm{
			\RR{\mathcal W}
		}_{\gamma_1,0,O_{b+h}^b}^{(b)},
		\quad
		\triplenorm{
			\RR{\mathcal V}
		}_{\gamma_1,0,O_{b+h}^b}^{(b)}
		\le E.
		\]
		For $\ell,\bar\ell\in\mathbb R$ and $\theta\in[0,1]$, set
		\[
		\RR{\mathcal W}_\theta
		:=(1-\theta)\RR{\mathcal V}+\theta\RR{\mathcal W},
		\qquad
		\ell_\theta:=(1-\theta)\bar\ell+\theta\ell.
		\]
		By \cite[Eq.~(1.11)]{Gh26},
		\begin{align*}
			&\Sigma_{\mathfrak a,\ell}(\RR{\mathcal W})
			-\Sigma_{\mathfrak a,\bar\ell}(\RR{\mathcal V})
			=
			\int_0^1
			\Sigma_{\mathfrak a,\ell_\theta}'(\RR{\mathcal W}_\theta)
			\star
			\Bigl(
			\RR{\mathcal W}-\RR{\mathcal V}
			+(\ell-\bar\ell)\mathbf{\gY}
			\Bigr)\,d\theta.
		\end{align*}
		%The shifted coefficients and their derivatives are bounded
		%uniformly in the levels. 
		Using \cite[Remark~2.3]{Gh26},
		together with \eqref{Kias} and \eqref{multi}, we obtain
		\begin{align}\label{TGBa}
			\begin{split}
				&\triplenorm{
					\mathcal N_{\ell,b}^\epsilon(\RR{\mathcal W})
				}_{\gamma_1,0,O_{b+h}^b}^{(b)}
				\\
				&\quad\le
				C_{\mathrm N}
				\left[1+\|\mathcal Z^\epsilon\|_{\overline{O_{s+1+T}^{s-1}}}^2\right]^2
				h^{\frac{1-\kappa}{2}}
				\left[
				1+
				\left(
				[\ \gIc\ ]_{\overline{O_{s+T}^s}}
				\right)^2
				+
				\left(
				[\ \gIs\ ]_{\overline{O_{s+T}^s}}
				\right)^2
				+E^2
				\right],
				\\[0.5em]
				&\triplenorm{
					\mathcal N_{\ell,b}^\epsilon(\RR{\mathcal W})
					-\mathcal N_{\bar\ell,b}^\epsilon(\RR{\mathcal V})
				}_{\gamma_1,0,O_{b+h}^b}^{(b)}
				\\
				&\quad\le
				C_{\mathrm N}
				\left[1+\|\mathcal Z^\epsilon\|_{\overline{O_{s+1+T}^{s-1}}}^2\right]^2
				h^{\frac{1-\kappa}{2}}
				\left[
				1+
				\left(
				[\ \gIc\ ]_{\overline{O_{s+T}^s}}
				\right)^2
				+
				\left(
				[\ \gIs\ ]_{\overline{O_{s+T}^s}}
				\right)^2
				+E^2
				\right]
				\\
				&\qquad\quad\times
				\left(
				\triplenorm{
					\mathbf R_b^+
					(\RR{\mathcal W}-\RR{\mathcal V})
				}_{\gamma_1,0,O_{b+h}^b}^{(b)}
				+|\ell-\bar\ell|
				\right).
			\end{split}
		\end{align}
		Here all model seminorms are computed with respect to
		$\mathcal Z^\epsilon$, and $C_{\mathrm N}\ge1$ depends
		only on $\beta$ and the fixed parameters.
		By \eqref{A222233}, there exists $C_{\mathrm D}\ge1$ such that
		\begin{align}\label{TGBa4}
			&\triplenorm{
				\mu\mathcal G^b_{\gamma_1,2}
				\left(
				\mathbf R_b^+
				(\RR{\mathcal W}-\RR{\mathcal V})
				\right)
			}_{\gamma_1,0,O_{b+h}^b}^{(b)}\le
			C_{\mathrm D}
			\left[1+\|\mathcal Z^\epsilon\|_{\overline{O_{s+1+T}^{s-1}}}^2\right]^2
			|\mu|h
			\triplenorm{
				\mathbf R_b^+
				(\RR{\mathcal W}-\RR{\mathcal V})
			}_{\gamma_1,0,O_{b+h}^b}^{(b)}.
		\end{align}
		Write
		\[
		\RR{\mathcal H}^{b,\epsilon}_\mu
		:=
		\RR{\mathcal H}_\mu^b[P^\epsilon,\mathfrak{R}^{\epsilon}].
		\]
		Since $\gamma_1+\eta<2$, Lemma~\ref{Force} gives
		\begin{align}\label{SG}
			\begin{split}
				&\triplenorm{
					\mathbf R_b^+\RR{\mathcal H}^{b,\epsilon}_\mu
				}_{\gamma_1,0,O_{b+h}^b}^{(b)}\le
				C_{\mathrm H}\Bigl[
				|\mu|h^{1-\frac{\eta}{2}}
				\|P^\epsilon\|_{-\eta,\overline{O_{s+T}^{s}}}
				+
				h\|\mathfrak{R}^{\epsilon}\|_{L^\infty([s,s+T]\times\T^2)}
				\Bigr].
			\end{split}
		\end{align}
		The constants $C_{\mathrm N}$, $C_{\mathrm D}$, and
		$C_{\mathrm H}$ depend only on the fixed parameters.
		Choose
		\[
		C_{\mathrm{aux}}
		\ge\max\{1,C_{\mathrm N},C_{\mathrm D},C_{\mathrm H}\}
		\]
		and set
		\begin{align}\label{SG:Q-explicit}
			\begin{split}
				Q:=
				C_{\mathrm{aux}}
				\Biggl[
				&\left(
				1+
				\|\mathcal Z^\epsilon\|_
				{\overline{O_{s+1+T}^{s-1}}}^{2}
				\right)^2
				\left[
				1+
				\left(
				[\ \gIc\ ]_{\overline{O_{s+T}^s}}
				\right)^2
				+
				\left(
				[\ \gIs\ ]_{\overline{O_{s+T}^s}}
				\right)^2
				\right]
				\\
				&+
				\|P^\epsilon\|_{-\eta,\overline{O_{s+T}^{s}}}
				+
				\|\mathfrak{R}^{\epsilon}\|_{L^\infty([s,s+T]\times\T^2)}
				\Biggr].
			\end{split}
		\end{align}
		Thus $Q\ge1$ is polynomial in the prescribed norms and
		is independent of $\mu$, $b$, and $\ell$.
		Define
		\[
		\mathcal M_{\ell,b}^\epsilon(\RR{\mathcal W})
		:=
		\mathcal N_{\ell,b}^\epsilon(\RR{\mathcal W})
		+
		\mu\mathcal G^b_{\gamma_1,2}(\RR{\mathcal W})
		+
		\mathbf R_b^+\RR{\mathcal H}^{b,\epsilon}_\mu.
		\]
		Following \cite[Lemma~2.1]{ES26}, choose
		\[
		B:=4Q,
		\qquad
		E_\mu:=B(1+|\mu|)^{\frac{\eta}{2}},
		\qquad
		\tau:=
		\min\left\{
		1,\,
		\frac1{8Q},\,
		\bigl(8Q(1+B^2)\bigr)^{-\frac{2}{1-\kappa}}
		\right\}.
		\]
		For $h\le\tau/(1+|\mu|)$, since
		$\eta<\frac{1-\kappa}{2}$,
		\begin{align*}
			Qh^{\frac{1-\kappa}{2}}(1+E_\mu^2)
			&\le
			Q\tau^{\frac{1-\kappa}{2}}
			\left[
			(1+|\mu|)^{-\frac{1-\kappa}{2}}
			+
			B^2(1+|\mu|)^{\eta-\frac{1-\kappa}{2}}
			\right]
			\le\frac18,
			\\
			Q|\mu|h
			&\le\frac18,
			\\
			\triplenorm{
				\mathbf R_b^+\RR{\mathcal H}^{b,\epsilon}_\mu
			}_{\gamma_1,0,O_{b+h}^b}^{(b)}
			&\le
			2Q(1+|\mu|)^{\frac{\eta}{2}}
			=\frac12E_\mu.
		\end{align*}
		Since $E_\mu\ge4$, these estimates imply that
		$\mathcal M_{\ell,b}^\epsilon$ maps the closed ball
		of radius $E_\mu$ into itself and has contraction
		constant at most $\frac14$. It therefore has a unique
		fixed point $\RR{\mathcal W}_\ell$ in this ball.
		For the fixed points corresponding to $\ell$ and $\bar\ell$,
		it follows from \eqref{TGBa}--\eqref{SG} and the above
		choice of $h$ that
		\begin{align*}
			&\triplenorm{
				\mathbf R_b^+
				(\RR{\mathcal W}_\ell-\RR{\mathcal W}_{\bar\ell})
			}_{\gamma_1,0,O_{b+h}^b}^{(b)}
			\\
			&\quad\le
			\frac14
			\triplenorm{
				\mathbf R_b^+
				(\RR{\mathcal W}_\ell-\RR{\mathcal W}_{\bar\ell})
			}_{\gamma_1,0,O_{b+h}^b}^{(b)}
			+
			\frac18|\ell-\bar\ell|,
		\end{align*}
		and hence
		\begin{align}\label{UAsk}
			\triplenorm{
				\mathbf R_b^+
				(\RR{\mathcal W}_\ell-\RR{\mathcal W}_{\bar\ell})
			}_{\gamma_1,0,O_{b+h}^b}^{(b)}
			\le\frac16|\ell-\bar\ell|.
		\end{align}
		For $h$ chosen as above and every $\ell\in\mathbb R$,
		the fixed point $\RR{\mathcal W}_\ell$ satisfies
		\[
		\mathbf R_b^+\RR{\mathcal W}_\ell
		=
		\mathcal N_{\ell,b}^\epsilon(\RR{\mathcal W}_\ell)
		+
		\mu\mathcal G^b_{\gamma_1,2}(\RR{\mathcal W}_\ell)
		+
		\mathbf R_b^+\RR{\mathcal H}^{b,\epsilon}_\mu
		\qquad\text{on }O_{b+h}^b.
		\]
		Reconstructing the fixed-point equation with the model
		$\mathcal Z^\epsilon$ shows that
		$\ell+\mathcal R(\RR{\mathcal W}_\ell)$ solves
		\eqref{SG:auxiliary-barrier}. Classical uniqueness
		therefore gives
		\[
		\mathcal R(\RR{\mathcal W}_\ell)
		=
		\Psi_{\mu,b}^\epsilon(\,\cdot\,;\ell)-\ell
		\qquad\text{on }O_{b+h}^b.
		\]
		For fixed $\epsilon>0$, the classical solution depends
		smoothly on $\ell$. Since reconstruction is given by the
		coefficient of $\gY$, whose boundary weight is one,
		\eqref{UAsk} implies
		\[
		\left|
		\partial_\ell\Psi_{\mu,b}^\epsilon(t,x;\ell)-1
		\right|
		\le\frac16,
		\qquad
		(t,x,\ell)\in[b,b+h]\times\T^2\times\mathbb R.
		\]
		Consequently,
		\begin{align}\label{SG:auxiliary-estimates}
			\begin{split}
				\sup_{\ell\in\mathbb R}\sup_{b\le t\le b+h}
				\|\Psi_{\mu,b}^\epsilon(t,\cdot;\ell)-\ell\|_{L^\infty(\T^2)}
				&\le E_\mu
				=B(1+|\mu|)^{\frac{\eta}{2}},
				\\
				\frac56
				\le\partial_\ell\Psi_{\mu,b}^\epsilon(t,x;\ell)
				&\le\frac76,
				\qquad
				(t,x,\ell)\in[b,b+h]\times\T^2\times\mathbb R.
			\end{split}
		\end{align}
		Since \eqref{SG:auxiliary-estimates} verifies \eqref{YUIa},
		the comparison argument in
		\hyperref[Step11111]{\textbf{Step 1}} yields the following:
		\begin{align}\label{SG:local-comparison-bound}
			\begin{gathered}
				\forall\, b\in[s,s+T),\quad
				\forall\,0<h\le
				\min\left\{\frac{\tau}{1+|\mu|},\,s+T-b\right\},
				\quad
				\forall\,t\in[b,b+h]:
				\\[0.3em]
				\|u_\mu^\epsilon(t,\cdot)\|_{L^\infty(\T^2)}
				\le
				e^{\frac{\mu}{2}(t-b)}
				\|u_\mu^\epsilon(b,\cdot)\|_{L^\infty(\T^2)}
				+
				B(1+|\mu|)^{\frac{\eta}{2}}.
			\end{gathered}
		\end{align}
		\textbf{Step 3.}\label{Step333333}
		Since $0<\kappa<1/3$, we have $\frac{2}{1-\kappa}<3$.
		Using $Q\ge1$, we obtain
		\[
		\begin{split}
			\tau^{-1}
			&=
			\max\left\{
			1,\,
			8Q,\,
			\bigl(8Q(1+B^2)\bigr)^{\frac{2}{1-\kappa}}
			\right\}
			\le
			1+8Q+\bigl(8Q(1+B^2)\bigr)^3.
		\end{split}
		\]
		Set
		\[
		h_\mu:=\frac{\tau}{1+|\mu|}.
		\]
		Fix $t\in(s,s+T]$ and choose
		\[
		N:=\left\lceil\frac{t-s}{h_\mu}\right\rceil,
		\qquad
		t_j:=s+\min\{jh_\mu,t-s\},
		\quad j=0,\ldots,N.
		\]
		Iterating \eqref{SG:local-comparison-bound} along this
		partition yields
		\begin{align}\label{SG:iterated-comparison}
			\begin{split}
				&\|u_\mu^\epsilon(t,\cdot)\|_{L^\infty(\T^2)}
				\\
				&\quad\le
				e^{\frac{\mu}{2}(t-s)}
				\|u_0\|_{L^\infty(\T^2)}
				+
				E_\mu
				\sum_{j=0}^{N-1}
				e^{\frac{\mu}{2}(t-t_{j+1})}
				\\
				&\quad\le
				e^{\frac{\mu}{2}(t-s)}
				\|u_0\|_{L^\infty(\T^2)}
				+
				E_\mu\left[1+\frac{2(T+2)}{\tau}\right].
			\end{split}
		\end{align}
		Here the last inequality uses $|\mu|h_\mu\le1$ and
		\[
		(1+|\mu|)\int_0^{t-s}e^{\frac{\mu}{2}a}\,da
		\le T+2,
		\]
		which holds for every $\mu\le0$.
		Using $E_\mu=B(1+|\mu|)^{\frac{\eta}{2}}$ in
		\eqref{SG:iterated-comparison}, we obtain
		\[
		\begin{split}
			\|u_\mu^\epsilon(t,\cdot)\|_{L^\infty(\T^2)}
			\le{}&
			e^{\frac{\mu}{2}(t-s)}
			\|u_0\|_{L^\infty(\T^2)}
			\\
			&+
			(1+|\mu|)^{\frac{\eta}{2}}
			B\left[1+2(T+2)\tau^{-1}\right].
		\end{split}
		\]
		
		To express the final bound as a polynomial in the three
		prescribed norms, note that the integrated-noise seminorms
		in \eqref{SG:Q-explicit} are bounded by the full model norm.
		Thus $Q\le\overline Q$, where
		\begin{align}\label{SG:D-polynomial1}
			\begin{split}
				\overline Q
				:=
				C_{\mathrm{aux}}\Biggl[
				&
				\left(
				1+\|\mathcal Z^\epsilon\|_
				{\overline{O_{s+1+T}^{s-1}}}^{2}
				\right)^2
				\left(
				1+2\|\mathcal Z^\epsilon\|_
				{\overline{O_{s+1+T}^{s-1}}}^{2}
				\right)
				\\
				&+
				\|P^\epsilon\|_{-\eta,\overline{O_{s+T}^{s}}}
				+
				\|\mathfrak{R}^{\epsilon}\|_{L^\infty([s,s+T]\times\T^2)}
				\Biggr].
			\end{split}
		\end{align}
		We may therefore choose
		\begin{align}\label{SG:D-polynomial}
			\begin{split}
				&D_{\eta,T}(\mathcal Z^\epsilon,P^\epsilon,\mathfrak{R}^{\epsilon})
				\\
				&\quad:=
				4\overline Q\Biggl[
				1+2(T+2)
				\left(
				1+8\overline Q
				+
				\bigl(8\overline Q(1+16\overline Q^2)\bigr)^3
				\right)
				\Biggr].
			\end{split}
		\end{align}
		Indeed, the bound for $\tau^{-1}$ above, together with
		$B=4Q$ and $Q\le\overline Q$, implies
		\[
		B\left[1+2(T+2)\tau^{-1}\right]
		\le
		D_{\eta,T}(\mathcal Z^\epsilon,P^\epsilon,\mathfrak{R}^{\epsilon}).
		\]
		The expression in \eqref{SG:D-polynomial} is a polynomial
		in the three prescribed norms, with nonnegative coefficients
		independent of $\mu$, $\epsilon$, and $u_0$.
		This proves \eqref{SG:regularised-apriori}; the case $t=s$
		is immediate.
		Finally, taking the supremum over $s<t\le s+T$ and using
		$\mu\le0$ gives
		\[
		\sup_{s<t\le s+T}
		\|u_\mu^\epsilon(t,\cdot)\|_{L^\infty(\T^2)}
		\le
		\|u_0\|_{L^\infty(\T^2)}
		+
		(1+|\mu|)^{\frac{\eta}{2}}
		D_{\eta,T}(\mathcal Z^\epsilon,P^\epsilon,\mathfrak{R}^{\epsilon}),
		\]
		as required.
	\end{proof}
	\section{Proof of Proposition \ref{prop:gPAM-one-step}}
	\begin{proof}\label{Alexiiii}
		The main idea is to factor out the scalar damping from the
		linearised evolution along a fixed base solution. Positivity
		then reduces the operator-norm estimate for the drift-free
		evolution to its action on the constant function $1$. The
		short-time bounds for the base solution control this action
		on each interval. Composing the resulting estimates over one
		unit of time gives the derivative bound with the factor $e^\mu$.
		We make this argument precise in three steps, obtaining a bound
		uniform over the absorbing ball with an integrable
		$K_{\mu_0}$ independent of $\mu$.
		
		\textbf{Step 1. Short-time bounds for the base solution.}\label{Step1111}
		Fix $\omega=\mathcal Z$ in the $\theta$-invariant set of full
		probability from Theorem~\ref{thm:gPAM-attractor}. Let
		$\mu\le\mu_0$, $s\in\mathbb R$, and $T\in(0,1]$.
		For each $u_0\in B_{\mu_0}(\theta_s\omega)$, set
		\[
		S_T(u_0)
		:=
		\sup_{w\in O_{s+T}^s}
		\|\mathcal U^{\gY}_{u_0}(w)\|.
		\]
		We follow the proof of \cite[Lemma~2.8]{Gh26},
		keeping the noise and drift contributions separate
		to track the dependence on $\mu$.
		First, recall that, for every $w\in O^s_{s+T}$,
		\begin{align}\label{I478}
			\left(\mathbf R_s^+\RR{\mathcal U}_{u_0}\right)(w)
			={}&
			\mathcal G^s_{\gamma_0,1-\kappa}
			\bigl(
			\Sigma(\RR{\mathcal U}_{u_0})\tilde\star\rb
			\bigr)(w)
			+\mu\mathcal G^s_{\gamma_1,2}
			\left(\RR{\mathcal U}_{u_0}\right)(w)
			+\RR{G^s}(u_0)(w).
		\end{align}
		For $r\in[s,s+T)$ and
		$0<\delta\le\min\{1,s+T-r\}$,
		it follows from \cite[Eq.~(A.21)]{Gh26} that
		\begin{align}\label{A6}
			\begin{split}
				&\triplenorm{
					\mathbf R_r^+
					\left(\Sigma(\RR{\mathcal U}_{u_0})\tilde\star\rb\right)
				}_{\gamma_0,-1-\kappa,O_{\delta+r}^r}^{(r)}
				\\
				&\quad\lesssim
				\triplenorm{
					\mathbf R_r^+\RR{\mathcal U}_{u_0}
				}_{\gamma_1,0,O_{\delta+r}^r}^{(r)}
				\left(
				\sup_{w\in O_{\delta+r}^r}
				\|\mathcal U^{\gY}_{u_0}(w)\|
				\right)^{\gamma_1-1}
				+
				\left(
				\sup_{w\in O_{\delta+r}^r}
				\|\mathcal U^{\gY}_{u_0}(w)\|
				\right)^{\gamma_1}
				\\
				&\qquad+
				\left[
				1+\delta^{\frac{1-\kappa}{2}}
				[\ \gI\ ]_{\overline{O_{\delta+r}^r}}
				\right]
				\triplenorm{
					\mathbf R_r^+\RR{\mathcal U}_{u_0}
				}_{\gamma_1,0,O_{\delta+r}^r}^{(r)}
				\\
				&\qquad+
				\delta^{1-\kappa}
				\left[
				[\ \gI\ ]_{\overline{O_{\delta+r}^r}}
				+
				\left(
				[\ \gI\ ]_{\overline{O_{\delta+r}^r}}
				\right)^2
				\right]
				+
				\delta^{\frac{(1-\kappa)\gamma_1}{2}}
				\left(
				[\ \gI\ ]_{\overline{O_{\delta+r}^r}}
				\right)^{\gamma_1}
				+1.
			\end{split}
		\end{align}
		We use the convention $\mathcal U^{\gY}_{u_0}(s,\cdot)=u_0$.
		We restart \eqref{I478} at time $r$ on an interval of length
		$\delta$. We use the noise and drift convolution estimates
		of \cite[Eqs.~(1.28) and~(1.32)]{Gh26}, respectively.
		Combining them with \eqref{A-11} gives, for some $C\ge1$,
		\begin{align}\label{JMMAs}
			\begin{split}
				&\triplenorm{
					\mathbf R_r^+\RR{\mathcal U}_{u_0}
				}_{\gamma_1,0,O_{\delta+r}^r}^{(r)}
				\\
				&\quad\le
				C\delta^{\frac{1-\kappa}{2}}
				\left[
				\|\mathcal Z\|_{\overline{O_{r+1}^{r-1}}}^2+1
				\right]
				\triplenorm{
					\mathbf R_r^+
					\left(
					\Sigma(\RR{\mathcal U}_{u_0})\tilde\star\rb
					\right)
				}_{\gamma_0,-1-\kappa,O_{\delta+r}^r}^{(r)}
				\\
				&\qquad+
				C|\mu|\delta
				\left[
				\|\mathcal Z\|_{\overline{O_{r+1}^{r-1}}}^2+1
				\right]
				\triplenorm{
					\mathbf R_r^+\RR{\mathcal U}_{u_0}
				}_{\gamma_1,0,O_{\delta+r}^r}^{(r)}
				+
				C\|\mathcal U^{\gY}_{u_0}(r,\cdot)\|_{L^\infty(\mathbb T^d)}.
			\end{split}
		\end{align}
		Let $\overline{C}\ge1$ denote the implicit constant in \eqref{A6},
		and choose $\widetilde C\ge C\overline{C}$.
		The constants $C$, $\overline{C}$, and $\widetilde C$ depend only
		on $\Sigma$, the regularity parameters, and the fixed
		spatial domain. In particular, they are independent of
		$\mu$, $u_0$, $r$, and $\delta$.
		Set
		\begin{align*}
			&M_1(\mathcal Z,r,\delta+r)
			\\
			&\quad:=
			\widetilde C\delta^{\frac{1-\kappa}{2}}
			\left[
			\|\mathcal Z\|_{\overline{O_{r+1}^{r-1}}}^2+1
			\right]
			\Biggl(
			\delta^{1-\kappa}
			\left[
			[\ \gI\ ]_{\overline{O_{\delta+r}^r}}
			+
			\left(
			[\ \gI\ ]_{\overline{O_{\delta+r}^r}}
			\right)^2
			\right]
			+
			\delta^{\frac{(1-\kappa)\gamma_1}{2}}
			\left(
			[\ \gI\ ]_{\overline{O_{\delta+r}^r}}
			\right)^{\gamma_1}
			+1
			\Biggr),
			\\[0.4em]
			&M_2(\mathcal Z,r,\delta+r):=
			\widetilde C
			\left[
			\|\mathcal Z\|_{\overline{O_{r+1}^{r-1}}}^2+1
			\right]
			\left[
			\delta^{\frac{1-\kappa}{2}}
			\left(
			1+
			\delta^{\frac{1-\kappa}{2}}
			[\ \gI\ ]_{\overline{O_{\delta+r}^r}}
			\right)
			+|\mu|\delta
			\right],
			\\[0.4em]
			&M_3(\mathcal Z,r,\delta+r)
			:=
			\widetilde C\delta^{\frac{1-\kappa}{2}}
			\left[
			\|\mathcal Z\|_{\overline{O_{r+1}^{r-1}}}^2+1
			\right].
		\end{align*}
		We suppress the dependence of $M_2$ on $\mu$ in the notation.
		Substituting \eqref{A6} into \eqref{JMMAs} and using these
		definitions yields
		\begin{align}\label{JMMAs-M}
			\begin{split}
				&\triplenorm{
					\mathbf R_r^+\RR{\mathcal U}_{u_0}
				}_{\gamma_1,0,O_{\delta+r}^r}^{(r)}
				\\
				&\quad\le
				C\|\mathcal U^{\gY}_{u_0}(r,\cdot)\|_{L^\infty(\mathbb T^d)}
				+M_1(\mathcal Z,r,\delta+r)
				\\
				&\qquad+
				\left[
				M_2(\mathcal Z,r,\delta+r)
				+
				M_3(\mathcal Z,r,\delta+r)
				\left(
				\sup_{w\in O_{\delta+r}^r}
				\|\mathcal U^{\gY}_{u_0}(w)\|
				\right)^{\gamma_1-1}
				\right]
				\triplenorm{
					\mathbf R_r^+\RR{\mathcal U}_{u_0}
				}_{\gamma_1,0,O_{\delta+r}^r}^{(r)}
				\\
				&\qquad+
				M_3(\mathcal Z,r,\delta+r)
				\left(
				\sup_{w\in O_{\delta+r}^r}
				\|\mathcal U^{\gY}_{u_0}(w)\|
				\right)^{\gamma_1}.
			\end{split}
		\end{align}
		We next bound these quantities uniformly over the admissible
		restarting times and interval lengths.
		Since $\delta\le1$ and $1<\gamma_1<2$, the elementary inequalities
		\[
		a\le1+a^2,
		\qquad
		a^{\gamma_1}\le1+a^2,
		\qquad a\ge0,
		\]
		allow us to control the terms in $M_1$ by a quadratic expression
		in the model seminorm.
		Set $C_\ast:=3\widetilde C$ and define
		\begin{align*}
			\widetilde M_1(\mathcal Z,s,T)
			&:=
			C_\ast
			\left[
			\|\mathcal Z\|_{\overline{O_{s+1+T}^{s-1}}}^2+1
			\right]
			\left[
			1+
			\left(
			[\ \gI\ ]_{\overline{O_{s+T}^s}}
			\right)^2
			\right],
			\\[0.3em]
			\widetilde M_2(\mathcal Z,s,T)
			&:=
			C_\ast
			\left[
			\|\mathcal Z\|_{\overline{O_{s+1+T}^{s-1}}}^2+1
			\right]
			\left[
			1+[\ \gI\ ]_{\overline{O_{s+T}^s}}
			\right],
			\\[0.3em]
			\widetilde M_3(\mathcal Z,s,T)
			&:=
			C_\ast
			\left[
			\|\mathcal Z\|_{\overline{O_{s+1+T}^{s-1}}}^2+1
			\right].
		\end{align*}
		The inclusions of the corresponding model domains imply
		that, for every admissible $r,\delta$,
		\begin{align*}
			M_1(\mathcal Z,r,\delta+r)
			&\le
			\delta^{\frac{1-\kappa}{2}}
			\widetilde M_1(\mathcal Z,s,T),
			\\[0.3em]
			M_2(\mathcal Z,r,\delta+r)
			&\le
			\delta^{\frac{1-\kappa}{2}}
			\widetilde M_2(\mathcal Z,s,T)
			+
			|\mu|\delta\,\widetilde M_3(\mathcal Z,s,T),
			\\[0.3em]
			M_3(\mathcal Z,r,\delta+r)
			&\le
			\delta^{\frac{1-\kappa}{2}}
			\widetilde M_3(\mathcal Z,s,T).
		\end{align*}
		In particular, $\widetilde M_1$, $\widetilde M_2$, and
		$\widetilde M_3$ are independent of $\mu$ for a fixed model
		$\mathcal Z$.
		Since $O_{\delta+r}^r\subseteq O_{s+T}^s$, we have
		\[
		\sup_{w\in O_{\delta+r}^r}
		\|\mathcal U^{\gY}_{u_0}(w)\|
		\le S_T(u_0).
		\]
		Substituting the uniform bounds for $M_1$, $M_2$, and $M_3$
		into \eqref{JMMAs-M} and using the supremum bound by
		$S_T(u_0)$, we obtain
		\begin{align}\label{IAkwewe}
			\begin{split}
				&\triplenorm{
					\mathbf R_r^+\RR{\mathcal U}_{u_0}
				}_{\gamma_1,0,O_{\delta+r}^r}^{(r)}
				\\
				&\quad\le
				C\|\mathcal U^{\gY}_{u_0}(r,\cdot)\|_{L^\infty(\mathbb T^d)}
				+
				\delta^{\frac{1-\kappa}{2}}
				\widetilde M_1(\mathcal Z,s,T)
				\\
				&\qquad+
				\Biggl[
				\delta^{\frac{1-\kappa}{2}}
				\left(
				\widetilde M_2(\mathcal Z,s,T)
				+
				\widetilde M_3(\mathcal Z,s,T)
				S_T(u_0)^{\gamma_1-1}
				\right)
				+
				|\mu|\delta\,\widetilde M_3(\mathcal Z,s,T)
				\Biggr]
				\triplenorm{
					\mathbf R_r^+\RR{\mathcal U}_{u_0}
				}_{\gamma_1,0,O_{\delta+r}^r}^{(r)}
				\\
				&\qquad+
				\delta^{\frac{1-\kappa}{2}}
				\widetilde M_3(\mathcal Z,s,T)S_T(u_0)^{\gamma_1}.
			\end{split}
		\end{align}
		Set
		\[
		A_T(u_0,\mathcal Z)
		:=
		\widetilde M_2(\mathcal Z,s,T)
		+
		\widetilde M_3(\mathcal Z,s,T)
		S_T(u_0)^{\gamma_1-1}.
		\]
		For fixed $s$ and $T$, define
		\begin{align}\label{NMaz}
			\delta_0
			=
			\delta_0(u_0,\mathcal Z,\mu)
			:=
			\min\Biggl\{
			1,\ T,\
			\left(
			\frac{1}{4A_T(u_0,\mathcal Z)}
			\right)^{\frac{2}{1-\kappa}},
			\frac{1}{
				4(1+|\mu|)\widetilde M_3(\mathcal Z,s,T)
			}
			\Biggr\}.
		\end{align}
		The last two entries in \eqref{NMaz} give
		\[
		\delta_0^{\frac{1-\kappa}{2}}
		A_T(u_0,\mathcal Z)
		\le\frac14,
		\qquad
		|\mu|\delta_0\widetilde M_3(\mathcal Z,s,T)
		\le\frac14.
		\]
		In particular,
		\begin{align}\label{NMasas}
			\begin{split}
				&\delta_0^{\frac{1-\kappa}{2}}
				\widetilde M_2(\mathcal Z,s,T)
				+\delta_0^{\frac{1-\kappa}{2}}
				\widetilde M_3(\mathcal Z,s,T)
				S_T(u_0)^{\gamma_1-1}
				\\
				&\qquad+|\mu|\delta_0\widetilde M_3(\mathcal Z,s,T)
				\le\frac12.
			\end{split}
		\end{align}
		Now let $s\le b<c\le s+T$ satisfy $h:=c-b\le\delta_0$.
		Applying \eqref{IAkwewe} with $r=b$ and $\delta=h$,
		and using \eqref{NMasas}, yields
		\begin{align*}
			&\triplenorm{
				\mathbf R_b^+\RR{\mathcal U}_{u_0}
			}_{\gamma_1,0,O_c^b}^{(b)}
			\\
			&\quad\le
			C\|\mathcal U^{\gY}_{u_0}(b,\cdot)\|_{L^\infty(\mathbb T^d)}
			+
			h^{\frac{1-\kappa}{2}}
			\widetilde M_1(\mathcal Z,s,T)
			\\
			&\qquad+
			\frac12
			\triplenorm{
				\mathbf R_b^+\RR{\mathcal U}_{u_0}
			}_{\gamma_1,0,O_c^b}^{(b)}
			+
			h^{\frac{1-\kappa}{2}}
			\widetilde M_3(\mathcal Z,s,T)
			S_T(u_0)^{\gamma_1}.
		\end{align*}
		Moreover, the choice of $\delta_0$ implies
		\[
		h^{\frac{1-\kappa}{2}}
		\widetilde M_3(\mathcal Z,s,T)
		S_T(u_0)^{\gamma_1}
		\le
		\delta_0^{\frac{1-\kappa}{2}}
		A_T(u_0,\mathcal Z)S_T(u_0)
		\le\frac14 S_T(u_0).
		\]
		Absorbing the term involving the modelled-distribution norm
		and using $h\le1$ and the convention
		$\mathcal U^{\gY}_{u_0}(s,\cdot)=u_0$, we obtain
		\begin{align}\label{ASSferg}
			\begin{split}
				&\triplenorm{
					\mathbf R_b^+\RR{\mathcal U}_{u_0}
				}_{\gamma_1,0,O_c^b}^{(b)}
				\\
				&\quad\le
				2\Biggl[
				C\|\mathcal U^{\gY}_{u_0}(b,\cdot)\|_{L^\infty(\mathbb T^d)}
				+
				h^{\frac{1-\kappa}{2}}
				\widetilde M_1(\mathcal Z,s,T)+
				h^{\frac{1-\kappa}{2}}
				\widetilde M_3(\mathcal Z,s,T)
				S_T(u_0)^{\gamma_1}
				\Biggr]
				\\
				&\quad\le
				\left(2C+\frac12\right)S_T(u_0)
				+
				2C\|u_0\|_{L^\infty(\mathbb T^d)}
				+
				2\widetilde M_1(\mathcal Z,s,T)
				\\
				&\quad=:
				\Lambda(u_0,\mathcal Z).
			\end{split}
		\end{align}
		In summary,
		\begin{align}\label{ASASa}
			\forall\,s\le b<c\le s+T,\quad c-b\le\delta_0:
			\qquad
			\triplenorm{
				\mathbf R_b^+\RR{\mathcal U}_{u_0}
			}_{\gamma_1,0,O_c^b}^{(b)}
			\le\Lambda(u_0,\mathcal Z).
		\end{align}
		\textbf{Step 2. Bounds for the drift-free linear evolution.}\label{Step2222} Fix $s\le b<c\le s+T$ with $h:=c-b\le\delta_0$.
		Choose smooth renormalised models $\mathcal Z^\epsilon\to\mathcal Z$
		and let $\RR{\mathcal U}_{u_0}^\epsilon$ be the corresponding
		base solutions with the same drift and initial datum.
		Stability on successive restarting intervals and continuity
		of composition give convergence of the pairs
		$(\mathcal Z^\epsilon,\Sigma'(\RR{\mathcal U}_{u_0}^\epsilon))$
		to $(\mathcal Z,\Sigma'(\RR{\mathcal U}_{u_0}))$ in the topology
		required by Lemma~\ref{lem:linear-positivity}, both on
		$O_{s+T}^s$ and on each restarted interval $O_c^b$.
		The modelled solution $\RR{\mathcal P}_b$ corresponding to
		$p_b[1]$ in that lemma solves
		
		\[
		\begin{cases}
			(\partial_t-\Delta)\RR{\mathcal P}_b
			=
			\bigl(
			\Sigma'(\RR{\mathcal U}_{u_0})
			\star\RR{\mathcal P}_b
			\bigr)\tilde\star\rb,
			& b<t\le c,\\
			\mathcal R(\RR{\mathcal P}_b)(b,\cdot)=1.
		\end{cases}
		\]
		Its coefficient is evaluated along the base solution
		$\RR{\mathcal U}_{u_0}$ with drift $\mu$.
		Applying \cite[Remark~2.3]{Gh26} with $F=\Sigma'$ and
		using \eqref{ASASa}, we obtain
		\begin{align}\label{Pcoeffbound}
			\triplenorm{
				\mathbf R_b^+\Sigma'(\RR{\mathcal U}_{u_0})
			}_{\gamma_1,0,O_c^b}^{(b)}
			\le
			C_0\left[
			1+
			\left([\ \gI\ ]_{\overline{O_{s+T}^s}}\right)^2
			+\Lambda(u_0,\mathcal Z)^2
			\right],
		\end{align}
		where $C_0\ge1$ depends only on $\Sigma$ and the fixed parameters.
		Define
		\[
		\mathcal L_b(\RR{\mathcal H})
		:=
		\mathcal G^b_{\gamma_0,1-\kappa}
		\left(
		\bigl(
		\Sigma'(\RR{\mathcal U}_{u_0})
		\star\RR{\mathcal H}
		\bigr)\tilde\star\rb
		\right).
		\]
		Combining \eqref{Kias}, \eqref{multi}, and \eqref{Pcoeffbound}
		and using
		$\|\Gamma\|_{\overline{O_c^b}}
		\le \|\mathcal Z\|_{\overline{O_{s+1+T}^{s-1}}}$,
		we obtain
		\begin{align}\label{Plinearbound}
			\triplenorm{
				\mathbf R_b^+\mathcal L_b(\RR{\mathcal H})
			}_{\gamma_1,0,O_c^b}^{(b)}
			\le
			\mathfrak M(u_0,\mathcal Z)
			h^{\frac{1-\kappa}{2}}
			\triplenorm{
				\mathbf R_b^+\RR{\mathcal H}
			}_{\gamma_1,0,O_c^b}^{(b)},
		\end{align}
		where
		\[
		\mathfrak M(u_0,\mathcal Z)
		:=
		C_1
		\left[
		1+\|\mathcal Z\|_{\overline{O_{s+1+T}^{s-1}}}^{2}
		\right]^2
		\left[
		1+
		\left([\ \gI\ ]_{\overline{O_{s+T}^s}}\right)^2
		+\Lambda(u_0,\mathcal Z)^2
		\right]
		\]
		and $C_1\ge1$ depends only on $\Sigma$ and the fixed parameters.
		Set
		\[
		\delta_1=\delta_1(u_0,\mathcal Z,\mu)
		:=
		\min\left\{
		\delta_0,\,
		(4\mathfrak M(u_0,\mathcal Z))^{-\frac{2}{1-\kappa}}
		\right\}.
		\]
		For $h\le\delta_1$, write
		$q:=\mathfrak M(u_0,\mathcal Z)h^{(1-\kappa)/2}\le\frac14$.
		The mild formulation is
		\begin{equation}\label{MAIN2}
			\RR{\mathcal P}_b
			=
			\RR{G^b}(1)+\mathcal L_b(\RR{\mathcal P}_b)
			\qquad\text{on }O_c^b.
		\end{equation}
		By \eqref{A-11}, the weighted norm of $\mathbf R_b^+\RR{G^b}(1)$
		is bounded by a constant $C_2\ge1$ depending only on the fixed
		parameters. Taking the weighted norm in \eqref{MAIN2} and
		using \eqref{Plinearbound} gives
		\[
		(1-q)
		\triplenorm{
			\mathbf R_b^+\RR{\mathcal P}_b
		}_{\gamma_1,0,O_c^b}^{(b)}
		\le C_2.
		\]
		Consequently,
		\begin{align}\label{Pcloseone}
			\begin{split}
				\triplenorm{
					\mathbf R_b^+\bigl(\RR{\mathcal P}_b-\RR{G^b}(1)\bigr)
				}_{\gamma_1,0,O_c^b}^{(b)}
				&\le \frac{C_2q}{1-q}\\
				&\le 2C_2\mathfrak M(u_0,\mathcal Z)
				h^{\frac{1-\kappa}{2}}.
			\end{split}
		\end{align}
		Write $p_b(t,x):=p_b[1](t,x)$.
		The degree-zero coefficient of
		$\RR{\mathcal P}_b-\RR{G^b}(1)$ is $p_b-1$ and has
		boundary weight one. Thus, for every $s\le b<c\le s+T$
		with $c-b\le\delta_1$, \eqref{Pcloseone} gives
		\begin{align}\label{Preconstructionbound}
			\sup_{b<t\le c}\|p_b(t,\cdot)\|_{L^\infty(\mathbb T^d)}
			\le
			1+2C_2\mathfrak M(u_0,\mathcal Z)(c-b)^{\frac{1-\kappa}{2}}.
		\end{align}
		\textbf{Step 3. Time-one derivative bound on the absorbing ball.}\label{Step3333}
		Take $T=1$ and fix $u_0\in B_{\mu_0}(\theta_s\omega)$.
		For $\tilde u\in L^\infty(\mathbb T^d)$, set
		\[
		\RR{\mathcal V}[\tilde u]
		:=
		D_{u_0}\RR{\mathcal J}_1[\tilde u],
		\qquad
		\RR{\mathcal J}_1(u_0)=\RR{\mathcal U}_{u_0}.
		\]
		By \cite[Proposition~2.11]{Gh26}, this derivative solves
		the linearised equation with coefficient
		$\Sigma'(\RR{\mathcal U}_{u_0})$ and drift $\mu$.
		Using the cutoff $\delta_1$ from \hyperref[Step2222]{\textbf{Step 2}}, set
		\[
		N:=\left\lceil\delta_1^{-1}\right\rceil,
		\qquad
		t_j:=s+\min\{j\delta_1,1\},
		\quad j=0,\ldots,N.
		\]
		Then $h_j:=t_{j+1}-t_j\in(0,\delta_1]$ for $j<N$ and
		$N\le 2\delta_1^{-1}$. By Corollary~\ref{UAIsasa},
		\eqref{Preconstructionbound}, and $1+x\le e^x$, we have
		\begin{align}\label{DerivativeDelta}
			\begin{split}
				&\|\mathcal R(\RR{\mathcal V}[\tilde u])
				(s+1,\cdot)\|_{L^\infty(\mathbb T^d)}
				\\
				&\quad\le
				e^\mu
				\prod_{j=0}^{N-1}
				\left[
				1+2C_2\mathfrak M(u_0,\mathcal Z)
				h_j^{\frac{1-\kappa}{2}}
				\right]
				\|\tilde u\|_{L^\infty(\mathbb T^d)}
				\\
				&\quad\le
				\exp\left[
				\mu+
				4C_2\mathfrak M(u_0,\mathcal Z)
				\delta_1^{-\frac{1+\kappa}{2}}
				\right]
				\|\tilde u\|_{L^\infty(\mathbb T^d)}.
			\end{split}
		\end{align}
		By \eqref{NMaz} and the definition of $\delta_1$ in \hyperref[Step2222]{\textbf{Step 2}},
		\begin{align}\label{delta1-explicit}
			\delta_1^{-1}
			=
			\max\Biggl\{
			1,\,
			\bigl(4A_1(u_0,\mathcal Z)\bigr)^{\frac{2}{1-\kappa}},\,
			4(1+|\mu|)\widetilde M_3(\mathcal Z,s,1),\,
			\bigl(4\mathfrak M(u_0,\mathcal Z)\bigr)^{\frac{2}{1-\kappa}}
			\Biggr\}.
		\end{align}
		Take $s=0$, so that $\mathcal Z=\omega$. The absorbing-ball
		bound and \eqref{GPAM:global-apriori} give
		\[
		\|u_0\|_{C(\T^d)}\le R_{\mu_0}(\omega),
		\qquad
		S_1(u_0)\le R_{\mu_0}(\omega)+F_\delta(\omega),
		\]
		uniformly for $u_0\in B_{\mu_0}(\omega)$ and $\mu\le\mu_0$.
		Dividing \eqref{delta1-explicit} by $1+|\mu|$ cancels this
		factor in the third entry of the maximum and decreases the
		other entries. For the fixed $\delta$ in the proposition,
		the local model norm controls the integrated-noise seminorm
		and bounds $F_\delta(\omega)$ polynomially. Using these bounds
		in $\Lambda$, $A_1$, and $\mathfrak M$, and bounding fractional
		powers by polynomials, we obtain a deterministic polynomial
		$Q$ with nonnegative coefficients such that
		\[
		4C_2\mathfrak M(u_0,\omega)
		\left(\frac{\delta_1^{-1}}{1+|\mu|}\right)^{\frac{1+\kappa}{2}}
		\le
		Q\left(
		R_{\mu_0}(\omega),
		\|\omega\|_{\overline{O_3^{-1}}}
		\right)
		=:K_{\mu_0}(\omega).
		\]
		By Remark~\ref{rem:local-model-moments} and \eqref{TTEEMM},
		we have $K_{\mu_0}\in L^1(\Omega)$. Thus
		\eqref{DerivativeDelta} yields
		\begin{align}\label{DerivativeFinal}
			\|\mathcal R(\RR{\mathcal V}[\tilde u])
			(1,\cdot)\|_{L^\infty(\mathbb T^d)}
			\le
			\exp\left[
			\mu+
			K_{\mu_0}(\omega)(1+|\mu|)^{\frac{1+\kappa}{2}}
			\right]
			\|\tilde u\|_{L^\infty(\mathbb T^d)}.
		\end{align}
		For $\tilde u\in C(\T^d)$, the reconstructed derivative at
		time $1$ is $D_{u_0}\varphi_{\mu,\omega}^{1}[\tilde u]$.
		Taking the operator norm and the supremum over
		$u_0\in B_{\mu_0}(\omega)$ in \eqref{DerivativeFinal} gives
		\eqref{gPAM:one-step-derivative}. Since $B_{\mu_0}(\omega)$ is convex, the mean-value inequality
		and \eqref{gPAM:one-step-derivative} give
		\eqref{gPAM:one-step-Lipschitz}.
	\end{proof}
	\section{Proof of Proposition \ref{prop:SG-one-step}}
	\begin{proof}\label{Alexiii}
		We follow the proof of Proposition~\ref{prop:gPAM-one-step}
		and focus on the modifications arising from the two noise
		terms, the additive forcing, and the $\mu$-dependent
		absorbing radius.
		Fix $\mu\le\mu_0$ and $\hat\omega=(\mathcal Z,P,\mathfrak R)$ in the
		$\widehat\theta$-invariant set of full probability from
		Theorem~\ref{thm:SG-attractor}. The differentiability argument
		of \cite[Proposition~2.11]{Gh26} applies to both trigonometric
		terms in \eqref{SG:fixed-point}. The derivative solves
		\eqref{SG:linearised-remainder} with $s=0$.
		Let $\RR{\mathcal U}_{u_0}$
		be the modelled solution of \eqref{SG:fixed-point} in the
		environment $\hat\omega$, with drift $\mu$ and initial datum
		$u_0$ at time $0$. Then
		\[
		\mathcal U^{\gY}_{u_0}(t,\cdot)
		=
		\mathcal R(\RR{\mathcal U}_{u_0})(t,\cdot)
		=
		\widehat\varphi_{\mu,\hat\omega}^{t}(u_0),
		\qquad 0<t\le1.
		\]
		For $u_0\in\widehat B_{\mu_0,\mu}(\hat\omega)$, the a priori bound
		used in Theorem~\ref{thm:SG-attractor} gives
		\begin{align}\label{2aswc}
			S_1(u_0)
			&:=
			\sup_{0\le t\le1}
			\|\widehat\varphi_{\mu,\hat\omega}^t(u_0)\|_{C(\T^2)}
			\le
			(1+|\mu|)^{\eta/2}\bigl(
			\widehat R_{\mu_0}(\hat\omega)+\widehat F_\eta(\hat\omega)
			\bigr).
		\end{align}
		In the estimates below, $C(\hat\omega)\ge1$ is a polynomial
		in the four quantities
		\[
		\widehat R_{\mu_0}(\hat\omega),\qquad
		\|\mathcal Z\|_{\overline{O_3^{-1}}},\qquad
		\|P\|_{-\eta,\overline{O_3^{-1}}},\qquad
		\|\mathfrak R\|_{L^\infty([-1,3]\times\T^2)}.
		\]
		The polynomial has deterministic nonnegative coefficients
		and may be enlarged between estimates. Each choice is
		independent of $\mu$, $u_0$, $b$, $h$, and $\tau$. 
		For $0\le b<b+h\le1$, we use the mild formulation on
		$O_{b+h}^b$ with initial datum
		$\widehat\varphi_{\mu,\hat\omega}^{b}(u_0)$ at time $b$.
		Set
		\[
		X_{b,h}:=
		\triplenorm{
			\mathbf R_b^+\RR{\mathcal U}_{u_0}
		}_{\gamma_1,0,O_{b+h}^b}^{(b)}.
		\]
		The lift of the forcing $\mu P+\mathfrak R$ in this formulation is
		$\RR{\mathcal H}_\mu^b[P,\mathfrak R]$. Applying
		\eqref{SG:forcing-lift-bound} with $Q=P$ and $f=\mathfrak R$ bounds
		its weighted norm by
		\[
		C_{\mathrm H}\left[
		|\mu|h^{1-\eta/2}\|P\|_{-\eta,\overline{O_1^0}}
		+h\|\mathfrak R\|_{L^\infty([0,1]\times\T^2)}
		\right].
		\]
		With $s=0$ and $T=1$, we apply the estimates leading to
		\eqref{IAkwewe} to the two noise terms, using the sum of the
		two integrated-noise seminorms. Adding the forcing bound and
		including the local model and forcing factors in $C(\hat\omega)$
		gives
		\begin{align}\label{IO8axz}
			\begin{split}
				X_{b,h}
				&\le C(\hat\omega)\left[
				S_1(u_0)+h^{(1-\kappa)/2}+h^{(1-\kappa)/2} S_1(u_0)^{\gamma_1}
				\right]\\
				&\quad+
				C(\hat\omega)\left[
				h^{(1-\kappa)/2}\bigl(1+S_1(u_0)^{\gamma_1-1}\bigr)+|\mu|h
				\right]X_{b,h}\\
				&\quad+
				C(\hat\omega)\left[|\mu|h^{1-\eta/2}+h\right].
			\end{split}
		\end{align}
		Let $\tau\in(0,1]$ and $0<h\le\tau/(1+|\mu|)$.
		\begin{itemize}
			\item By \eqref{2aswc}, the restriction on $h$, and
			$\eta(\gamma_1-1)/2<(1-\kappa)/2$, we have
			\begin{align}\label{48xsas}
				h^{(1-\kappa)/2} S_1(u_0)^{\gamma_1-1}
				&\le C(\hat\omega)\tau^{(1-\kappa)/2}
				(1+|\mu|)^{\eta(\gamma_1-1)/2-{(1-\kappa)/2}}
				\le C(\hat\omega)\tau^{(1-\kappa)/2}.
			\end{align}
			Since $h^{(1-\kappa)/2},|\mu|h\le\tau^{(1-\kappa)/2}$, the full coefficient
			of $X_{b,h}$ in \eqref{IO8axz} is bounded by
			$C(\hat\omega)\tau^{(1-\kappa)/2}$ after enlarging the polynomial
			$C(\hat\omega)$.
			
			\item Multiplying \eqref{48xsas} by $S_1(u_0)$ gives
			\[
			h^{(1-\kappa)/2} S_1(u_0)^{\gamma_1}
			\le C(\hat\omega)\tau^{(1-\kappa)/2} S_1(u_0).
			\]
			Since $h^{(1-\kappa)/2},\tau^{(1-\kappa)/2}\le1$, the first bracket in
			\eqref{IO8axz} is bounded by $1+(1+C(\hat\omega))S_1(u_0)$.
			By \eqref{2aswc},
			\[
			1+(1+C(\hat\omega))S_1(u_0)
			\le
			\Bigl[
			1+(1+C(\hat\omega))
			\bigl(\widehat R_{\mu_0}(\hat\omega)
			+\widehat F_\eta(\hat\omega)\bigr)
			\Bigr](1+|\mu|)^{\eta/2}.
			\]
			The product of the displayed prefactor with the factor
			$C(\hat\omega)$ in \eqref{IO8axz} is polynomially bounded in
			the same quantities. Increasing $C(\hat\omega)$ to absorb this
			product bounds the first term in \eqref{IO8axz} by
			$C(\hat\omega)(1+|\mu|)^{\eta/2}$.
			
			\item The forcing terms satisfy
			\[
			|\mu|h^{1-\eta/2}+h
			\le \tau^{1-\eta/2}(1+|\mu|)^{\eta/2}+1
			\le 2(1+|\mu|)^{\eta/2}.
			\]
		\end{itemize}
		Substituting the preceding bounds into \eqref{IO8axz} and
		enlarging the polynomial $C(\hat\omega)$ gives
		\[
		X_{b,h}
		\le C(\hat\omega)(1+|\mu|)^{\eta/2}
		+C(\hat\omega)\tau^{(1-\kappa)/2} X_{b,h}.
		\]
		For $0\le b<b+h\le1$, absorption as in \eqref{ASSferg} gives
		\begin{align}\label{YUJas}
			\begin{gathered}
				X_{b,h}\le 2C(\hat\omega)(1+|\mu|)^{\eta/2},
				\\
				\text{provided that}\quad
				0<\tau\le\bigl(2C(\hat\omega)\bigr)^{-\frac{2}{1-\kappa}}
				\quad\text{and}\quad
				0<h\le\frac{\tau}{1+|\mu|}.
			\end{gathered}
		\end{align}
		On the same intervals, write $F_{\mathrm c}(v)=\beta\cos(\beta v)$
		and $F_{\mathrm s}(v)=-\beta\sin(\beta v)$ for the two coefficient
		functions in \eqref{SG:linearised-remainder}. As in the passage
		from \eqref{ASASa} to \eqref{Pcoeffbound}, for each
		$\mathfrak a\in\{\mathrm c,\mathrm s\}$ we obtain
		\[
		\triplenorm{
			\mathbf R_b^+F_{\mathfrak a}(\RR{\mathcal U}_{u_0})
		}_{\gamma_1,0,O_{b+h}^b}^{(b)}
		\le C(\hat\omega)(1+X_{b,h}^2)
		\le C(\hat\omega)(1+|\mu|)^\eta.
		\]
		The prefactor in the first inequality includes the squared
		integrated-noise seminorms. The second inequality follows
		from \eqref{YUJas} after enlarging the polynomial
		$C(\hat\omega)$ to absorb the square of the prefactor in that bound.
		With the base solution $\RR{\mathcal U}_{u_0}$ held fixed,
		we define the drift-free integral operator on $O_{b+h}^b$ by
		\[
		\widehat{\mathcal L}_b(\RR{\mathcal H})
		:=
		\mathcal G^b_{\gamma_0,1-\kappa}
		\left(
		\sum_{\mathfrak a\in\{\mathrm c,\mathrm s\}}
		\bigl(
		F_{\mathfrak a}(\RR{\mathcal U}_{u_0})
		\star\RR{\mathcal H}
		\bigr)\tilde\star\rb_{\mathfrak a}
		\right).
		\]
		Applying the product and convolution estimates used in
		\eqref{Plinearbound} to each noise term and inserting the
		coefficient bounds gives
		\[
		\triplenorm{
			\mathbf R_b^+\widehat{\mathcal L}_b(\RR{\mathcal H})
		}_{\gamma_1,0,O_{b+h}^b}^{(b)}
		\le
		q_{b,h}
		\triplenorm{
			\mathbf R_b^+\RR{\mathcal H}
		}_{\gamma_1,0,O_{b+h}^b}^{(b)},
		\]
		where $q_{b,h}:=C(\hat\omega)(1+|\mu|)^\eta h^{(1-\kappa)/2}$.
		Here we enlarge $C(\hat\omega)$ to absorb the constants in the
		product and convolution estimates and the factor $2$ from summing
		the two noise terms.
		We fix $C(\hat\omega)$ at the value used to define $q_{b,h}$
		and set
		\begin{align}\label{IAKSxa}
			\tau:=\bigl(4C(\hat\omega)\bigr)^{-\frac{2}{1-\kappa}}.
		\end{align}
		Since $C(\hat\omega)$ has only increased, this choice satisfies
		the restriction on $\tau$ in \eqref{YUJas}. For
		$0\le b<b+h\le1$ and $h\le\tau/(1+|\mu|)$, we have
		\[
		q_{b,h}
		\le C(\hat\omega)\tau^{(1-\kappa)/2}
		(1+|\mu|)^{\eta-(1-\kappa)/2}
		\le C(\hat\omega)\tau^{(1-\kappa)/2}
		=\tfrac14,
		\]
		where the second inequality uses $\eta<(1-\kappa)/2$.
		Recall from Remark~\ref{UJUJJxs} that $\widehat p_b[1]$ is
		the reconstructed solution of the drift-free linearised
		equation with initial datum $1$ at time $b$. The fixed-point
		argument leading to \eqref{Preconstructionbound} gives
		\[
		\|\widehat p_b[1](b+h,\cdot)-1\|_{L^\infty(\T^2)}
		\le \frac{C_2q_{b,h}}{1-q_{b,h}}
		\le 2C_2q_{b,h},
		\]
		where $C_2\geq 1$ bounds the weighted norm of the heat lift
		$\RR{G^b}(1)$ by \eqref{A-11}. The triangle inequality gives
		\begin{align}\label{SG:short-time-linear-bound}
			\begin{split}
				\|\widehat p_b[1](b+h,\cdot)\|_{L^\infty(\T^2)}
				&\le 1+2C_2q_{b,h}\\
				&=1+2C_2C(\hat\omega)(1+|\mu|)^\eta h^{(1-\kappa)/2}.
			\end{split}
		\end{align}
		Set $N:=\lceil(1+|\mu|)/\tau\rceil$ and partition $[0,1]$ at
		\[
		t_j:=\frac{j\tau}{1+|\mu|},\qquad j=0,\ldots,N-1,
		\qquad t_N:=1.
		\]
		The lengths $h_j:=t_{j+1}-t_j$ satisfy
		\[
		h_j=\frac{\tau}{1+|\mu|}\quad (0\le j<N-1),
		\qquad
		h_{N-1}=1-\frac{(N-1)\tau}{1+|\mu|}
		\in\left(0,\frac{\tau}{1+|\mu|}\right].
		\]
		Since $\tau\le1$, we have $N\le 2(1+|\mu|)/\tau$.
		By \eqref{SG:linear-product-bound} with $s=0$,
		\eqref{SG:short-time-linear-bound}, and $1+x\le e^x$, we obtain
		\begin{align*}
			\left\|D_{u_0}\widehat\varphi_{\mu,\hat\omega}^{1}\right\|_
			{\mathcal L(C(\T^2))}
			&\le
			\exp\left[
			\mu+2C_2C(\hat\omega)(1+|\mu|)^\eta
			\sum_{j=0}^{N-1}h_j^{(1-\kappa)/2}
			\right]\\
			&\le
			\exp\left[
			\mu+4C_2C(\hat\omega)\tau^{-(1+\kappa)/2}
			(1+|\mu|)^{(1+\kappa)/2+\eta}
			\right].
		\end{align*}
		The bound is uniform over
		$u_0\in\widehat B_{\mu_0,\mu}(\hat\omega)$, so
		\eqref{SG:one-step-derivative} holds with
		\[
		\widehat K_{\mu_0}(\hat\omega)
		:=4C_2C(\hat\omega)\tau^{-(1+\kappa)/2}
		=C_2\tau^{-1}
		=C_2\bigl(4C(\hat\omega)\bigr)^{2/(1-\kappa)},
		\]
		where the equalities use \eqref{IAKSxa}. This choice is
		independent of $\mu$. The moment bounds in
		Theorem~\ref{thm:SG-attractor} and Remark~\ref{rem:SG-model-moments}
		give moments of every finite order for $C(\hat\omega)$, hence
		$\widehat K_{\mu_0}\in L^1(\widehat\Omega)$.
		The mean-value theorem on the convex ball
		$\widehat B_{\mu_0,\mu}(\hat\omega)$ gives
		\eqref{SG:one-step-Lipschitz}.
	\end{proof}
	\section{Proof of Lemma \ref{lem:gPAM-Ito}}
	\begin{proof}\label{Alexiii5}
		We adapt the identification argument of
		\cite[Theorem~6.2 and Corollary~6.5]{HP15} to the spatial
		covariance operator $Q$. Let $\RR{\mathcal U}_{s,u_0}$ solve
		\eqref{LOAswe} for the limiting model $\mathcal Z=(\Pi,\Gamma)$,
		and set $u=\mathcal R(\RR{\mathcal U}_{s,u_0})$.
		The model identities give the noise term in It\^o form after
		reconstruction. Testing the resulting weak equation against
		Fourier modes yields the mild formulation.
		
		Let $(\mathcal F_t)_{t\in\mathbb R}$ be the usual augmentation
		of the filtration generated by the increments of $W^Q$ up to
		time $t$. For a predictable integrand $g$ with compact time
		support and $\|g\|_{\mathcal W^{1/2,Q}}<\infty$ almost surely,
		we write $W^{1/2,Q}(g)$ for its It\^o integral against $W^Q$,
		using localization when needed (see \cite[Section~4.2.1]{DZ14}).
		For deterministic $g$, this agrees with the isonormal integral
		of Definition~\ref{isonormal}.
		
		\noindent\textbf{Identification of the model on future-supported tests.}
		We show that the model pairings with tests supported strictly after
		the base time are given by It\^o integrals against $W^Q$.
		
		\begin{enumerate}
			\item\label{item:gPAM-Ito-Wick}
			Fix $z=(t,x)$ and $\phi\in C_c^2(\mathbb R^{d+1})$ with
			$\operatorname{supp}\phi\subset(t,\infty)\times\mathbb R^d$.
			Recall that the Wick decomposition of \eqref{Ik78965}, with
			$C_\epsilon$ as in \eqref{AISmfdsd}, gives
			\[
			\Pi_z^\epsilon(\gIb)
			=
			\hat{\mathcal Y}^{\epsilon;2}(z,\cdot)
			-
			\hat{\mathcal Y}^{\epsilon;0}(z,\cdot).
			\]
			The deterministic term (i.e.\ $\hat{\mathcal Y}^{\epsilon;0}(z,\cdot)$)
			vanishes on $\operatorname{supp}\phi$ for sufficiently small $\epsilon$,
			since $K$ vanishes at negative times, the noise is white in time, and
			the mollifier has compact support (see \cite[Remark~5.4]{HP15}).
			Recall that
			\[
			\hat{\mathcal Y}^{\epsilon;2}(z,w)
			=
			\int_{\mathbb R^{d+1}}
			\bigl(K(w-v)-K(z-v)\bigr)
			\bigl(
			\xi^{1/2,Q,\epsilon}(\omega,v)
			\diamond
			\xi^{1/2,Q,\epsilon}(\omega,w)
			\bigr)
			\,\mathrm dv.
			\]
			For $w\in\operatorname{supp}\phi$, both $K(w-v)$ and $K(z-v)$
			restrict the time of $v$ to be at most that of $w$. 
			For each fixed $w\in\operatorname{supp}\phi$, convergence of the
			mollified kernels in $\mathcal W^{1/2,Q}$ and the isonormal
			isometry give
			\begin{align}\label{NAJSxasaas}
				\int_{\mathbb R^{d+1}}
				\bigl(K(w-v)-K(z-v)\bigr)
				\xi^{1/2,Q,\epsilon}(\omega,v)\,\mathrm dv
				\xrightarrow[\epsilon\to0]{L^2(\Omega)}
				\mathcal I[\xi^{1/2,Q}](w)-\mathcal I[\xi^{1/2,Q}](z).
			\end{align}
			On $\operatorname{supp}\phi$, this difference depends only on
			the noise up to the time of $w$. After multiplication by $\phi$
			and periodization, it gives a continuous adapted process, hence
			a predictable integrand for $W^{1/2,Q}$.
			By Proposition~\ref{IKaszx}, the pairings
			$\langle\Pi_z^\epsilon\gIb,\phi\rangle$ converge in probability
			to $\langle\Pi_z\gIb,\phi\rangle$. 
			To identify the $L^2(\Omega)$-limit of
			$\langle\hat{\mathcal Y}^{\epsilon;2}(z,\cdot),\phi\rangle$
			as $\epsilon\to0$, we apply dominated convergence in $w$ to the
			kernels underlying \eqref{NAJSxasaas}. The Wiener-chaos isometry
			and the iterated It\^o representation \cite[Eq.~(1.27)]{Nua06}
			then give
			\[
			\int_{\mathbb R^{d+1}}
			\hat{\mathcal Y}^{\epsilon;2}(z,w)\phi(w)\,\mathrm dw
			\xrightarrow[\epsilon\to0]{L^2(\Omega)}
			W^{1/2,Q}\left(
			\left[
			\phi\bigl(
			\mathcal I[\xi^{1/2,Q}]
			-\mathcal I[\xi^{1/2,Q}](z)
			\bigr)
			\right]^{\mathrm{per}}
			\right).
			\]
			Comparing these limits gives
			\[
			\langle\Pi_z\gIb,\phi\rangle
			=
			W^{1/2,Q}\left(
			\left[
			\phi\bigl(
			\mathcal I[\xi^{1/2,Q}]
			-\mathcal I[\xi^{1/2,Q}](z)
			\bigr)
			\right]^{\mathrm{per}}
			\right).
			\]
			The model formulas in \eqref{Ik7896508} also give
			\begin{align*}
				\langle\Pi_z\rb,\phi\rangle
				&=W^{1/2,Q}(\phi^{\mathrm{per}}),\\
				\langle\Pi_z(\gXXXX\rb),\phi\rangle
				&=W^{1/2,Q}\bigl([\phi(X^i-X^i(z))]^{\mathrm{per}}\bigr),
				\qquad i=1,\ldots,d.
			\end{align*}
			\item\label{item:gPAM-Ito-adapted}
			Let $\RR{\mathcal U}_{s,u_0}^{\epsilon}$ be the fixed-point solution
			for the smooth renormalized model $\mathcal Z^\epsilon$. Since the
			kernels in \eqref{HEAT} vanish at negative times,
			$\RR{\mathcal U}_{s,u_0}^{\epsilon}(z)$ depends only on the mollified
			noise up to time $t$ for $z=(t,x)$ with $t>s$. By the time support
			of the mollifier, it is $\mathcal F_{t+c_\rho\epsilon^2}$-measurable.
			Fixed-point stability under model convergence gives convergence in
			probability to $\RR{\mathcal U}_{s,u_0}(z)$. The limit is
			$\mathcal F_{t+\delta}$-measurable for every $\delta>0$, hence
			$\mathcal F_t$-measurable by right-continuity of the completed
			filtration. Its $\gY$-coefficient is $u(t,x)$, so spatial continuity
			gives $\mathcal F_t$-measurability of $u(t,\cdot)$ in $C(\T^d)$.
			The coefficients of $\Sigma(\RR{\mathcal U}_{s,u_0})(z)$ are also
			$\mathcal F_t$-measurable as functions of $\RR{\mathcal U}_{s,u_0}(z)$.
			For each such coefficient $A$, the process
			$r\mapsto A\mathbf 1_{(t,\infty)}(r)$ is left-continuous and
			adapted, hence predictable. Since $\phi$ is supported strictly
			after $t$, multiplication by $A$ agrees with multiplication by
			this process on the support of the integrands in
			item~\ref{item:gPAM-Ito-Wick}. We take the coefficients inside
			the It\^o integrals by localization on events where they are
			bounded, using the multiplication rule in
			\cite[Proposition~5.31(b)]{Sep12}. Summing over the symbols gives
			\[
			\left\langle
			\Pi_z\left[
			\bigl(\Sigma(\RR{\mathcal U}_{s,u_0})\tilde\star\rb\bigr)(z)
			\right],\phi
			\right\rangle
			=
			W^{1/2,Q}\left(
			\left[
			\phi\,\Pi_z\bigl[\Sigma(\RR{\mathcal U}_{s,u_0})(z)\bigr]
			\right]^{\mathrm{per}}
			\right).
			\]
			The integrand on the right-hand side is predictable as a finite
			sum of predictable products. The identity is the counterpart of
			\cite[Eq.~(4.12)]{HP15} for the modelled nonlinearity.
			\item\label{item:gPAM-Ito-scaling}
			As in \cite[proof of Theorem~6.2]{HP15}, choose a scaling function
			$\zeta\in C_c^2(\mathbb R^{d+1})$ as in Remark~\ref{asdada} with
			$\operatorname{supp}_t\zeta\subset[1,K_0]$. For every integer
			$n\ge0$ and every $z=(t,x)\in\Lambda_n$ with $t>s$, we have
			\[
			\operatorname{supp}_t\zeta_{n,z}
			\subset [t+2^{-2n},\,t+K_0\,2^{-2n}]
			\subset(t,\infty).
			\]
			Since these pairs $(n,z)$ are countable,
			item~\ref{item:gPAM-Ito-adapted} with $\phi=\zeta_{n,z}$ gives
			\begin{equation}\label{eq:gPAM-Ito-scaling}
				\left\langle
				\Pi_z\left[
				\bigl(\Sigma(\RR{\mathcal U}_{s,u_0})\tilde\star\rb\bigr)(z)
				\right],\zeta_{n,z}
				\right\rangle
				=
				W^{1/2,Q}\left(
				\left[
				\zeta_{n,z}\,\Pi_z\bigl[\Sigma(\RR{\mathcal U}_{s,u_0})(z)\bigr]
				\right]^{\mathrm{per}}
				\right)
			\end{equation}
			simultaneously for all such pairs on a single event of full
			probability that may depend on $s,\mu$ and the deterministic
			initial datum $u_0$. The periodized integrand in
			\eqref{eq:gPAM-Ito-scaling} is predictable by
			item~\ref{item:gPAM-Ito-adapted}.
		\end{enumerate}
		\noindent\textbf{Reconstruction of the noise term.}
		The scaling-function identities in item~\ref{item:gPAM-Ito-scaling}
		give the It\^o representation of the noise term after passing to
		the reconstruction limit.
		Fix $T>s$ and $\psi\in C_c^\infty((s,T)\times\mathbb T^d)$, and
		let $\psi_\chi$ be its compactly supported lift from
		Definition~\ref{CHII}. As in \cite[Eq.~(6.3)]{HP15}, define
		\[
		\mathcal R_n\bigl(\Sigma(\RR{\mathcal U}_{s,u_0})\tilde\star\rb\bigr)
		:=
		\sum_{\substack{z=(t,x)\in\Lambda_n\\s<t<T}}
		\left\langle
		\Pi_z\bigl[(\Sigma(\RR{\mathcal U}_{s,u_0})\tilde\star\rb)(z)\bigr],
		\zeta_{n,z}
		\right\rangle\zeta_{n,z}.
		\]
		Since $\gamma_0>0$, these approximations converge pathwise to
		$\mathcal R(\Sigma(\RR{\mathcal U}_{s,u_0})\tilde\star\rb)$ in
		$\mathcal D'((s,T)\times\mathbb R^d)$ (see
		\cite[Theorem~3.23]{Hai14} and \cite[Eq.~(6.2)]{HP15}).
		By compactness of the time support of $\psi_\chi$, for all
		sufficiently large $n$ we have
		\[
		K_0 2^{-2n}<\operatorname{dist}(\operatorname{supp}_t\psi_\chi,\{s,T\}).
		\]
		For such $n$ and every $z=(t,x)\in\Lambda_n$, we have
		\[
		\operatorname{supp}\zeta_{n,z}\cap\operatorname{supp}\psi_\chi
		\ne\varnothing
		\quad\Longrightarrow\quad
		s<t<T
		\quad\text{and}\quad
		\operatorname{supp}_t\zeta_{n,z}\subset(s,T).
		\]
		Pairing
		with $\psi_\chi$ and applying item~\ref{item:gPAM-Ito-scaling}
		to the finitely many contributing terms gives
		\begin{align}\label{PAIRn}
			\left\langle
			\mathcal R_n\bigl(\Sigma(\RR{\mathcal U}_{s,u_0})\tilde\star\rb\bigr),
			\psi_\chi
			\right\rangle
			=
			W^{1/2,Q}(G_n^\psi),
		\end{align}
		where
		\begin{align}\label{GGB}
			G_n^\psi
			=
			\Big[
			\sum_{\substack{z=(t,x)\in\Lambda_n\\s<t<T}}
			\langle\psi_\chi,\zeta_{n,z}\rangle\,\zeta_{n,z}\,
			\Pi_z\bigl[\Sigma(\RR{\mathcal U}_{s,u_0})(z)\bigr]
			\Big]^{\mathrm{per}}.
		\end{align}
		By linearity, the finite sum of the individual It\^o integrals
		with deterministic weights $\langle\psi_\chi,\zeta_{n,z}\rangle$
		is a version of $W^{1/2,Q}(G_n^\psi)$. With this version,
		\eqref{PAIRn} holds for every such $n$ on the full-probability event
		from item~\ref{item:gPAM-Ito-scaling}, independently of $\psi$.
		On this event, for $z\in\Lambda_n$ with
		$\langle\psi_\chi,\zeta_{n,z}\rangle\ne0$, the support of
		$\zeta_{n,z}$ meets $\operatorname{supp}\psi_\chi$.
		Since $d(z,w)\lesssim 2^{-n}$ for
		$w\in\operatorname{supp}\zeta_{n,z}$, both $z$ and $w$ lie in a
		fixed compact subset of $(s,T)\times\mathbb R^d$ for large $n$.
		Thus $\|z,w\|_{P_s}$ is uniformly bounded away from zero and
		$d(z,w)\le\|z,w\|_{P_s}$ for sufficiently large $n$. 
		By \eqref{Asasqqq}, the degree-zero estimate in \eqref{Q00}
		applies to $\Sigma(\RR{\mathcal U}_{s,u_0})$. Combining it with
		$\Pi_z=\Pi_w\Gamma_{w,z}$ and \eqref{Hnasssss},
		\eqref{OPASxzaxsa}, and \eqref{Ik7896508}, we obtain
		\begin{align}\label{UJAKasasasaa}
			\begin{split}
				&\left|
				\Pi_z\bigl[\Sigma(\RR{\mathcal U}_{s,u_0})(z)\bigr](w)
				-\Sigma(u(w))
				\right|\\
				&\qquad =
				\left\|
				\Gamma_{w,z}\Sigma(\RR{\mathcal U}_{s,u_0})(z)
				-\Sigma(\RR{\mathcal U}_{s,u_0})(w)
				\right\|_{\gY}\lesssim
				\frac{d(z,w)^{\gamma_1}}{\|z,w\|_{P_s}^{\gamma_1}}
				\lesssim_\psi 2^{-n\gamma_1}.
			\end{split}
		\end{align}
		The implicit constants may depend on the model and the solution.
		The sums run over the base points selected above, with each
		summand extended by zero outside its scaling support. At fixed
		$w$, the indices with $\zeta_{n,z}(w)\ne0$ lie in a parabolic
		ball of radius $O(2^{-n})$ about $w$, which contains a uniformly
		bounded number of points of $\Lambda_n$. The triangle inequality and \eqref{UJAKasasasaa} give the first
		bound in
		\begin{align}\label{Ikacasa}
			\begin{split}
				&\left|
				\sum_z \langle\psi_\chi,\zeta_{n,z}\rangle\,\zeta_{n,z}(w)
				\Bigl(
				\Pi_z\bigl[\Sigma(\RR{\mathcal U}_{s,u_0})(z)\bigr](w)
				-\Sigma(u(w))
				\Bigr)
				\right|\\
				&\qquad \lesssim_\psi 2^{-n\gamma_1}
				\sum_z |\langle\psi_\chi,\zeta_{n,z}\rangle|\,|\zeta_{n,z}(w)|\\
				&\qquad \lesssim 2^{-n\gamma_1}
				\left(
				\sum_z |\langle\psi_\chi,\zeta_{n,z}\rangle|^2
				|\zeta_{n,z}(w)|^2
				\right)^{1/2}.
			\end{split}
		\end{align}
		The second bound follows from Cauchy--Schwarz on the uniformly
		bounded set of indices with $\zeta_{n,z}(w)\ne0$. Taking the
		$L^2(\R^{d+1})$ norm in $w$ of \eqref{Ikacasa} gives
		\begin{align}\label{UJAKasasasa}
			\begin{split}
				&\left\|
				\sum_z \langle\psi_\chi,\zeta_{n,z}\rangle\,\zeta_{n,z}
				\Bigl(\Pi_z\bigl[\Sigma(\RR{\mathcal U}_{s,u_0})(z)\bigr]
				-\Sigma(u)\Bigr)
				\right\|_{L^2(\mathbb R^{d+1})}\\
				&\qquad \lesssim_\psi 2^{-n\gamma_1}
				\left(
				\sum_z |\langle\psi_\chi,\zeta_{n,z}\rangle|^2
				\|\zeta_{n,z}\|_{L^2(\mathbb R^{d+1})}^2
				\right)^{1/2} \le 2^{-n\gamma_1}\|\psi_\chi\|_{L^2(\mathbb R^{d+1})},
			\end{split}
		\end{align}
		where the last inequality uses the orthonormality of the scaling
		functions. For all sufficiently large $n$, the spatial periodicity of
		$\Sigma(u)$ and the identity $(\psi_\chi)^{\mathrm{per}}=\psi$ give
		\begin{equation}\label{eq:gPAM-Ito-integrand-decomposition}
			\begin{aligned}
				G_n^\psi-\psi\Sigma(u)
				={}&
				\Biggl[
				\underbrace{
					\sum_z \langle\psi_\chi,\zeta_{n,z}\rangle\,\zeta_{n,z}
					\Bigl(\Pi_z\bigl[\Sigma(\RR{\mathcal U}_{s,u_0})(z)\bigr]
					-\Sigma(u)\Bigr)
				}_{E_{n,\mathrm{model}}^\psi}
				\Biggr]^{\mathrm{per}}\\
				&+\Sigma(u)\Biggl[
				\underbrace{
					\sum_{z\in\Lambda_n}
					\langle\psi_\chi,\zeta_{n,z}\rangle\,\zeta_{n,z}
					-\psi_\chi
				}_{E_{n,\mathrm{proj}}^\psi}
				\Biggr]^{\mathrm{per}}.
			\end{aligned}
		\end{equation}
		\begin{itemize}
			\item
			Choose a compact set $K_\psi\subset(s,T)\times\mathbb R^d$ whose
			interior contains $\operatorname{supp}\psi_\chi$. If
			$\langle\psi_\chi,\zeta_{n,z}\rangle\ne0$, the support of
			$\zeta_{n,z}$ meets $\operatorname{supp}\psi_\chi$ and has
			parabolic diameter $O(2^{-n})$. For all sufficiently large $n$,
			all such supports lie in $K_\psi$. Hence both errors
			$E_{n,\mathrm{model}}^\psi$ and $E_{n,\mathrm{proj}}^\psi$ in
			\eqref{eq:gPAM-Ito-integrand-decomposition} are supported in $K_\psi$.
			\item
			For all such $n$, each periodization on $[0,2\pi)^d$ is a sum over
			the finitely many shifts $2\pi k$, $k\in\mathbb Z^d$, for which
			$(s,T)\times([0,2\pi)^d+2\pi k)$ meets $K_\psi$. The triangle
			inequality gives
			\begin{equation}\label{eq:gPAM-Ito-periodization-bound}
				\begin{aligned}
					\bigl\|[E_{n,\mathrm{model}}^\psi]^{\mathrm{per}}\bigr\|_{L^2((s,T)\times\T^d)}
					&\le C_\psi\|E_{n,\mathrm{model}}^\psi\|_{L^2(\mathbb R^{d+1})},\\
					\bigl\|[E_{n,\mathrm{proj}}^\psi]^{\mathrm{per}}\bigr\|_{L^2((s,T)\times\T^d)}
					&\le C_\psi\|E_{n,\mathrm{proj}}^\psi\|_{L^2(\mathbb R^{d+1})},
				\end{aligned}
			\end{equation}
			where $C_\psi$ depends on $K_\psi$ and is independent of $n$.
			\item
			The errors $E_{n,\mathrm{model}}^\psi$ and $E_{n,\mathrm{proj}}^\psi$
			converge pathwise to zero in $L^2(\mathbb R^{d+1})$ by
			\eqref{UJAKasasasa} and \eqref{eq:parabolic-scaling-projection},
			respectively. By \eqref{eq:gPAM-Ito-periodization-bound}, their
			periodizations also converge to zero in $L^2((s,T)\times\T^d)$.
			The decomposition \eqref{eq:gPAM-Ito-integrand-decomposition} and
			the boundedness of $\Sigma$ then give
			\begin{equation}\label{UAIscsda}
				\bigl\|G_n^\psi(\omega)-\psi\Sigma(u(\omega))\bigr\|_{L^2((s,T)\times\T^d)}
				\longrightarrow 0
				\qquad\text{as }n\to\infty.
			\end{equation}
		\end{itemize}
		For each contributing $z$ in \eqref{GGB},
		item~\ref{item:gPAM-Ito-adapted} with $\phi=\zeta_{n,z}$ gives
		a predictable periodized function. By linearity of periodization,
		$G_n^\psi$ is a finite linear combination of these functions
		with deterministic weights $\langle\psi_\chi,\zeta_{n,z}\rangle$,
		so it is predictable.
		Item~\ref{item:gPAM-Ito-adapted} shows that the coefficients of
		$\Sigma(\RR{\mathcal U}_{s,u_0})(t,x)$ are $\mathcal F_t$-measurable
		for $t>s$. In particular, its $\gY$-coefficient $\Sigma(u(t,x))$
		is $\mathcal F_t$-measurable. Thus the continuous process
		$\psi\Sigma(u)$ is adapted and hence predictable.
		
		The periodization bound
		\eqref{eq:gPAM-Ito-periodization-bound} and the boundedness of
		$\Sigma$ show that this difference belongs to
		$L^2((s,T)\times\T^d)$ almost surely.  For all sufficiently large $n$, the difference
		$G_n^\psi-\psi\Sigma(u)$ is supported in $(s,T)\times\T^d$.
		For such $n$, the preceding $L^2$ bound and the boundedness of $Q$
		allow us to define
		\[
		M_n(t)
		:=
		W^{1/2,Q}\!\left(
		\mathbf 1_{(s,t]}\bigl(G_n^\psi-\psi\Sigma(u)\bigr)
		\right),
		\qquad t\in[s,T].
		\]
		Then $M_n$ is a continuous local martingale with
		\[
		\begin{aligned}
			[M_n]_T
			&=\bigl\|G_n^\psi-\psi\Sigma(u)\bigr\|_{\mathcal W^{1/2,Q}}^2\\
			&\le \|Q\|_{\mathcal L(L^2(\T^d))}
			\bigl\|G_n^\psi-\psi\Sigma(u)\bigr\|_{L^2((s,T)\times\T^d)}^2.
		\end{aligned}
		\]
		By \eqref{UAIscsda}, $[M_n]_T\to0$ almost surely. Hence \cite[Section~3, Proposition~I]{Len77} gives
		\[
		M_n(T)
		=
		W^{1/2,Q}(G_n^\psi)-W^{1/2,Q}(\psi\Sigma(u))
		\xrightarrow[n\to\infty]{\mathbb P}0.
		\]
		The left-hand side of \eqref{PAIRn} converges pathwise by
		reconstruction. Uniqueness of the limit in probability
		therefore gives
		\begin{align}\label{TTT}
			\left\langle
			\mathcal R\bigl(\Sigma(\RR{\mathcal U}_{s,u_0})\tilde{\star}\rb\bigr),
			\psi_\chi
			\right\rangle
			&= W^{1/2,Q}(\psi\Sigma(u))
		\end{align}
		on an event of full probability that, for fixed $s,\mu,T$,
		may depend on $u_0$ and $\psi$.
		
		\noindent\textbf{Weak and mild formulations.}
		We reconstruct \eqref{LOAswe}, using \eqref{YHsssNa} for the
		forcing term. Pairing at time \(t>s\) with
		\(\eta\in C^\infty(\T^d)\) and using the spatial symmetry of \(G\)
		gives, in the notation of \eqref{MNAsss},
		\[
		\begin{aligned}
			\langle\mathcal R(\RR{\mathcal U}_{s,u_0})(t),\eta\rangle
			&=\langle u_0,G^s(\eta)(t,\cdot)\rangle+\mu\int_s^t
			\langle\mathcal R(\RR{\mathcal U}_{s,u_0})(\tau),
			G^\tau(\eta)(t,\cdot)\rangle\,\mathrm d\tau\\
			&\quad+\left\langle
			\Bigl[G*\mathcal R\bigl(
			\mathbf{R}_s^+(\Sigma(\RR{\mathcal U}_{s,u_0})\tilde\star\rb)
			\bigr)\Bigr](t),\eta
			\right\rangle.
		\end{aligned}
		\]
		We use the same identity at time \(r\) with test function
		\(\Delta\eta\), integrate from \(s\) to \(t\), and subtract the
		result from the identity above. By Fubini and
		\(\int_\tau^t G^\tau(\Delta\eta)(r,\cdot)\,\mathrm dr
		=G^\tau(\eta)(t,\cdot)-\eta\) for \(s\le\tau<t\), we obtain
		\begin{equation}\label{eq:gPAM-weak-bracket}
			\begin{aligned}
				&\langle\mathcal R(\RR{\mathcal U}_{s,u_0})(t),\eta\rangle
				=\langle u_0,\eta\rangle
				+\int_s^t
				\langle\mathcal R(\RR{\mathcal U}_{s,u_0})(\tau),
				(\Delta+\mu)\eta\rangle\,\mathrm d\tau\\
				&\qquad+
				\underbrace{\left[
					\left\langle
					\Bigl[G*\mathcal R\bigl(
					\mathbf{R}_s^+(\Sigma(\RR{\mathcal U}_{s,u_0})\tilde\star\rb)
					\bigr)\Bigr](t),\eta
					\right\rangle
					-\int_s^t
					\left\langle
					\Bigl[G*\mathcal R\bigl(
					\mathbf{R}_s^+(\Sigma(\RR{\mathcal U}_{s,u_0})\tilde\star\rb)
					\bigr)\Bigr](\tau),\Delta\eta
					\right\rangle\,\mathrm d\tau
					\right]}_{B_\eta(t)}.
			\end{aligned}
		\end{equation}
		For \(\vartheta\in C_c^\infty((s,T))\), set
		\(\psi(\tau,x)=\vartheta(\tau)\eta(x)\) and let \(\psi_\chi\) be
		its lift from Definition~\ref{CHII}. By integration by parts and
		\((\partial_\tau-\Delta)G=\delta_0\), the distributional time
		derivative of \(B_\eta\) satisfies
		\begin{equation}\label{eq:gPAM-bracket-derivative}
			\langle B_\eta',\vartheta\rangle
			=
			\left\langle
			\mathcal R\bigl(
			\mathbf{R}_s^+(\Sigma(\RR{\mathcal U}_{s,u_0})\tilde\star\rb)
			\bigr),\psi_\chi
			\right\rangle
			=
			\left\langle
			\mathcal R\bigl(\Sigma(\RR{\mathcal U}_{s,u_0})\tilde\star\rb\bigr),
			\psi_\chi
			\right\rangle.
		\end{equation}
		The second equality follows from locality of reconstruction, since
		\(\psi_\chi\) is supported strictly after \(s\), where
		\(\mathbf{R}_s^+\) acts as the identity. This derivative identity allows us to use \eqref{TTT} to identify
		$B_\eta$ as the It\^o term in the weak equation.
		Fix \(s<t<T\) and \(\eta\in C^\infty(\T^d)\). Choose a nonnegative
		\(m\in C_c^\infty((0,1))\) with unit integral and set, for
		\(0<\varepsilon<T-t\),
		\[
		m_\varepsilon(r)=\varepsilon^{-1}m(r/\varepsilon),
		\qquad
		\vartheta_\varepsilon=m_\varepsilon*\mathbf 1_{(s,t]}.
		\]
		Then \(\vartheta_\varepsilon\in C_c^\infty((s,T))\) and
		\(\vartheta_\varepsilon'
		=m_\varepsilon(\cdot-s)-m_\varepsilon(\cdot-t)\).
		Choose a deterministic sequence \(\varepsilon_j\downarrow0\) in
		\((0,T-t)\). Applying \eqref{TTT} and
		\eqref{eq:gPAM-bracket-derivative} with
		\(\psi=\vartheta_{\varepsilon_j}\eta\) and changing variables gives
		\begin{align*}
			W^{1/2,Q}(\vartheta_{\varepsilon_j}\Sigma(u)\eta)
			&=
			\left\langle
			\mathcal R\bigl(\Sigma(\RR{\mathcal U}_{s,u_0})\tilde{\star}\rb\bigr),
			(\vartheta_{\varepsilon_j}\eta)_\chi
			\right\rangle\\
			&=-\int_s^T B_\eta(\tau)\vartheta_{\varepsilon_j}'(\tau)\,
			\mathrm d\tau\\
			&=\int_0^1
			\bigl[B_\eta(t+\varepsilon_j r)-B_\eta(s+\varepsilon_j r)\bigr]
			m(r)\,\mathrm dr.
		\end{align*}
		For the fixed \(t\) and \(\eta\), the tests form a deterministic
		countable family, so this identity holds almost surely for all
		\(j\) simultaneously. By \eqref{eq:gPAM-weak-bracket} and the
		continuity of \(u\) on \([s,T]\) with \(u(s)=u_0\), the function
		\(B_\eta\) extends continuously to \([s,T]\) with \(B_\eta(s)=0\).
		Hence
		\[
		\int_0^1
		\bigl[B_\eta(t+\varepsilon_j r)-B_\eta(s+\varepsilon_j r)\bigr]
		m(r)\,\mathrm dr
		\longrightarrow B_\eta(t)
		\qquad\text{almost surely}.
		\]
		Since \(0\le\vartheta_{\varepsilon_j}\le1\) and
		\(\vartheta_{\varepsilon_j}\to\mathbf 1_{(s,t]}\) almost everywhere,
		the It\^o isometry and boundedness of \(Q\) and \(\Sigma\) give
		convergence of $W^{1/2,Q}(\vartheta_{\varepsilon_j}\Sigma(u)\eta)$ in \(L^2(\Omega)\) to
		\(W^{1/2,Q}(\mathbf 1_{(s,t]}\Sigma(u)\eta)\). The two limits agree almost surely for each fixed \(t\in(s,T)\).
		Taking a countable dense set of times and using continuity of both
		processes, we substitute the identity for \(B_\eta\) into
		\eqref{eq:gPAM-weak-bracket} to obtain
		\begin{equation}\label{eq:gPAM-weak-Ito}
			\begin{aligned}
				&\langle\mathcal R(\RR{\mathcal U}_{s,u_0})(t),\eta\rangle
				=\langle u_0,\eta\rangle
				+\int_s^t
				\langle\mathcal R(\RR{\mathcal U}_{s,u_0})(\tau),
				(\Delta+\mu)\eta\rangle\,\mathrm d\tau\\
				&\qquad+
				W^{1/2,Q}\bigl(\mathbf 1_{(s,t]}\Sigma(u)\eta\bigr).
			\end{aligned}
		\end{equation}
		This identity holds for all \(t\in[s,T]\) on an event of full
		probability that may depend on \(u_0\) and \(\eta\).
		Let \((\eta_k)_{k\ge0}\) be a real orthonormal Fourier basis of
		\(L^2(\T^d)\), with \(-\Delta\eta_k=\lambda_k\eta_k\). For fixed
		\(u_0\), the countable intersection of the events for these tests
		has full probability. On this event, \eqref{eq:gPAM-weak-Ito}
		holds with \(\eta=\eta_k\) for every \(k\ge0\) and all \(t\in[s,T]\).
		In particular, for each \(k\ge0\), set
		\(u_k(t)=\langle\mathcal R(\RR{\mathcal U}_{s,u_0})(t),\eta_k\rangle\).
		Applying the It\^o product rule to \(e^{\lambda_k(t-s)}u_k(t)\)
		in \eqref{eq:gPAM-weak-Ito} with \(\eta=\eta_k\) gives
		\begin{align*}
			u_k(t)
			&=e^{-\lambda_k(t-s)}\langle u_0,\eta_k\rangle
			+\mu\int_s^t e^{-\lambda_k(t-\tau)}u_k(\tau)\,\mathrm d\tau\\
			&\quad+
			W^{1/2,Q}\!\left(
			\mathbf 1_{(s,t]}(\tau)\,
			e^{-\lambda_k(t-\tau)}\Sigma(u(\tau))\eta_k
			\right).
		\end{align*}
		Let \(M_f\) denote multiplication by \(f\) on \(L^2(\T^d)\),
		and let \(q_j\) be the Fourier multiplier of \(Q\) at
		\(j\in\mathbb Z^d\). 
		For \(0<r\le1\) and \(f\in L^\infty(\T^d)\), we have
		\begin{align}
			\|e^{r\Delta}M_fQ^{1/2}\|_{\mathrm{HS}}^2
			&\lesssim
			\sum_{m\in\mathbb Z^d}|\widehat f(m)|^2
			\sum_{j\in\mathbb Z^d}q_j e^{-2r|j+m|^2}
			\label{eq:gPAM-Ito-HS-Fourier}\\
			&\lesssim r^{-\overline{\kappa}}\|f\|_{L^2(\T^d)}^2,
			\label{eq:gPAM-Ito-HS-bound}
		\end{align}
		where \(\overline{\kappa}=d/2-\beta\) for \(H=\frac12\).
		The bound \eqref{eq:gPAM-Ito-HS-Fourier} follows from Parseval's
		identity in the complex Fourier basis. For
		\eqref{eq:gPAM-Ito-HS-bound}, set \(R=r^{-1/2}\) and split the
		inner sum at \(|j|=R\). Using \(q_j\lesssim(1+|j|^2)^{-\beta}\),
		we obtain
		\begin{equation}\label{eq:gPAM-Ito-shifted-sum}
			\begin{aligned}
				\sum_{j\in\mathbb Z^d}q_j e^{-2r|j+m|^2}
				&\lesssim
				\sum_{|j|\le R}(1+|j|^2)^{-\beta}
				+R^{-2\beta}\sum_{j\in\mathbb Z^d}e^{-2r|j+m|^2}\\
				&\lesssim R^{d-2\beta}=r^{-\overline{\kappa}},
			\end{aligned}
		\end{equation}
		uniformly in \(m\in\mathbb Z^d\). 
		Since \(\overline{\kappa}<1\) and \(\Sigma\) is bounded, this
		estimate and the semigroup property ensure that the stochastic
		convolution below is \(L^2(\T^d)\)-valued. By completeness of
		the Fourier basis, the identities for \(u_k(t)\) yield the
		mild It\^o formulation for each fixed \(t\in(s,T]\), almost surely,
		\begin{align*}
			\mathcal R(\RR{\mathcal U}_{s,u_0})(t)
			&=G^s(u_0)(t,\cdot)
			+\mu\int_s^t G^\tau(u(\tau))(t,\cdot)\,\mathrm d\tau\\
			&\quad+\int_s^t e^{(t-\tau)\Delta}
			M_{\Sigma(u(\tau))}\,\mathrm dW_\tau^Q.
		\end{align*}
		The reconstructed process provides a continuous version of the
		right-hand side with initial value \(u_0\). By uniqueness of mild
		solutions, it coincides with the It\^o solution on \([s,T]\)
		almost surely. Intersecting these events along a sequence
		\(T\uparrow\infty\) gives the claimed identification for all
		\(t\ge s\) on a single event of full probability that may depend
		on \(u_0\).
	\end{proof}

	\subsection*{Acknowledgements}
	\label{sec:acknowledgements}
	The authors acknowledge funding by the Deutsche Forschungsgemeinschaft (DFG, German Research Foundation) - CRC/TRR 388 "Rough Analysis, Stochastic Dynamics and Related Fields" - Project ID 516748464.
	\\
	\\
	\textbf{Declaration on the use of AI tools.}
	The authors acknowledge the use of OpenAI tools for language and
	stylistic editing, checking notation and mathematical arguments,
	correcting typographical errors, and refining the presentation of
	standard definitions and the literature review. All underlying
	mathematical ideas are due to the authors. The proofs were developed
	solely by the authors, apart from the acknowledged AI assistance
	with Lemma~\ref{TEH}. The authors take full responsibility for the
	content of the manuscript.
	\bibliographystyle{alpha}
	\bibliography{refs}
\end{document}